\documentclass[reqno]{amsart}
\usepackage[T1]{fontenc}
\usepackage[utf8]{inputenc}
\usepackage{amsmath,amsthm,amssymb,mathtools,mathrsfs,esint}
\usepackage{microtype,enumitem}
\usepackage[dvipsnames]{xcolor}
\usepackage{tikz,float}
\usepackage{xurl}
\definecolor{paperlink}{RGB}{0,0,114}
\usepackage[colorlinks=true,linktoc=all,linkcolor=black,citecolor=orange,urlcolor=red!40!black]{hyperref}
\usepackage[margin=1.05in]{geometry}
\usepackage[backend=biber,style=trad-abbrv,maxnames=99,maxalphanames=9,
isbn=false,giveninits=true,doi=false,url=true]{biblatex}
\allowdisplaybreaks[4]
\numberwithin{equation}{section}

\newtheorem{theorem}{Theorem}[section]
\newtheorem{proposition}[theorem]{Proposition}
\newtheorem{lemma}[theorem]{Lemma}
\newtheorem{corollary}[theorem]{Corollary}
\theoremstyle{definition}

\newtheorem{example}[theorem]{Example}
\newtheorem{analyticinput}[theorem]{Assumption}
\theoremstyle{remark}
\newtheorem{remark}[theorem]{Remark}
\setlist[enumerate,1]{label=\textup{(\roman*)},leftmargin=2em,itemsep=.2\baselineskip}
\setlist[itemize,1]{leftmargin=2em,itemsep=.2\baselineskip}
\DeclareMathOperator{\Ric}{Ric}
\DeclareMathOperator{\tr}{tr}
\DeclareMathOperator{\diam}{diam}
\DeclareMathOperator{\dist}{dist}
\DeclareMathOperator{\osc}{osc}
\DeclareMathOperator{\supp}{supp}

\DeclareMathOperator{\PSH}{PSH}
\DeclareMathOperator{\Vol}{Vol}
\newcommand{\ddc}{dd^c}
\newcommand{\cA}{\mathcal{A}}
\newcommand{\cB}{\mathcal{B}}
\newcommand{\cC}{\mathcal{C}}

\newcommand{\cE}{\mathcal{E}}
\newcommand{\cG}{\mathcal{G}}
\newcommand{\cL}{\mathcal{L}}
\newcommand{\cO}{\mathcal{O}}
\newcommand{\cR}{\mathcal{R}}
\newcommand{\cT}{\mathcal{T}}
\newcommand{\cX}{\mathcal{X}}
\newcommand{\CC}{\mathbb{C}}
\newcommand{\DD}{\mathbb{D}}
\newcommand{\PP}{\mathbb{P}}
\newcommand{\QQ}{\mathbb{Q}}
\newcommand{\RR}{\mathbb{R}}
\newcommand{\TT}{\mathbb{T}}
\newcommand{\ZZ}{\mathbb{Z}}
\renewcommand{\Re}{\operatorname{Re}}
\renewcommand{\Im}{\operatorname{Im}}
\DeclareMathOperator{\pr}{pr}
\DeclareMathOperator{\Div}{div}
\DeclareMathOperator{\Dom}{Dom}
\DeclareMathOperator{\initial}{in}
\DeclareMathOperator{\gr}{gr}
\DeclareMathOperator{\Id}{Id}
\DeclareMathOperator{\ord}{ord}
\DeclareMathOperator{\Spec}{Spec}
\DeclareMathOperator{\rank}{rank}
\DeclareMathOperator{\Span}{span}
\DeclareMathOperator{\diag}{diag}
\DeclareMathOperator{\Cl}{Cl}
\DeclareMathOperator{\Ran}{Ran}

\title{Complete Ricci-flat K\"ahler metrics with prescribed asymptotic cones}
\author{Junbang Liu}
\address{Department of Mathematics, The Hong Kong University of Science and Technology, Clear Water Bay, Kowloon, Hong Kong}
\email{junbangliu@ust.hk}


\hypersetup{pdftitle={Complete Ricci-flat Kahler metrics with prescribed asymptotic cones},bookmarksdepth=2}
\begin{document}
\begin{abstract}
Given a Ricci-flat K\"ahler cone, a normal affine variety $X'$ degenerating to $\cC$ by a negative valuation, and a smooth model $X\to X'$ with torsion $K_X$, we construct a complete Calabi-Yau metric on $X$ with Euclidean volume growth and the prescribed asymptotic cone in any given K\"ahler class, which confirms Sun--Zhang's conjecture~\cite[Conjecture 5.2]{SZ26}. Together with the two-step degeneration theory at infinity of Sun--Zhang, it gives an algebro-geometric characterization of complete Ricci-flat K\"ahler manifolds with Euclidean volume growth. 
\end{abstract}
\maketitle

\tableofcontents

\section{Introduction}\label{introduction}
Searching for canonical metrics in a given class is a basic problem in K\"ahler geometry. For the case of K\"ahler-Einstein metrics on compact manifolds, we have a well understood theory by Yau's seminal work~\cite{Yau78} of solving Calabi's conjecture (nonpositive first Chern class), and Chen--Donaldson--Sun's theorem for the Fano case~\cite{CDS1,CDS2,CDS3}. 
For the noncompact case, the foundational work was done by Tian--Yau~\cite{TY90,TY91}, where they extended the method of solving a complex Monge-Amp\`ere equation to certain complete noncompact K\"ahler manifolds (see also Cheng--Yau~\cite{CY80}), and constructed a complete noncompact Ricci-flat K\"ahler metric. Those techniques are developed into currently so called Tian-Yau-Hein's package~\cite{Hei10}. The basic ideas are firstly, constructing a model metric, with good asymptotic geometry at infinity, and then solving a complex Monge-Amp\`ere equation to correct the volume form. One common feature is that the good geometry at infinity gives weighted linear elliptic estimates, which allows one to perform the continuity method to solve the nonlinear equation. Those appear in, for example~\cite{BK90,Joy01a,Joy01b,vC11,CH13,CH15,CDR19,Li19,Sze19,CR21,CR26}. To mention some: Conlon--Rochon characterize the complete Calabi-Yau metrics converging to a smooth cone at a polynomial rate as crepant resolutions of negative-weight deformations of the cone. When the cone is singular, the situation becomes more complicated. Joyce handled the case $\CC^n/G$, where it is called quasi-ALE in~\cite{Joy01b}. Conlon--Degeratu--Rochon~\cite{CDR19} developed quasi-asymptotically conical Calabi--Yau constructions beyond the quotient. Li~\cite{Li19} constructed a metric on $\CC^3$ with tangent cone $\CC\times(\CC^2/\ZZ_2)$. For higher dimensions, Sz\'ekelyhidi~\cite{Sze19} and Conlon--Rochon~\cite{CR21} constructed non-flat Calabi-Yau metrics on $\CC^n$, $n\ge3$, with tangent cones at infinity of the form $\CC\times V$, where $V\subset\CC^n$ is a Ricci-flat K\"ahler hypersurface cone with an isolated singularity at $0$. More recently, Conlon--Rochon~\cite{CR26} treat certain smoothings of products by warped quasi-asymptotically conical geometry. Chiu--Conlon--Rochon~\cite{CCR26} studied the case of smoothings of nonproduct 3-dim Calabi--Yau cones with orbifold singularities. Langlais--Majewski~\cite{LM26} studied the case where both small resolutions of the conifold $\{z_1^2+\cdots+z_4^2=0\}\subset\CC^4$, with tangent cone at infinity $\CC\times(\CC^2/\ZZ_2)$. A natural question is to develop a method to construct complete Calabi-Yau metrics for general singular cones.  

On the other hand, Donaldson--Sun~\cite{DS14,DS17} developed an algebraic description of local tangent cones of noncollapsed K\"ahler--Einstein limits, with further developments in~\cite{LS21,LWX21}. For the corresponding theory at infinity, let $(X,g)$ be a complete Ricci-flat K\"ahler manifold with Euclidean volume growth. Its ring of polynomial-growth holomorphic functions is defined as 
\[
 \cR_g=\{f\in\cO(X):|f(x)|\le C_f(1+d_g(x,x_0))^{a_f}
                         \text{ for some }C_f,a_f\}.
\]
The growth degree defines a valuation $v$ and an associated graded ring. The algebraic description has two degenerations
\[
 X'_g=\Spec\cR_g
   \ \rightsquigarrow\ W=\Spec\gr_v\cR_g
   \ \rightsquigarrow\ \cC,
\]
where $\cC$ is a metric asymptotic cone. Under the additional assumption of quadratic curvature decay, Sun--Zhang~\cite[Theorems~1.1--1.2]{SZ23} proved that $W\cong\cC$ and obtained polynomial convergence of the metric. More recently, they~\cite[Theorems~1.1--1.2]{SZ26} removed the curvature-decay assumption, and showed finite generation of $\cR_g$, projectivity and crepancy of the evaluation map $X\to X'_g$, and uniqueness of the metric asymptotic cone. Their no-semistability theorem again gives $W\cong\cC$. Their conjecture~5.2 in~\cite{SZ26} asks for the converse construction of complete Calabi-Yau metrics in any given class. We confirm their conjecture. 

Now we describe the setting. Let $\pi:X\to X'$ be a proper bimeromorphic holomorphic map from a connected smooth K\"ahler manifold to a connected normal affine variety of complex dimension $n\ge2$. Let $(\cC,d_{\cC},O)$ be a normal affine variety and also a Ricci-flat K\"ahler cone of complex dimension $n$, with vertex $O$ and positive Reeb grading. Write $R(Z)$ for the coordinate ring of an affine variety $Z$. Assume that $mK_X$ is holomorphically trivial for some positive $m$. By~\cite[Theorem~2.13]{SZ26}, $X$ has an algebraic structure for which $\pi$ is projective. Fix this structure, and assume that for some $m>0$ and a negative valuation $v$ on $R(X')$,
\[
 K_X^{\otimes m}\simeq\cO_X\quad\text{algebraically},
 \qquad \gr_vR(X')\simeq R(\cC)
       \quad\text{as Reeb-graded algebras}.
\]
Section~\ref{algebraic data} gives the precise cone and valuation conventions. Fix a real K\"ahler class $\alpha\in H^2(X,\RR)$ and a smooth K\"ahler representative $\omega_\alpha\in\alpha$. For a Riemannian metric $g$, put $B_g(x,R)=\{y:d_g(x,y)<R\}$. We write $\mathrm{pGH}$ for pointed Gromov--Hausdorff convergence.

\begin{theorem}\label{main theorem}
Under these hypotheses(more precisely, assumption~\ref{geometric assumptions}), there is $u\in C^\infty(X,\RR)$ such that
 \begin{enumerate}
  \item $\omega=\omega_\alpha+i\partial\bar\partial u>0$, $\Ric(\omega)=0$, and the associated Riemannian metric $g_\omega$ is complete;
  \item for every $x_0\in X$ there is $c>0$ such that $\Vol_{g_\omega}B_{g_\omega}(x_0,R)\ge cR^{2n}$ for $R\ge1$;
  \item for every $x_0\in X$,
   \[
    (X,R^{-2}g_\omega,x_0)\xrightarrow[R\to\infty]{\mathrm{pGH}}
        (\cC,d_{\cC},O).
   \]
 \end{enumerate}
\end{theorem}

We can apply this theorem to the example $X=\{z_1z_2^2+z_3^2+z_4^2=-1\}\subset \CC^4$. 
Chiu--Conlon--Rochon~\cite[Example~3.2]{CCR26} constructed complete Calabi--Yau metrics on the smoothings
\[
 z_1z_2^2+z_3^2+z_4^2=z_1^k+1,\qquad k=1,2,3,
\]
with tangent cone at infinity $
\{z_1z_2^2+z_3^2+z_4^2=0\}\subset\mathbb C^4$. They explicitly ask about the constant deformation in~\cite[Remark~3.5]{CCR26}. We can apply our theorem to answer their question.

\begin{example}
Every real K\"ahler class on $X=\{z_1z_2^2+z_3^2+z_4^2=-1\}\subset\CC^4$, 
contains a complete Ricci-flat K\"ahler metric with Euclidean volume growth, and tangent cone $(\cC=\{z_1z_2^2+z_3^2+z_4^2=0\}, d_\cC)$. Here $d_{\cC}$ is a toric Ricci-flat K\"ahler cone metric with dilations $\Lambda_R(z)=(R^{d_i}z_i)_{i=1}^4$, where
\begin{equation}\label{example reeb weights}
 (d_1,d_2,d_3,d_4)
 =\left(3-\sqrt3,\sqrt3,\frac{3+\sqrt3}{2},\frac{3+\sqrt3}{2}\right).
\end{equation}
\end{example}
\begin{proof}
Put $Q(z)=z_1z_2^2+z_3^2+z_4^2$. Since
\[
 dQ=(z_2^2,2z_1z_2,2z_3,2z_4),\qquad
 \{dQ=0\}=\{z_2=z_3=z_4=0\}\subset\{Q=0\},
\]
the hypersurface $X=\{Q=-1\}$ is smooth. The subset $X\cap\{z_2\ne0\}$ is isomorphic to $\CC^*\times\CC^2$, so $X$ is connected. 
\[
 \Omega_X=\operatorname{Res}_{X}
 \frac{dz_1\wedge dz_2\wedge dz_3\wedge dz_4}{z_1z_2^2+z_3^2+z_4^2+1}
\]
is a nowhere-zero algebraic section of $K_X$.

The cone $\cC=\{Q=0\}$ is an irreducible normal Gorenstein hypersurface. Changing variables as $w_3=z_3+iz_4$ and $w_4=-z_3+iz_4$, the equation of $\cC$ becomes $w_3w_4=z_1z_2^2$. The open subset $\cC\cap\{z_1z_2w_3w_4\ne0\}$ is a dense torus $(\CC^*)^3$, with coordinates $(z_1,z_2,w_3)$ and $w_4=z_1z_2^2/w_3$. Its torus action extends to $\cC$. By Berman's theorem~\cite[Theorem~1.3]{Ber23}, there is a toric Ricci-flat K\"ahler metric on $\cC$ with Reeb weights~\eqref{example reeb weights}. By~\cite[Lemma~3.1]{CCR26}, the metric is smooth in the sense of orbifold away from $O$. 

We use these weights to filter $R(X)$. For each $a\ge0$, let
\[
 R_{\le a}=\Span_{\CC}\{z^\beta|_X:
       \beta\in\ZZ_{\ge0}^4, \sum_i d_i\beta_i\le a\}.
\]
The monomials $z_1z_2^2$, $z_3^2$ and $z_4^2$ in $Q$ have respective weights
\[
 d_1+2d_2=3+\sqrt3,\qquad
 2d_3=3+\sqrt3,\qquad
 2d_4=3+\sqrt3.
\]
For every nonzero polynomial $P$, write $P_{\rm top}$ for its highest-weight part. Then
\[
 \bigl(P(Q+1)\bigr)_{\rm top}=P_{\rm top}Q,
 \qquad
 \gr R(X)\simeq\CC[z_1,z_2,z_3,z_4]/(Q)=R(\cC).
\]
Since this graded ring is a domain, the induced degree $d(f)=\min\{a:f\in R_{\le a}\}$ is additive on products of nonzero functions. Thus $v=-d$, with $v(0)=+\infty$, is a negative valuation. Moreover, $\gr_vR(X)\simeq R(\cC)$ as graded algebras. So we can apply Theorem~\ref{main theorem} with $X'=X$, $\pi=\Id_X$ and $m=1$.
\end{proof}

\medskip\noindent\textbf{Ideas in the proof.}
We solve a family of complex Monge--Amp\`ere equations on a projective compactification of $X$. The projective closures of the rescaled affine varieties $\overline{X_t'}$ converge to a projective compactification $\overline{\cC}$ of the cone. By prescribing the canonical volume form on fixed affine regions, we obtain Ricci-flat metrics on expanding domains of $X$ after undoing the rescaling. Their rescaled potentials converge uniformly to the cone potential, including near the vertex, and their rescaled metrics converge smoothly on compact subsets away from the vertex and singular locus of $\cC$.

The main difficulty is to obtain a smoothly convergent subsequence on fixed compact subsets of $X$ without rescaling. Any fixed compact subset approaches the cone vertex after rescaling, which may be singular, so convergence on the regular part of $\cC$ supplies no uniform metric bounds there. Inspired by Chiu--Sz\'ekelyhidi~\cite{CS23}, we compare the potentials at successively smaller scales and correct the low-degree harmonic terms in their differences by subtracting pluriharmonic functions and changing the comparison coordinates. With a suitable choice of initial coordinates, we obtain uniform estimates on every fixed compact subset of $X$ and hence a smooth subsequential limit. 

For the uniform estimates, we adapt Di Nezza--Guedj--Guenancia's work on uniform bounds for $\alpha$-invariants~\cite{DGG26} and Guo--Phong--Song--Sturm's work on Sobolev inequalities on singular K\"ahler spaces~\cite{GPSS23}. An ingredient of independent interest is that, by combining closeness of the K\"ahler potentials with a Schwarz-type estimate, we obtain a local $C^2$ bound independent of the boundary maximum of the $C^2$ norm. Now we sketch steps of the proof. 

\begin{enumerate}[label=\arabic*.,leftmargin=2em]
 \item There are normal projective compactifications $X\subset Y$ and $X'\subset\overline{X'}$ so that $\pi$ extends to a projective birational map $\bar\pi:Y\to\overline{X'}$ with $\bar\pi^{-1}(X')=X$, and the K\"ahler class $\alpha$ is also extended: there is a K\"ahler form $\bar\omega_*$ on $Y$, so that $\omega_*:=\bar\omega_*|_X$, $[\omega_*]=\alpha$. We will construct a family of K\"ahler metrics by solving Monge--Amp\`ere equations on this fixed compact space $Y$.

 \item 
We embed $\cC$ into $\CC^N$ by homogeneous functions $z_1,\ldots,z_N$ of weights $d_i>0$ and choose $f_i\in R(X')$ whose leading terms are $z_i$. For $R>0$, define $F_R:X\to\CC^N$ by $F_R=(R^{-d_i}f_i\circ\pi)_{i=1}^N$. For each admissible pair $(R,A)$ in~\eqref{admissible matrices}, where $A$ is a cone automorphism, one can choose a K\"ahler form $\eta_{R,A}$ on $Y$ with $[\eta_{R,A}|_X]=R^{-2}\alpha$ and a positive measure $\mu_{R,A}$ with the same total mass as $\eta_{R,A}^n$. We solve
 \[
 (\eta_{R,A}+dd^cv_{R,A})^n=\mu_{R,A}\quad\text{on }Y.
 \]
Let $\mu_X=|\Omega_X|^{2/m}$ be the canonical measure on $X$. For a fixed large $L_0>0$, we prescribe the volume measure $\mu_{R,A}=R^{-2n}\mu_X$ on $\{x\in X:|AF_R(x)|<2L_0\}$. The reason that we add the automorphism $A$ into the equation comes from the decomposition of homogeneous harmonic functions of degree at most $2$ on the cone. And we use this to correct the metric we obtained from the solutions to complex Monge-Amp\`ere equations. 

 \item On $X$, we write the solution metrics as $\omega_{R,A}=R^{-2}\omega_*+dd^cu_{R,A}$. Let $r$ be a fixed continuous extension of the cone radius to $\CC^N$. With suitable prescribed measures and normalized potentials, for every fixed $0<L<2L_0$ we prove the convergence of the potentials and the uniform Schwarz estimates:
 \begin{gather*}
  \sup_{\{|AF_R|\le L\}}\left|u_{R,A}-\frac{r(AF_R)^2}{2}\right|
       \longrightarrow0\quad\text{as }R\to\infty,\\
  \sup_{\{|AF_R|\le L\}}\tr_{\omega_{R,A}}dd^c|AF_R|^2\le C_L.
\end{gather*}
The convergence is uniform in $A$, and $C_L$ is independent of $R,A$. 

 \item At large scales, the potential difference between nearby solutions with the same volume form is approximately harmonic on $\cC$, since $\frac{d}{dt}\omega_u^n=(\Delta_{\omega_u}\frac{d}{dt}u)\omega_u^n$. Those are the candidates to correct the metric to get uniform estimates. We prove that, as in the case of cones with smooth links~\cite[Theorem~2.14]{HS17}, the harmonic functions on $\cC$ with degree at most $2$ can be decomposed as a direct sum of those from pluriharmonic functions and those from automorphisms. The pluriharmonic terms can be subtracted without changing the metric. The automorphism term can be absorbed by changing coordinates. This harmonic correction method is inspired by~\cite{CS23}. 

 \item Then we iterate the harmonic corrections. First, keep one metric fixed and apply finitely many harmonic corrections down to a fixed smaller scale. By choosing the initial coordinates (automorphisms) so that the final coordinate change is unitary, we obtain uniform metric and derivative bounds on fixed compact subsets of $X$. As the starting scale tends to infinity, we extract a smooth subsequential limit. Section~\ref{harmonic iteration} gives the details.

 \item Finally, we prove the required completeness, Euclidean volume growth, and Gromov-Hausdorff convergence of the rescalings to the given cone $\cC$. Completeness follows from the uniform trace estimates. Euclidean volume growth is proved by a similar method of Guo--Phong--Song--Sturm~\cite{GPSS23}. 
\end{enumerate}

\medskip\noindent\textbf{Organization.}
In Section~\ref{algebraic data}, we recall the constructions of the affine degeneration and its canonical measures. In Section~\ref{compactification}, we introduce the projective compactifications and the representative of K\"ahler class $\alpha$. The details of the proof are given in the Appendix~\ref{appendix}. Then in Section~\ref{cone analysis}, we prove some uniform estimates and extend the harmonic decomposition to the singular cone. Section~\ref{uniform estimates} is about the uniform estimates of the family of complex Monge-Amp\`ere equations. And in Section~\ref{harmonic iteration}, we perform the iteration of harmonic corrections and obtain a smooth local limit. Finally, Section~\ref{global geometry} proves completeness, volume growth and convergence to the prescribed cone. 

\textbf{Acknowledgements} The research is partially supported by the Hong Kong General Research Fund \#16305625 of the Hong Kong Research Grants Council.

\textbf{Declaration on the use of AI}. The author had the initial ideas to construct the Ricci-flat K\"ahler metrics on expanding domains on $X$ with uniform trace estimates, in the case where the cone has smooth link and without considering the action of automorphism $A$. We have very rough ideas about harmonic corrections to extract smooth convergent subsequences, but was not able to work it out. AI solved this, by establishing the full harmonic decomposition(Proposition~\ref{harmonic decomposition}) and then the uniform $L^p$-estimates for the volume density for varying automorphisms(which may even not be bounded)~Proposition~\ref{affine density convergence}. Those two are essential to the harmonic correction procedure and the uniform estimates. AI tools are also used to explore related ideas, especially those from algebraic geometry. They are also used to proofread, and improve the arguments.

\section{Algebraic degeneration and canonical measures}\label{algebraic data}
In this section, we describe the family of degenerations from $X'$ to $\cC$ under the assumption that their graded coordinate rings are isomorphic, and we show how the canonical volume form on the smooth model $X$ descends along this family. This follows the algebraic construction in~\cite[Section~2]{SZ26}.

\subsection{Preliminaries}
For a complex variety $Z$, we write $Z^{\rm reg}$ and $Z^{\rm sing}$ for its regular and singular loci. If $Z\subset\CC^N$ is affine, we set
\[
 I_Z=\{Q\in\CC[z_1,\ldots,z_N]:Q|_Z=0\},\qquad R(Z)=\CC[z_1,\ldots,z_N]/I_Z.
\]
We use $d^c=\frac i2(\bar\partial-\partial)$ and $dd^c=i\partial\bar\partial$ throughout the paper. The space $\PSH(Z)$ consists of functions that are locally restrictions of ambient plurisubharmonic functions. For a smooth closed real $(1,1)$-form $\theta$ with local potentials, we define
\[
 \PSH(Z,\theta)=\{u:u+u_\theta\in\PSH(Z)\text{ whenever }dd^cu_\theta=\theta\}.
\]
Smooth functions and forms on $Z$ are defined as local restrictions of smooth ambient functions and forms.

Let $\cC$ be a connected normal affine variety of complex dimension $n\ge2$ whose underlying metric space is a cone over a compact link $L$,
\[
  (\cC,d_{\cC})=C(L)
    =([0,\infty)\times L)/(\{0\}\times L).
\]
Let $O$ be the vertex corresponding to $\{0\}\times L$. We identify $L$ with $\{1\}\times L\subset C(L)$ and put
\[
  r=d_{\cC}(O,\cdot),\qquad
  \cC^\circ=\cC^{\rm reg}\setminus\{O\},\qquad
  L^\circ=L\cap\cC^\circ.
\]
Let $g_{L^\circ}$ be a Riemannian metric on $L^\circ$, and assume that on $\cC^\circ=(0,\infty)\times L^\circ$,
\[
  g_{\cC}=dr^2+r^2g_{L^\circ},\qquad
  \omega_{\cC}=dd^c(r^2/2)>0,\qquad
  \Ric(\omega_{\cC})=0,
\]
where $\omega_{\cC}$ and $g_{\cC}$ are associated via the induced complex structure $J_{\cC}$. We assume that $(\cC,d_{\cC})$ is the metric completion of $(\cC^\circ,g_{\cC})$ and that its metric topology agrees with the analytic topology. The Reeb vector field $\xi=J_{\cC}(r\partial_r)$ generates a dense subgroup of a compact torus $\TT$ whose complexification acts algebraically on $\cC$. The radial dilations are given by $\Lambda_R(r,y)=(Rr,y)$ for $R>0$, and the potential $r^2/2$ is continuous and plurisubharmonic on $\cC$.

The positive Reeb grading on $R(\cC)$ is given by
\[
    R(\cC)=\bigoplus_{a\ge0}R_a(\cC),\qquad
    R_a(\cC)=\{f\in R(\cC):
      f\circ\Lambda_R=R^af\ \text{for all }R>0\},\qquad R_0(\cC)=\CC.
\]
As recalled in Section~\ref{introduction}, for a complete Ricci-flat K\"ahler metric $g$ with Euclidean volume growth, Sun--Zhang~\cite[Theorems~1.1--1.2]{SZ26} show that the growth degree on the ring $\cR_g$ of polynomial-growth holomorphic functions defines a negative valuation whose associated graded variety is isomorphic to the metric asymptotic cone.

In our setting, let $X'$ be a connected normal affine variety of complex dimension $n$. A negative valuation $v:R(X')\to\RR\cup\{+\infty\}$ determines a degree $d=-v$ with $d(0)=-\infty$ and $d(c)=0$ for every $c\in\CC^*$. Moreover, $d(f)\ge0$ for every nonzero $f\in R(X')$, and for all $f,g\in R(X')$,
\[
    d(fg)=d(f)+d(g),\qquad
    d(f+g)\le\max\{d(f),d(g)\}.
\]
We define
\begin{gather*}
    R_{\le a}=\{f\in R(X'):d(f)\le a\},\qquad
    R_{<a}=\{f\in R(X'):d(f)<a\},\\
    \gr_vR(X')=\bigoplus_{a\ge0}R_{\le a}/R_{<a},
\end{gather*}
so that $R_{\le a}/R_{<a}$ consists of the leading terms of degree $a$.

Let $X$ be a connected smooth K\"ahler manifold and let $\pi:X\to X'$ be a proper bimeromorphic holomorphic map. Write $K_X=\bigwedge^nT^{*(1,0)}X$, and assume that $K_X^{\otimes m}$ is holomorphically trivial for some integer $m>0$. By~\cite[Theorem~2.13]{SZ26}, $X$ admits an algebraic structure for which $\pi$ is projective. Since $X'$ is affine, $\pi$ factors for some integer $N_X$ as a closed algebraic embedding followed by projection:
\[
  X\hookrightarrow X'\times\PP^{N_X}\xrightarrow{\pr_1}X'.
\]
We fix this algebraic structure, a real K\"ahler class $\alpha\in H^2(X,\RR)$, and a smooth K\"ahler representative $\omega_\alpha\in\alpha$.

\begin{analyticinput}\label{geometric assumptions}
The data satisfy
  \begin{enumerate}
    \item There is a complex algebra isomorphism $\gr_vR(X')\simeq R(\cC)$ carrying $R_{\le a}/R_{<a}$ onto $R_a(\cC)$ for every $a\ge0$.
    \item $K_X^{\otimes m}\simeq\cO_X$ algebraically for some integer $m>0$.
  \end{enumerate}
\end{analyticinput}

We choose finitely many weights $a>0$ such that the spaces $R_a(\cC)$ generate $R(\cC)$ as an algebra. On each chosen $R_a(\cC)$, we consider the inner product
\[
  \langle f,h\rangle
    =\int_{\cC^\circ}f\overline h e^{-r^2/2}\,\omega_{\cC}^n.
\]
We pick an orthonormal basis in each such space and denote the resulting generators by $z_1,\ldots,z_N$, with $z_i\in R_{d_i}(\cC)$. Then $R(\cC)=\CC[z_1,\ldots,z_N]$ and $\langle z_i,z_j\rangle=\delta_{ij}$ whenever $d_i=d_j$. In these bases, any graded automorphism preserving $r$ preserves the inner product by change of variables, so its matrix is unitary. We will use this normalization later to identify the compact subgroup $K$ in Section~\ref{cone automorphisms}. By Assumption~\ref{geometric assumptions}, we choose $f_i\in R_{\le d_i}$ whose class in $R_{\le d_i}/R_{<d_i}$ corresponds to $z_i$. Since $z_i\in R_{d_i}(\cC)$, we have $z_i(\Lambda_Rx)=R^{d_i}z_i(x)$ for all $x\in\cC$ and $R>0$. So the embedding into $\CC^N$ intertwines the cone dilations with the linear map
\begin{equation}
    \cC\hookrightarrow\CC^N,\qquad
    \Lambda_R(z_1,\ldots,z_N)=(R^{d_1}z_1,\ldots,R^{d_N}z_N).
\end{equation}
We also define
\[
    F_R:X\longrightarrow\CC^N,\qquad
    F_R=(R^{-d_i}f_i\circ\pi)_{i=1}^N,\qquad R>0.
\]
Notice that the lifts $f_1,\ldots,f_N$ generate $R(X')$. Indeed, subtracting a polynomial in the $f_i$ with the same leading term strictly lowers the degree, and the semigroup $\{\sum_i k_id_i:k_i\in\ZZ_{\ge0}\}$ has only finitely many elements below any given bound. Hence $(f_1,\ldots,f_N)$ embeds $X'$ into $\CC^N$. Because the grading is positive and the link $L$ is compact, for every $z\in\cC$ we have
\begin{equation}\label{radius comparison}
  c\sum_i|z_i|^{2/d_i}\le r(z)^2/2\le
  C\sum_i|z_i|^{2/d_i}.
\end{equation}
We extend $r$ continuously to $\CC^N$ with $r(0)=0$ and $r(z)>0$ for all $z\ne0$, so that $r\circ\Lambda_R=Rr$ for every $R>0$. We can construct such an extension by first extending $r$ positively to the compact weighted sphere $\{\sum_i|z_i|^{2/d_i}=1\}$ and then extending homogeneously. We still write $r^2/2$ for the extended potential.

\subsection{Affine coordinates and degeneration}\label{affine convergence}
We set $\boldsymbol d=(d_1,\ldots,d_N)$ and $I_{X'}=\{T\in\CC[z_1,\ldots,z_N]:T(f_1,\ldots,f_N)=0\}$. For $\lambda=(\lambda_1,\ldots,\lambda_N)\in\ZZ_{\ge0}^N$, we write $z^\lambda=\prod_{i=1}^N z_i^{\lambda_i}$, whose weight is $\boldsymbol d\cdot\lambda=\sum_i d_i\lambda_i$. For a nonzero polynomial $T=\sum_\lambda c_\lambda z^\lambda$, we let $\deg_{\boldsymbol d}T=\max_{c_\lambda\ne0}\boldsymbol d\cdot\lambda$, and for any $q\in\RR^N$ we define the $q$-degree in the same way. Its highest $\boldsymbol d$-weight part is
\begin{gather}
    \initial_{\boldsymbol d}T
      =\sum_{\boldsymbol d\cdot\lambda=\deg_{\boldsymbol d}T}
      c_\lambda z^\lambda,\notag\\
    I_{\cC}=\initial_{\boldsymbol d}I_{X'}
      =(\initial_{\boldsymbol d}T:T\in I_{X'}),\label{initial ideal}
\end{gather}
where the ideal identity follows from $\gr_vR(X')\simeq R(\cC)$.

We order monomials first by $\boldsymbol d$-weight and then lexicographically, and choose a finite monic Gr\"obner basis $T_1,\ldots,T_{N_G}$ of $I_{X'}$ for this order, meaning that the leading monomial of any polynomial in $I_{X'}$ is divisible by the leading monomial of some $T_\nu$. Write $T_\nu=\sum_\lambda c_{\nu\lambda}z^\lambda$. \phantomsection Let $T_{\nu,0}$ be the sum of all terms of maximal $\boldsymbol d$-weight in $T_\nu$:
\[
  T_{\nu,0}:=\initial_{\boldsymbol d}T_\nu
  =\sum_{\boldsymbol d\cdot\lambda=\deg_{\boldsymbol d}T_\nu}
     c_{\nu\lambda}z^\lambda.
\]
Let $z^{\gamma_\nu}$ be the lexicographically largest monomial in $T_{\nu,0}$, which is the leading monomial of both $T_{\nu,0}$ and $T_\nu$. We check that $T_{1,0},\ldots,T_{N_G,0}$ form a Gr\"obner basis of $I_{\cC}$ for the same order. Given any nonzero $H\in I_{\cC}$ with $a=\deg_{\boldsymbol d}H$, we take the degree-$a$ part of an expression for $H$ in the generators~\eqref{initial ideal} to write
\[
  \initial_{\boldsymbol d}H=\sum_j b_j\,\initial_{\boldsymbol d}P_j,
  \qquad P_j\in I_{X'},\quad b_j\ \text{homogeneous of degree }a-\deg_{\boldsymbol d}P_j.
\]
Then $P=\sum_j b_jP_j\in I_{X'}$ satisfies $\initial_{\boldsymbol d}P=\initial_{\boldsymbol d}H$, so $P$ and $H$ share the same leading monomial. Since the $T_\nu$ form a Gr\"obner basis of $I_{X'}$, this leading monomial is divisible by some $z^{\gamma_\nu}$, which is also the leading monomial of $T_{\nu,0}$.

Now fix $\varepsilon_0>0$ sufficiently small (to be specified later). We choose $q\in\ZZ_{>0}^N$ and $b\in\ZZ_{>0}$ satisfying:
\begin{subequations}\label{integral weight choice}
  \begin{enumerate}
    \item The weights approximate the Reeb weights:
      \begin{equation}
        \|q-b\boldsymbol d\|_\infty<\varepsilon_0.
      \end{equation}
    \item For every $k\in\ZZ^N$ and $c\in\ZZ$ satisfying $k\cdot\boldsymbol d=c$,
      \begin{equation}
        k\cdot q=bc.
      \end{equation}
      In particular, monomials of equal $\boldsymbol d$-degree have equal $q$-degree.
    \item For every $\nu$ and $\lambda$ with $c_{\nu\lambda}\ne0$ and $\boldsymbol d\cdot\lambda<\boldsymbol d\cdot\gamma_\nu$,
      \begin{equation}
        q\cdot(\gamma_\nu-\lambda)>0.
      \end{equation}
  \end{enumerate}
\end{subequations}
To see that such $q$ and $b$ exist, simultaneous rational approximation gives integer vectors with $\|q-b\boldsymbol d\|_\infty\to0$, giving~(i). If we choose generators $(k_j,c_j)$ of the subgroup $\{(k,c)\in\ZZ^{N+1}:k\cdot\boldsymbol d=c\}$, then a sufficiently close approximation satisfies
\[
  |k_j\cdot q-bc_j|=|k_j\cdot(q-b\boldsymbol d)|<1.
\]
Since $k_j\cdot q-bc_j$ is an integer, it must be zero, so~(ii) holds on the entire subgroup. Finally, dividing each inequality in~(iii) by $b$ and using $q/b\to\boldsymbol d$, all finitely many strict inequalities in~(iii) hold once the approximation is close enough.

We define
\[
  D_tz=(t^{q_i}z_i)_{i=1}^N,\qquad
  \widetilde T_\nu(z,t)=\sum_\lambda c_{\nu\lambda}
    t^{q\cdot(\gamma_\nu-\lambda)}z^\lambda,
  \qquad \cX'=\{(z,t)\in\CC^N\times\CC:
    \widetilde T_\nu(z,t)=0\ \forall\nu\}.
\]
Since every exponent $q\cdot(\gamma_\nu-\lambda)$ is a nonnegative integer, $\widetilde T_\nu$ is a polynomial in $t$, including at $t=0$. Also, for $s\in\CC^*$,
\[
  T_{\nu,0}(D_sz)=s^{q\cdot\gamma_\nu}T_{\nu,0}(z).
\]
Because the $T_{\nu,0}$ generate $I_{\cC}$, we have $D_s\cC=\cC$. Consider the family map $(z,t)\mapsto t$, and let $X'_t=\{z:(z,t)\in\cX'\}$ be its fiber over $t$.

\begin{lemma}\label{affine degeneration}
  \leavevmode
  \begin{enumerate}
    \item The map $\cX'\to\CC$ is flat and its total space is normal. Its fibers are reduced and irreducible, with $X'_t=D_tX'$ for $t\ne0$ and $X'_0=\cC$.
    \item For every $x\in\cC^{\rm reg}$, there are affine coordinates centered at $x$, numbers $a,t_x>0$, and a holomorphic map
      \[
        \psi:B_{2a}^n\times\{|t|<t_x\}\longrightarrow\CC^{N-n}
      \]
      such that, writing $\psi_t(z)=\psi(z,t)$, the maps $\Phi_t(z)=(z,\psi_t(z))$ parametrize $X'_t$ near $x$. For every integer $j\ge0$ and every $|t|<t_x$,
      \[
        \|\psi_t-\psi_0\|_{C^j(\overline B_a^n)}\le C_{j,x}|t|.
      \]
  \end{enumerate}
\end{lemma}
\begin{proof}
\emph{(i)} For $t\ne0$, we have $\widetilde T_\nu(D_tz,t)=t^{q\cdot\gamma_\nu}T_\nu(z)$, so $X'_t=D_tX'$. We call a monomial $z^\lambda$ standard if it is not divisible by any leading monomial $z^{\gamma_\nu}$. To divide $Q\in\CC[t,z]$ by the $\widetilde T_\nu$, we look at its leading term $c(t)z^\lambda$: if $z^\lambda$ is divisible by some $z^{\gamma_\nu}$, we subtract $c(t)z^{\lambda-\gamma_\nu}\widetilde T_\nu$; otherwise, we move that term to the remainder. Since each step strictly lowers the leading monomial, this procedure terminates with
\[
 Q-[Q]_t\in(\widetilde T_1,\ldots,\widetilde T_{N_G}),\qquad
 [Q]_t=\sum_{\lambda\ \mathrm{standard}}a_\lambda(t)z^\lambda,
 \quad a_\lambda\in\CC[t].
\]
For every $t\ne0$, the standard monomials are linearly independent on $D_tX'$, because their pullbacks under $D_t$ are nonzero scalar multiples of the basis of standard monomials on $X'$. Therefore they are independent over $\CC[t]$, and
\[
 \CC[t,z]/(\widetilde T_1,\ldots,\widetilde T_{N_G})
   =\bigoplus_{\lambda\ \mathrm{standard}}\CC[t]z^\lambda.
\]
This proves that the family is flat and that the remainder is unique, including after setting $t=0$. Since $\widetilde T_\nu(z,0)=T_{\nu,0}(z)$, the central fiber is the reduced variety $\cC$. Away from $t=0$, the family is isomorphic to $X'\times\CC^*$. Along $t=0$, since the family is flat, $t$ is a nonzerodivisor and its quotient is normal, so the total space $\cX'$ is normal by Serre's criterion.

\emph{(ii)} At $x\in\cC^{\rm reg}$, we choose $N-n$ equations $T_{\nu_i,0}$ and permute the ambient coordinates into $(z,w)\in\CC^n\times\CC^{N-n}$ so that
\[
 \det\left(\frac{\partial T_{\nu_i,0}}{\partial w_j}(x)\right)_{i,j=1}^{N-n}\ne0.
\]
Translating $x$ to the origin and applying the holomorphic implicit function theorem, we get
\[
 \{\widetilde T_{\nu_1}=\cdots=\widetilde T_{\nu_{N-n}}=0\}
     =\{(z,\psi(z,t),t)\}
\]
near $(x,0)$. The family $\cX'$ lies inside this smooth graph. By~(i), $\cX'$ is reduced of pure dimension $n+1$, which equals the dimension of the graph, so their germs near $(x,0)$ coincide. Shrinking the product neighborhood slightly, holomorphy of $\psi$ on a slightly larger product gives
\[
 \psi_t-\psi_0=t\int_0^1\partial_t\psi(\cdot,st)\,ds,\qquad
 \|\psi_t-\psi_0\|_{C^j(\overline B_a^n)}\le C_{j,x}|t|.
\]
\end{proof}

For $L>0$, we write $B_L=\{z\in\CC^N:|z|<L\}$ for the ambient Euclidean ball and $\omega_{\rm Euc}=dd^c|z|^2$, whereas intrinsic cone balls are denoted by $\{r<L\}$. We fix $L_0>1$ large enough that $\{r\le3\}\Subset B_{L_0}$ for the ambient extension of $r$. All spatial cutoffs and compact reference data below are chosen after $L_0$ is fixed, and constants may depend on $L_0$ and the initial geometric data.

\subsection{Canonical tensors and measures}\label{canonical forms}
We fix a nowhere-zero algebraic section $\Omega_X$ of $K_X^{\otimes m}$. Let $d\lambda(w)$ be Euclidean volume in holomorphic coordinates $w=(w^1,\ldots,w^n)$, and write
\[
  \Omega_X=a(w)(dw^1\wedge\cdots\wedge dw^n)^{\otimes m},\qquad
  |\Omega_X|^{2/m}=n!|a(w)|^{2/m}\,d\lambda(w).
\]
We set $\mu_X=|\Omega_X|^{2/m}$, and extend canonical measures by zero across singular loci.

For a normal complex variety $Z$ with inclusion $\iota:Z^{\rm reg}\hookrightarrow Z$, we write $K_Z^{[m]}=\iota_*(K_{Z^{\rm reg}}^{\otimes m})$ for the \emph{reflexive pluricanonical sheaf}, and we call $Z$ \emph{$\QQ$-Gorenstein} if $K_Z^{[m]}$ is a line bundle for some $m>0$. On a log resolution $\rho:\widetilde Z\to Z$ with discrepancies $a_j$ and normal-crossing coordinates $w$, a local frame $\sigma$ satisfies
\begin{equation}\label{canonical local density}
 \rho^*|\sigma|^{2/m}=e^{\psi(w)}\prod_j|w^j|^{2a_j}\,d\lambda(w),
 \qquad \psi\in C^\infty.
\end{equation}
Recall that $Z$ is \emph{canonical} when all $a_j\ge0$, and \emph{Kawamata log terminal} (klt) when all $a_j>-1$, which is equivalent to local integrability of these canonical measures.

\begin{lemma}\label{canonical descent}
There is a generator $\Omega_{X'}$ of $K_{X'}^{[m]}$ such that
  \[
    \pi^*\Omega_{X'}=\Omega_X,\qquad
    \pi:\pi^{-1}(X'^{\rm reg})\xrightarrow{\simeq}X'^{\rm reg}.
  \]
On any resolution dominating $X$, the exponents in~\eqref{canonical local density} satisfy $a_j\ge0$.
\end{lemma}
\begin{proof}
To compare vanishing orders on $X$ and $X'$, we choose a nonzero rational $n$-form $\eta$ in their common function field $\CC(X)=\CC(X')$. Then $\Omega_X=h\eta^{\otimes m}$ for some nonzero rational function $h$. Writing $K_X=\Div_X\eta$ and $K_{X'}=\Div_{X'}\eta$, we have $\Div_Xh+mK_X=0$. Since $\pi$ is an isomorphism at the generic point of every hypersurface of $X'$, comparing orders there and pulling back $h$ gives
  \[
    mK_{X'}=-\Div_{X'}h,\qquad
    \pi^*(mK_{X'})=-\Div_Xh=mK_X.
  \]
Hence $\Omega_{X'}:=h\eta^{\otimes m}$ is holomorphic and nowhere zero on $X'^{\rm reg}$. For any holomorphic pluricanonical section $s$ on $U\cap X'^{\rm reg}$, since $X'$ is normal we have $s/\Omega_{X'}\in\cO(U\cap X'^{\rm reg})=\cO(U)$, so $\Omega_{X'}$ generates $K_{X'}^{[m]}$. On any resolution of the smooth manifold $X$, the Jacobian determinant is holomorphic, so the discrepancies $a_j$ are nonnegative. Finally, over $X'^{\rm reg}$ the pullback identity $\pi^*\Omega_{X'}=\Omega_X$ shows that the Jacobian determinant of $\pi$ is nowhere zero, so $\pi$ is a proper local biholomorphism of degree one and hence an isomorphism.
\end{proof}

\begin{lemma}\label{Dolbeault vanishing}
For every $q>0$,
  \[
    H^q(X^{\rm an},\cO_X)=0.
  \]
Equivalently, every smooth $\bar\partial$-closed $(0,q)$-form on $X$ is $\bar\partial$-exact.
\end{lemma}
\begin{proof}
We pass to the finite unramified cover
  \[
    p:\widetilde X=\{\tau\in K_X:\tau^{\otimes m}=\Omega_X\}
      \longrightarrow X.
  \]
Its tautological $n$-form is nowhere zero, so $K_{\widetilde X}=p^*K_X\simeq\cO_{\widetilde X}$. On each connected component, we factor $\pi\circ p$ as a projective birational map $\widetilde\pi:\widetilde X\to\widetilde X'$ followed by a finite map $\widetilde X'\to X'$, with $\widetilde X'$ normal and therefore affine. Applying the Grauert--Riemenschneider vanishing theorem~\cite[Satz~2.3]{GR70} and Cartan's theorem~B on the affine space $\widetilde X'$, we obtain for every integer $q>0$
  \[
    H^q(\widetilde X^{\rm an},K_{\widetilde X})=0.
  \]
The tautological form identifies $K_{\widetilde X}$ with $\cO_{\widetilde X}$, so $H^q(\widetilde X^{\rm an},\cO_{\widetilde X})=0$. Averaging over the finite fibers of $p$ splits the pullback on cohomology, so $H^q(X^{\rm an},\cO_X)=0$ as well.
\end{proof}

Write $K_{\cX'/\CC}^{[m]}$ for the $m$th reflexive power of the \emph{relative canonical sheaf}. Over $t\ne0$, the product identification $(x,t)\mapsto(D_tx,t)$ transports $\Omega_{X'}$ to a \emph{relative pluricanonical tensor} $\Omega_{\rm rel}$, characterized by
\[
 (D_t\pi)^*(\Omega_{\rm rel}|_{X'_t})=\Omega_X.
\]
The next lemma shows that multiplying $\Omega_{\rm rel}$ by a power of $t$ extends it across $t=0$.

\begin{lemma}\label{relative canonical tensor}
There is an integer $c$ such that $\widehat\Omega=t^{-c}\Omega_{\rm rel}$ is a generator of $K_{\cX'/\CC}^{[m]}$. Its restriction $\widehat\Omega_t$ generates $K_{X'_t}^{[m]}$ for every $t$, including $t=0$.
\end{lemma}
\begin{proof}
The rational form $\Omega_{\rm rel}$ has no zeros or poles away from $t=0$. Because the central fiber $X'_0$ is irreducible and cut out with multiplicity one by $t$, there is an integer $c$ such that
  \[
    \Div(\Omega_{\rm rel})=cX'_0,\qquad
    \Div(t^{-c}\Omega_{\rm rel})=0.
  \]
On smooth charts of the family, a meromorphic coefficient with no divisorial zeros or poles is holomorphic and nowhere zero. Since every fiber is normal, the complement of these smooth charts has codimension at least two, so the quotient of any other relative canonical tensor by $\widehat\Omega$ extends across this complement by normality of $\cX'$. Thus $\widehat\Omega$ is a local frame. At any regular point of a fiber $X'_t$, the family map to $t$ is smooth, so restricting $\widehat\Omega$ gives a nowhere-zero generator on $(X'_t)^{\rm reg}$, which generates $K_{X'_t}^{[m]}$ since each fiber is normal (cf.~\cite[proof of Proposition~2.12]{SZ26}).
\end{proof}

\begin{lemma}\label{canonical normalization}
After multiplying $\Omega_X$ by a constant, we have
  \begin{equation}
    (D_t\pi)^*\widehat\Omega_t=t^{bmn}\Omega_X,
    \qquad |\widehat\Omega_0|^{2/m}=\omega_{\cC}^n.
  \end{equation}
The first identity holds for every $t\ne0$. On the central fiber, $\Omega_{\cC}:=\widehat\Omega_0$ satisfies, for every $R>0$ and $s\in\CC^*$,
  \[
    \Lambda_R^*\Omega_{\cC}=R^{mn}\Omega_{\cC},
    \qquad D_s^*\Omega_{\cC}=s^{bmn}\Omega_{\cC}.
  \]
Moreover, its exponents in~\eqref{canonical local density} satisfy $a_j>-1$ on every resolution.
\end{lemma}
\begin{proof}
We first normalize the cone measure. On $\cC^\circ$, set $u=\log(|\Omega_{\cC}|^{2/m}/\omega_{\cC}^n)$. Since $\omega_{\cC}$ is Ricci-flat, we have $dd^cu=0$. Because $n\ge2$, $u$ extends continuously to $\cC$ by Hartogs' theorem at a smooth vertex and by the pluriharmonic extension theorem on normal spaces~\cite[Corollary~2]{Vajaitu01} at singular points. For every $R>0$, we have
\[
 \frac{\Lambda_R^*\Omega_{\cC}}{\Omega_{\cC}}
       \in R(\cC)^*=\CC^*,\qquad
 \Lambda_R^*\omega_{\cC}^n=R^{2n}\omega_{\cC}^n.
\]
Hence, for any fixed $x,y\in\cC^\circ$, letting $R\downarrow0$ gives
\[
 u(x)-u(y)=u(\Lambda_Rx)-u(\Lambda_Ry)
       \longrightarrow u(O)-u(O)=0.
\]
Rescaling $\Omega_X$ by $e^{-mu(O)/2}$, we obtain $|\Omega_{\cC}|^{2/m}=\omega_{\cC}^n$. The holomorphic tensor $\Omega_{\cC}$ then has constant norm and is parallel for the Levi-Civita connection $\nabla$ of $g_{\cC}$. Since $\nabla(r\partial_r)=\Id$, we get $\cL_{r\partial_r}\Omega_{\cC}=mn\Omega_{\cC}$, and hence $\Lambda_R^*\Omega_{\cC}=R^{mn}\Omega_{\cC}$.

Next, we determine the exponent $c$ in Lemma~\ref{relative canonical tensor}. Choose $I=(i_1<\cdots<i_n)$ such that $dz_I:=dz_{i_1}\wedge\cdots\wedge dz_{i_n}\not\equiv0$. Because $\cC$ is normal,
\[
 h_I:=\frac{(dz_I)^{\otimes m}}{\Omega_{\cC}}\in R(\cC),\qquad
 h_I\circ\Lambda_R=R^{m\sum_{i\in I}d_i-mn}h_I.
\]
Write $h_I$ as a $\boldsymbol d$-homogeneous polynomial in $z_1,\ldots,z_N$. For each monomial $z^\lambda$ appearing in $h_I$, condition~\eqref{integral weight choice}(ii) implies
\[
 \boldsymbol d\cdot\lambda=m\sum_{i\in I}d_i-mn
 \quad\Longrightarrow\quad
 q\cdot\lambda=m\sum_{i\in I}q_i-bmn.
\]
Therefore $h_I\circ D_s=s^{m\sum_{i\in I}q_i-bmn}h_I$, and first on $\{h_I\ne0\}$ and then everywhere,
\[
 D_s^*\Omega_{\cC}
   =\frac{s^{m\sum_{i\in I}q_i}(dz_I)^{\otimes m}}
          {s^{m\sum_{i\in I}q_i-bmn}h_I}
   =s^{bmn}\Omega_{\cC}.
\]
The action $(z,t)\mapsto(D_sz,st)$ preserves $\Omega_{\rm rel}$, so $\widehat\Omega=t^{-c}\Omega_{\rm rel}$ satisfies $(D_s|_{X'_t})^*\widehat\Omega_{st}=s^{-c}\widehat\Omega_t$. Setting $t=0$ and comparing with the formula for $D_s^*\Omega_{\cC}$ above gives $-c=bmn$. Thus
\[
 (D_t\pi)^*\widehat\Omega_t=t^{-c}\Omega_X=t^{bmn}\Omega_X.
\]

Finally, on any resolution $\rho:\widetilde{\cC}\to\cC$, the locally bounded psh function $(r^2/2)\circ\rho$ has locally finite Monge--Amp\`ere mass~\cite{BT82}. Since this measure coincides with $\rho^*|\Omega_{\cC}|^{2/m}$ on $\rho^{-1}(\cC^\circ)$, the canonical measure is locally integrable, so~\eqref{canonical local density} gives $a_j>-1$.
\end{proof}

In the regular graphs from Lemma~\ref{affine degeneration}, we have
\[
  \Phi_t^*\widehat\Omega_t
  =a(z,t)(dz^1\wedge\cdots\wedge dz^n)^{\otimes m},\qquad
  a(\cdot,t)\longrightarrow a(\cdot,0)\text{ in }C^\infty_{\rm loc},
\]
where $a$ is holomorphic and nowhere zero. We set $\mu_{\cC}=\omega_{\cC}^n$ and $\mu_t^{\rm can}=|\widehat\Omega_t|^{2/m}$. Then
\[
  (D_t\pi)^*\mu_t^{\rm can}=|t|^{2bn}\mu_X,\qquad
  \mu_0^{\rm can}=\mu_{\cC},\qquad
  \Phi_t^*\mu_t^{\rm can}=n!|a(z,t)|^{2/m}\,d\lambda.
\]

\section{Compactification}\label{compactification}
In this section, we show that the smooth model $X$ and the flat family $\cX'$ admit compactifications as normal projective klt varieties, which we will use to construct K\"ahler metrics by solving complex Monge--Amp\`ere equations. The ideas are essentially contained in Sun--Zhang~\cite{SZ26}, and we defer the proofs to Appendix~\ref{compactification proofs}.

\subsection{Projective compactification}\label{projective compactification}
For the integers $q_i,b$ in~\eqref{integral weight choice}, we set
\begin{equation}\label{primitive weights}
 g_q=\gcd(q_1,\ldots,q_N),\qquad p_i=q_i/g_q,\qquad a=bn/g_q.
\end{equation}
The action $z_i\mapsto\lambda^{p_i}z_i$ agrees with $D_s$ for any $s$ satisfying $s^{g_q}=\lambda$. By Lemma~\ref{canonical normalization}, $D_s^*\Omega_{\cC}=s^{bmn}\Omega_{\cC}$. Taking $s^{g_q}=1$ shows that $g_q\mid bmn$, so
\begin{equation}\label{compact weight choice}
  (z_i\mapsto\lambda^{p_i}z_i)^*\Omega_{\cC}
      =\lambda^{ma}\Omega_{\cC},\qquad ma\in\ZZ_{>0}.
\end{equation}
By~\eqref{integral weight choice}, monomials of equal $\boldsymbol d$-degree have equal $p$-degree, and every term of $T_\nu$ below its top $\boldsymbol d$-degree has $p$-degree strictly smaller than $p\cdot\gamma_\nu$.

In the weighted projective space $\PP(1,p_1,\ldots,p_N)$, we write $[z_0:z]=[\lambda z_0:(\lambda^{p_i}z_i)_i]$, where the chart $z_0=1$ is identified with $\CC^N$. Let $\overline{X'_t}$ be the closure of $X'_t$ in $\PP(1,p_1,\ldots,p_N)$, defined by
\[
 \overline T_\nu(z_0,z,t)=
   \sum_{c_{\nu\lambda}\ne0}c_{\nu\lambda}
    t^{q\cdot(\gamma_\nu-\lambda)}
    z_0^{p\cdot(\gamma_\nu-\lambda)}z^\lambda=0.
\]
For each $t$, division by these monic equations gives the following basis of the weighted homogeneous coordinate ring:
\[
 \bigl\{z_0^jz^\lambda:
     j\in\ZZ_{\ge0},\quad \lambda\in\ZZ_{\ge0}^N,\quad
     z^{\gamma_\nu}\nmid z^\lambda\ \text{for every }\nu\bigr\},
\]
where the weighted degree of $z_0^jz^\lambda$ is $j+p\cdot\lambda$. Indeed, to see that these monomials span, we reduce the $z$-monomial using the monomial order from Lemma~\ref{affine degeneration} and restore the weighted degree with powers of $z_0$. For linear independence, we look at each weighted homogeneous part separately: there $j$ is uniquely determined by $\lambda$, so setting $z_0=1$ produces a linear relation among the affine standard monomials, and since they are independent (including at $t=0$), every coefficient must vanish. Because multiplication by $z_0$ is injective on this basis, homogenization introduces no extra component or scheme structure along $z_0=0$. At $t=1$ and $t=0$, we write
\[
 \overline{X'_1}=\overline{X'},\qquad \overline{X'_0}=\overline{\cC}.
\]
Both compactifications share the same boundary $D_\infty=\{[0:z]:T_{\nu,0}(z)=0\text{ for all }\nu\}$. In Appendix~\ref{compactification proofs}, we show that both are \emph{$\QQ$-Fano varieties} (normal projective varieties with klt singularities and ample $\QQ$-Cartier anticanonical divisor), and that for $t=0,1$,
\[
 K_{\overline{X'_t}}\sim_{\QQ}-(a+1)D_\infty,
\]
where $\sim_{\QQ}$ denotes $\QQ$-linear equivalence.

We choose an integer $\ell$ large and divisible enough that the weighted degree-$\ell$ monomials define a projective embedding, and such that for every $k\ge1$, each weighted degree-$k\ell$ monomial is a product of $k$ weighted degree-$\ell$ monomials. For every $\lambda\in\ZZ_{\ge0}^N$ with $p\cdot\lambda\le\ell$, we set
\begin{equation}\label{projective monomials}
 S_\lambda(z_0,z)=z_0^{\ell-p\cdot\lambda}z^\lambda,\qquad S_0=z_0^\ell.
\end{equation}
Let $N_\infty+1$ be the number of monomials in~\eqref{projective monomials}. We denote the resulting embedding by $\Phi_\infty:\PP(1,p_1,\ldots,p_N)\hookrightarrow\PP^{N_\infty}$ and the normalized Fubini--Study form on $\PP^{N_\infty}$ by $\theta$. On $\overline{X'}$, we put $H=\cO_{\overline{X'}}(\ell D_\infty)=\Phi_\infty^*\cO(1)$. \phantomsection On both affine charts, the restriction of $\theta$ is $dd^cP$, where
\[
 P(z)=\frac1{2\pi}\log\sum_{p\cdot\lambda\le\ell}|z^\lambda|^2,
 \qquad \theta_0=\theta|_{\overline{\cC}}.
\]
By our choice of $\ell$, ordinary degree $k$ in the coordinates $S_\lambda$ corresponds to weighted degree $k\ell$ in $(z_0,z)$. A basis monomial $z_0^jz^\lambda$ contributes precisely when $j=k\ell-p\cdot\lambda\ge0$. Hence, for every integer $k\ge0$, the degree-$k$ piece of either projective coordinate ring has dimension
\[
 \#\bigl\{\lambda\in\ZZ_{\ge0}^N:
      p\cdot\lambda\le k\ell,\quad
      z^{\gamma_\nu}\nmid z^\lambda\ \text{for every }\nu\bigr\}.
\]
Since this dimension is independent of $t$, $\overline{X'}$ and $\overline{\cC}$ have the same Hilbert function. Comparing the leading coefficients of $k^n/n!$ gives
\begin{equation}\label{projective degree}
 d:=\int_{\overline{X'}}\theta^n=\deg \overline{X'}=\deg \overline{\cC}=\int_{\overline{\cC}}\theta_0^n.
\end{equation}

We next extend $X$ and the K\"ahler class $\alpha$ over $\overline{X'}$. The boundary construction and the representation of $\alpha$ by algebraic line bundles follow~\cite[proof of Lemma~3.3]{SZ26}, while the extension of the model uses the ample-model argument of~\cite[proof of Theorem~2.13]{SZ26}. We give the complete proofs in Appendix~\ref{compactification proofs}.

\begin{lemma}\label{fixed extension}
There exist a normal projective variety $Y$ and a projective birational morphism $\bar\pi:Y\to \overline{X'}$ such that
  \[
   \bar\pi^{-1}(X')=X,\qquad \bar\pi|_X=\pi,\qquad
   K_Y=\bar\pi^*K_{\overline{X'}}.
  \]
The variety $Y$ is klt, and $\bar\pi$ is an isomorphism over $\overline{X'}^{\rm reg}$. Moreover, there are projective embeddings $\iota_i:Y\hookrightarrow\PP^{N_i}$ and constants $c_i>0$ such that
  \begin{gather}
    L_i=\iota_i^*\cO(1),\qquad
    \bar\omega_* = \sum_i c_i\iota_i^*\omega_{\rm FS},\notag\\
    \omega_* = \bar\omega_*|_X,\qquad
    [\omega_*]=\alpha\quad\text{in }H^2(X,\RR).
\end{gather}
\end{lemma}
In the \hyperref[fixed extension proof]{proof in Appendix~\ref*{compactification proofs}}, we choose a relatively ample divisor $D_X$ representing $\alpha$ and recover $X$ as its ample model over $X'$. Since $S_0$ is nowhere zero on $X'$, twisting by $\bar\pi^*H$ does not change the restriction of the class to $X$.

\subsection{Reference measures}\label{reference measures}
We continue to write $\mu_t^{\rm can}=|\widehat\Omega_t|^{2/m}$ on the affine fibers. On the compactified cone $\overline{\cC}$, we need a reference measure that equals $\omega_{\cC}^n$ on $B_{4L_0}$, has smooth canonical weights at infinity, and satisfies the bounds below.

For the compact constructions in this subsection, we replace $m$ by a sufficiently divisible multiple so that $K_{\overline{X'}}^{[m]}$, $K_{\overline{\cC}}^{[m]}$, and $K_Y^{[m]}$ are line bundles and $m(a+1)/\ell$ is an integer. We take the corresponding tensor powers of the canonical tensors and keep the same notation locally; this does not change any of the canonical measures.

Fix a smooth ambient cutoff $0\le\zeta_0\le1$ equal to $1$ on $B_{4L_0}$ and supported in $B_{5L_0}$, and put $\nu_t=\omega_{\rm Euc}^n|_{(X'_t)^{\rm reg}}$. We define the reference measure on $\cC^\circ$ by
\phantomsection
\begin{equation}\label{reference affine weight}
 \mu_0^{\rm ref}
   =\exp\!\left[-\frac{2\pi(a+1)}{\ell}(1-\zeta_0)P\right]\omega_{\cC}^n,
\end{equation}
and extend it by zero across $\overline{\cC}\setminus\cC^\circ$.

\begin{lemma}\label{canonical density bounds}
  \leavevmode
  \begin{enumerate}
    \item There is $p_+>1$, depending only on the embedded affine varieties $X',\cC$ and their original tensors, such that for every fixed $L>0$ there are $C_L,t_L>0$ with
  \[
   \sup_{|t|<t_L}\int_{X'_t\cap B_L}
     \left(\frac{d\mu_t^{\rm can}}{d\nu_t}\right)^{p_+}d\nu_t\le C_L,
    \qquad \sup_{|t|<t_L}\nu_t(X'_t\cap B_L)\le C_L.
  \]
    \item The reference measure $\mu_0^{\rm ref}$ is induced by a smooth Hermitian metric on $K_{\overline{\cC}}^{[m]}$, and
  \[
   \mu_0^{\rm ref}=\omega_{\cC}^n\quad\text{on }\cC\cap B_{4L_0}.
  \]
Moreover, there are $p_*>1$ and $C>0$ such that
  \begin{equation}\label{projective density bounds}
   \Ric(\mu_0^{\rm ref})\ge-C\theta_0,\qquad
   \theta_0^n\le C\mu_0^{\rm ref},\qquad
   \int_{\overline{\cC}}\left(\frac{d\mu_0^{\rm ref}}{d\theta_0^n}\right)^{p_*}\theta_0^n\le C.
  \end{equation}
  \end{enumerate}
\end{lemma}
\begin{proof}
\emph{(i)} We prove the uniform $L^{p_+}$ bound on balls in Appendix~\ref{density proofs}. The exponent $p_+$ is chosen on fixed affine resolutions before choosing $q$ and $b$, while the constants $t_L$ and $C_L$ may depend on $q$ and $b$. Since $X'_t=D_tX'$ for $t\ne0$ and $X'_0=\cC$, the affine degrees of $X'_t$ are uniformly bounded. By~\cite[p.~479, (4.17)]{Gri78} with $k=n$, for every $L>0$ we have
  \[
    \nu_t(X'_t\cap B_L)\le C_{N,n}\deg_{\rm aff}(X'_t)L^{2n}\le C_L.
  \]

\emph{(ii)} Since $K_{\overline{\cC}}\sim_{\QQ}-(a+1)D_\infty$, the section $\Omega_{\cC}\otimes S_0^{m(a+1)/\ell}$ is a nowhere-zero frame of $K_{\overline{\cC}}^{[m]}\otimes\cO(m(a+1)/\ell)$. Giving this frame constant norm $1$ and combining it with the Fubini--Study metric on $\cO(m(a+1)/\ell)$ defines a smooth Hermitian metric $h_0$ on $K_{\overline{\cC}}^{[m]}$. We then set
  \[
    h=h_0\exp\!\left(-\zeta_0
          \log\|\Omega_{\cC}\|_{h_0}^2\right).
  \]
Because $\zeta_0$ has compact affine support, $h$ is smooth globally. On the affine chart, we have $\|S_0\|_{\rm FS}^2=e^{-2\pi P}$, so
  \begin{align*}
    \|\Omega_{\cC}\|_{h_0}^{2/m}
      &=\|S_0\|_{\rm FS}^{-2(a+1)/\ell}
        =e^{2\pi(a+1)P/\ell},\\
    \|\Omega_{\cC}\|_h^{2/m}
      &=e^{2\pi(a+1)(1-\zeta_0)P/\ell}.
  \end{align*}
Since $|\Omega_{\cC}|^{2/m}=\omega_{\cC}^n$, it follows from~\eqref{reference affine weight} that in every local frame $\sigma$ of $K_{\overline{\cC}}^{[m]}$,
  \[
    \mu_0^{\rm ref}=\frac{|\sigma|^{2/m}}{\|\sigma\|_h^{2/m}}.
  \]
Thus $\mu_0^{\rm ref}$ is induced by $h$ and agrees with $\omega_{\cC}^n$ on $\cC\cap B_{4L_0}$.

In any projective chart on $\overline{\cC}$, we have $\Ric(\mu_0^{\rm ref})=m^{-1}dd^c\log\|\sigma\|_h^2$, so the smoothness of $h$ gives the first bound in~\eqref{projective density bounds}. For any ambient coordinate $n$-form $\eta=dz_{i_1}\wedge\cdots\wedge dz_{i_n}$, the ratio $\eta^{\otimes m}/\sigma$ extends holomorphically across the singular locus because $\overline{\cC}$ is normal, and is bounded on smaller charts. Since the Hermitian weight is bounded above and away from zero, the Cauchy--Binet formula gives $\theta_0^n\le C\mu_0^{\rm ref}$.

Finally, we choose a log resolution $\rho$ principalizing the ideal generated by the Jacobian determinants of the pulled-back ambient coordinate projections. By~\eqref{canonical local density} and the Cauchy--Binet formula, the pulled-back densities of $\mu_0^{\rm ref}$ and $\theta_0^n$ are comparable to $\prod_i|w_i|^{2a_i}\,d\lambda$ and $\prod_i|w_i|^{2b_i}\,d\lambda$, respectively, with $a_i>-1$ and $b_i\ge0$. Choosing $p_*>1$ sufficiently close to $1$, we have $p_*a_i-(p_*-1)b_i>-1$ for every divisor. Integrating over the resolution charts gives the last bound in~\eqref{projective density bounds}.
\end{proof}

For the density approximation in Section~\ref{reference MA}, we fix a projective resolution $\rho:\widetilde{\overline{\cC}}\to\overline{\cC}$ that is an isomorphism off $S=\overline{\cC}^{\rm sing}$, refining the resolution above so that it also principalizes the ideal of $S$ and the Jacobian ideal of the defining equations~\cite{Hir64}. The local density formulas remain valid on this common log resolution. We fix a K\"ahler form $\kappa$ on $\widetilde{\overline{\cC}}$ and set $\cT_\delta=\{y\in\overline{\cC}:\dist_{\rm amb}(y,S)<\delta\}$. For $s>0$ and $k\ge0$, write $B_s^k=\{z\in\CC^k:|z|<s\}$, and let $d\lambda$ be Lebesgue measure on $\CC^n$.

\begin{lemma}\label{regular charts}
There are constants $C,\tau>0$ and positive integers $k_j$ for $j\ge0$ such that, for every sufficiently small $\delta>0$, the following hold.
\begin{enumerate}
  \item The singular neighborhood satisfies
  \[
    \mu_0^{\rm ref}(\cT_\delta)+
    \int_{\rho^{-1}(\cT_\delta)}\kappa^n\le C\delta^\tau.
  \]
  \item For some $s\ge C^{-1}\delta^{k_0}$, there are at most $C\delta^{-k_0}$ holomorphic coordinate parametrizations $\Phi_\ell:B_{2s}^n\to\overline{\cC}^{\rm reg}$ such that
  \[
    \overline{\cC}\setminus\cT_\delta
       \subset\bigcup_\ell\Phi_\ell(B_s^n).
  \]
  \item For every integer $j\ge0$, there is $C_j>0$ such that the parametrizations on $B_s^n$ and their inverses on the corresponding images have $C^j$ norms bounded by $C_j\delta^{-k_j}$. The same bound holds for the coordinate densities of $\Phi_\ell^*\mu_0^{\rm ref}$ and their reciprocals on $B_s^n$. All constants are independent of $\delta$ and $\ell$.
\end{enumerate}
\end{lemma}
\begin{proof}
We first prove~(i). On a fixed resolution coordinate ball $\{|w|<1\}$, the density formulas from the previous proof give
  \[
    \rho^*\mu_0^{\rm ref}=e^\psi\prod_i|w_i|^{2a_i}\,d\lambda,\qquad
    \rho^*\theta_0^n=e^\chi\prod_i|w_i|^{2b_i}\,d\lambda,\qquad
    a_i>-1,\quad b_i\ge0,
  \]
where $\psi,\chi$ are smooth, every coordinate divisor with nonzero $a_i$ or $b_i$ lies over $S$, and $\kappa^n\le C\,d\lambda$. For local generators $f_j$ of the ideal of $S$, principalization gives $f_j\circ\rho=(\prod_iw_i^{e_i})u_j$ with nonnegative integers $e_i$ and holomorphic functions $u_j$ satisfying $\max_j|u_j|\ge c$. On any chart meeting $\rho^{-1}(S)$, set $|e|=\sum_i e_i>0$. Because the ambient derivatives of the $f_j$ are bounded, we have
  \[
    \rho(w)\in\cT_\delta
    \quad\Longrightarrow\quad
    \prod_i|w_i|^{e_i}\le C\delta
    \quad\Longrightarrow\quad
    w\in\bigcup_{e_i>0}\{|w_i|\le C'\delta^{1/|e|}\}.
  \]
Integrating over these coordinate strips gives
  \[
    \int_{\rho^{-1}(\cT_\delta)\cap\{|w|<1\}}
       (\rho^*\mu_0^{\rm ref}+\kappa^n)
       \le C\sum_{e_i>0}
          \bigl(\delta^{2(a_i+1)/|e|}+\delta^{2/|e|}\bigr).
  \]
Summing over the finite cover proves~(i), since charts disjoint from $\rho^{-1}(S)$ do not meet $\rho^{-1}(\cT_\delta)$ once $\delta$ is small.

Next we prove~(ii). Every divisor appearing in the principalized ideals maps into $S$. So for each coordinate factor $w_i$ of these ideals, we have $\dist_{\rm amb}(\rho(w),S)\le C|w_i|$, and hence $|w_i|\ge c\delta$ whenever $\rho(w)\notin\cT_{\delta/2}$. We fix finitely many nested projective affine charts and polynomial defining equations on their larger domains. Because the Jacobian ideal has finite monomial vanishing orders on the fixed resolution, the lower bounds $|w_i|\ge c\delta$ give a fixed exponent $k_*\ge1$ such that at every $x\notin\cT_\delta$, we can choose $N_\infty-n$ defining equations $\boldsymbol T$ and centered ambient coordinates $(z,w)\in\CC^n\times\CC^{N_\infty-n}$ satisfying, for every $j\ge0$,
  \[
    \boldsymbol T(0,0)=0,\qquad
    \|(\partial_w\boldsymbol T(0,0))^{-1}\|\le C\delta^{-k_*},\qquad
    \|\boldsymbol T\|_{C^j(B_1^{N_\infty})}\le C_j,
  \]
after a fixed rescaling of the affine charts so that the domain contains the unit ball. Here all constants are independent of $x$, $\delta$, and the chosen equations because the atlas and defining equations are finite and fixed.

By the quantitative holomorphic implicit function theorem, we obtain a coordinate parametrization $\Phi:B_{2s}^n\to\overline{\cC}^{\rm reg}$ with $\Phi(0)=x$ and $s=c\delta^{2k_*+2}$, where $c>0$ and the threshold for $\delta$ depend only on the uniform $C^2$ and inverse-Jacobian bounds, and hence are independent of $\delta$ and $\ell$. Both $\Phi$ and $\Phi^{-1}$ have polynomial derivative bounds. The remaining defining equations vanish on this connected chart by the identity theorem, and its image stays within distance $C\delta^{k_*+1}$ of $x$, hence outside $\cT_{\delta/2}$. By local uniqueness and Cauchy's derivative estimates, we have
  \[
    \overline{\cC}\cap B_{\rm amb}(x,cs)\subset\Phi(B_s^n),
    \qquad \|\Phi\|_{C^j(B_s^n)}\le C_j s^{-j}.
  \]
Using an ambient net of mesh $cs$, we can cover $\overline{\cC}\setminus\cT_\delta$ by at most $Cs^{-2N_\infty}$ such charts, with all constants independent of $\ell$. Taking $k_0\ge2N_\infty(2k_*+2)$ proves~(ii).

Finally, we prove~(iii). Outside $\rho^{-1}(\cT_{\delta/2})$, we use $|w_i|\ge c\delta$ in the volume formula and increase $k_*$ if needed so that
  \[
    c\delta^{k_*}\kappa\le\rho^*\theta_0\le C\kappa,
  \]
where the lower bound follows from the determinant lower bound and the upper bound. Differentiating $\rho\circ(\rho^{-1}\circ\Phi_\ell)=\Phi_\ell$, we see that every derivative of $\rho^{-1}\circ\Phi_\ell$ is bounded by a power of $\delta^{-1}$. On the resolution, the density ratio is
  \[
    \rho^*\!\left(\frac{\mu_0^{\rm ref}}{\theta_0^n}\right)
       =e^{\psi-\chi}\prod_i|w_i|^{2(a_i-b_i)}.
  \]
Where $|w_i|\ge c\delta$, this function, its reciprocal, and all their derivatives have polynomial bounds in $\delta^{-1}$, so the same holds after composing with $\rho^{-1}\circ\Phi_\ell$. Writing
  \[
    \frac{\Phi_\ell^*\mu_0^{\rm ref}}{d\lambda}
      =\left(\frac{\mu_0^{\rm ref}}{\theta_0^n}\circ\Phi_\ell\right)
         \frac{\Phi_\ell^*\theta_0^n}{d\lambda},
  \]
the last factor and its reciprocal also satisfy polynomial derivative bounds by the bounds on $\Phi_\ell$ and $\Phi_\ell^{-1}$ from~(ii). This proves~(iii).
\end{proof}

\section{Analysis on the cone}\label{cone analysis}
In this section, we extend the decomposition of homogeneous harmonic function with degree at most $2$ in the case of smooth cone~\cite{HS17}, to the singular case. Those functions consist of real part of a holomorhic polynomial, and those from automorphism of the cone. Our main tool is the zero-capacity cut-off and a weighted $\bar\partial$-estimate. 

\subsection{Cutoffs, Sobolev and weighted estimates}\label{cone cutoff estimates}
Let $M=\cC^{\rm reg}\setminus\{O\}$ and $\Sigma=\cC\setminus M$. Recall the compactification $\overline{\cC}=\cC\cup D_\infty$ and the Fubini-Study form $\theta_0$ from Section~\ref{projective compactification}. On $\cC$, we have
\[
  dd^cP=\theta_0,\qquad
  e^{2\pi P(z)}=\sum_{p\cdot\lambda\le\ell}|z^\lambda|^2.
\]
We construct a reference metric on $\overline{\cC}$ that will be used repeatedly later.

\begin{lemma}\label{current extension}
Let $K=\cC\cap\overline B_{3L_0}$. There exist $b_0>0$ and $v_0\in C^0(\overline{\cC})$ such that $T=b_0\theta_0+dd^cv_0\ge0$ on $\overline{\cC}$,
  \[
    b_0P+v_0=r^2/2 \quad\text{near }K,\qquad
    T=b_0\theta_0 \quad\text{near }D_\infty.
  \]
\end{lemma}
In particular, $T=\omega_{\cC}$ near $K$, and $T$ is smooth on $M$.
\begin{proof}
We choose an even nonnegative function $\rho\in C_c^\infty((-1,1))$ with $\int_{\RR}\rho=1$, and use the regularized maximum(see~~\cite[Chapter~I, Lemma~5.18]{Dem12})
  \[
    M_1(x,y)=\int_{\RR^2}\max\{x+s,y+t\}\rho(s)\rho(t)\,ds\,dt.
  \]
$M_1$ is smooth, convex, and nondecreasing in each variable, and it satisfies
  \[
    M_1(x,y)=\max\{x,y\}\quad\text{whenever }|x-y|\ge2.
  \]
Let $a_0=1+\max_K P$ and $b_0=7+\max_{\{P\le a_0+1\}}(r^2/2)$. We define
  \[
    v_0=
    \begin{cases}
      M_1\bigl(r^2/2,b_0(P-a_0)-3\bigr)-b_0P, &P<a_0+1,\\
      -b_0a_0-3, &\text{elsewhere on }\overline{\cC}.
    \end{cases}
  \]
Then it's straightforward to see the property of $T$. 
\end{proof}

From now on, we fix the choice of $T$. Let $U=\cC\cap B_{2L_0}$ and $d\mu=\omega_{\cC}^n/n!$. We define the Sobolev space as $W_0^{1,2}(D)=\overline{C_c^\infty(D\cap M)}^{\,W^{1,2}(D)},$ 
where $
  \|v\|_{W^{1,2}(D)}^2
    =\int_{D\cap M}(|v|^2+|dv|_{g_{\cC}}^2)\,d\mu.$ Similarly we define $W^{1,2}(D)$ also by taking closure of the smooth functions on $D\cap M$ with the same $W^{1,2}$-norm. The space $W^{1,2}(D)$ also has the characterization $
  W^{1,2}(D)=\{v\in L^2(D\cap M,d\mu):
    dv\in L^2(T^*(D\cap M),g_{\cC},d\mu)\}.$ We say a function is weakly harmonic on $D$ if for any $D'\Subset D$, $u|_{D'}\in W^{1,2}(D')$ and 
\[
 \int_{D'\cap M}\langle du,d\varphi\rangle_{g_{\cC}}\,d\mu=0, \quad \forall \varphi\in W^{1,2}_0(D').
\]
The following zero-capacity lemma originates comes form Sturm~\cite{SturmCutoff}.

Compact support in $D\cap M$ imposes a Dirichlet condition on the outer boundary of $D$. The next lemma shows that we do not need an extra boundary condition along $\Sigma$. The proof is similar to~\cite{GPSS23}.

\begin{lemma}\label{singular cutoffs}
  \leavevmode
  \begin{enumerate}
    \item For each $s>0$, there are smooth ambient restrictions $0\le\eta_j\le1$ on $\cC\cap B_s$ that vanish near $\Sigma\cap B_s$ and eventually equal $1$ on every compact subset of $M\cap B_s$, such that
      \begin{equation}\label{cutoff energy}
        \lim_{j\to\infty}\int_{M\cap B_s}|d\eta_j|_{g_{\cC}}^2\,d\mu=0.
      \end{equation}
    \item For every open $D\Subset\cC$, if $v\in W^{1,2}(D)$ satisfies $\supp_{\cC}v\Subset D$, then $v\in W_0^{1,2}(D)$.
  \end{enumerate}
\end{lemma}
\begin{proof}
Note that $T$ closed positive with continuous potentials on $\overline{\cC}$, and $S=D_\infty\cup \overline{\cC}^{\rm sing}\cup\{O\}$ is an analytic subset of $\overline{\cC}$. We choose compact sets $K_j\Subset M$ exhausting $M$. By Proposition~1 of~\cite{SturmCutoff}, there exist $\chi_j\in C^\infty(\overline{\cC})$ with $0\le\chi_j\le1$, $\supp\chi_j\subset M$, $\chi_j|_{K_j}=1$, and
  \[
    \int_M i\partial\chi_j\wedge\bar\partial\chi_j\wedge T^{n-1}<j^{-1}.
  \]
Since $T=\omega_{\cC}$ on $U=\cC\cap B_{2L_0}$, we have
  \[
    \int_{M\cap U}|d\chi_j|_{g_{\cC}}^2\,d\mu
      =\frac{2}{(n-1)!}\int_{M\cap U}i\partial\chi_j\wedge\bar\partial\chi_j\wedge T^{n-1}
      \le\frac{2}{(n-1)!\,j}.
  \]
For any fixed $s>0$, we can choose $0<t<1$ such that $s\max_i t^{d_i}<2L_0$.  So we have $\Lambda_t(\overline B_s)\subset B_{2L_0}$. We define $\eta_j=\chi_j\circ\Lambda_t$ on $\cC\cap B_s$.By rescaling property of $\omega_\cC$, we get
  \[
      \int_{M\cap B_s}|d\eta_j|_{g_{\cC}}^2\,d\mu
        =t^{2-2n}\int_{\Lambda_t(M\cap B_s)}|d\chi_j|_{g_{\cC}}^2\,d\mu
        \le\frac{2t^{2-2n}}{(n-1)!\,j}\longrightarrow0
  \]
as $j\to\infty$. It's easy to check that $\eta_j$ satisfy the requirement in (i). 

For (ii), we pick $s>0$ so that $\overline D\subset B_s$ and let $\eta_j$ be the cutoffs from (i). Consider the truncations $v_k=\max\{-k,\min\{v,k\}\}$, which converge to $v$ in $W^{1,2}(D)$ as $k\to\infty$. For each fixed $k$, taking all $L^2$ norms over $D\cap M$, we have
  \[
    \|\eta_jv_k-v_k\|_{W^{1,2}(D)}
      \le\|(1-\eta_j)v_k\|_2+\|(1-\eta_j)dv_k\|_2
      +k\|d\eta_j\|_2\longrightarrow0
  \]
as $j\to\infty$, by dominated convergence and~\eqref{cutoff energy}. Since each $\eta_jv_k$ is compactly supported in $D\cap M$, we can mollify it locally to see that $\eta_jv_k\in W_0^{1,2}(D)$. Because $W_0^{1,2}(D)$ is closed, we first let $j\to\infty$ and then $k\to\infty$ to conclude that $v\in W_0^{1,2}(D)$. 
\end{proof}

For simplicity, we use the following notations when there is ambiguity: 
\begin{equation}
  \omega=\omega_{\cC}=dd^c(r^2/2),\qquad
  g=g_{\cC},\qquad \Delta=\Delta_\omega=\tr_\omega dd^c,\qquad
  d\mu=\omega^n/n!.
\end{equation}
The following Sobolev inequality is inspired by \cite{GPSS23}, and \cite{ZZ26}. The proof need to take a smooth approximation of the right-hand side of equation~\eqref{indicator MA} as in the cited reference, but for clearness of the main idea, we skip this standard smooth approximation. 
\begin{lemma}\label{cone Sobolev}
For each $q>n$, there is a constant $S_q>0$ such that for every $v\in W_0^{1,2}(U)$,
  \begin{equation}\label{cone Sobolev bound}
    \|v\|_{L^{2q/(q-1)}(U,\mu)}^2
    \le S_q\int_{U\cap M}|dv|_g^2\,d\mu.
  \end{equation}
\end{lemma}
\begin{proof}
Recall $d=\int_{\overline{\cC}}\theta_0^n$. 
For any nonempty smooth domain $D\Subset U\cap M$, we consider the auxiliary Monge--Amp\`ere equation
  \begin{equation}\label{indicator MA}
    (\theta_0+dd^cu_D)^n
      =\frac{d\bigl(\theta_0^n+[n!\mu(D)]^{-n/q}\mathbf1_D\omega^n\bigr)}
             {d+[n!\mu(D)]^{1-n/q}},\qquad
    \sup_{\overline{\cC}}u_D=0.
  \end{equation}
We first show that~\eqref{indicator MA} has a solution $u_D\in\PSH(\overline{\cC},\theta_0)$ satisfying $-C_q\le u_D\le0$, with $C_q$ independent of $D$. Note that the right-hand side has total mass $d$. Choose $s>1$ by $1/s=n/q+(1-n/q)/p_*$. Since $\int_D\omega^n=n!\mu(D)$ and $\mu_0^{\rm ref}=\omega^n$ on $U$, by H\"older's inequality we have
  \begin{align*}
    \left\|\mathbf1_D\frac{\omega^n}{\theta_0^n}\right\|_{L^s(\theta_0^n)}
      &\le\left(\int_D\omega^n\right)^{n/q}
        \left(\int_D\left(\frac{\omega^n}{\theta_0^n}\right)^{p_*}\theta_0^n
        \right)^{(1-n/q)/p_*}\\
      &\le[n!\mu(D)]^{n/q}
        \left\|\frac{\omega^n}{\theta_0^n}\right\|_{L^{p_*}(U,\theta_0^n)}^{1-n/q}.
  \end{align*}
By~\eqref{projective density bounds}, the norm on the right is bounded independently of $D$. Therefore,
  \[
    \left\|[n!\mu(D)]^{-n/q}\mathbf1_D\frac{\omega^n}{\theta_0^n}\right\|_{L^s(\theta_0^n)}
      \le\left\|\frac{\omega^n}{\theta_0^n}\right\|_{L^{p_*}(U,\theta_0^n)}^{1-n/q}
      \le C_q.
  \]
On the fixed resolution $\rho:\widetilde{\overline{\cC}}\to\overline{\cC}$ with K\"ahler form $\kappa$, we have $(\rho^*\theta_0)^n\le C\kappa^n$, so the pulled-back density is uniformly bounded in $L^s(\kappa^n)$. Because $\rho^*\theta_0$ is semipositive and big, Theorems~3.1 and~4.1 of~\cite{BEGZ10} give a solution on $\widetilde{\overline{\cC}}$ with the uniform bound $-C_q\le u_D\circ\rho\le0$. Since this solution is bounded, it is constant along the compact connected fibers of $\rho$, and because $\overline{\cC}$ is normal, it descends to $\overline{\cC}$.

Now we follow the method of~\cite{GPS24} to deduce~\eqref{cone Sobolev bound}. On $D$, we have
  \[
    (dd^c(P+u_D))^n\ge c\,[n!\mu(D)]^{-n/q}\omega^n,\qquad
    \Delta(P+u_D)\ge c\,[n!\mu(D)]^{-1/q},
  \]
where $c>0$ does not depend on $D$. Let $T_D$ be the solution of $-\Delta T_D=1$ on $D$ with $T_D|_{\partial D}=0$. Since $P+u_D\le\sup_U P$ on $\partial D$, by maximal principle, we have
  \[
    0\le T_D\le c^{-1}[n!\mu(D)]^{1/q}(\sup_U P-P-u_D)
      \le C_q\mu(D)^{1/q}.
  \]
Let $e_D\not\equiv0$ be a nonnegative first eigenfunction of $-\Delta$ on $D$. Integrating by parts, we get
  \[
    \int_D e_D\,d\mu
      =\lambda_1(D)\int_D T_De_D\,d\mu
      \le C_q\lambda_1(D)\mu(D)^{1/q}\int_D e_D\,d\mu,
  \]
so $\lambda_1(D)\ge C_q^{-1}\mu(D)^{-1/q}$. By exhausting with smooth domains, we obtain the same lower bound for every nonempty open $D\Subset U\cap M$. By~\cite[Theorem~5.6(iv)$\Rightarrow$(i)]{Gri06} with exponent $2q$, this Faber--Krahn inequality implies~\eqref{cone Sobolev bound} for all $v\in C_c^\infty(U\cap M)$. Since $C_c^\infty(U\cap M)$ is dense in $W_0^{1,2}(U)$, the estimate extends to $W_0^{1,2}(U)$, and by Lemma~\ref{singular cutoffs}\textup{(ii)} it applies to every $v\in W^{1,2}(U)$ with $\supp_{\cC}v\Subset U$.
\end{proof}

Since $\Lambda_t^*g=t^2g$ and $\Lambda_t^*\mu=t^{2n}\mu$, the Sobolev constant on $\Lambda_t U$ is $t^{2-2n/q}S_q$. In particular,~\eqref{cone Sobolev bound} holds on any fixed bounded annulus in $\cC$.

\phantomsection
On $L^\circ=\{r=1\}\cap M$, let $g_L$ be the induced metric and $dV_L$ its volume measure. We define
\[
  W^{1,2}(L^\circ)
    =\left\{h\in L^2(L^\circ,dV_L):
       dh\in L^2(T^*L^\circ,g_L,dV_L)\right\},
\]
where $dh$ is the weak differential. We say that $h\in W^{1,2}(L^\circ)$ lies in $\Dom\mathsf A_L$ if there is $f\in L^2(L^\circ,dV_L)$ such that
\[
  \tfrac12\int_{L^\circ}\langle dh,d\varphi\rangle_{g_L}\,dV_L
    =\int_{L^\circ}f\overline{\varphi}\,dV_L
\]
for every $\varphi\in W^{1,2}(L^\circ)$. In this case, we set $\mathsf A_Lh=f$. This defines a nonnegative self-adjoint operator on $L^2(L^\circ,dV_L)$.

We consider homogeneous harmonic functions of the form
\[
  h(r,y)=r^\gamma\varphi(y),\qquad
  \varphi\in W^{1,2}(L^\circ),\qquad
  \Delta_{\omega_{\cC}}h=0,
\]
where $\Delta_{\omega_{\cC}}h=0$ holds weakly on every annulus $\{a<r<b\}$ with $0<a<b<\infty$.

\begin{lemma}\label{link spectrum}
  \leavevmode
  \begin{enumerate}
    \item The embedding $W^{1,2}(L^\circ)\hookrightarrow L^2(L^\circ)$ is compact, and
      \[
        \overline{C_c^\infty(L^\circ)}^{\,W^{1,2}}=W^{1,2}(L^\circ).
      \]
    \item There is a real orthonormal basis $(\varphi_i)_{i\ge0}$ of $L^2(L^\circ,dV_L)$ with
      \[
        \mathsf A_L\varphi_i=\lambda_i\varphi_i,\qquad 0=\lambda_0<\lambda_1\le\lambda_2\le\cdots\longrightarrow\infty.
      \]
      Every eigenspace is finite-dimensional and consists of bounded functions.
    \item The nonnegative homogeneous harmonic degrees are given by
      \[
        \gamma_i=-(n-1)+\sqrt{(n-1)^2+2\lambda_i}.
      \]
      In particular, there is $\varepsilon_*>0$ such that $\gamma_i\notin(2,2+\varepsilon_*)$ for all $i$.
  \end{enumerate}
\end{lemma}
\begin{proof}
\emph{(i)} Fix $q>n$ and choose $\zeta\in C_c^\infty((1/2,2))$ with $\zeta=1$ on $[3/4,3/2]$. Given $h\in W^{1,2}(L^\circ)$, we set $v(r,y)=\zeta(r)h(y)$. Because $\{1/2\le r\le2\}\subset B_{L_0}$, Lemma~\ref{singular cutoffs}\textup{(ii)} gives $v\in W_0^{1,2}(U)$. We have $d\mu=r^{2n-1}\,dr\,dV_L$ and $|dv|_g^2=|\zeta'|^2|h|^2+r^{-2}\zeta^2|dh|_{g_L}^2$. Applying Lemma~\ref{cone Sobolev} to $v$ and integrating in $r$, we obtain
  \begin{equation}\label{link Sobolev bound}
    \|h\|_{L^{2\kappa}(L^\circ)}^2
      \le C\bigl(\|dh\|_2^2+\|h\|_2^2\bigr),\qquad
      \kappa=q/(q-1)>1,
  \end{equation}
where all norms on $L^\circ$ are with respect to $g_L$ and $dV_L$. Since the annulus has finite $\mu$-volume, we also have $\Vol_L(L^\circ)<\infty$.

Now let $(h_j)$ be a bounded sequence in $W^{1,2}(L^\circ)$. For any measurable subset $E\subset L^\circ$, H\"older's inequality and~\eqref{link Sobolev bound} give
  \[
    \sup_j\int_E|h_j|^2\,dV_L
    \le\sup_j\|h_j\|_{2\kappa}^2\Vol_L(E)^{1-1/\kappa}
    \le C\Vol_L(E)^{1/q}.
  \]
We choose compact sets $K_\ell\Subset L^\circ$ exhausting $L^\circ$. By the Rellich--Kondrachov theorem on smooth charts, we can pass to a diagonal subsequence that converges in $L^2(K_\ell)$ for each $\ell$. On the complement $L^\circ\setminus K_\ell$, the bound above gives
  \[
    \limsup_{j,k\to\infty}\|h_j-h_k\|_{L^2(L^\circ)}^2
      \le C\,\Vol_L(L^\circ\setminus K_\ell)^{1/q}
      \longrightarrow0\qquad\text{as }\ell\to\infty.
  \]
So the embedding $W^{1,2}(L^\circ)\hookrightarrow L^2(L^\circ)$ is compact.

To prove the density of $C_c^\infty(L^\circ)$, we take the cutoffs $\eta_j$ from Lemma~\ref{singular cutoffs}\textup{(i)} on $U$ and set
  \[
    \eta_j^L(y)=\tfrac43\int_{3/4}^{3/2}\eta_j(r,y)\,dr.
  \]
Then $\eta_j^L\in C_c^\infty(L^\circ)$, $0\le\eta_j^L\le1$, and $\eta_j^L=1$ eventually on every compact subset of $L^\circ$. Writing $d_L$ for the differential on $L^\circ$, we have
  \[
    |d_L\eta_j^L(y)|_{g_L}^2
      =\left|\tfrac43\int_{3/4}^{3/2}d_L\eta_j(r,y)\,dr\right|_{g_L}^2
      \le\tfrac43\int_{3/4}^{3/2}|d_L\eta_j(r,y)|_{g_L}^2\,dr.
  \]
Since $|d_L\eta_j|_{g_L}^2\le r^2|d\eta_j|_g^2$ and $d\mu=r^{2n-1}\,dr\,dV_L$, integrating over $L^\circ$ gives
  \[
      \int_{L^\circ}|d_L\eta_j^L|_{g_L}^2\,dV_L
        \le C\int_{3/4}^{3/2}\int_{L^\circ}
          r^{2n-3}|d_L\eta_j|_{g_L}^2\,dV_L\,dr
        \le C\int_{\{3/4<r<3/2\}}|d\eta_j|_g^2\,d\mu\longrightarrow0.
  \]
Thus $\eta_j^Lh\to h$ in $W^{1,2}(L^\circ)$ for every bounded $h\in W^{1,2}(L^\circ)$. For a general $h\in W^{1,2}(L^\circ)$, we first truncate $h$, then multiply by $\eta_j^L$, and mollify locally to see that $C_c^\infty(L^\circ)$ is dense in $W^{1,2}(L^\circ)$.

\emph{(ii)} From the definition of $\mathsf A_L$, the resolvent $(\Id+\mathsf A_L)^{-1}:L^2(L^\circ)\to W^{1,2}(L^\circ)$ is bounded, so by \textup{(i)} it is compact as an operator on $L^2(L^\circ)$. The spectral theorem then gives the real orthonormal eigenbasis $(\varphi_i)$ with finite-dimensional eigenspaces and $\lambda_i\to\infty$. Since constants belong to $\Dom\mathsf A_L$ and $L^\circ$ is connected, $\mathsf A_Lh=0$ implies $\int_{L^\circ}|dh|^2\,dV_L=0$, so $h$ must be constant. Hence $0=\lambda_0<\lambda_1$.

Let $h$ be a real eigenfunction with $\mathsf A_Lh=\lambda h$. Suppose $h\in L^p$ for some $p\ge2$. We test the weak equation $\mathsf A_Lh=\lambda h$ against $h\min\{|h|,k\}^{p-2}$ and let $k\to\infty$. By Fatou's lemma, we get
  \[
    \bigl\|d|h|^{p/2}\bigr\|_2^2
      \le\frac{p^2\lambda}{2(p-1)}\|h\|_p^p
      \le p\lambda\|h\|_p^p.
  \]
Now we apply~\eqref{link Sobolev bound} to $|h|^{p/2}$ and obtain
  \[
    \|h\|_{\kappa p}\le[Cp(1+\lambda)]^{1/p}\|h\|_p.
  \]
Then by Moser iteration, we obtain $\|h\|_\infty\le C(1+\lambda)^{q/2}\|h\|_2$.

\emph{(iii)} For $\varphi\in\Dom\mathsf A_L$, in the weak sense on each annulus we have
  \[
    \Delta_{\omega_{\cC}}(r^\gamma\varphi)
      =\frac{\varphi}{2r^{2n-1}}
          \partial_r(r^{2n-1}\partial_r r^\gamma)
          -r^{\gamma-2}\mathsf A_L\varphi
      =r^{\gamma-2}
          \bigl(\tfrac12\gamma(\gamma+2n-2)\varphi-\mathsf A_L\varphi\bigr).
  \]
Conversely, suppose $\varphi\in W^{1,2}(L^\circ)$ and $r^\gamma\varphi$ is weakly harmonic on every annulus. If we test weak harmonicity against products of radial and angular smooth compactly supported test functions, we get the same angular equation. Because $C_c^\infty(L^\circ)$ is dense in $W^{1,2}(L^\circ)$ by \textup{(i)}, this holds for all test functions in $W^{1,2}(L^\circ)$, so $\varphi\in\Dom\mathsf A_L$. Hence the nonnegative homogeneous harmonic degrees satisfy $\frac12\gamma(\gamma+2n-2)=\lambda_i$, which gives
  \[
    \gamma=\gamma_i=-(n-1)+\sqrt{(n-1)^2+2\lambda_i}.
  \]
Since $\gamma_i\to\infty$, we can choose $\varepsilon_*=\min_{\gamma_i>2}(\gamma_i-2)>0$.
\end{proof}

Next, we prove a weighted $\bar\partial$ estimate on $M$ by applying Demailly's $L^2$ theorem~\cite[Chapter~VIII, Theorem~4.5]{Dem12} with a complete auxiliary metric, while expressing the final bound in terms of the original cone metric $g$. Here $L^2_{(0,1)}(M,g,e^{-r^2/2}d\mu)$ denotes the space of measurable $(0,1)$-forms $\alpha$ on $M$ satisfying $\int_M|\alpha|_g^2e^{-r^2/2}\,d\mu<\infty$.

\begin{lemma}\label{weighted dbar}
For every $\bar\partial$-closed $\alpha\in L^2_{(0,1)}(M,g,e^{-r^2/2}d\mu)$, there is a distributional solution $v$ of $\bar\partial v=\alpha$ such that
  \begin{equation}\label{weighted dbar bound}
      \int_M |v|^2e^{-r^2/2}\,d\mu\le\int_M|\alpha|_g^2e^{-r^2/2}\,d\mu.
  \end{equation}
\end{lemma}
\begin{proof}
We first construct a complete auxiliary metric on $M$. Since $\Sigma$ is algebraic, we can choose finitely many ambient polynomials $f_a$ such that $\Sigma=\cC\cap\bigcap_a\{f_a=0\}$. Because $1+|z|^2\le e^{2\pi P}$, there are $A,C>0$ with $\sum_a|f_a|^2\le C e^{AP}$. On $M$, we set
  \[
    \psi=\log\sum_a|f_a|^2-AP-\log C-2\le-2,
  \]
so that $dd^c\psi\ge-A\theta_0$. Since $-\psi\ge2$, we compute
  \[
    dd^c[-\log(-\psi)]
      =\frac{dd^c\psi}{-\psi}
        +\frac{i\partial\psi\wedge\bar\partial\psi}{\psi^2}.
  \]
Let $\omega_{\mathrm{cusp}}:=\omega_{\rm Euc}+(A+1)\theta_0+dd^c[-\log(-\psi)]$. Then
  \[
    \omega_{\mathrm{cusp}}
      \ge\omega_{\rm Euc}+\theta_0
        +\frac{i\partial\psi\wedge\bar\partial\psi}{\psi^2}.
  \]
For the corresponding Riemannian metric $g_{\mathrm{cusp}}$ and any piecewise $C^1$ curve $c:[0,T]\to M$, this lower bound gives
  \[
    \ell_{g_{\mathrm{cusp}}}(c)\ge c_0\ell_{\rm Euc}(c),\qquad
    \ell_{g_{\mathrm{cusp}}}(c)\ge c_0\bigl|
      \log(-\psi(c(T)))-\log(-\psi(c(0)))\bigr|
  \]
for a fixed constant $c_0>0$. Any curve escaping all compact subsets of $M$ is either unbounded in $\CC^N$ or approaches $\Sigma$, where $\psi\to-\infty$. In either case, its $g_{\mathrm{cusp}}$-length is infinite. Therefore $g_{\mathrm{cusp}}$, and hence the metric $\widehat g$ associated with $\widehat\omega=\omega+\omega_{\mathrm{cusp}}$, is complete on $M$.

Now consider the line bundle $E=K_M^{-1}$ equipped with the weighted Hermitian metric $|s|_E^2=e^{-r(x)^2/2}|s|_g^2$, where $|\cdot|_g$ is the metric induced by $g$. Since $\Ric(\omega)=0$, the curvature of $E$ is
  \[
    i\Theta(E)=\Ric(\omega)+dd^c(r^2/2)=\omega.
  \]
In local holomorphic coordinates $w^1,\ldots,w^n$, let $\sigma=dw^1\wedge\cdots\wedge dw^n$ and let $\sigma^{-1}$ be the dual frame of $E$. Then $\alpha\mapsto(\alpha\wedge\sigma)\otimes\sigma^{-1}$ canonically identifies scalar $(0,q)$-forms with $E$-valued $(n,q)$-forms and commutes with $\bar\partial$.

Let $\Lambda_{\widehat\omega}$ be contraction with $\widehat\omega$, and put $\cR=[\omega,\Lambda_{\widehat\omega}]$ on $(n,1)$-forms. Set $\vartheta=(\alpha\wedge\sigma)\otimes\sigma^{-1}$. At any point, we can choose coordinates so that
  \[
    \widehat\omega=i\sum_{a=1}^n dw^a\wedge d\bar w^a,\qquad
    \omega=i\sum_{a=1}^n\lambda_a\,dw^a\wedge d\bar w^a.
  \]
Since $\widehat\omega\ge\omega$, we have $0<\lambda_a\le1$ for each $a$. At this point, we have
  \[
    |\sigma|_{\widehat\omega}^2=1,\qquad
    |\sigma^{-1}|_E^2=e^{-r^2/2}\prod_a\lambda_a,\qquad
    d\mu=\left(\prod_a\lambda_a\right)dV_{\widehat g}.
  \]
Therefore, for any scalar function $v$,
  \[
    |v\sigma\otimes\sigma^{-1}|_{\widehat\omega,E}^2\,dV_{\widehat g}
      =|v|^2e^{-r^2/2}\,d\mu.
  \]
Writing $\alpha=\sum_a\alpha_{\bar a}\,d\bar w^a$, we have
  \[
    \cR^{-1}\vartheta
      =\sum_a\frac{\alpha_{\bar a}}{\lambda_a}
        (d\bar w^a\wedge\sigma)\otimes\sigma^{-1},
  \]
and hence
  \begin{align}
      \langle\cR^{-1}\vartheta,\vartheta\rangle_{\widehat\omega,E}\,
        dV_{\widehat g}
      &=e^{-r^2/2}\left(\prod_{b=1}^n\lambda_b\right)
        \sum_{a=1}^n\frac{|\alpha_{\bar a}|^2}{\lambda_a}\,dV_{\widehat g}\notag\\
      &=|\alpha|_g^2e^{-r^2/2}\,d\mu.\label{weighted norm identity}
  \end{align}
For these bundle and curvature formulas, see~\cite[Chapter~VII, (3.2) and Chapter~VIII, pp.~376--378]{Dem12}.

Since $0<\cR\le\Id$ and $\bar\partial\vartheta=0$, equation~\eqref{weighted norm identity} shows that $\vartheta$ satisfies the $L^2$ assumption of~\cite[Chapter~VIII, Theorem~4.5]{Dem12} on the complete K\"ahler manifold $(M,\widehat\omega)$. Thus there is an $E$-valued $(n,0)$-form $v\sigma\otimes\sigma^{-1}$, with $v$ globally defined on $M$, such that $\bar\partial(v\sigma\otimes\sigma^{-1})=\vartheta$, i.e.\ $\bar\partial v=\alpha$, and
  \begin{align*}
    \int_M|v|^2e^{-r^2/2}\,d\mu
      &=\int_M|v\sigma\otimes\sigma^{-1}|_{\widehat\omega,E}^2\,
         dV_{\widehat g}\\
      &\le\int_M\langle\cR^{-1}\vartheta,\vartheta
        \rangle_{\widehat\omega,E}\,dV_{\widehat g}
      =\int_M|\alpha|_g^2e^{-r^2/2}\,d\mu.
  \end{align*}
This gives~\eqref{weighted dbar bound}.
\end{proof}

Now let $u\in C^\infty(M,\CC)\cap L^\infty_{\mathrm{loc}}(\cC\setminus\{O\})$ satisfy $\Delta_\omega u=0$ and $u(\Lambda_Rx)=R^\gamma u(x)$ for some $\gamma\ge0$ and all $R>0$, $x\in M$.

\begin{lemma}\label{degrees and charges}
If $u\not\equiv0$ and $\xi u=iqu$ for some $q\in\RR$, then
  \begin{equation}
    \frac{\gamma-q}{2},\ \frac{\gamma+q}{2}
      \in\{0\}\cup[1,\infty).
  \end{equation}
\end{lemma}
\begin{proof}
Since $u$ is homogeneous of degree $\gamma\ge0$, we have $|u|\le Cr^\gamma$, so $u$ is bounded near $O$. We choose a smooth function $0\le\chi\le1$ on $[0,\infty)$ with $\chi=1$ on $[0,1]$ and $\chi=0$ on $[2,\infty)$, and put $\chi_R=\chi(r/R)$. For fixed $R>0$, let $\eta_j$ be the cutoffs from Lemma~\ref{singular cutoffs}\textup{(i)} on an ambient ball containing $\{r\le2R\}$. We multiply $\Delta_\omega u=0$ by $\chi_R^2\eta_j^2\bar u$ and integrate by parts to get
  \[
    \int_M\chi_R^2\eta_j^2|du|_g^2\,d\mu
      \le4\int_M|u|^2|d(\chi_R\eta_j)|_g^2\,d\mu.
  \]
As $j\to\infty$, the terms containing $d\eta_j$ tend to $0$ by~\eqref{cutoff energy}, so we obtain
  \[
    \int_{\{r<R\}}|du|_g^2\,d\mu
      \le\frac C{R^2}\int_{\{r<2R\}}|u|^2\,d\mu
      \le CR^{2\gamma+2n-2}.
  \]
If we sum over the annuli $\{k\le r<k+1\}$ for $k\ge0$, we see that
  \[
    \int_M(|u|^2+|du|_g^2)e^{-r^2/2}\,d\mu
      \le C\sum_{k=0}^\infty e^{-k^2/2}(k+1)^{2\gamma+2n}<\infty.
  \]
  Integration by parts, we have, for every $f\in C_c^\infty(M)$
  \[
    \int_M\langle\bar\partial u,\bar\partial f\rangle_g
      e^{-r^2/2}\,d\mu
      =\int_M\left[-\Delta_\omega u
        +\langle\bar\partial u,\bar\partial(r^2/2)\rangle_g\right]
        \bar f e^{-r^2/2}\,d\mu.
  \]
Since $\nabla_g(r^2/2)=r\partial_r$ and $\xi=J(r\partial_r)$, we have
  \begin{align*}
    \langle\bar\partial u,\bar\partial(r^2/2)\rangle_g
      &=\tfrac12du\bigl(\nabla_g(r^2/2)+iJ\nabla_g(r^2/2)\bigr)\\
      &=\tfrac12(r\partial_r+i\xi)u
       =\tfrac12\bigl(\gamma u+i(iqu)\bigr)
       =\frac{\gamma-q}{2}u.
  \end{align*}
Because $\Delta_\omega u=0$, we get
  \[
    \int_M\langle\bar\partial u,\bar\partial f\rangle_g
      e^{-r^2/2}\,d\mu
      =\frac{\gamma-q}{2}\int_Mu\bar f e^{-r^2/2}\,d\mu.
  \]
We claim that this identity still holds for $f=u$ and for every $f\in\cO(M)\cap L^2(M,e^{-r^2/2}d\mu)$. Indeed, any such holomorphic $f$ extends to $\cC$ because $\cC$ is normal (using Hartogs' theorem at $O$), so in both cases $f$ is bounded on every ball $\{r<2R\}$. We replace $f$ by $\chi_R^2\eta_j^2f$ and first let $j\to\infty$; the error terms with $d\eta_j$ vanish by~\eqref{cutoff energy}. The remaining term satisfies
  \[
      \left|\int_M2\chi_R\bar f
        \langle\bar\partial u,\bar\partial\chi_R\rangle_g
        e^{-r^2/2}\,d\mu\right|
      \le\frac C R
        \left(\int_M|\bar\partial u|_g^2e^{-r^2/2}\,d\mu\right)^{1/2}
        \left(\int_M|f|^2e^{-r^2/2}\,d\mu\right)^{1/2},
  \]
which goes to $0$ as $R\to\infty$. In particular, taking $f=u$ gives
  \begin{equation}\label{Gaussian energy identity}
    \int_M|\bar\partial u|_g^2e^{-r^2/2}\,d\mu
      =\frac{\gamma-q}{2}\int_M|u|^2e^{-r^2/2}\,d\mu.
  \end{equation}
So $\gamma\ge q$.

If $\gamma=q$, then $(\gamma-q)/2=0$. Suppose now that $\gamma>q$. Then for every $f\in\cO(M)\cap L^2(M,e^{-r^2/2}d\mu)$, the identity above gives
  \[
    \int_Mu\bar f e^{-r^2/2}\,d\mu
      =\frac2{\gamma-q}\int_M
        \langle\bar\partial u,\bar\partial f\rangle_g
        e^{-r^2/2}\,d\mu=0.
  \]
By Lemma~\ref{weighted dbar}, we can find $v$ solving $\bar\partial v=\bar\partial u$ with $\int_M|v|^2e^{-r^2/2}\,d\mu\le\int_M|\bar\partial u|_g^2e^{-r^2/2}\,d\mu$. Since $u-v$ is holomorphic and orthogonal to $u$, we get from~\eqref{Gaussian energy identity} that
  \[
      0<\int_M|u|^2e^{-r^2/2}\,d\mu
      \le\int_M|v|^2e^{-r^2/2}\,d\mu
      \le\int_M|\bar\partial u|_g^2e^{-r^2/2}\,d\mu
       =\frac{\gamma-q}{2}\int_M|u|^2e^{-r^2/2}\,d\mu,
  \]
so $(\gamma-q)/2\ge1$. If we apply the same argument to $\bar u$, which satisfies $\xi\bar u=-iq\bar u$, we get the same result for $(\gamma+q)/2$.
\end{proof}

\subsection{Comparison of the cone metric with the ambient Euclidean metric}
The main goal of this subsection is to prove that the cone metric dominates the ambient Euclidean metric on bounded regions. The key ingredient is the following uniform bound for algebraic holomorphic vector fields on annuli.

An \emph{algebraic holomorphic vector field} on $\cC$ is a $\CC$-linear map $W:R(\cC)\to R(\cC)$ satisfying $W(fh)=f\,Wh+h\,Wf$. On $M$, it defines a holomorphic tangent vector $W(x)$ by $df_x(W(x))=(Wf)(x)$. Throughout this subsection we write $\omega=\omega_{\cC}$ and $\mu_{\cC}=\omega^n=|\Omega_{\cC}|^{2/m}$.

\begin{lemma}\label{annular fields}
Let $W$ be an algebraic holomorphic vector field on $\cC$. For every closed annulus $\cA=\{a\le r\le b\}$ with $0<a<b<\infty$, there is a constant $C_{W,\cA}>0$ such that
  \begin{equation}\label{annular field bound}
    \sup_{\cA\cap M}|W|_\omega\le C_{W,\cA}.
  \end{equation}
\end{lemma}

We will first deduce the metric comparison from Lemma~\ref{annular fields}, and then prove Lemma~\ref{annular fields} at the end of the subsection.

Fix $\cA=\{1/2\le r\le2\}$, and let $g_1,\ldots,g_l$ generate the ideal of functions in $R(\cC)$ vanishing on $\Sigma=\cC\setminus M$. We choose an algebraic log resolution $\rho:\widetilde{\cC}\to\cC$ of this ideal that is an isomorphism over $M$~\cite{Hir64}. Then $\widetilde{\cC}$ is smooth, $E=\rho^{-1}(\Sigma)_{\rm red}$ has simple normal crossings, and the pullback ideal is locally generated by a monomial. We fix a smooth K\"ahler metric $\kappa$ on $\widetilde{\cC}$ and set $\delta(y)=\min(1,\dist_\kappa(y,E))$. Since $\rho$ is proper, $\rho^{-1}(\cA)$ is compact.

\begin{lemma}\label{polynomial gradient bound}
There exist $C,A>0$ such that on $\rho^{-1}(\cA)\setminus E$,
\[
 \left(\sum_i|\partial z_i|_\omega^2\right)\circ\rho\le C\delta^{-A}.
\]
\end{lemma}
\begin{proof}
We first estimate $d\rho$. \phantomsection For each multi-index $I=(i_1<\cdots<i_n)$, let
\[
 \tau_I=dz_{i_1}\wedge\cdots\wedge dz_{i_n},\qquad
 q_I=\tau_I^{\otimes m}/\Omega_{\cC}.
\]
For $h\in R(\cC)$ and $1\le j\le n$, we also set
\[
 W_{I,j}h=
 \frac{(dz_{i_1}\wedge\cdots\wedge dh\wedge\cdots\wedge dz_{i_n})
              \otimes\tau_I^{\otimes(m-1)}}{\Omega_{\cC}},
\]
where $dh$ replaces $dz_{i_j}$. Because $\cC$ is normal, both ratios extend to regular functions on $\cC$. Thus $W_{I,j}$ is an algebraic holomorphic vector field, and $W_{I,j}z_{i_k}=q_I\delta_{jk}$ for $1\le j,k\le n$. On $\{q_I\ne0\}$, the functions $z_{i_1},\ldots,z_{i_n}$ give local coordinates, and the vectors $W_{I,j}/q_I$ are dual to their differentials.

Given $y\in\rho^{-1}(\cA)\setminus E$, put $x=\rho(y)$ and choose $I$ such that $|q_I(x)|=\max_{I'}|q_{I'}(x)|>0$. Then for every $v\in T_y^{1,0}\widetilde{\cC}$,
\[
 d\rho_y(v)=\frac1{q_I(x)}\sum_{j=1}^n
     d(z_{i_j}\circ\rho)_y(v)\,W_{I,j}(x).
\]
Since $z_i\circ\rho$ is smooth and $\rho^{-1}(\cA)$ is compact, $|d(z_i\circ\rho)|_\kappa$ is bounded. On the other hand, Lemma~\ref{annular fields} bounds $|W_{I,j}|_\omega$ on $\cA\cap M$. Therefore,
\[
 |v|_{\rho^*\omega}=|d\rho_y(v)|_\omega
 \le\frac{\sum_{j=1}^n|d(z_{i_j}\circ\rho)_y(v)|\,|W_{I,j}(x)|_\omega}{|q_I(x)|}
 \le\frac{C|v|_\kappa}{\max_{I'}|q_{I'}(x)|}.
\]

Next we bound $\max_I|q_I\circ\rho|$ from below. The functions $q_I$ have no common zero on $M$, so by Hilbert's Nullstellensatz there are an integer $k\ge1$ and $a_{jI}\in R(\cC)$ such that $g_j^k=\sum_I a_{jI}q_I$. Since the $a_{jI}$ are bounded on $\cA$, we get $(\max_j|g_j|)^k\le C\max_I|q_I|$ on $\cA$. We cover $\rho^{-1}(\cA)$ by finitely many normal-crossing charts on which
\[
 E=\{s_1\cdots s_d=0\},\qquad
 g_j\circ\rho=\Bigl(\prod_{i=1}^d s_i^{e_i}\Bigr)\widetilde g_j,
 \qquad e_i\ge1.
\]
Since the functions $\widetilde g_j$ have no common zero, we have $\max_j|\widetilde g_j|\ge c$ on the finite cover. We also have $|s_i|\ge c\delta$ because $\{s_i=0\}\subset E$. Choosing $L\ge k\sum_i e_i$ across all charts, we get $\max_I|q_I\circ\rho|\ge c(\max_j|g_j\circ\rho|)^k\ge c\delta^L$, and hence
\[
 \rho^*\omega\le\frac{C}{(\max_I|q_I\circ\rho|)^2}\kappa
                  \le C\delta^{-2L}\kappa.
\]

Now let $\lambda_1\le\cdots\le\lambda_n$ be the eigenvalues of $\rho^*\omega$ with respect to $\kappa$. We already have $\lambda_n\le C\delta^{-2L}$. If $ma_i$ is the order of $\rho^*\Omega_{\cC}$ along $\{s_i=0\}$, then $a_i>-1$ by Lemma~\ref{canonical normalization}. From $\omega^n=\mu_{\cC}$ and~\eqref{canonical local density}, we have
\[
 \prod_i\lambda_i=\frac{\rho^*\mu_{\cC}}{\kappa^n}
      \ge c\prod_{i=1}^d|s_i|^{2a_i}\ge c'\delta^D,
\]
where $D$ is the maximum of $2\sum_i\max(a_i,0)$ over the finite cover. Setting $A=2(n-1)L+D$, we obtain
\begin{align}
  \lambda_1^{-1}
    &=\frac{\lambda_2\cdots\lambda_n}{\prod_i\lambda_i}
       \le\frac{\lambda_n^{n-1}}{\prod_i\lambda_i}\le C\delta^{-A},\notag\\
  (\rho^*\omega)^{-1}&\le C\delta^{-A}\kappa^{-1}.\label{polynomial metric bound}
\end{align}
Since $\partial(z_i\circ\rho)$ are bounded in $\kappa$,~\eqref{polynomial metric bound} gives
\[
 \left(\sum_i|\partial z_i|_\omega^2\right)\circ\rho
   =\sum_i|\partial(z_i\circ\rho)|_{\rho^*\omega}^2
   \le C\delta^{-A}\sum_i|\partial(z_i\circ\rho)|_\kappa^2
   \le C\delta^{-A}.
\]
\end{proof}

We choose $C_0$ large enough that
\[
 \psi=\log\sum_{j=1}^l|g_j|^2-C_0
\]
satisfies $\psi\le-1$ near $\cA$ and $\psi=-\infty$ on $\Sigma$. We will use the following technical lemma later.

\begin{lemma}\label{logarithmic integration}
For every $1\le p<\infty$, we have $\psi\in L^p(\cA,\mu_{\cC})$. Moreover, for every nonnegative smooth radial function $\zeta=\chi(r^2/2)$ with $\supp\zeta\Subset\cA^\circ$,
\begin{equation}\label{logarithmic integral identity}
 \int_M\psi\,\Delta_\omega\zeta\,d\mu_{\cC}
   =\int_M\zeta\,\Delta_\omega\psi\,d\mu_{\cC}.
\end{equation}
\end{lemma}
\begin{proof}
On each normal-crossing chart, we have
\[
 g_j\circ\rho=\prod_{i=1}^d s_i^{e_i}\widetilde g_j,\qquad
 \sum_j|\widetilde g_j|^2>0,\qquad
 \rho^*\mu_{\cC}\sim\prod_{i=1}^d|s_i|^{2a_i}d\lambda,
 \qquad a_i>-1.
\]
We pick $\epsilon>0$ small enough that $a_i-\epsilon e_i>-1$ on the finite cover. Then $\rho^*(e^{-\epsilon\psi}\mu_{\cC})\sim\prod_{i=1}^d|s_i|^{2(a_i-\epsilon e_i)}d\lambda$, so $\int_{\cA}e^{-\epsilon\psi}\,d\mu_{\cC}<\infty$. Because $|\psi|^p\le C_{p,\epsilon}e^{-\epsilon\psi}$, we get $\psi\in L^p(\cA,\mu_{\cC})$.

Note that $|\partial(r^2/2)|_\omega^2=r^2/2$ and $\Delta_\omega\zeta=n\chi'(r^2/2)+(r^2/2)\chi''(r^2/2)$, so both $\partial\zeta$ and $\Delta_\omega\zeta$ are bounded. For $\varepsilon>0$, we set $\psi_\varepsilon=\log(\varepsilon+\sum_j|g_j|^2)-C_0$. Because $\psi_\varepsilon$ is smooth in the ambient space and Bedford--Taylor products are locally finite, we can use the cutoffs from Lemma~\ref{singular cutoffs}\textup{(i)} to integrate by parts for $\psi_\varepsilon$ on $M$. On $\widetilde{\cC}$, the potential $(r^2/2)\circ\rho$ of $\rho^*\omega$ is continuous and $\psi_\varepsilon\circ\rho$ is smooth, so $dd^c(\psi_\varepsilon\circ\rho)\wedge(\rho^*\omega)^{n-1}$ puts no mass on $E$. Changing variables by $\rho:\widetilde{\cC}\setminus E\to M$, we have
  \begin{align*}
      \int_M\psi_\varepsilon\,\Delta_\omega\zeta\,d\mu_{\cC}
        &=\int_M\zeta\,\Delta_\omega\psi_\varepsilon\,d\mu_{\cC}\\
        &=n\int_{\widetilde{\cC}}(\zeta\circ\rho)\,
          dd^c(\psi_\varepsilon\circ\rho)\wedge(\rho^*\omega)^{n-1}.
  \end{align*}
Now we let $\varepsilon\downarrow0$. The left-hand side converges because $\psi\in L^1(\cA,\mu_{\cC})$ and $\Delta_\omega\zeta$ is bounded. On the right-hand side, $dd^c(\psi_\varepsilon\circ\rho)\to dd^c(\psi\circ\rho)$ as positive currents. Since $(r^2/2)\circ\rho$ is continuous, the recursive definition of Bedford--Taylor products~\cite{BT82} shows that wedging with $(\rho^*\omega)^{n-1}$ preserves this weak convergence.

By the Poincar\'e--Lelong formula,
  \[
    dd^c(\psi\circ\rho)
       =2\pi\sum_{i=1}^d e_i[s_i=0]+dd^c\log\sum_j|\widetilde g_j|^2.
  \]
When wedged with $(\rho^*\omega)^{n-1}$, the smooth term gives $E$ zero mass. Fix a component $E_i=\{s_i=0\}$, and choose locally smooth ambient plurisubharmonic functions $u_\nu$ such that $u_\nu|_{\cC}\downarrow r^2/2$. Since $\rho(E_i)\subset\Sigma$, we have
  \[
    \rank\bigl(dd^c(u_\nu\circ\rho)|_{E_i}\bigr)
      \le\rank d(\rho|_{E_i})
      \le n-2<n-1=\dim_{\CC}E_i,
  \]
so the $(n-1)$-th power of $dd^c(u_\nu\circ\rho)|_{E_i}$ vanishes on $E_i$. By the Bedford--Taylor monotone convergence theorem on $E_i$,
  \[
    [E_i]\wedge(\rho^*\omega)^{n-1}
      =\lim_{\nu\to\infty}[E_i]\wedge
        \bigl(dd^c(u_\nu\circ\rho)\bigr)^{n-1}=0.
  \]
Therefore the limiting measure assigns zero mass to $E$, and we obtain~\eqref{logarithmic integral identity}.
\end{proof}

\begin{lemma}
For the fixed embedding $\cC\subset\CC^N$ with coordinates $z_1,\ldots,z_N$ and any $s>0$, there is a constant $C_s>0$ such that
  \begin{equation}\label{Euclidean metric bound}
    dd^c|z|^2\le C_s\omega_{\cC}
      \qquad\text{on }\cC\cap B_s
  \end{equation}
as currents with continuous potentials.
\end{lemma}
\begin{proof}
We use the Moser iteration method noted in~\cite[Proposition~2.11]{DS17}, combined with Lemmas~\ref{polynomial gradient bound} and~\ref{logarithmic integration} to justify integration by parts near $\Sigma$.

Let $H=1+\log(1+\sum_i|\partial z_i|_\omega^2)$. Since the smooth functions $g_j\circ\rho$ vanish on $E$ and have bounded first derivatives near the compact set $\rho^{-1}(\cA)$, we have $\sum_j|g_j\circ\rho|^2\le C\delta^2$, and therefore $-\psi\circ\rho\ge2\log\delta^{-1}-C$. By Lemma~\ref{polynomial gradient bound}, on $\rho^{-1}(\cA)\setminus E$ we get
\[
 H\circ\rho
   \le1+\log(1+C\delta^{-A})
   \le C(1+\log\delta^{-1})
   \le C(1-\psi\circ\rho).
\]
By Lemma~\ref{logarithmic integration}, for every $1\le p<\infty$ we have
\begin{equation}\label{gradient logarithm}
 H\le C(1-\psi),\qquad H\in L^p(\cA,\mu_{\cC}).
\end{equation}
Since $\omega$ is Ricci-flat, the Bochner formula and Cauchy--Schwarz inequality give
  \begin{align*}
    \Delta_\omega\left(\sum_i|\partial z_i|_\omega^2\right)
      &=\sum_i|\nabla^{1,0}\partial z_i|_\omega^2,\\
    \left|\partial\left(\sum_i|\partial z_i|_\omega^2\right)\right|_\omega^2
      &\le\left(\sum_i|\partial z_i|_\omega^2\right)
        \left(\sum_i|\nabla^{1,0}\partial z_i|_\omega^2\right),
  \end{align*}
so
  \[
    \Delta_\omega H
      \ge\frac{\sum_i|\nabla^{1,0}\partial z_i|_\omega^2}
        {(1+\sum_i|\partial z_i|_\omega^2)^2}\ge0.
  \]

Fix $p\ge2$ and a nonnegative smooth radial function $\zeta$ with $\supp\zeta\Subset\cA^\circ$. For $k>1$, define $G_k(t)=t^p$ on $[1,k]$ and continue it linearly by its tangent line for $t>k$. Then $G_k$ is increasing and convex, and $G_k(H)\le C_k(1-\psi)$ by~\eqref{gradient logarithm}. We choose $c_k>C_k$. Then on $M$,
  \[
    \Delta_\omega(G_k(H)+c_k\psi)
      \ge p(p-1)\mathbf1_{\{H<k\}}H^{p-2}|\partial H|_\omega^2
            +c_k\Delta_\omega\psi\ge0.
  \]
Because $G_k(H)+c_k\psi\le C_k+(c_k-C_k)\psi\to-\infty$ along $\Sigma$, the truncation $v_j=\max\{G_k(H)+c_k\psi,-j\}$ is identically $-j$ near $\Sigma\cap\supp\zeta$. Hence we can integrate $v_j+j$ by parts on $M$. Since $\int_M\Delta_\omega\zeta\,d\mu_{\cC}=0$, we obtain
  \[
    \int_M\zeta\,\Delta_\omega v_j\,d\mu_{\cC}
      =\int_M v_j\,\Delta_\omega\zeta\,d\mu_{\cC}.
  \]
Notice that $\Delta_\omega v_j\ge0$, and $v_j=G_k(H)+c_k\psi$ eventually on each compact subset of $M$, while $|v_j|\le(C_k+c_k)(1-\psi)$ is integrable. Letting $j\to\infty$, we get
  \begin{align*}
    p(p-1)\int_{\{H<k\}}\zeta H^{p-2}|\partial H|_\omega^2\,d\mu_{\cC}
    &\le \int_M G_k(H)\,\Delta_\omega\zeta\,d\mu_{\cC}\\
    &\quad+c_k\left(\int_M\psi\,\Delta_\omega\zeta\,d\mu_{\cC}
              -\int_M\zeta\,\Delta_\omega\psi\,d\mu_{\cC}\right).
  \end{align*}
The last term vanishes by~\eqref{logarithmic integral identity}. Since $G_k(H)\le H^p\in L^1$, we let $k\to\infty$ and obtain
  \[
    \int_M\zeta|\partial H^{p/2}|_\omega^2\,d\mu_{\cC}
       \le \frac{p}{4(p-1)}\int_M H^p|\Delta_\omega\zeta|\,d\mu_{\cC}.
  \]
Now let $A'\Subset A$ be concentric open annuli in $\cA$ separated by radial distance $s\le1$. We choose $\zeta=\gamma^2$, where $\gamma=1$ on $A'$, $\supp\gamma\subset A$, and $|\partial\gamma|_\omega^2+|\Delta_\omega(\gamma^2)|\le Cs^{-2}$. Then $\gamma H^{p/2}\in W^{1,2}(A)$ and $\supp_{\cC}(\gamma H^{p/2})\Subset A$, so $\gamma H^{p/2}\in W_0^{1,2}(A)$ by Lemma~\ref{singular cutoffs}\textup{(ii)}. Applying~\eqref{cone Sobolev bound} with $q=n+1$ and $\sigma=(n+1)/n>1$, we get
  \[
     \|H\|_{L^{p\sigma}(A',\mu_{\cC})}
       \le (Cs^{-2})^{1/p}\|H\|_{L^p(A,\mu_{\cC})}.
  \]
We iterate this with $p_i=2\sigma^i$ and $A_i=\{3/4-2^{-i}/4<r<3/2+2^{-i}/2\}$, starting from $p=2$, and get
  \[
    \sup_{\{r=1\}\cap M}H
       \le \|H\|_{L^2(\cA,\mu_{\cC})}
                    \prod_{i\ge0}(C4^i)^{1/p_i}<\infty.
  \]

Next, we scale from $\{r=1\}$ to $\cC\cap B_s$. Since each $z_i$ is holomorphic and homogeneous of weight $d_i$, we have $\xi z_i=i d_i z_i$. Applying Lemma~\ref{degrees and charges} with $\gamma=q=d_i$, we get
  \begin{equation}\label{minimum coordinate weight}
    d_i\ge1.
  \end{equation}
From $z_i\circ\Lambda_R=R^{d_i}z_i$ and $\Lambda_R^*\omega=R^2\omega$, we have for every $x\in M$ and $R>0$,
  \begin{equation}\label{cone gradient scaling}
    |\partial z_i|_\omega(\Lambda_Rx)
      =R^{d_i-1}|\partial z_i|_\omega(x).
  \end{equation}
Since $\sum_i|\partial z_i|_\omega^2=e^{H-1}-1$ is bounded on $\{r=1\}\cap M$, equations~\eqref{minimum coordinate weight}, \eqref{cone gradient scaling}, and~\eqref{radius comparison} give, for every $s>0$,
  \begin{equation}
    \tr_\omega\omega_{\rm Euc}
      =\sum_i|\partial z_i|_\omega^2
      \le C\sum_i r^{2d_i-2}\le C_s
      \qquad\text{on }M\cap B_s.
  \end{equation}
Because $\omega_{\rm Euc}\le(\tr_\omega\omega_{\rm Euc})\omega$, we have
  \begin{equation}
    dd^c\left(r^2/2-C_s^{-1}|z|^2\right)
      =\omega_{\cC}-C_s^{-1}\omega_{\rm Euc}\ge0
      \qquad\text{on }M\cap B_s.
  \end{equation}
The function $r^2/2-C_s^{-1}|z|^2$ is continuous across $\Sigma$. Since $\cC$ is normal, plurisubharmonicity extends to $\cC\cap B_s$ by Theorem~1.2 of~\cite{GGZ23}, so we get~\eqref{Euclidean metric bound}.
\end{proof}

Now we prove Lemma~\ref{annular fields}.

\begin{proof}[Proof of Lemma~\ref{annular fields}]
Fix $W$ and a closed annulus $\cA=\{a\le r\le b\}$ with $a>0$. Because $\omega=dd^c(r^2/2)$, for any holomorphic curve through $x$ with velocity $W(x)$ at $t=0$, the mixed derivative $\partial_t\partial_{\bar t}(r^2/2)$ at $t=0$ equals $|W(x)|_\omega^2$. We construct these curves using the local complex flow of $W$.

\phantomsection
We choose ambient polynomials $V_1,\ldots,V_N$ representing $Wz_1,\ldots,Wz_N$, and consider the holomorphic ODE in $\CC^N$:
  \[
     \Phi_0^W(x)=x,\qquad
     \frac{d}{dt}\Phi_t^W(x)=\bigl(V_1(\Phi_t^W(x)),\ldots,V_N(\Phi_t^W(x))\bigr).
  \]
Since a slightly larger closed annulus is compact, there is $t_0>0$ such that the solution $\Phi_t^W(x)$ is jointly holomorphic for $|t|<t_0$ and $x$ near this larger annulus, and by uniqueness we have $(\Phi_t^W)^{-1}=\Phi_{-t}^W$ wherever defined. For the generators $T_{\nu,0}$ of $I_{\cC}$, we have $W(T_{\nu,0}|_{\cC})=0$, so there are polynomials $c_{\nu\ell}$ such that $\sum_i V_i\partial_{z_i}T_{\nu,0}=\sum_{\ell=1}^{N_G}c_{\nu\ell}T_{\ell,0}$. Thus for $x\in\cC$,
\[
 \frac{d}{dt}T_{\nu,0}(\Phi_t^W(x))
   =\sum_{\ell=1}^{N_G}c_{\nu\ell}(\Phi_t^W(x))T_{\ell,0}(\Phi_t^W(x)),
 \qquad T_{\nu,0}(x)=0.
\]
By uniqueness for this linear system, we have $\Phi_t^W(x)\in\cC$, and the same holds for $\Phi_{-t}^W(x)$. Using local smooth charts and the inverses $\Phi_{\pm t}^W$, we see that $\Phi_t^W$ preserves both $\cC^{\rm reg}$ and $\cC^{\rm sing}$. If we shrink $t_0$, we may assume that the image of the larger annulus stays bounded away from $O$.

For $0<h<t_0$ and $x$ in the larger annulus, we define
  \[
    w_h(x)=\frac1{h^2}\left(\frac1{2\pi}\int_0^{2\pi}
             \frac{r(\Phi_{he^{i\vartheta}}^W(x))^2}{2}\,d\vartheta
                       -\frac{r(x)^2}{2}\right)\ge0,
  \]
where $w_h\ge0$ because $t\mapsto r(\Phi_t^W(x))^2/2$ is subharmonic. Write $\langle a(t)\rangle_h=(2\pi)^{-1}\int_0^{2\pi}a(he^{i\vartheta})\,d\vartheta$. Since $\langle t\rangle_h=\langle\bar t\rangle_h=\langle t^2\rangle_h=\langle\bar t^2\rangle_h=0$ and $\langle t\bar t\rangle_h=h^2$, taking the Taylor expansion in $t$ at any $x\in M$ gives
  \begin{equation}\label{circle average}
    \lim_{h\downarrow0}w_h(x)
       =\left.\partial_t\partial_{\bar t}\frac{r(\Phi_t^W(x))^2}{2}\right|_{t=0}
       =g_{i\bar j}(x)W^i(x)\overline{W^j(x)}=|W(x)|_\omega^2.
  \end{equation}

On $M$, let $j_t=(\Phi_t^W)^*\Omega_{\cC}/\Omega_{\cC}$. Since $\cC$ is normal, both $j_t$ and $1/j_t$ extend holomorphically in $(x,t)$ across $\Sigma$, and we have $(\Phi_t^W)^*\mu_{\cC}=|j_t|^{2/m}\mu_{\cC}$. On $M$, the arithmetic--geometric mean inequality gives
  \[
    \tr_\omega(\Phi_t^W)^*\omega
        \ge n\left(\frac{((\Phi_t^W)^*\omega)^n}{\omega^n}\right)^{1/n}
        =n|j_t|^{2/(mn)}.
  \]
Because $j_0=1$ and $|j_t|^{2/(mn)}$ is subharmonic in $t$, we have
  \[
    h^2\Delta_\omega w_h=\langle\tr_\omega(\Phi_t^W)^*\omega\rangle_h-n
      \ge n\bigl(\langle|j_t|^{2/(mn)}\rangle_h-1\bigr)\ge0.
  \]
Now we choose a nonnegative smooth ambient cutoff $\chi$ equal to $1$ on a larger annulus and supported in the domain of the flow. Changing variables by $\Phi_t^W$, we get
  \[
    \int\chi w_h\,d\mu_{\cC}
      =\int\frac{r(x)^2}{2h^2}
          \bigl(\langle (\chi\circ \Phi_{-t}^W)|j_{-t}|^{2/m}\rangle_h-\chi(x)\bigr)\,
             d\mu_{\cC}(x)\le C.
  \]
Here $(\chi\circ\Phi_{-t}^W)|j_{-t}|^{2/m}$ has support in a fixed compact set and bounded first and second derivatives in $\Re t$ and $\Im t$. Its value at $t=0$ is $\chi(x)$, and the circle average cancels the first-order terms in $t$, so the difference inside the integral is uniformly $O(h^2)$.

Fix $h>0$ and $p\ge2$. Since $w_h$ is continuous on the larger closed annulus, $\|w_h\|_\infty<\infty$. For a radial cutoff $0\le\gamma\le1$, we set $\gamma_j=\gamma\eta_j$ with $\eta_j$ from Lemma~\ref{singular cutoffs}\textup{(i)}, and take all norms and integrals below with respect to $\omega$ and $\mu_{\cC}$. We multiply $\Delta_\omega w_h\ge0$ by $\gamma_j^2 w_h^{p-1}$, integrate by parts, and apply the Cauchy--Schwarz inequality:
  \begin{align*}
    (p-1)\int\gamma_j^2 w_h^{p-2}|\partial w_h|_\omega^2
     &\le 2\int\gamma_j w_h^{p-1}|\partial w_h|_\omega
                                      |\partial\gamma_j|_\omega\\
     &\le 2\left(\int\gamma_j^2 w_h^{p-2}|\partial w_h|_\omega^2\right)^{1/2}
             \left(\int w_h^p|\partial\gamma_j|_\omega^2\right)^{1/2}.
  \end{align*}
Therefore $\|\gamma_j\partial(w_h^{p/2})\|_2\le\frac{p}{p-1}\|w_h^{p/2}\partial\gamma_j\|_2$, and hence
  \[
    \|\partial(\gamma_j w_h^{p/2})\|_2
       \le 3\|w_h^{p/2}\partial\gamma_j\|_2.
  \]
We apply~\eqref{cone Sobolev bound} to $\gamma_j w_h^{p/2}$ and let $j\to\infty$. For fixed $h$ and $p$, we have $\|\gamma w_h^{p/2}\partial\eta_j\|_2\le\|w_h\|_\infty^{p/2}\|\partial\eta_j\|_2\to0$, so the term with $\partial\eta_j$ goes to zero. For concentric annuli $A'\Subset A$ with radial separation $s\le1$, we choose $\gamma=1$ on $A'$, supported in $A$, with $|\partial\gamma|_\omega\le C/s$, and obtain
  \[
    \|w_h\|_{L^{p\sigma}(A')}\le(Cs^{-2})^{1/p}\|w_h\|_{L^p(A)},
       \qquad \sigma=q/(q-1).
  \]
We iterate this with $p_i=2\sigma^i$ and radial steps $s2^{-i-1}$. Since $\sum_i 2/p_i=q$ and $\sum_i(i+1)/p_i<\infty$, using the $L^1$ bound above we get, for $A\subset\{\chi=1\}$,
  \[
    \sup_{A'\cap M}w_h\le Cs^{-q}\|w_h\|_{L^2(A)}
       \le Cs^{-q}\left(\int_A w_h\,d\mu_{\cC}\right)^{1/2}
                    (\sup_{A\cap M}w_h)^{1/2}
       \le C's^{-q}(\sup_{A\cap M}w_h)^{1/2}.
  \]
Starting from $\cA$, we enlarge the annulus successively by $s_i=s_0 2^{-i-1}$ on each side, where $s_0>0$ is small enough to stay in $\{\chi=1\}$. After $k$ steps, we have
  \[
    \sup_{\cA\cap M}w_h
       \le\prod_{i=0}^{k-1}(C's_i^{-q})^{2^{-i}}\,
                         \max(1,\|w_h\|_\infty)^{2^{-k}}.
  \]
Since $\sum_i(i+1)2^{-i}<\infty$, the product converges. For each fixed $h$, we let $k\to\infty$ and get $\sup_{\cA\cap M}w_h\le C$, with $C$ independent of $h$. Letting $h\downarrow0$ in~\eqref{circle average}, we obtain~\eqref{annular field bound}.
\end{proof}

\subsection{Harmonic decomposition and cone automorphisms}\label{cone automorphisms}
In this subsection, we show that any locally bounded real weakly harmonic function near $O$ decomposes into three parts: the real part of a holomorphic polynomial of weight at most two, a degree-two variation of $r^2/2$ coming from cone automorphisms preserving $\Omega_{\cC}$, and a harmonic remainder of degrees greater than two. This decomposition is known for cones with smooth compact links~\cite[Theorem~2.14]{HS17} and for tangent cones of noncollapsed K\"ahler--Einstein limits~\cite[Lemma~3.1 and proof of Proposition~3.5]{CS23}, and the strictly subquadratic case also appears in~\cite[Corollary~4.4]{Chi24}. We prove it under our cone assumptions using the cutoffs and weighted $\bar\partial$ estimate from Section~\ref{cone cutoff estimates}.

\phantomsection\label{automorphism group}
For each chosen Reeb weight $a$, the coordinates $z_i$ with $d_i=a$ form a Gaussian-orthonormal basis of $R_a(\cC)$, so every graded automorphism is given by a block matrix in these bases. Let $I$ be the identity matrix, $A^*=\overline A^{\,\mathsf T}$ the adjoint, $\|A\|$ the operator norm, and $G^\circ$ the identity component of a matrix group $G$. We define
\begin{align*}
 \cG&=\{A\in\mathrm{GL}(N,\CC): A_{ij}=0\text{ if }d_i\ne d_j,\quad
                    A\cC=\cC,\quad A^*\Omega_{\cC}=\Omega_{\cC}\}^{\circ},\\
 \mathfrak g&=T_I\cG,\qquad
 \mathfrak p=\{Z\in\mathfrak g:Z^*=Z\},\qquad K=\cG\cap\mathrm U(N),
\end{align*}
where $A^*\Omega_{\cC}$ is the tensor pullback. For $Z\in\mathfrak g$, we define on $M$
\[
 h_Z(x)=\left.\frac{d}{dt}\right|_{t=0}\frac{r(e^{tZ}x)^2}{2},\qquad t\in\RR.
\]
Because $Z$ is block-diagonal, $e^{tZ}$ commutes with $\Lambda_R$ and preserves $\xi$. Since $r\circ\Lambda_R=Rr$ and $\xi r=0$, we have
\[
 h_Z(\Lambda_Rx)=R^2h_Z(x),\qquad \xi h_Z(x)=0
\]
for all $R>0$ and $x\in M$. Moreover, for every $t\in\RR$ we have $e^{tZ}\in\cG$, so on $M$,
\[
 \left(dd^c\frac{r(e^{tZ}x)^2}{2}\right)^n
   =(e^{tZ})^*\omega_{\cC}^n
   =\left|(e^{tZ})^*\Omega_{\cC}\right|^{2/m}
   =\omega_{\cC}^n.
\]
If we differentiate at $t=0$, we obtain $n\,dd^ch_Z\wedge\omega_{\cC}^{n-1}=(\Delta_{\omega_{\cC}}h_Z)\,\omega_{\cC}^n=0$. So each $h_Z$ is a real harmonic function on $M$, homogeneous of degree two, with $\xi h_Z=0$.

Let $\cL_{\le2}$ be the real span of all real-valued homogeneous harmonic functions on $\cC^\circ$ of degree in $[0,2]$ that are bounded on the unit annulus. By the cutoff argument in Lemma~\ref{degrees and charges} together with Lemma~\ref{singular cutoffs}\textup{(ii)}, every function in $\cL_{\le2}$ has finite local energy and is weakly harmonic on $\cC$.

\begin{proposition}\label{harmonic decomposition}
  \leavevmode
  \begin{enumerate}
    \item There are finitely many homogeneous holomorphic polynomials $q_\ell^{\rm hol}$ of weights in $[0,2]$, including $1$, such that
\[
 \cL_{\le2}=\Span_{\RR}\{\Re q_\ell^{\rm hol}\}
               \oplus\{h_Z:Z\in\mathfrak p\},
\]
and the map $Z\mapsto h_Z$ is injective on $\mathfrak p$.
    \item Choose $\gamma>0$ as in Lemma~\ref{link spectrum}\textup{(iii)} so that no homogeneous harmonic degree lies in $(2,2+\gamma)$. Let $w$ be bounded, real-valued, and weakly harmonic on $\{r<1\}$, and let $w_{\le2}$ be its $L^2(\{r<1\},\omega_{\cC}^n)$-orthogonal projection onto $\cL_{\le2}$. Then for every $0<t<1$,
\begin{equation}\label{high mode decay}
 \|w-w_{\le2}\|_{L^2(\{r<t\},\omega_{\cC}^n)}
   \le t^{n+2+\gamma}\|w\|_{L^2(\{r<1\},\omega_{\cC}^n)}.
\end{equation}
  \end{enumerate}
\end{proposition}

To prove Proposition~\ref{harmonic decomposition}, we first use $\xi$ to separate homogeneous harmonic functions into pluriharmonic and Reeb-invariant parts, and then we identify the Reeb-invariant degree-two functions with $\{h_Z:Z\in\mathfrak p\}$.

In the next lemma, let $u$ be real, harmonic on $M$, homogeneous of degree $\gamma>0$, and locally bounded on $\cC\setminus\{O\}$. When $\gamma=2$, let $dA$ be the Haar probability measure on the closure $\TT$ of the Reeb flow, and set
\[
  u_0(x)=\int_{\TT}u(Ax)\,dA,\qquad
  f_2=u-u_0-\tfrac i2\xi u.
\]
\begin{lemma}\label{low degree harmonics}
  \leavevmode
  \begin{enumerate}
    \item Every nonconstant homogeneous $f\in R(\cC)$ has weight $w\ge1$.
    \item If $0<\gamma<2$, then $u=\Re f$ for a homogeneous $f\in R(\cC)$ of weight $\gamma$.
    \item If $\gamma=2$, then
      \[
        u=u_0+\Re f_2,\qquad \xi u_0=0,\qquad
        f_2\in R(\cC),\quad r\partial_rf_2=2f_2,
      \]
      and this decomposition is unique.
  \end{enumerate}
\end{lemma}
\begin{proof}
\emph{(i)} A nonconstant homogeneous $f\in R(\cC)$ of weight $w>0$ satisfies $\Delta_\omega f=0$ and $\xi f=df(J_{\cC}(r\partial_r))=i(r\partial_r)f=iwf$. Applying Lemma~\ref{degrees and charges} with $(\gamma,q)=(w,w)$, we get $w\in\{0\}\cup[1,\infty)$, so $w\ge1$.

For \textup{(ii)} and \textup{(iii)}, the energy estimate in Lemma~\ref{degrees and charges} and the cutoffs of Lemma~\ref{singular cutoffs}\textup{(i)} show that $u|_{L^\circ}\in W^{1,2}(L^\circ)$ and $\mathsf A_L(u|_{L^\circ})=\frac12\gamma(\gamma+2n-2)u|_{L^\circ}$. By Lemma~\ref{link spectrum}, this eigenspace is finite-dimensional and consists of bounded functions. Since the Reeb flow preserves $g_L$, it acts unitarily on this eigenspace, so $\xi$ is diagonalizable there with eigenvalues $iq$ for $q\in\RR$. If $\xi v=iqv$ in this eigenspace, then $(r,y)\mapsto r^\gamma v(y)$ is harmonic on $M$. By Lemma~\ref{degrees and charges}, we must have
  \[
    q\in
    \begin{cases}
      \{-\gamma,\gamma\},&0<\gamma<2,\\
      \{-2,0,2\},&\gamma=2.
    \end{cases}
  \]

\emph{(ii)} When $0<\gamma<2$, the allowed eigenvalues imply $\xi^2u=-\gamma^2u$. We set $f=u-i\xi u/\gamma$. Then $f$ is locally bounded on $\cC\setminus\{O\}$, harmonic, homogeneous of degree $\gamma$, and satisfies $\Re f=u$ and $\xi f=\xi u+i\gamma u=i\gamma f$. By~\eqref{Gaussian energy identity}, we get $\bar\partial f=0$.

Because $\cC$ is normal, $f$ extends holomorphically to $\cC$ (using Hartogs' theorem at $O$). We represent its germ at $O$ by a convergent ambient power series $\sum_\lambda c_\lambda z^\lambda$, and choose an integer $k\ge0$ with $(k+1)\min_i d_i>\gamma$. For any fixed $z\in\cC$, homogeneity gives, as $t\downarrow0$,
  \[
      f(z)=t^{-\gamma}f(\Lambda_tz)
        =\sum_{|\lambda|\le k}c_\lambda
             t^{\boldsymbol d\cdot\lambda-\gamma}z^\lambda
          +O\bigl(t^{(k+1)\min_i d_i-\gamma}\bigr).
  \]
Since the left-hand side does not depend on $t$, every negative power of $t$ vanishes on $\cC$. Letting $t\downarrow0$, we get $f=\sum_{\boldsymbol d\cdot\lambda=\gamma}c_\lambda z^\lambda\in R(\cC)$.

\emph{(iii)} When $\gamma=2$, because the Reeb flow is dense in $\TT$, averaging over $\TT$ picks out the $q=0$ component $u_0$, and the remaining eigenvalues are $q=\pm2$. Thus $\xi u_0=0$ and $\xi^2(u-u_0)=-4(u-u_0)$. For $f_2=u-u_0-\frac i2\xi u$, we have $\Re f_2=u-u_0$ and $\xi f_2=\xi u-\frac i2\xi^2(u-u_0)=2if_2$. Again~\eqref{Gaussian energy identity} gives $\bar\partial f_2=0$, and the same power series argument as in \textup{(ii)} shows $f_2\in R(\cC)$. Finally, since $\xi f_2=2if_2$, we have $\int_{\TT}f_2(Ax)\,dA=0$. Hence averaging any such decomposition recovers $u_0$, and then $f_2=\Re f_2-\frac i2\xi\Re f_2$ is also uniquely determined.
\end{proof}

Next we show that $h_Z$ extends continuously to $\cC$ and approximates $(r(e^Zx)^2-r(x)^2)/2$ up to order $\|Z\|^{3/2}$.

\begin{lemma}\label{potential variation}
  \leavevmode
  \begin{enumerate}
    \item For every $Z\in\mathfrak g$, $h_Z$ extends continuously to $\cC$, and $Z\mapsto h_Z$ is $\RR$-linear. On $M$, we have $\Delta_{\omega_{\cC}}h_Z=0$ and $\xi h_Z=0$. On $\cC$, $h_Z\circ\Lambda_R=R^2h_Z$ for all $R>0$.
    \item For every compact $E\subset\cC$, there is $C_E>0$ such that for every $Z\in\mathfrak g$ with $\|Z\|\le1/2$,
      \begin{equation}\label{potential Taylor bound}
        \sup_{x\in E}\left|\frac{r(e^Zx)^2-r(x)^2}{2}-h_Z(x)\right|
          \le C_E\|Z\|^{3/2}.
      \end{equation}
  \end{enumerate}
\end{lemma}
\begin{proof}
It is enough to prove both parts on $E=\{r\le R\}$ for a fixed $R>0$.

\emph{(i)} For $Z\in\mathfrak g$ and $x\in M$, the holomorphic curve $\tau\mapsto e^{\tau Z}x$ stays in $M$ and has velocity $Zx\in T_x^{1,0}M$ at $\tau=0$. Because $x\mapsto Zx$ has linear coefficients, it is an algebraic holomorphic vector field. We apply Lemma~\ref{annular fields} to a basis of $\mathfrak g$ and scale by $\Lambda_R$ to obtain $|Zx|_{\omega_{\cC}}\le C\|Z\|r(x)$ for all $Z\in\mathfrak g$ and $x\in M$.

Suppose $\|Z\|=1$. For $x\in E\cap M$ and $|\tau|<2$, we define $u_x(\tau)=r(e^{\tau Z}x)^2/2$. All points $e^{\tau Z}x$ stay in a fixed compact subset of $\cC$ independent of $Z$ and $x$, so for $|\tau|<2$ we have
  \[
    |u_x(\tau)|\le C_E,\qquad
    0\le\partial_\tau\partial_{\bar\tau}u_x(\tau)
      =|Ze^{\tau Z}x|_{\omega_{\cC}}^2\le C_E.
  \]
By interior elliptic estimates, $\|u_x\|_{C^{1,1/2}(\{|\tau|\le1\})}\le C_E$. Along the real axis we have $u_x'(0)=h_Z(x)$, so for $0<t\le1/2$,
  \[
    \left|\frac{u_x(t)-u_x(0)}{t}-h_Z(x)\right|
      \le\frac1t\int_0^t|u_x'(s)-u_x'(0)|\,ds
      \le C_E t^{1/2}.
  \]
The quotients $[r(e^{tZ}x)^2-r(x)^2]/(2t)$ are continuous on $E$ and uniformly Cauchy on the dense set $E\cap M$, so they converge uniformly on $E$ to a continuous extension of $h_Z$. Scaling $Z$ gives the extension for all $Z\in\mathfrak g$. Linearity and homogeneity then follow by continuity, and the two differential identities on $M$ were already verified above.

\emph{(ii)} For $0<\|Z\|\le1/2$, we apply the estimate in \textup{(i)} to $Z/\|Z\|$ at $t=\|Z\|$. Since $h_Z=\|Z\|h_{Z/\|Z\|}$, we get for all $x\in E$,
  \[
    \left|\frac{r(e^Zx)^2-r(x)^2}{2}-h_Z(x)\right|
      \le \|Z\|\,C_E\|Z\|^{1/2}
      =C_E\|Z\|^{3/2}.
  \]
When $Z=0$,~\eqref{potential Taylor bound} holds trivially.
\end{proof}

Now let $u_0$ be a real Reeb-invariant harmonic function of degree two that is locally bounded on $\cC\setminus\{O\}$, and set
\[
  V=g^{i\bar j}(u_0)_{\bar j}\partial_i,\qquad
  X=V+\bar V=\nabla u_0,\qquad Y=JX.
\]
We say that a derivation of $R(\cC)$ is \emph{graded} if it preserves each Reeb weight space. The properties $\bar\partial V=0$ and $\cL_Yg=0$ are known for cones with smooth links~\cite[Theorem~2.14(2)--(3)]{HS17} and for tangent cones of noncollapsed K\"ahler--Einstein limits~\cite[Lemma~3.1(3)]{CS23}. Since our cone may have a singular link without arising as such a limit, we give a proof below.

\begin{lemma}\label{quadratic harmonic field}
  \leavevmode
  \begin{enumerate}
    \item $V$ is holomorphic and graded. For every $t\in\CC$, $\exp(tV)$ is a graded algebraic automorphism of $\cC$ preserving its canonical measure.
    \item The real fields $X,Y$ satisfy
      \[
        X(r^2/2)=2u_0,\qquad Y(r^2/2)=0,\qquad
        \cL_X\omega=2dd^cu_0,\qquad \iota_Y\omega=-du_0,
        \qquad \cL_Yg=0.
      \]
  \end{enumerate}
\end{lemma}
\begin{proof}
We use the complete auxiliary metric $\widehat\omega$ and the weighted bundle $E=K_M^{-1}$ from Lemma~\ref{weighted dbar}, writing $\|\cdot\|_2$ and $\langle\cdot,\cdot\rangle_2$ for the norm and inner product in $L^2(M,\widehat\omega,E)$. Let $\bar\partial$ be the maximal $L^2$ operator, let $\partial_E$ be the $(1,0)$ Chern derivative, and put $\cR=[\omega,\Lambda_{\widehat\omega}]$.

By the energy bound in Lemma~\ref{degrees and charges}, we have $\int_M(|u_0|^2+|du_0|_g^2)e^{-r^2/2}\,d\mu<\infty$. We identify $u_0$ with an $E$-valued $(n,0)$-form and put $\vartheta=\bar\partial u_0$. Since $0<\cR\le\Id$, the norm identities in Lemma~\ref{weighted dbar} (including~\eqref{weighted norm identity}) give
  \[
      \|u_0\|_2^2=\int_M|u_0|^2e^{-r^2/2}\,d\mu<\infty,\qquad
      \|\vartheta\|_2^2\le\|\cR^{-1/2}\vartheta\|_2^2
        =\int_M|\bar\partial u_0|_g^2e^{-r^2/2}\,d\mu<\infty.
  \]
In particular, $u_0\in\Dom\bar\partial$.

By the Bochner--Kodaira identity~\cite[Chapter~VII, Theorem~1.1 and Corollary~1.3]{Dem12}, for compactly supported $E$-valued $(n,1)$-forms $\eta$ we have $\|\partial_E^*\eta\|_2^2+\|\cR^{1/2}\eta\|_2^2\le\|\bar\partial^*\eta\|_2^2+\|\bar\partial\eta\|_2^2$. Since $\widehat g$ is complete, we can choose compactly supported cutoffs $\chi_\nu\to1$ with $|d\chi_\nu|_{\widehat g}\le C/\nu$. By graph-norm approximation~\cite[Chapter~VIII, Theorem~3.2]{Dem12}, the inequality extends to every $\eta\in\Dom\bar\partial^*\cap\Dom\bar\partial$:
  \begin{equation}\label{Bochner Kodaira identity}
    \|\partial_E^*\eta\|_2^2+\|\cR^{1/2}\eta\|_2^2
      \le\|\bar\partial^*\eta\|_2^2+\|\bar\partial\eta\|_2^2.
  \end{equation}
Moreover, since $\gamma=2$ and $\xi u_0=0$, Lemma~\ref{degrees and charges} and~\eqref{Gaussian energy identity} give $u_0\perp\ker\bar\partial$ and
  \[
      \|\cR^{-1/2}\vartheta\|_2^2
        =\int_M|\bar\partial u_0|_g^2e^{-r^2/2}\,d\mu
        =\int_M|u_0|^2e^{-r^2/2}\,d\mu=\|u_0\|_2^2.
  \]

Because $u_0\in(\ker\bar\partial)^\perp=\overline{\Ran\bar\partial^*}$, we can find $\widetilde\eta_j\in\Dom\bar\partial^*$ such that $\bar\partial^*\widetilde\eta_j\to u_0$ in $L^2(M,\widehat\omega,E)$. Let $\eta_j$ be the orthogonal projection of $\widetilde\eta_j$ onto $\ker\bar\partial$ in degree $(n,1)$. For any $E$-valued $(n,0)$-form $v\in\Dom\bar\partial$, since $\bar\partial v\in\ker\bar\partial$, we have $\langle\eta_j,\bar\partial v\rangle_2=\langle\widetilde\eta_j,\bar\partial v\rangle_2=\langle\bar\partial^*\widetilde\eta_j,v\rangle_2$. So $\eta_j\in\Dom\bar\partial^*\cap\ker\bar\partial$ and $\bar\partial^*\eta_j=\bar\partial^*\widetilde\eta_j\to u_0$ in $L^2$. We apply~\eqref{Bochner Kodaira identity} to $\eta_j$ and use $\|\cR^{-1/2}\vartheta\|_2=\|u_0\|_2$ to complete the square:
  \begin{align}
      &\|\cR^{1/2}\eta_j-\cR^{-1/2}\vartheta\|_2^2
        +\|\partial_E^*\eta_j\|_2^2\notag\\
      &\quad\le\|\bar\partial^*\eta_j\|_2^2
        -2\Re\langle\bar\partial^*\eta_j,u_0\rangle_2+\|u_0\|_2^2
       =\|\bar\partial^*\eta_j-u_0\|_2^2\longrightarrow0.
  \end{align}
Thus both terms on the left go to $0$. Because $\cR^{-1}$ is bounded on every compact subset of $M$, we have $\eta_j\to\eta:=\cR^{-1}\vartheta$ in $L^2_{\rm loc}(M)$, and passing to the limit against compactly supported test forms gives $\bar\partial\eta=0$ and $\partial_E^*\eta=0$. By the K\"ahler identity $\partial_E^*=i[\Lambda_{\widehat\omega},\bar\partial]$, we get $\bar\partial\Lambda_{\widehat\omega}\eta=0$. In the diagonal frame of~\eqref{weighted norm identity}, we have
\[
 \Lambda_{\widehat\omega}\eta
   =i\sum_a\frac{\partial u_0/\partial\bar w^a}{\lambda_a}
       (\iota_{\partial_{w^a}}\sigma)\otimes\sigma^{-1}
   =i(\iota_V\sigma)\otimes\sigma^{-1}.
\]
This tensor identity holds in every holomorphic chart. Writing $V=\sum_a V^a\partial_{w^a}$ and using that $\sigma$ and $\sigma^{-1}$ are holomorphic, we obtain
\[
 0=\bar\partial\Lambda_{\widehat\omega}\eta
   =i\sum_a(\bar\partial V^a\wedge\iota_{\partial_{w^a}}\sigma)
      \otimes\sigma^{-1}.
\]
Hence $\bar\partial V^a=0$ for every $a$, which shows that $V$ is holomorphic.

By homogeneity and Reeb invariance, $[r\partial_r,V]=[\xi,V]=0$. Since $\nabla_g(r^2/2)=r\partial_r$, we have
  \[
      X(r^2/2)=r\partial_ru_0=2u_0,\qquad Y(r^2/2)=-\xi u_0=0,\qquad
      \iota_X\omega=2d^cu_0,\qquad \iota_Y\omega=-du_0.
  \]
By Cartan's formula, $\cL_X\omega=2dd^cu_0$ and $\cL_Y\omega=0$. Since $Y$ is real holomorphic, $\cL_Y\omega=0$ gives $\cL_Yg=0$. Moreover, because $|\Omega_{\cC}|^{2/m}=\omega^n$, the tensor $\Omega_{\cC}$ is parallel for the Levi-Civita connection $\nabla$ of $g$, so
  \[
    \cL_V\Omega_{\cC}
      =m(\nabla_iV^i)\Omega_{\cC}
      =m(\Delta_\omega u_0)\Omega_{\cC}=0.
  \]
For any $f\in R_a(\cC)$, the commutator identities and holomorphicity of $V$ imply that $Vf$ is holomorphic on $M$ and homogeneous of weight $a$. Since $\cC$ is normal, the power series argument in Lemma~\ref{low degree harmonics} gives $Vf\in R_a(\cC)$. So $V$ acts as a graded derivation on $R(\cC)$. Because each weight space is finite-dimensional, we can exponentiate $tV$ for any $t\in\CC$. Since $V$ is a derivation, $e^{tV}(f_1f_2)=(e^{tV}f_1)(e^{tV}f_2)$ and $e^{-tV}e^{tV}=\Id$, so $e^{tV}$ is a graded algebraic automorphism, holomorphic in $t$. Finally, $\cL_V\Omega_{\cC}=0$ implies $(e^{tV})^*\Omega_{\cC}=\Omega_{\cC}$, so $e^{tV}$ preserves the canonical measure.
\end{proof}

\begin{remark}[Integration by parts near the singular set]
The annular proof in~\cite[Theorem~2.14(2)]{HS17} does not apply directly here because integration by parts for $\nabla u_0$ needs control near $\Sigma$. The scalar cutoffs $\chi_j$ from Lemma~\ref{singular cutoffs} satisfy $\int|d\chi_j|_g^2\,d\mu\to0$, which is not enough to control $\int|d\chi_j|_g^2|du_0|_g^2\,d\mu$. Instead, we use the complete auxiliary metric $\widehat\omega=\omega+\omega_{\mathrm{cusp}}$ on $M$ and apply integration by parts on $(M,\widehat\omega)$ via~\cite[Chapter~VIII, Theorem~3.2]{Dem12}.
\end{remark}

For a positive Hermitian matrix, we write $\log$ for the Hermitian logarithm obtained by taking the real logarithm of its eigenvalues.

\begin{lemma}\label{polar decomposition}
Every $A\in\cG$ has a unique decomposition $A=ke^{x(A)}$ with $k\in K$ and
\begin{equation}\label{polar factors}
 x(A)=\tfrac12\log(A^*A)\in\mathfrak p.
\end{equation}
In particular, $x$ identifies $K\backslash\cG$ homeomorphically with $\mathfrak p$. Moreover, $K$ is connected and consists precisely of the elements of $\cG$ preserving $r$.
\end{lemma}
\begin{proof}
If $A\in\cG$ preserves $r$, then it preserves both the canonical measure and the Gaussian weight $e^{-r^2/2}$, so $A$ is unitary in our Gaussian-orthonormal bases and hence $A\in K$. Now let $Z\in\mathfrak g$. We apply Lemma~\ref{quadratic harmonic field} to the Reeb-invariant quadratic harmonic function $h_Z/2$, and let $S\in\mathfrak g$ represent its real gradient. Then $h_S=h_Z$, and the flow of $iS$ preserves $r$. Therefore this flow lies in $K$, which gives $(iS)^*=-iS$ and hence $S^*=S$. Since $h_{Z-S}=0$, the flow of $Z-S$ also preserves $r$ and lies in $K$. Thus
\[
 S=\frac{Z+Z^*}{2}\in\mathfrak p,\qquad
 Z-S\in T_IK,\qquad h_{Z-S}=0,
\]
so $\mathfrak g=T_IK\oplus\mathfrak p$ as real vector spaces. In particular, if $Z\in T_IK$, then $Z^*=-Z$, so $S=0$ and $h_Z=0$.

Now consider the restriction of the usual matrix polar diffeomorphism $(k,Z)\mapsto ke^Z$ to $K\times\mathfrak p$. Since $\cG$ is the identity component of a closed matrix group, it is closed and connected. The differential of the restricted map is injective, and $\mathfrak g=T_IK\oplus\mathfrak p$ shows that domain and target have the same real dimension. By the inverse function theorem, $K\exp\mathfrak p$ is open in $\cG$. On the other hand, if $A_j=k_je^{Z_j}\to A\in\cG$ with $k_j\in K$ and $Z_j\in\mathfrak p$, then by continuity of the matrix polar decomposition we have $Z_j\to Z:=\frac12\log(A^*A)$ and $k_j\to k:=Ae^{-Z}$. Since $K$ and $\mathfrak p$ are closed, $k\in K$, $Z\in\mathfrak p$, and $A=ke^Z$, so $K\exp\mathfrak p$ is also closed in $\cG$. Because $I\in K\exp\mathfrak p$ and $\cG$ is connected, we get $\cG=K\exp\mathfrak p$. Uniqueness of~\eqref{polar factors} follows from the usual polar decomposition, and $x:K\backslash\cG\to\mathfrak p$ is a homeomorphism with inverse $Z\mapsto Ke^Z$.

Finally, the continuous map $\cG\to K$, $A\mapsto Ae^{-x(A)}$, fixes $K$ because $x(k)=0$ for $k\in K$. Since $\cG$ is connected, its continuous image $K$ is also connected. Therefore every element of $K$ is a finite product of exponentials $e^Z$ with $Z\in T_IK$. For any $Z\in T_IK$, we already showed $h_Z=0$, so $\frac{d}{dt}(r(e^{tZ}x)^2/2)=h_Z(e^{tZ}x)=0$ on $M$, and by continuity $r(e^{tZ}x)=r(x)$ on $\cC$. Thus every element of $K$ preserves $r$.
\end{proof}

\begin{proof}[Proof of Proposition~\ref{harmonic decomposition}]
\emph{(i)} By Lemma~\ref{link spectrum}, the degree-zero harmonic functions are constants, and by Lemma~\ref{low degree harmonics}, the polynomial terms account for weights in $(0,2]$ other than the Reeb-invariant degree-two part. It remains to show that the Reeb-invariant degree-two harmonic functions are precisely $\{h_Z:Z\in\mathfrak p\}$.

Let $u$ be such a function. We apply Lemma~\ref{quadratic harmonic field} to $u/2$ and represent $\nabla(u/2)$ by a matrix $Z\in\mathfrak g$ with $h_Z=u$. Since the flow of $J\nabla(u/2)$ preserves $r$ and the canonical measure, it preserves the Gaussian inner product. Hence $(iZ)^*=-iZ$, so $Z^*=Z$ and $Z\in\mathfrak p$. Conversely, by Lemma~\ref{potential variation}, every $h_Z$ with $Z\in\mathfrak p$ is Reeb-invariant, harmonic, and homogeneous of degree two. If $h_Z=0$ for $Z\in\mathfrak p$, then $e^{tZ}$ preserves $r$ for all $t\in\RR$, so $e^{tZ}\in K$ by Lemma~\ref{polar decomposition}. This implies $Z^*=-Z$, and therefore $Z=0$.

Functions of different homogeneous degrees are orthogonal on the link. For a homogeneous holomorphic function $f$ of degree two, $\xi f=2if$ implies $\int_{\TT}\Re f(Ax)\,dA=0$, whereas $\int_{\TT}h_Z(Ax)\,dA=h_Z(x)$. So the sum is direct. Since $\cL_{\le2}$ is finite-dimensional by Lemma~\ref{link spectrum}, we can choose finitely many homogeneous polynomials $q_\ell^{\rm hol}$, including $1$, whose real parts form a basis of the pluriharmonic summand.

\emph{(ii)} Let $(\varphi_i)$ be the orthonormal basis of $L^2(L^\circ,dV_L)$ from Lemma~\ref{link spectrum}\textup{(ii)}, with eigenvalues $\lambda_i$ and degrees $\gamma_i$. For almost every $r\in(0,1)$, we expand $w(r,\cdot)$ in $L^2(L^\circ,dV_L)$:
\[
 a_i(r)=\int_{L^\circ}w(r,y)\varphi_i(y)\,dV_L,\qquad
 w(r,\cdot)=\sum_i a_i(r)\varphi_i.
\]
Since $\omega_{\cC}^n=n!r^{2n-1}\,dr\,dV_L$, Parseval's identity and dominated convergence give
\[
 \left\|w-\sum_{i=0}^k a_i(r)\varphi_i\right\|_{L^2(\cC\cap\{r<1\},\omega_{\cC}^n)}^2
 =n!\int_0^1\sum_{i>k}|a_i(r)|^2r^{2n-1}\,dr\longrightarrow0
\]
as $k\to\infty$. Because $C_c^\infty(L^\circ)$ is dense in $W^{1,2}(L^\circ)$ by Lemma~\ref{link spectrum}\textup{(i)}, we can test weak harmonicity of $w$ with $\psi(r)\varphi_i(y)$ for any $\psi\in C_c^\infty((0,1))$. This gives $(r^{2n-1}a_i')'=2\lambda_i r^{2n-3}a_i$, so
\[
 a_i(r)=c_ir^{\gamma_i}+b_ir^{-2n+2-\gamma_i}.
\]
Because $|a_i(r)|\le\|w\|_\infty\Vol_L(L^\circ)^{1/2}$, $n\ge2$, and $\gamma_i\ge0$, we must have $b_i=0$. Therefore
\[
 w(r,y)=\sum_i c_ir^{\gamma_i}\varphi_i(y),\qquad
 w_{\le2}(r,y)=\sum_{\gamma_i\le2}c_ir^{\gamma_i}\varphi_i(y).
\]
Since every $\gamma_i>2$ satisfies $\gamma_i\ge2+\gamma$, we have
\begin{align*}
 \|w-w_{\le2}\|_{L^2(\{r<t\},\omega_{\cC}^n)}^2
   &=n!\sum_{\gamma_i>2}\frac{|c_i|^2t^{2n+2\gamma_i}}{2n+2\gamma_i}\\
   &\le t^{2n+4+2\gamma}\,
       n!\sum_i\frac{|c_i|^2}{2n+2\gamma_i}
    =t^{2n+4+2\gamma}\|w\|_{L^2(\{r<1\},\omega_{\cC}^n)}^2,
\end{align*}
which gives~\eqref{high mode decay}.
\end{proof}

\subsection{The reference current and its Monge--Amp\`ere equation}\label{reference MA}
Recall the current $T=b_0\theta_0+dd^cv_0$ from Lemma~\ref{current extension} and the reference measure $\mu_0^{\rm ref}$ from Section~\ref{reference measures}. On $\overline{\cC}^{\rm reg}\setminus\{O\}$, we write $G_0=T^n/\mu_0^{\rm ref}$. Then $T$ is smooth on $\overline{\cC}^{\rm reg}\setminus\{O\}$, $G_0\in C^\infty(\overline{\cC}^{\rm reg})$, and there are $c,C>0$ such that
  \begin{equation}\label{reference current bounds}
    T\ge c\theta_0\quad\text{on }\overline{\cC},\qquad
    T^n=G_0\mu_0^{\rm ref},\qquad
    0<G_0\le C\quad\text{on }\overline{\cC}^{\rm reg}.
  \end{equation}
On $\cC\cap B_{3L_0}$, we have $G_0=1$.

Next we approximate $G_0$ by smooth ambient densities with controlled derivatives. We fix a smooth ambient function $\zeta\ge0$ and $c_1>0$ such that
\begin{gather*}
  \supp\zeta\Subset\CC^N\setminus
    (\overline B_{3L_0}\cup\cC^{\rm sing}),\qquad
  \int_{\overline{\cC}}\zeta\,d\mu_0^{\rm ref}=1,\\
  G_0\ge2c_1\quad\text{near }\cC\cap\supp\zeta.
\end{gather*}
\begin{lemma}\label{density approximation}
For $0<\delta\ll1$, there exist smooth functions $G_\delta$ on an ambient neighborhood of $\overline{\cC}$ and constants $k_*,\kappa>0$ independent of $\delta$ such that
  \begin{gather}
      \int_{\overline{\cC}}G_\delta\,d\mu_0^{\rm ref}=\int_{\overline{\cC}}T^n,\qquad
      G_\delta=1\ \text{on }B_{2L_0},\notag\\
      \delta\le G_\delta\le C,\qquad G_\delta\ge c_1
      \ \text{near }\supp\zeta,\notag\\
      \|G_\delta-G_0\|_{L^1(\overline{\cC},\mu_0^{\rm ref})}\le C\delta^\kappa,\qquad
      |dd^c\log G_\delta|\le C\delta^{-k_*}\theta.\label{density approximation bounds}
  \end{gather}
Writing $D^k$ for the array of real coordinate derivatives of order $k$, we also have $\|D^kG_\delta\|_\infty\le C\delta^{-k_*}$ for $k=1,2$ in each fixed ambient chart.
\end{lemma}
\begin{proof}
We first bound $\|DG_0\|_1$ on charts outside $\cT_\delta$. Let $\Phi_\ell:B_{4s}^n\to\overline{\cC}^{\rm reg}$ be the charts from Lemma~\ref{regular charts} so that $\Phi_\ell(B_s^n)$ cover $\overline{\cC}\setminus\cT_\delta$. Their number, $s^{-1}$, and the $C^3$ bounds in Lemma~\ref{regular charts}\textup{(iii)} on $B_{2s}^n$ and its image are all at most $C\delta^{-k_*}$, and $\mu_0^{\rm ref}(\cT_\delta)\le C\delta^\tau$. For simplicity, we drop $\Phi_\ell^*$ from the notation and use Euclidean coefficient norms on $B_{3s/2}^n$ in the estimates below.

On $\{a_0<P<a_0+1\}$, we write $\omega_{\cC}=ig_{i\bar j}\,dz^i\wedge d\bar z^j$. By~\eqref{Euclidean metric bound} and the volume equation, we have $C^{-1}\delta^{k_*}I\le g\le C\delta^{-k_*}I$. Since $\partial\bar\partial\log\det g=0$, at a point where $g=\diag(\lambda_1,\ldots,\lambda_n)$, K\"ahler symmetry gives
\[
 \Delta_{\omega_{\cC}}\tr g
 =\sum_{i,k}\frac{\partial_k\partial_{\bar k}g_{i\bar i}}{\lambda_i}
 =\sum_{i,k,l}\frac{|\partial_k g_{i\bar l}|^2}{\lambda_i\lambda_l}
 \ge c\delta^{2k_*}|Dg|^2.
\]
We choose a cutoff supported in $B_{2s}^n$ and equal to $1$ on $B_{3s/2}^n$, multiply by it, and integrate by parts to bound $\|Dg\|_2$. Applying interior elliptic estimates to $\sum_i\partial_i\partial_{\bar i}(r^2/2)=\tr g$, we also bound $D(r^2/2)$ and $D^2(r^2/2)$. After increasing $k_*$, we obtain
\begin{equation}
 \|Dg\|_2+\|D(r^2/2)\|_\infty+\|D^2(r^2/2)\|_2\le C\delta^{-k_*}.
\end{equation}
From $T=dd^cM_1(r^2/2,b_0(P-a_0)-3)$, using $Dg_{i\bar j}=D\partial_i\partial_{\bar j}(r^2/2)$, the polynomial $C^3$ bounds for $P$, and the bounded derivatives of $M_1$, we get
\[
 \|T\|_\infty+\|DT\|_2
 \le C\delta^{-k_*}\bigl(1+\|Dg\|_2+\|D^2(r^2/2)\|_2\bigr)
 \le C\delta^{-k_*}.
\]
Now we differentiate $G_0\mu_0^{\rm ref}=T^n$ in each real coordinate direction $\partial_a$, divide by the density of $\mu_0^{\rm ref}$, and apply the Cauchy--Schwarz inequality:
\[
  (\partial_aG_0)\mu_0^{\rm ref}
    =n(\partial_aT)\wedge T^{n-1}-G_0\partial_a\mu_0^{\rm ref},\qquad
  \|DG_0\|_1\le C\delta^{-k_*}(1+\|DT\|_2)\le C\delta^{-k_*}.
\]
Outside $\{a_0<P<a_0+1\}$, we have $T=\omega_{\cC}$ or $T=b_0\theta_0$ (and $G_0=1$ near $O$), so the same bound follows directly from the density bounds for $\mu_0^{\rm ref}$.

Next, we regularize $G_0$. On each chart, we convolve $G_0\circ\Phi_\ell$ at radius $\epsilon<s/4$ and extend constantly in the normal variables to obtain $G_{\epsilon,\ell}$. We choose smooth ambient weights $\chi_\ell\ge0$ with $\sum\chi_\ell\le1$, equal to $1$ near $(\overline{\cC}\setminus\cT_\delta)\cup\supp\zeta$, and with polynomial derivative bounds (using fixed charts near $\supp\zeta$, where $G_0\ge2c_1$). We also choose a smooth cutoff $0\le\rho\le1$ equal to $1$ on $B_{2L_0}$ and supported in $B_{3L_0}$, and set
\[
  \widetilde G_\delta=\rho+(1-\rho)
     \left(\delta+\sum_\ell\chi_\ell G_{\epsilon,\ell}\right).
\]
By the $L^1$ gradient bound above and the bound on $\mu_0^{\rm ref}(\cT_\delta)$, we have
\[
  \|\widetilde G_\delta-G_0\|_{L^1(\mu_0^{\rm ref})}
     \le C(\delta^\tau+\delta+\epsilon\delta^{-k_*}).
\]
We set $\epsilon=\delta^{k_*+1}$ and increase $k_*$ to include all covering and cutoff bounds. Then the $L^1$ error is $O(\delta^\kappa)$ with $\kappa=\min\{1,\tau\}$, and the first two ambient derivatives are bounded by $C\delta^{-k_*}$.

Finally, since $\int_{\overline{\cC}}\zeta\,d\mu_0^{\rm ref}=1$, we adjust the total mass by setting
\begin{equation}
 G_\delta=\widetilde G_\delta+
 \zeta\int_{\overline{\cC}}(G_0-\widetilde G_\delta)\,d\mu_0^{\rm ref}.
\end{equation}
This changes $\widetilde G_\delta$ by $O(\delta^\kappa)$ on $\supp\zeta$, where $\widetilde G_\delta\ge2c_1$, so positivity and all the previous bounds still hold. The bound on $|dd^c\log G_\delta|$ follows from $dd^c\log G_\delta=G_\delta^{-1}dd^cG_\delta-G_\delta^{-2}dG_\delta\wedge d^cG_\delta$ and $G_\delta\ge\delta$.
\end{proof}

We also need the following regularity lemma, which is an application of Theorem~3 of~\cite{DNL17}.

\begin{lemma}\label{MA regularity}
Let $Y$ be a projective klt variety of complex dimension $n$, and let $m>0$ be an integer such that $K_Y^{[m]}$ is a line bundle. Let $\eta$ be a smooth ambient K\"ahler form on $Y$ and $\mu'$ a smooth positive multiple of the measure induced by a smooth Hermitian metric on $K_Y^{[m]}$. Then every bounded $u\in\PSH(Y,\eta)$ solving $(\eta+dd^cu)^n=\mu'$ is smooth on $Y^{\rm reg}$ with $\eta+dd^cu>0$ there.
\end{lemma}
\begin{proof}
We choose a projective log resolution $q:\widetilde Y\to Y$ with exceptional divisor $E$ that is an isomorphism over $Y^{\rm reg}$, and fix a K\"ahler form $\kappa$ on $\widetilde Y$. Then $q^*\eta$ is semipositive and big, and for suitable positive multiplicities in $E$, the class $[q^*\eta]-a[E]$ is K\"ahler for some $a>0$. By~\eqref{canonical local density} and the klt assumption, there are quasi-psh functions $\psi^\pm$, smooth off $E$, and $p>1$ such that
  \begin{equation}
    q^*\mu'=e^{\psi^+-\psi^-}\kappa^n,\qquad
    e^{\psi^+-\psi^-}\in L^p(\widetilde Y,\kappa^n).
  \end{equation}
Since the bounded pullback $q^*u$ solves the pulled-back equation with full Monge--Amp\`ere mass, Theorem~3 of~\cite{DNL17} shows that $q^*u$ is smooth off $E$. Descending by $q$, we have $u\in C^\infty(Y^{\rm reg})$, and positivity follows from the volume equation.
\end{proof}

Recall the potential $v_0\in\PSH(\overline{\cC},b_0\theta_0)\cap C^0(\overline{\cC})$ from Lemma~\ref{current extension}, which satisfies $b_0\theta_0+dd^cv_0=T$, $T^n=G_0\mu_0^{\rm ref}$, and $b_0P+v_0=r^2/2$ near $\cC\cap\overline B_{3L_0}$.

\begin{proposition}
For $G_\delta$ from Lemma~\ref{density approximation}, there is a unique $v_{0,\delta}\in\PSH(\overline{\cC},b_0\theta_0)\cap C^0(\overline{\cC})$ such that
  \begin{equation}\label{central MA}
    (b_0\theta_0+\ddc v_{0,\delta})^n=G_\delta\mu_0^{\rm ref},\qquad
    \sup_{\overline{\cC}}v_{0,\delta}=\sup_{\overline{\cC}}v_0.
  \end{equation}
The form $b_0\theta_0+\ddc v_{0,\delta}$ is smooth and K\"ahler on $\overline{\cC}^{\rm reg}$. Moreover, there are $C,\gamma>0$ independent of $\delta$ such that
  \begin{equation}\label{central stability bound}
    \|v_{0,\delta}-v_0\|_{L^\infty(\overline{\cC})}\le C\delta^\gamma.
  \end{equation}
\end{proposition}
\begin{proof}
Let $h=d\mu_0^{\rm ref}/d\theta_0^n$. By~\eqref{projective density bounds}, \eqref{reference current bounds}, and Lemma~\ref{density approximation}, for the fixed exponent $p_*>1$ we have
  \[
      \|G_\delta h\|_{L^{p_*}(\theta_0^n)}+\|G_0h\|_{L^{p_*}(\theta_0^n)}\le C,\qquad
      \|(G_\delta-G_0)h\|_{L^1(\theta_0^n)}\le C\delta^\kappa,\qquad
      \int_{\overline{\cC}}G_\delta\,d\mu_0^{\rm ref}=\int_{\overline{\cC}}(b_0\theta_0)^n.
  \]
By~\cite[Theorem~6.3]{EGZ09}, there is a unique bounded solution with the prescribed supremum. Since $b_0[\theta_0]$ is a positive real multiple of a hyperplane class, Theorem~3.9 of~\cite{GGZ23} gives continuity of $v_{0,\delta}$. Smoothness and positivity on $\overline{\cC}^{\rm reg}$ follow from Lemma~\ref{MA regularity}.

On the fixed resolution $\rho:\widetilde{\overline{\cC}}\to\overline{\cC}$, the change of variables in Lemma~\ref{cone Sobolev} preserves the $L^1$ error and the uniform $L^{p_*}$ bound. We subtract the common supremum from both pullbacks and apply Theorem~C of~\cite{GZ12} in the big class $b_0[\rho^*\theta_0]$. For some fixed $t>0$, we get
  \[
    \|v_{0,\delta}-v_0\|_{L^\infty(\overline{\cC})}
      \le C_t\left(\int_{\overline{\cC}}|G_\delta-G_0|\,d\mu_0^{\rm ref}\right)^t
      \le C_t'\delta^{\kappa t}.
  \]
Setting $\gamma=\kappa t$, we obtain~\eqref{central stability bound}.
\end{proof}

\section{Uniform estimates under cone automorphisms}\label{uniform estimates}
In the iteration of Section~\ref{harmonic iteration}, we compare metrics at successive scales and adjust coordinates by harmonic corrections. In this section, we establish uniform estimates that remain valid when these accumulated coordinate changes grow slowly with the scale.

\subsection{Canonical densities and projective reference measures}
Fix $C_*\ge1$. We call a pair $(R,A_R)$ admissible if
\begin{equation}\label{admissible matrices}
 R\ge1,\qquad A_R\in\cG,\qquad
 1+\|A_R\|+\|A_R^{-1}\|\le C_*R^\sigma,
\end{equation}
where $\cG$ is the group from Section~\ref{automorphism group} and $\sigma>0$ will be chosen sufficiently small. For an admissible sequence with $R_j\to\infty$, we write $A_j=A_{R_j}$ and set
\begin{equation}\label{marked canonical measure}
 Y_j=A_jF_{R_j}(X),\qquad
 \mu_j^{\rm can}=(A_jF_{R_j})_*(R_j^{-2n}\mu_X)
       =G_j\,\omega_{\rm Euc}^n|_{Y_j^{\rm reg}}.
\end{equation}
For a single admissible pair, we write $\mu_{R,A_R}^{\rm can}$ and $G_{R,A_R}$. All integrals over varieties below are taken on their regular loci.

\begin{proposition}\label{affine density convergence}
Suppose the approximation in~\eqref{integral weight choice} is sufficiently accurate and $\sigma>0$ is sufficiently small. Set $p_0=(1+p_+)/2$, where $p_+>1$ is from Lemma~\ref{canonical density bounds}\textup{(i)}.
\begin{enumerate}
\item For every $L>0$, there are constants $C_{L,C_*}$ and $R_*(L,C_*)$, independent of the admissible sequence, such that
\begin{equation}
 \int_{Y_j\cap B_L}G_j^{p_0}\,\omega_{\rm Euc}^n\le C_{L,C_*}
 \qquad\text{whenever }R_j\ge R_*(L,C_*).
\end{equation}
\item As $j\to\infty$, $Y_j\to\cC$ locally in Hausdorff distance and $[Y_j]\rightharpoonup[\cC]$ as integration currents.
\item For each $x\in\cC^{\rm reg}$, there exist an index set $I=\{i_1<\cdots<i_n\}$, an ambient neighborhood $W$ of $x$, and a ball $U\subset\CC^n$ such that $\pr_I(z)=(z_{i_1},\ldots,z_{i_n})$ maps $\cC\cap W$ and, for all large $j$, $Y_j\cap W$ biholomorphically onto $U$. Their inverse maps $\Phi_0,\Phi_j$ satisfy
\[
 \Phi_j\longrightarrow\Phi_0,\qquad
 \Phi_j^*\mu_j^{\rm can}\longrightarrow\Phi_0^*\omega_{\cC}^n
 \quad\text{in }C^\infty_{\rm loc}(U).
\]
\end{enumerate}
\end{proposition}
\begin{proof}
Fix $j$ and set
\[
 t=R_j^{-1/b},\qquad g=A_jD_{1/t}\Lambda_{1/R_j},\qquad
 H=\max\{1,\|g\|,\|g^{-1}\|\},\qquad Y_j=gX'_t.
\]
Since $g$ preserves $\cC$ and $D_{1/t}\Lambda_{1/R_j}=\diag(t^{bd_i-q_i})$, we have
\begin{equation}
 H\le C_*t^{-\eta},\qquad
 \eta=\|q-b\boldsymbol d\|_\infty+b\sigma.
\end{equation}
By Lemma~\ref{canonical normalization}, for all $s,r>0$ we have
\begin{equation}\label{transformed canonical tensor}
 D_s^*\widehat\Omega_{st}=s^{bmn}\widehat\Omega_t,\qquad
 \Lambda_r^*\Omega_{\cC}=r^{mn}\Omega_{\cC}.
\end{equation}
Thus $D_{1/t}^*\Omega_{\cC}=R_j^{mn}\Omega_{\cC}$ and $\Lambda_{1/R_j}^*\Omega_{\cC}=R_j^{-mn}\Omega_{\cC}$. Since $A_j^*\Omega_{\cC}=\Omega_{\cC}$, it follows that $g^*\Omega_{\cC}=\Omega_{\cC}$. Setting $\Omega_j=(g^{-1})^*\widehat\Omega_t$ on $Y_j$, we have $|\Omega_j|^{2/m}=\mu_j^{\rm can}$.

We first bound both the defining-equation error and the canonical-coefficient error by $tH^D$, where $D>0$ is a fixed exponent independent of $q,b$ chosen to absorb the polynomial growth in $g$ and $g^{-1}$. Once $D$ is fixed, we will require $D\eta<1/2$, so that $tH^D\le C_*^D t^{1-D\eta}\le C_*^D\sqrt t$.

For a polynomial $Q(z,t)$, let $[Q]_t$ denote the remainder of $Q(\cdot,t)$ from the division procedure in the proof of Lemma~\ref{affine degeneration}, and let $\|Q\|_{\rm coeff}$ be the sum of the absolute values of its coefficients (for $[Q]_t$, we take this norm in $z$ with $t$ fixed). If $Q(\cdot,0)|_{\cC}=0$, then $[Q]_0=0$, so $[Q]_t$ is divisible by $t$. Because division does not increase $\boldsymbol d$-weight, for $0<t\le1$ we have
\begin{equation}\label{polynomial remainder}
 \|[Q]_t\|_{\rm coeff}\le Ct\|Q\|_{\rm coeff},\qquad
 \deg_z[Q]_t\le\frac{\max_i d_i}{\min_i d_i}\deg_z Q,
\end{equation}
where $C$ is uniform for any fixed bound on $\deg_z Q$, and the degree bound is independent of $q,b$. For any polynomial $P$ vanishing on $\cC$, we define
\begin{equation}
 P_j=P-[P\circ g]_t\circ g^{-1},\qquad P_j|_{Y_j}=0.
\end{equation}
Since $\|P\circ g\|_{\rm coeff}\le CH^{\deg P}\|P\|_{\rm coeff}$ and substituting $g^{-1}y$ contributes another fixed power of $H$ to each monomial, for bounded $\deg P$, every fixed $L>0$, and every integer $k\ge0$, we obtain
\begin{equation}\label{polynomial error}
 \|P_j-P\|_{C^k(B_L)}
 \le C_{L,k}tH^D\|P\|_{\rm coeff}
 \le C_{L,k}\sqrt t\,\|P\|_{\rm coeff}.
\end{equation}

For the canonical coefficients, let $I=\{i_1<\cdots<i_n\}$ and $dz_I=dz_{i_1}\wedge\cdots\wedge dz_{i_n}$. With $g$ fixed, we choose a polynomial $h_I(z,t)$ extending the quotient
\[
 h_I(z,t)=\frac{(g^*dz_I)^{\otimes m}}{\widehat\Omega_t}(z)
 \qquad\text{on }(X'_t)^{\rm reg}.
\]
Specifically, we expand $(g^*dz_I)^{\otimes m}$ and fix, independently of $g$, polynomial extensions of the resulting quotients of coordinate differentials using the normality of $\cX'$. Their coefficients are multiplied by polynomials of degree $nm$ in the entries of $g$. By~\eqref{transformed canonical tensor}, these extensions only involve monomials $z^\alpha t^\ell$ with $q\cdot\alpha+\ell\le nm\max_iq_i$, so
\[
 \|h_I\|_{\rm coeff}\le CH^{nm},\qquad
 \deg_z h_I\le nm\frac{\max_iq_i}{\min_iq_i}
       \le4nm\frac{\max_i d_i}{\min_i d_i}.
\]
We make the same choice for $g=\mathrm{Id}$ and $t=0$, denoting the resulting fixed polynomial by $h_{0,I}$. On $Y_j$, we set $h_{j,I}(y)=h_I(g^{-1}y,t)$, so that $(dz_I)^{\otimes m}=h_{j,I}\Omega_j$. Because $g^*\Omega_{\cC}=\Omega_{\cC}$, the polynomial $h_I(z,0)-h_{0,I}(gz)$ vanishes on $\cC$. Applying~\eqref{polynomial remainder} to $h_I(z,t)-h_{0,I}(gz)$ and absorbing its coefficient bound and the substitution $g^{-1}y$ into $H^D$, we get on $Y_j^{\rm reg}\cap B_L$
\begin{align*}
 h_{j,I}(y)-h_{0,I}(y)
   &=\bigl[h_I(\cdot,t)-h_{0,I}\circ g\bigr]_t(g^{-1}y),\\
 |h_{j,I}(y)-h_{0,I}(y)|&\le C_LtH^D\le C_L\sqrt t.
\end{align*}
Because all degree bounds above depend only on the initial data, we can fix $D$ large enough to cover these coefficients, the fixed defining equations of $\cC$, and polynomials of degree at most $\deg_{\rm aff}\cC$. Since $h_{0,I}$ is a fixed ambient polynomial, for every $x\in\cC^{\rm reg}\cap B_{L+1}$ we obtain
\begin{equation}
 |h_{j,I}(y)-h_{0,I}(x)|\le C_L(\sqrt t+|y-x|).
\end{equation}

Next, we match points of $Y_j$ and $\cC$ on the same affine slice. Let $\deg_{\rm aff}V$ denote the number of points in the intersection of $V$ with a generic complementary affine plane. We choose a generic linear projection $\pr:\CC^N\to\CC^n$ such that
\[
 |x|\le C(1+|\pr(x)|)\qquad\text{for all }x\in\cC.
\]
Indeed, in $\PP^N$, the boundary $\overline{\{[1:x]:x\in\cC\}}\cap\{z_0=0\}$ has dimension at most $n-1$, whereas $\pr(u)=0$ imposes $n$ independent linear conditions on $\pr$; hence a generic kernel avoids this boundary, and normalizing an unbounded sequence would otherwise produce a point $[0:u]$ in the boundary with $\pr(u)=0$. Thus $\pr|_{\cC}$ is proper with finite fibers.

Outside a proper algebraic subset of $\CC^n$, we write the fiber of $\pr|_{\cC}$ as $\{x_1(v),\ldots,x_e(v)\}\subset\cC^{\rm reg}$, with $e\le\deg_{\rm aff}\cC$. For any unit linear functional $\ell:\CC^N\to\CC$, define
\begin{equation}
 P_\ell(y)=\prod_{k=1}^e\ell\bigl(y-x_k(\pr(y))\bigr).
\end{equation}
This product is symmetric in the local holomorphic branches and satisfies $|P_\ell(y)|\le C(1+|y|)^e$, so it extends holomorphically across the exceptional locus by the removable singularity theorem. By Cauchy's derivative estimates, $P_\ell$ is a polynomial of degree at most $e$ whose coefficients are bounded uniformly for $\|\ell\|=1$. Since $P_\ell$ vanishes on $\cC$,~\eqref{polynomial error} gives $|P_\ell(y)|\le C_L\sqrt t$ on $Y_j\cap B_L$.

For any $e$ unit vectors $u_1,\ldots,u_e\in\CC^N$, there is a unit functional $\ell$ that does not vanish on any of them. By compactness and continuity,
\[
 c_e:=\min_{|u_1|=\cdots=|u_e|=1}
       \max_{\|\ell\|=1}\min_{1\le k\le e}|\ell(u_k)|>0.
\]
If $y\in Y_j\cap B_L$ is distinct from all $x_k(v)$, applying this to $u_k=(y-x_k(v))/|y-x_k(v)|$ yields
\[
 c_e^e\min_k|y-x_k(v)|^e
 \le c_e^e\prod_k|y-x_k(v)|
 \le |P_\ell(y)|\le C_L\sqrt t.
\]
Hence, setting $\kappa=(2\deg_{\rm aff}\cC)^{-1}$, for every such $y$ (and trivially when $y=x_k(v)$) there is $x\in\cC^{\rm reg}$ such that
\begin{equation}\label{projection comparison}
 \pr(x)=\pr(y),\qquad
 |y-x|\le C_Lt^\kappa,\qquad
 |h_{j,I}(y)-h_{0,I}(x)|\le C_Lt^\kappa,
\end{equation}
and for all sufficiently large $j$ the matched points $x$ lie in $B_{L+1}$.

We now prove~(i). Set $G_{\cC}=\omega_{\cC}^n/\omega_{\rm Euc}^n$. In local coordinates with $\Omega_j=a(dw^1\wedge\cdots\wedge dw^n)^{\otimes m}$, we have $h_{j,I}=(\det(\partial z_I/\partial w))^m/a$, so the Cauchy--Binet formula gives
\begin{equation}
 G_j^{-1}=2^n\sum_I|h_{j,I}|^{2/m},\qquad
 G_{\cC}^{-1}=2^n\sum_I|h_{0,I}|^{2/m}.
\end{equation}
At matched points $y,x$ from~\eqref{projection comparison}, we obtain
\[
 |G_j(y)^{-1/2}-G_{\cC}(x)^{-1/2}|
 \le 2^{n/2}\left(\sum_I|h_{j,I}(y)-h_{0,I}(x)|^{2/m}\right)^{1/2}
 \le C_Lt^{\kappa/m}.
\]
On the set $E=\{y\in Y_j^{\rm reg}\cap B_L:G_j(y)\le t^{-\kappa/m}\}$, this error is at most $G_j(y)^{-1/2}$ for small $t$, which gives $G_j(y)\le4G_{\cC}(x)$.

For almost every $v\in\CC^n$, the slice $\pr^{-1}(v)$ meets $Y_j$ transversely in at most $\deg_{\rm aff}X'$ points (since transverse intersections persist under small perturbations to a generic slice, which has $\deg_{\rm aff}Y_j=\deg_{\rm aff}X'$ points). Therefore
\[
 \sum_{y\in E\cap\pr^{-1}(v)}G_j(y)^{p_0}
 \le4^{p_0}\deg_{\rm aff}X'
       \sum_{x\in\cC\cap B_{L+1}\cap\pr^{-1}(v)}
          G_{\cC}(x)^{p_0}.
\]
Integrating in $v$ and applying the area formula gives
\[
 \int_EG_j^{p_0}\,\pr^*d\lambda
 \le4^{p_0}\deg_{\rm aff}X'
       \int_{\cC\cap B_{L+1}}G_{\cC}^{p_0}\,
          \pr^*d\lambda.
\]
We can choose an invertible matrix $a$ such that every $n$-row projection $\pr_{a,I}(z)=((az)_i)_{i\in I}$ satisfies the properness condition above, since each of the finitely many choices of $I$ imposes a dense open condition. Since
\[
 2^nn!\sum_{|I|=n}\pr_{a,I}^*d\lambda
       =(a^*\omega_{\rm Euc})^n\sim\omega_{\rm Euc}^n,
\]
summing the estimates over $I$ and applying Lemma~\ref{canonical density bounds}\textup{(i)} at $t=0$ yields
\[
 \int_EG_j^{p_0}\,\omega_{\rm Euc}^n
 \le C\int_{\cC\cap B_{L+1}}G_{\cC}^{p_0}\,
          \omega_{\rm Euc}^n\le C_L.
\]

To control the complement of $E$, we use the higher exponent $p_+$. Put $d_{\min}=\min_i d_i$, $q_{\min}=\min_iq_i$, and $s=H^{1/q_{\min}}$. Then the map $gD_s:X'_{t/s}\to Y_j$ satisfies
\[
 \|(gD_s)^{-1}\|\le1,\qquad
 (gD_s)^*\mu_j^{\rm can}=s^{2bn}\mu_{t/s}^{\rm can},\qquad
 (gD_s)^*\omega_{\rm Euc}^n\ge\omega_{\rm Euc}^n,
\]
and its inverse maps $B_L$ into $B_L$. By Lemma~\ref{canonical density bounds}\textup{(i)}, for every fixed $L>0$ we have
\begin{equation}
 \sup_{|u|<t_L}\int_{X'_u\cap B_L}
       \left(\frac{\mu_u^{\rm can}}{\omega_{\rm Euc}^n}\right)^{p_+}
          \omega_{\rm Euc}^n\le C_L.
\end{equation}
Changing variables and using $q_{\min}\ge bd_{\min}/2$, we get
\begin{align*}
 \int_{Y_j\cap B_L}G_j^{p_+}\omega_{\rm Euc}^n
 &=\int_{Y_j\cap B_L}G_j^{p_+-1}\,d\mu_j^{\rm can}\\
 &\le Cs^{2bnp_+}\le CH^{4np_+/d_{\min}}
 \le C_{L,C_*}t^{-4np_+\eta/d_{\min}},
\end{align*}
and hence
\[
 \int_{(Y_j^{\rm reg}\cap B_L)\setminus E}G_j^{p_0}\,\omega_{\rm Euc}^n
 \le C_{L,C_*}t^{\kappa(p_+-p_0)/m-4np_+\eta/d_{\min}}.
\]
Recall that $D,\kappa,m,p_+,p_0$ were fixed before choosing $q$ and $b$. We choose the approximation tolerance in~\eqref{integral weight choice}, then $q,b$, and finally $\sigma>0$ so that
\begin{equation}\label{weight accuracy}
 \|q-b\boldsymbol d\|_\infty<\frac{d_{\min}}{2n},\qquad
 D\eta<\frac12,\qquad \eta<1,\qquad
 \frac{4np_+}{d_{\min}}\eta<\frac{\kappa}{m}(p_+-p_0).
\end{equation}
This guarantees $q_{\min}\ge bd_{\min}/2$ and makes the exponent of $t$ positive in the integral over the complement of $E$. Combining the estimates on $E$ and its complement proves~(i).

Finally, we prove~(ii) and~(iii). Applying~\eqref{polynomial error} to the generators $T_{\nu,0}$ of $I_{\cC}$ shows that every limit point of $Y_j$ lies in $\cC$. The slice count and area formula above also give $\int_{Y_j\cap B_L}\omega_{\rm Euc}^n\le C\deg_{\rm aff}X'\,L^{2n}$, so every sequence has a subsequence whose integration currents converge weakly. By the support theorem~\cite[Chapter~III, Corollary~2.14]{Dem12}, any subsequential limit has the form $c[\cC]$ with $c\ge0$. For a fixed $z\in X'$, we have $gD_tz\in Y_j$ and $|gD_tz|\le C_*t^{q_{\min}-\eta}|z|\to0$. By volume monotonicity, the balls of radius $1/2$ around $gD_tz$ have a uniform positive volume, so $c>0$. Hence every neighborhood of a point in $\cC$ meets $Y_j$ for all sufficiently large $j$ (otherwise a subsequential current limit would vanish there), proving local Hausdorff convergence.

At any $x\in\cC^{\rm reg}$, choose $N-n$ equations $T_{\nu,0}$ with a nonzero Jacobian minor. By~\eqref{polynomial error} and the implicit function theorem, the corresponding perturbed equations cut out connected graphs $\Phi_j(U)$ in a fixed product neighborhood $W$, with $\Phi_j\to\Phi_0$ smoothly and $\Phi_0(U)=\cC\cap W$. Since $Y_j\cap W$ is a nonempty closed analytic subset of $\Phi_j(U)$ of the same dimension, we have $Y_j\cap W=\Phi_j(U)$. Because $Y_j$ is reduced, for every smooth $(n,n)$-form $\Psi$ compactly supported in $W$,
\[
 \int_{Y_j}\Psi=\int_U\Phi_j^*\Psi
       \longrightarrow\int_U\Phi_0^*\Psi=\int_{\cC}\Psi.
\]
Thus $c=1$ for every subsequential limit, which proves~(ii). In these coordinates, write $\Phi_j^*\Omega_j=a_j(dw)^{\otimes m}$ and $\Phi_0^*\Omega_{\cC}=a_0(dw)^{\otimes m}$. Because the graph projection is $\pr_I$, we have $a_j^{-1}=h_{j,I}\circ\Phi_j$ and $a_0^{-1}=h_{0,I}\circ\Phi_0$, so $|a_j^{-1}-a_0^{-1}|\le C_L(\sqrt t+|\Phi_j-\Phi_0|)\to0$. Since $a_0\ne0$, Cauchy's derivative estimates imply $a_j\to a_0$ smoothly on smaller charts, and hence $\Phi_j^*\mu_j^{\rm can}=n!|a_j|^{2/m}\,d\lambda\to\Phi_0^*\omega_{\cC}^n$, proving~(iii).
\end{proof}

We next construct the corresponding projective reference measures. Let $T_j=A_j\Lambda_{1/R_j}$, and use the same notation for its extension to $\PP(1,p_1,\ldots,p_N)$ defined by $T_j([z_0:z])=[z_0:T_jz]$. Because $(A_j)_{ik}=0$ whenever $d_i\ne d_k$ (and hence whenever $p_i\ne p_k$), for every $\lambda\in\CC^*$ we have
\[
 T_j(\lambda^{p_i}z_i)_i
   =\bigl(\lambda^{p_i}(T_jz)_i\bigr)_i,
\]
so $T_j$ is well-defined on $\PP(1,p_1,\ldots,p_N)$. Let $\overline{Y_j}$ be the closure of $Y_j$ in this weighted projective space. We identify $\PP(1,p_1,\ldots,p_N)$ with its image under $\Phi_\infty$ from Section~\ref{projective compactification}, using this embedding for all reference forms, ambient distances, and currents, and we write $\omega_{\rm FS}$ for the restricted Fubini--Study form.

Using $\bar\pi:Y\to\overline{X'}$ from Lemma~\ref{fixed extension}, we set
\begin{equation}\label{projective maps}
 f_j=T_j\circ\bar\pi,\qquad f_j|_X=A_jF_{R_j},\qquad
 f_j(Y)=T_j(\overline{X'})=\overline{Y_j},
\end{equation}
and for a single pair we write $f_{R,A_R},T_{R,A_R}$. Recall the common degree $d$ from~\eqref{projective degree}.

By~\eqref{admissible matrices}, we have $\|T_j\|+\|T_j^{-1}\|\le CR_j^{k_*}$ for a fixed $k_*>0$. Recall from Section~\ref{projective compactification} that
\[
 P(z)=\frac1{2\pi}\log\sum_{\substack{\lambda\in\ZZ_{\ge0}^N\\p\cdot\lambda\le\ell}}|z^\lambda|^2.
\]
Since $T_j$ mixes only coordinates of equal $p$-weight, expanding the monomials in $P(T_jz)$ gives $e^{2\pi P(T_jz)}\le C(1+\|T_j\|)^{2\ell}e^{2\pi P(z)}$ for every $z\in\CC^N$. Applying the same estimate to $T_j^{-1}$ and taking logarithms, we get
\begin{equation}\label{projective potential change}
 \|P\circ T_j-P\|_{L^\infty(\CC^N)}
 \le C\log(2+\|T_j\|+\|T_j^{-1}\|)
 \le C(1+\log R_j).
\end{equation}

We define the reference measure on $Y_j^{\rm reg}$ using the same weight as in~\eqref{reference affine weight}:
\begin{equation}
 W=\exp\!\left[-\frac{2\pi(a+1)}{\ell}(1-\zeta_0)P\right],\qquad
 \mu_j^{\rm ref}=W\mu_j^{\rm can}\quad\text{on }Y_j^{\rm reg},
\end{equation}
so $\mu_j^{\rm ref}=\mu_j^{\rm can}$ on $Y_j\cap B_{4L_0}$ (for a single pair, we write $\mu_{R,A_R}^{\rm ref}$). Working with the divisible multiple of $m$ fixed before Lemma~\ref{canonical density bounds}, since $mK_{\overline{X'}}\sim-m(a+1)D_\infty$ and $R(X')^*=\CC^*$, we have $\Div_{\overline{X'}}(\Omega_{X'})=-m(a+1)D_\infty$. Because both $A_j$ and $\Lambda_{1/R_j}$ preserve $\cC$, the isomorphism $T_j$ preserves $D_\infty=\{[0:z]:z\in\cC\setminus\{O\}\}$ and fixes $z_0$, so $T_j^*D_\infty=D_\infty$ and $T_j^*S_0=S_0$. Hence
\[
 \Div_{\overline{Y_j}}\bigl((T_j^{-1})^*\Omega_{X'}\bigr)
 =(T_j^{-1})^*\Div_{\overline{X'}}(\Omega_{X'})
 =-m(a+1)D_\infty.
\]
As in the proof of Lemma~\ref{canonical density bounds}\textup{(ii)}, this extends $\mu_j^{\rm ref}$ to $\overline{Y_j}$ via a smooth Hermitian metric on $K_{\overline{Y_j}}^{[m]}$, extending by zero across the singular locus. In particular,
\begin{equation}\label{projective reference curvature}
 \Ric(\mu_j^{\rm ref})
 =\frac{2\pi(a+1)}{\ell}\bigl(\omega_{\rm FS}-dd^c(\zeta_0P)\bigr)
 \ge-C\omega_{\rm FS},\qquad
 \Ric(f_j^*\mu_j^{\rm ref})\ge-Cf_j^*\omega_{\rm FS}.
\end{equation}

Let $\mu_{1,I}^{\rm ref}$ be the fixed reference measure on $\overline{X'}$ for $(R,A_R)=(1,I)$. On $X'^{\rm reg}$, using~\eqref{projective potential change} and the boundedness of $\zeta_0P$ (increasing $k_*$ if necessary), we have
\[
 \frac{T_j^*\mu_j^{\rm ref}}{\mu_{1,I}^{\rm ref}}(z)
 =R_j^{-2n}\frac{W(T_jz)}{W(z)}
 \le CR_j^{k_*}.
\]
If $h_j$ and $h_{1,I}$ denote the smooth Hermitian metrics defining $\mu_j^{\rm ref}$ and $\mu_{1,I}^{\rm ref}$, identifying $T_j^*K_{\overline{Y_j}}^{[m]}$ with $K_{\overline{X'}}^{[m]}$ by pullback gives, in any local frame $\sigma$,
\[
 \frac{T_j^*\mu_j^{\rm ref}}{\mu_{1,I}^{\rm ref}}
 =\left(\frac{\|\sigma\|_{h_{1,I}}^2}
                  {\|\sigma\|_{T_j^*h_j}^2}\right)^{1/m},
\]
which is smooth and strictly positive on all of $\overline{X'}$, including along $D_\infty$ and the singular set.

\begin{lemma}\label{projective convergence}
There exist $p>1$ and $C>0$, independent of the admissible sequence, such that
\[
 \int_{\overline{Y_j}}\left(\frac{d\mu_j^{\rm ref}}{\omega_{\rm FS}^n}\right)^p
       \omega_{\rm FS}^n\le C.
\]
Moreover, $\overline{Y_j}\to\overline{\cC}$ in Hausdorff distance, and
\[
 [\overline{Y_j}]\rightharpoonup[\overline{\cC}],\qquad
 \mu_j^{\rm ref}\rightharpoonup\mu_0^{\rm ref}.
\]
\end{lemma}
\begin{proof}
We first prove the uniform $L^p$ bound. Since $p_i=q_i/g_q$, $a=bn/g_q$, and~\eqref{weight accuracy} holds, we have for every $i$
\[
 (a+1)\frac{d_i}{p_i}-n
 =\frac{g_qd_i-n(q_i-bd_i)}{q_i}
 \ge\frac{d_i}{2q_i}>0,
\]
so we can choose $\gamma>0$ such that $(a+1)d_i/p_i\ge n+\gamma$ for all $i$. Using the continuous homogeneous extension of $r$ fixed after~\eqref{radius comparison}, on the compact annulus $\{1\le r(w)\le2\}$ at least one coordinate satisfies $|w_i|\ge c>0$. Because $P$ contains the monomial $z_i^{\ell/p_i}$ and $\zeta_0P$ is bounded, for every $s\ge1$ we have
\[
 e^{2\pi P(\Lambda_sw)}\ge c\,s^{2\ell d_i/p_i},\qquad
 W(\Lambda_sw)\le Cs^{-2(a+1)d_i/p_i}\le Cs^{-2n-2\gamma}.
\]
Since $A_jF_{R_j}=\Lambda_sA_jF_{sR_j}$, on this annulus we obtain
\[
 \Lambda_s^*\mu_j^{\rm can}=s^{2n}\mu_{sR_j,A_j}^{\rm can},\qquad
 \Lambda_s^*\mu_j^{\rm ref}\le Cs^{-2\gamma}\mu_{sR_j,A_j}^{\rm can},
\]
and the pair $(sR_j,A_j)$ remains admissible since $R_j^\sigma\le(sR_j)^\sigma$.

To bound the volume denominator from below, we apply the Cauchy--Schwarz inequality to $dd^cP$. Since the monomials in $P$ include $1,z_1,\ldots,z_N$, there is a fixed $k_*>0$ such that
\[
 dd^cP\ge
 \frac{c\,\omega_{\rm Euc}}{(\sum_{p\cdot\lambda\le\ell}|z^\lambda|^2)^2},
 \qquad
 \Lambda_s^*dd^cP\ge cs^{-k_*}\omega_{\rm Euc}
 \quad\text{on }\{1\le r\le2\}.
\]
Choose $1<p<p_0$ with $nk_*(p-1)<\gamma$. Changing variables by $\Lambda_s$, we get
\begin{align*}
 &\int_{Y_j\cap\{s\le r\le2s\}}
       \left(\frac{d\mu_j^{\rm ref}}{\omega_{\rm FS}^n}\right)^p
           \omega_{\rm FS}^n\\
 &\qquad\le Cs^{-2\gamma p+nk_*(p-1)}
       \int_{A_jF_{sR_j}(X)\cap\{1\le r\le2\}}
           G_{sR_j,A_j}^{p}\,\omega_{\rm Euc}^n
 \le Cs^{-\gamma},
\end{align*}
where the last integral is uniformly bounded by Proposition~\ref{affine density convergence}\textup{(i)}, H\"older's inequality, and the fixed affine degree (with a threshold for $R_j$ independent of $s$). Summing over $s=2^k$ ($k\ge0$) and applying Proposition~\ref{affine density convergence}\textup{(i)} on $\{r\le1\}$ (where $\omega_{\rm FS}^n$ and $\omega_{\rm Euc}^n$ are comparable) gives the uniform bound for large $R_j$. When $R_j$ is bounded, we pull back to $\overline{X'}$: the matrices $T_j$ then lie in a compact set of invertible matrices preserving the $p$-weights, so $T_j^*\omega_{\rm FS}$ are uniformly comparable and the reference-measure ratios are uniformly bounded. Since $\overline{X'}$ is klt,~\eqref{canonical local density} and the finite vanishing orders of the Jacobian minors give an $L^p$ bound after decreasing $p>1$ if needed.

Next, we prove the convergence of $\overline{Y_j}$. By~\eqref{projective degree}, $\int_{\overline{Y_j}}\omega_{\rm FS}^n=d=\int_{\overline{\cC}}\theta_0^n$. Let $S$ be any subsequential weak limit of $[\overline{Y_j}]$. By Proposition~\ref{affine density convergence}\textup{(ii)}, the restriction of $S$ to the affine chart is $[\cC]$, and since $[\overline{\cC}]$ puts zero mass on $D_\infty$, we have $S-[\overline{\cC}]\ge0$ and $\langle S-[\overline{\cC}],\omega_{\rm FS}^n\rangle=d-d=0$. Hence $S=[\overline{\cC}]$. If points of $\overline{Y_j}$ stayed at a fixed positive distance from $\overline{\cC}$, volume monotonicity would force positive limiting mass outside $\supp S$, a contradiction. Conversely, every neighborhood of a point in $\overline{\cC}$ has positive limiting mass and therefore meets $\overline{Y_j}$ for all sufficiently large $j$, giving Hausdorff convergence.

Finally, let $E=\overline{\cC}\setminus\cC^{\rm reg}$ and let $U_\epsilon(E)$ be its ambient projective $\epsilon$-neighborhood. By the uniform $L^p$ bound, H\"older's inequality, and current convergence,
\[
 \limsup_j\mu_j^{\rm ref}(U_\epsilon(E))
 \le C\left(\int_{\overline{\cC}\cap\overline{U_\epsilon(E)}}
                   \theta_0^n\right)^{1-1/p}
 \longrightarrow0\qquad\text{as }\epsilon\downarrow0.
\]
On compact subsets of $\cC^{\rm reg}$, Proposition~\ref{affine density convergence}\textup{(iii)} identifies the smooth limit of $\mu_j^{\rm ref}$ as $W\omega_{\cC}^n=\mu_0^{\rm ref}$. For any continuous test function $\varphi$, inserting a smooth cutoff supported in $U_\epsilon(E)$ and equal to $1$ near $E$ (and using $\mu_0^{\rm ref}(E)=0$) gives
\[
 \limsup_j\left|\int\varphi\,d\mu_j^{\rm ref}
                    -\int\varphi\,d\mu_0^{\rm ref}\right|
 \le\|\varphi\|_\infty
      \left(\limsup_j\mu_j^{\rm ref}(U_\epsilon(E))
                    +\mu_0^{\rm ref}(U_\epsilon(E))\right)
 \longrightarrow0
\]
as $\epsilon\downarrow0$, proving $\mu_j^{\rm ref}\rightharpoonup\mu_0^{\rm ref}$.
\end{proof}

\subsection{Uniform $\alpha$-invariant and Sobolev inequality}
In this subsection, we prove a uniform $\alpha$-invariant bound and a uniform Sobolev inequality on the approximating spaces.

\begin{lemma}\label{target exponential integrability}
There exist constants $c,C>0$, independent of $j$, such that for every $v\in\PSH(\overline{Y_j},\omega_{\rm FS})$ with $v\not\equiv-\infty$,
\[
 \int_{\overline{Y_j}}e^{-c(v-\sup_{\overline{Y_j}}v)}\,\omega_{\rm FS}^n\le C.
\]
After decreasing $c$, the same bound holds with $\mu_j^{\rm ref}$ in place of $\omega_{\rm FS}^n$.
\end{lemma}
\begin{proof}
Throughout this proof, unmarked norms and integrals are taken with respect to $\omega_{\rm FS}|_{\overline{Y_j}^{\rm reg}}$ and $\omega_{\rm FS}^n$. We normalize $\sup v=0$ and set $\bar v=d^{-1}\int v$. By~\cite[Proposition~2.5]{DGG26}, there is a fixed $c_0>0$ such that
\[
 \int_{\overline{Y_j}}e^{-c_0v}\,\omega_{\rm FS}^n
 \le C\exp(-Cd\,\bar v),
\]
so it suffices to prove a uniform lower bound $\bar v\ge-C$.

We first establish uniform Sobolev and Poincar\'e inequalities: for any real-valued $h$ with $h,\partial h\in L^2$ and mean $\bar h=d^{-1}\int h$,
\[
 \|h\|_{2n/(n-1)}^2\le C(\|\partial h\|_2^2+\|h\|_2^2),\qquad
 \|h-\bar h\|_2^2\le C\|\partial h\|_2^2.
\]
Choose a fixed finite cover of $\PP^{N_\infty}$ by bounded affine coordinate charts. In these coordinates $w$, we have $\omega_{\rm FS}=\frac1{2\pi}dd^c\log(1+|w|^2)$ and $C^{-1}dd^c|w|^2\le\omega_{\rm FS}\le Cdd^c|w|^2$. Because $\overline{Y_j}^{\rm reg}$ is a complex submanifold, it is minimal in Euclidean space, so for smooth $h$ compactly supported in a chart, the Michael--Simon inequality~\cite[Theorem~2.1]{MS73} gives
\[
 \left(\int |h|^{2n/(n-1)}(dd^c|w|^2)^n\right)^{(n-1)/n}
 \le C\int |\partial h|_{dd^c|w|^2}^2(dd^c|w|^2)^n.
\]
Using a fixed partition of unity gives the Sobolev inequality for functions supported off the singular locus, and the zero-capacity cutoffs of~\cite[Proposition~1]{SturmCutoff} extend it across the singular set.

For the Poincar\'e inequality, we adapt the compactness argument in~\cite[Section~3.4]{DGG26}. When $1\le R_j\le R_{\max}$, admissibility bounds $\|T_j\|+\|T_j^{-1}\|$, so the isomorphisms $T_j:\overline{X'}\xrightarrow{\simeq}\overline{Y_j}$ satisfy $C^{-1}\theta\le T_j^*\omega_{\rm FS}\le C\theta$ on $\overline{X'}^{\rm reg}$ (with $\theta=\omega_{\rm FS}|_{\overline{X'}}$ and $C$ depending only on $R_{\max}$). Thus the fixed Poincar\'e inequality on $(\overline{X'},\theta)$ applies uniformly for bounded $R_j$. If the uniform Poincar\'e inequality failed, we could therefore find a sequence with $R_j\to\infty$, $\bar h_j=0$, $\|h_j\|_2=1$, and $\|\partial h_j\|_2\to0$. By Proposition~\ref{affine density convergence}\textup{(iii)} and the Rellich--Kondrachov theorem, after passing to a subsequence we have $h_j\to h_\infty$ in $L^2_{\rm loc}(\cC^{\rm reg})$, where $h_\infty$ is constant on the connected set $\cC^{\rm reg}$. Let $U_\delta$ be the ambient $\delta$-neighborhood of $\overline{\cC}\setminus\cC^{\rm reg}$. By Lemma~\ref{projective convergence},
\[
 \limsup_j\Vol(\overline{Y_j}\cap U_\delta)
 \le\Vol(\overline{\cC}\cap\overline{U_\delta})
 \xrightarrow[\delta\downarrow0]{}0,
\]
since $\overline{\cC}\setminus\cC^{\rm reg}$ is a proper analytic subset of zero $\omega_{\rm FS}^n$-measure. The Sobolev bound gives $\|h_j\|_{2n/(n-1)}\le C$, so by H\"older's inequality,
\[
 \int_{U_\delta}|h_j|^2
 \le\|h_j\|_{2n/(n-1)}^2\Vol(\overline{Y_j}\cap U_\delta)^{1/n}
 \le C\Vol(\overline{Y_j}\cap U_\delta)^{1/n},
\]
and by Cauchy--Schwarz, $\int_{U_\delta}|h_j|\le\Vol(\overline{Y_j}\cap U_\delta)^{1/2}$. Combining these tail bounds with local $L^2$ convergence lets us pass to the limit:
\[
 0=\lim_j\int h_j=d\,h_\infty,\qquad
 1=\lim_j\int|h_j|^2=d\,|h_\infty|^2,
\]
which is a contradiction.

Now, because $\overline{Y_j}$ is reduced, irreducible, and projective,~\cite[Lemma~3.11 and (3.9)]{DGG26} give a lower bound on its Green function depending only on the fixed volume $d$ and the uniform Sobolev and Poincar\'e constants. Applying~\cite[Claim~3.12]{DGG26}, we obtain
\[
 0\le\sup_{\overline{Y_j}}v-\bar v=-\bar v\le C.
\]
Substituting this into the first inequality above yields $\int_{\overline{Y_j}}e^{-c_0v}\,\omega_{\rm FS}^n\le C$. Taking $p>1$ from Lemma~\ref{projective convergence} and applying H\"older's inequality, we conclude that
\[
 \int_{\overline{Y_j}}e^{-c_0(p-1)v/p}\,d\mu_j^{\rm ref}
 \le\left\|\frac{d\mu_j^{\rm ref}}{\omega_{\rm FS}^n}\right\|_p
       \left(\int_{\overline{Y_j}}e^{-c_0v}\,\omega_{\rm FS}^n\right)^{(p-1)/p}\le C.
\]
\end{proof}

For a single admissible pair $(R,A_R)$, we put $y=A_RF_R$ and $\mu=R^{-2n}\mu_X$. We will also use the eigenvalue lower bound below in Section~\ref{global geometry} to prove Euclidean volume growth.

\begin{proposition}\label{affine Sobolev}
Fix $0<a\le 2L_0$ and $q>n$. For each admissible pair $(R,A_R)$ with $R$ sufficiently large, set $U=y^{-1}(B_a)$, and let $\omega$ be any smooth K\"ahler form on $U$ satisfying $\omega^n=\mu$. Then for every nonempty open $D\Subset U$,
  \begin{equation}\label{affine eigenvalue bound}
    \lambda_1(-\Delta_\omega,D)\ge c_{a,q}\,\mu(D)^{-1/q},
  \end{equation}
and for every $v\in C_c^\infty(U)$,
  \begin{equation}\label{affine Sobolev bound}
    \|v\|_{L^{2q/(q-1)}(U,\mu)}^2
      \le C_{a,q}\int_U|\partial v|_\omega^2\,d\mu,
  \end{equation}
with constants independent of $R,A_R$, and $\omega$.
\end{proposition}
\begin{proof}
We follow Lemma~\ref{cone Sobolev}, checking that the bounds are uniform over the varying projective images. For a nonempty smooth domain $D\Subset U$, consider on $\overline{y(X)}$ the equation
\[
 (\omega_{\rm FS}+dd^cu_D)^n
 =\frac{d\bigl(\omega_{\rm FS}^n+\mu(D)^{-n/q}y_*(\mathbf1_D\mu)\bigr)}
        {d+\mu(D)^{1-n/q}},\qquad \sup u_D=0,
\]
whose right-hand side has total mass $d$. We apply~\cite[Theorem~1.1]{DGG26} on a projective resolution of $\overline{y(X)}$, where the pullback of $\omega_{\rm FS}$ is smooth, semipositive, and big of volume $d>0$, and the reference probability measure is the pullback of $d^{-1}\omega_{\rm FS}^n$. Since psh functions descend to the normal variety $\overline{y(X)}$ while preserving suprema and integrals, the two analytic hypotheses reduce to the following uniform bounds:
\begin{enumerate}[label=\textup{(H\arabic*)},leftmargin=3em]
 \item For every $v\in\PSH(\overline{y(X)},\omega_{\rm FS})$ with $\sup v=0$, Lemma~\ref{target exponential integrability} gives
 \[
  \frac1d\int_{\overline{y(X)}}e^{-cv}\,\omega_{\rm FS}^n\le C
 \]
 for fixed $c,C>0$.
 \item Because $W=1$ on $B_a$, we have $y_*(\mathbf1_D\mu)\le\mu_{R,A_R}^{\rm ref}$ and $\mu(D)\le C$ by Lemma~\ref{projective convergence}. Taking $p>1$ from that lemma and setting $1/s=n/q+(1-n/q)/p$, H\"older interpolation as in Lemma~\ref{cone Sobolev} gives
 \[
  \left\|\mu(D)^{-n/q}\frac{y_*(\mathbf1_D\mu)}{\omega_{\rm FS}^n}\right\|_{L^s(\omega_{\rm FS}^n)}
  \le\left\|\frac{\mu_{R,A_R}^{\rm ref}}{\omega_{\rm FS}^n}\right\|_{L^p(\omega_{\rm FS}^n)}^{1-n/q}
  \le C.
 \]
 Since $d/(d+\mu(D)^{1-n/q})\le1$, the normalized right-hand side has a uniformly bounded $L^s$ density relative to $d^{-1}\omega_{\rm FS}^n$.
\end{enumerate}
The lifted right-hand side has total mass $d$ and puts zero mass on pluripolar sets, so~\cite[Theorem~3.1]{BEGZ10} provides a full-mass solution on the resolution. Applying~\cite[Theorem~1.1]{DGG26} and descending to $\overline{y(X)}$, we obtain $-C\le u_D\le0$ on $\overline{y(X)}$, with $C$ independent of $R,A_R$, and $D$.

Pulling the equation back to the isomorphism locus of $y$ (whose complement has $\mu$-measure zero) and using $\omega^n=\mu$ and the boundedness of $P$ on $B_a$, we have
\[
 \bigl(dd^c((P+u_D)\circ y)\bigr)^n
 \ge c\,\mu(D)^{-n/q}\mathbf1_D\mu,\qquad
 \osc_U((P+u_D)\circ y)\le C_a.
\]
Repeating the torsion comparison, eigenfunction test, and smooth exhaustion from Lemma~\ref{cone Sobolev} yields~\eqref{affine eigenvalue bound}, and the Faber--Krahn criterion then gives~\eqref{affine Sobolev bound}.
\end{proof}

\subsection{Uniform \texorpdfstring{$C^0$}{C0} and stability estimates}
On the fixed compactification $Y$, using $f_j$ from~\eqref{projective maps}, $b_0$ from Lemma~\ref{current extension}, and $\bar\omega_*$ from Lemma~\ref{fixed extension}, we set
\begin{equation}\label{source forms}
 \chi_j=f_j^*\omega_{\rm FS},\qquad \epsilon_j=R_j^{-2},\qquad
 \eta_j=b_0\chi_j+\epsilon_j\bar\omega_*.
\end{equation}
Let $H=\cO_{\overline{X'}}(\ell D_\infty)$ be the hyperplane bundle of the fixed embedding. Since $T_j^*\cO(1)\simeq\cO(1)$, we have $[\chi_j]=c_1(\bar\pi^*H)$. Because $f_j$ is birational, $\int_Y\chi_j^n=d$, and the probability measure $\nu_j=d^{-1}\chi_j^n$ satisfies $(f_j)_*\nu_j=d^{-1}\omega_{\rm FS}^n$. To apply Lemma~\ref{target exponential integrability} to an $\eta_j$-psh function on $Y$, we absorb $\epsilon_j\bar\omega_*$ into a potential with logarithmic poles.

\begin{lemma}\label{source exponential integrability}
There exist constants $K_0,c,C>0$, a fixed effective divisor on $Y$, and functions $\psi_j\le0$ with logarithmic poles along its support, such that:
\begin{enumerate}
\item For every $j$ and every $v\in\PSH(Y,\eta_j)$ with $v\not\equiv-\infty$, there is $w_j\in\PSH(\overline{Y_j},(b_0+K_0\epsilon_j)\omega_{\rm FS})$ satisfying
\[
 v+\epsilon_j\psi_j=w_j\circ f_j.
\]
\item For each $1\le q<\infty$, there is $C_q>0$ independent of $j$ such that
\begin{equation}\label{source logarithmic bound}
 \epsilon_j\|\psi_j\|_{L^q(\nu_j)}\le C_qR_j^{-2}(1+\log R_j).
\end{equation}
\item For every $j$ and every $v$ as in \textup{(i)},
\[
 \int_Y e^{-c(v-\sup_Yv)}\,d\nu_j\le C.
\]
\end{enumerate}
\end{lemma}
\begin{proof}
\emph{(i)} We construct $\psi_j$ so that $K_0\chi_j+\ddc\psi_j\ge\bar\omega_*$. Equip $H\to\overline{X'}$ and $L_i\to Y$ with their fixed projective metrics $h_H$ and $h_i$. On $\overline{X'}$, each $\bar\pi_*L_i^{-1}$ is a nonzero coherent sheaf. Since $H$ is ample on $\overline{X'}$, by Serre's theorem we can choose an integer $k>0$ such that $\bar\pi_*L_i^{-1}\otimes H^k$ is globally generated for every $i$. By the projection formula,
\[
 H^0(Y,\bar\pi^*H^k\otimes L_i^{-1})
 \simeq H^0(\overline{X'},\bar\pi_*L_i^{-1}\otimes H^k).
\]
Choose a nonzero section $\sigma_i$ in $H^0(Y,\bar\pi^*H^k\otimes L_i^{-1})$, put $K_0=k\sum_i c_i$, and define $\psi_{\rm fix}$ by subtracting the supremum from
\[
 \frac1{2\pi}\sum_i c_i\log|\sigma_i|^2_{\bar\pi^*h_H^k h_i^{-1}}.
\]
By the Poincar\'e--Lelong formula,
\[
 K_0\bar\pi^*\theta+\ddc\psi_{\rm fix}
 =\bar\omega_*+\sum_i c_i[\Div\sigma_i]\ge\bar\omega_*.
\]
Using the projective monomials $S_\lambda$ from~\eqref{projective monomials}, we extend $P\circ T_j-P$ globally via
\[
 [z_0:z]\longmapsto\frac1{2\pi}\log
 \frac{\sum_\lambda|S_\lambda(z_0,T_jz)|^2}
      {\sum_\lambda|S_\lambda(z_0,z)|^2}.
\]
Because $T_j$ preserves the $p$-weights, substituting $T_j$ acts as an invertible linear transformation on the coordinates $S_\lambda$, so this ratio of positive quadratic forms is smooth on $\overline{X'}$. We now define
\begin{align*}
 \psi_j={}&\psi_{\rm fix}-K_0(P\circ T_j-P)\circ\bar\pi\\
 &-\sup_Y\bigl[\psi_{\rm fix}-K_0(P\circ T_j-P)\circ\bar\pi\bigr].
\end{align*}
Since $\ddc((P\circ T_j-P)\circ\bar\pi)=\chi_j-\bar\pi^*\theta$, we have $K_0\chi_j+\ddc\psi_j\ge\bar\omega_*$. By~\eqref{projective potential change} and the supremum normalizations, away from the poles we have
\[
 |\psi_j-\psi_{\rm fix}|\le2K_0\|P\circ T_j-P\|_\infty
 \le C(1+\log R_j).
\]
Now let $v\in\PSH(Y,\eta_j)$ with $v\not\equiv-\infty$. Then
\[
 (b_0+K_0\epsilon_j)\chi_j+\ddc(v+\epsilon_j\psi_j)
 \ge\eta_j+\ddc v\ge0.
\]
We define $w_j$ on the isomorphism locus of $f_j$ by $w_j\circ f_j=v+\epsilon_j\psi_j$. After adding local projective potentials, the properness of $f_j$ ensures that $w_j$ is locally bounded above on $\overline{Y_j}$. Since $\overline{Y_j}$ is normal, $w_j$ extends to a $(b_0+K_0\epsilon_j)\omega_{\rm FS}$-psh function on $\overline{Y_j}$, and $v+\epsilon_j\psi_j=w_j\circ f_j$ holds everywhere by uniqueness of psh extension.

\emph{(ii)} Let $\rho:\widetilde Y\to Y$ be a log resolution of the fixed divisors $\Div\sigma_i$, equipped with a smooth Hermitian metric of distance $d_{\widetilde Y}$ and probability volume $dV$, and let $d_{\rm FS}$ be the ambient Fubini--Study distance on $\PP^{N_\infty}$. Cover $\widetilde Y$ by finitely many coordinate polydiscs whose closures lie in larger coordinate polydiscs where
\[
 \psi_{\rm fix}\circ\rho=\sum_i a_i\log|z_i|^2+O(1),\qquad a_i\ge0.
\]
Choosing $c>0$ small enough that $ca_i<1$ in every chart gives $e^{-c\psi_{\rm fix}\circ\rho}\in L^1(dV)$. Since $f_j\circ\rho=T_j\circ\bar\pi\circ\rho$ and $\bar\pi\circ\rho$ is fixed,~\eqref{admissible matrices} gives a fixed $k_*>0$ such that for all $x,x'\in\widetilde Y$,
\begin{align*}
 d_{\rm FS}\bigl(f_j\rho(x),f_j\rho(x')\bigr)
 &\le CR_j^{k_*}d_{\widetilde Y}(x,x'),\\
 \rho^*\nu_j=d^{-1}(f_j\circ\rho)^*\omega_{\rm FS}^n
 &\le CR_j^{k_*}dV.
\end{align*}
Using $|\psi_j-\psi_{\rm fix}|\le C(1+\log R_j)$ from~(i) and increasing $k_*$ if needed, we get
\[
 \int_Ye^{-c\psi_j}\,d\nu_j
 \le CR_j^{k_*}\int_{\widetilde Y}e^{-c\psi_{\rm fix}\circ\rho}\,dV
 \le CR_j^{k_*}.
\]
Because $\nu_j(Y)=1$, for every $s\ge0$ we have $\nu_j\{-\psi_j>s\}\le\min\{1,CR_j^{k_*}e^{-cs}\}$. Splitting the layer-cake integral at $s=C'(1+\log R_j)$ with $cC'>k_*$ gives
\[
 \|\psi_j\|_{L^q(\nu_j)}^q
 =q\int_0^\infty s^{q-1}\nu_j\{-\psi_j>s\}\,ds
 \le C_q(1+\log R_j)^q.
\]
Taking $q$th roots and multiplying by $\epsilon_j=R_j^{-2}$ proves~\eqref{source logarithmic bound}.

\emph{(iii)} For each $x\in\widetilde Y$, take a coordinate polydisc containing $x$ from~(ii), and in its larger chart define $\DD(x,h)=\{y:\max_i|z_i(y)-z_i(x)|<h\}$ with $h=c_0R_j^{-k_*-2}$. We pick $c_0>0$, independently of $x$ and $j$, so that $\DD(x,h)$ stays in the larger chart and its image under $f_j\circ\rho$ lies in a single projective chart (using the Lipschitz bound above). Taking averages with respect to coordinate Lebesgue measure $d\lambda$ and diameters in $d_{\rm FS}$, since the disk average of $-\log|z|^2$ is at most $C+2|\log h|$ uniformly in the center, integrating the local expression for $\psi_{\rm fix}\circ\rho$ and using~(i) and the Lipschitz bound yields
\begin{equation}\label{source polydiscs}
 \fint_{\DD(x,h)}(-\psi_j\circ\rho)\,d\lambda\le C(1+\log R_j),\qquad
 \diam\bigl((f_j\circ\rho)(\DD(x,h))\bigr)\le C\epsilon_j.
\end{equation}
Choose local potentials $P_{\rm loc},u_*$ from fixed finite covers with $\ddc P_{\rm loc}=\omega_{\rm FS}$ and $\ddc u_*=\rho^*\bar\omega_*$. On $\DD(x,h)$, we have
\[
 \osc\bigl(b_0P_{\rm loc}\circ f_j\circ\rho+\epsilon_j u_*\bigr)
 \le C(R_j^{k_*}h+\epsilon_j h)\le C\epsilon_j.
\]
Adding this potential to $v\circ\rho$ and applying the submean inequality with $v=w_j\circ f_j-\epsilon_j\psi_j$ almost everywhere, we obtain
\begin{align}
 (v\circ\rho)(x)
 &\le\fint_{\DD(x,h)}(w_j\circ f_j\circ\rho-\epsilon_j\psi_j\circ\rho)\,d\lambda
       +C\epsilon_j\notag\\
 &\le\sup_{(f_j\circ\rho)(\DD(x,h))}w_j
       +C\epsilon_j(1+\log R_j).\label{source maximum}
\end{align}
Normalize $\sup_Yv=0$. Since $w_j\circ f_j\le v$, taking suprema in~\eqref{source maximum} gives $-C\epsilon_j(1+\log R_j)\le\sup_{\overline{Y_j}}w_j\le0$. Applying Lemma~\ref{target exponential integrability} to $(w_j-\sup w_j)/(b_0+K_0\epsilon_j)$ (where $b_0+K_0\epsilon_j\le b_0+K_0$, so $c>0$ can be chosen independently of $j$) and using $w_j\circ f_j\le v$ and $(f_j)_*\nu_j=d^{-1}\omega_{\rm FS}^n$, we conclude that
\[
 \int_Y e^{-cv}\,d\nu_j
 \le d^{-1}e^{-c\sup w_j}\int_{\overline{Y_j}}e^{-c(w_j-\sup w_j)}\,\omega_{\rm FS}^n\le C.
\]
\end{proof}

By~\eqref{source forms}, the total volume is
\[
 V_j:=\int_Y\eta_j^n
 =\int_Y(b_0\bar\pi^*\theta+\epsilon_j\bar\omega_*)^n
 =b_0^nd+O(R_j^{-2}).
\]
For any $g_j\ge0$ with $\int_Yg_j\,d\nu_j=1$ and $\|g_j\|_{L^p(\nu_j)}\le C$ for some $p>1$, consider on $Y$ the Monge--Amp\`ere equation
\[
 (\eta_j+\ddc v_j)^n=V_jg_j\nu_j,\qquad \sup_Yv_j=0.
\]
Because $Y$ is normal, pullback identifies $\PSH(Y,\eta_j)$ with $\PSH(\widetilde Y,\rho^*\eta_j)$. On $\widetilde Y$, the form $\rho^*\eta_j$ is semipositive and big, and Lemma~\ref{source exponential integrability}\textup{(iii)} together with the $L^p$ bound verifies hypotheses~(H1) and~(H2) of~\cite[Theorem~1.1]{DGG26}. Combining~\cite[Theorem~3.1]{BEGZ10} and~\cite[Theorem~1.1]{DGG26}, we obtain a unique solution $v_j$ satisfying $-C'\le v_j\le0$, with $C'$ independent of $j$.

Recall from Lemma~\ref{projective convergence} that $\overline{Y_j}\to\overline{\cC}$ in Hausdorff distance in $\PP^{N_\infty}$ and, for a fixed $p>1$,
\[
 [\overline{Y_j}]\rightharpoonup[\overline{\cC}],\qquad
 \mu_j^{\rm ref}\rightharpoonup\mu_0^{\rm ref},\qquad
 \int_{\overline{Y_j}}\left(\frac{d\mu_j^{\rm ref}}{d\omega_{\rm FS}^n}\right)^p\omega_{\rm FS}^n\le C.
\]
The graphs from Proposition~\ref{affine density convergence}\textup{(iii)} cover compact subsets of $\cC^\circ$, and in the affine chart we write $y_j=f_j|_X=A_jF_{R_j}$, where $\omega_{\rm FS}=\ddc P$.

Fix $\delta>0$ as in Lemma~\ref{density approximation}. By Hausdorff convergence, $\overline{Y_j}$ lies in the ambient domain of $G_\delta$ for all large $j$. Using the cutoff $\zeta$ from Section~\ref{reference MA}, we define
\[
 c_{j,\delta}=
 \frac{V_j-\int_{\overline{Y_j}}G_\delta\,d\mu_j^{\rm ref}}
      {\int_{\overline{Y_j}}\zeta\,d\mu_j^{\rm ref}},\qquad
 G_{j,\delta}=G_\delta+c_{j,\delta}\zeta.
\]
As $j\to\infty$, the denominator tends to $\int\zeta\,d\mu_0^{\rm ref}=1$, while by~\eqref{density approximation bounds} the numerator tends to $b_0^nd-\int G_\delta\,d\mu_0^{\rm ref}=0$. We take $\delta<c_1/2$ and then $j$ large enough that $|c_{j,\delta}|\,\|\zeta\|_\infty\le c_1/2$. Since $G_\delta\ge c_1$ on $\supp\zeta$ and $G_{j,\delta}=G_\delta$ outside $\supp\zeta$, the derivative bounds in Lemma~\ref{density approximation} give (after increasing $k_*$ if necessary)
\begin{gather}
 \int_{\overline{Y_j}}G_{j,\delta}\,d\mu_j^{\rm ref}=V_j,\qquad
 \delta\le G_{j,\delta}\le C,\notag\\
 |\ddc\log G_{j,\delta}|\le C\delta^{-k_*}\omega_{\rm FS},\qquad
 G_{j,\delta}=1\quad\text{on }B_{2L_0}\cap \overline{Y_j}.\label{source mass correction}
\end{gather}

On $Y$, we solve with the same supremum normalization as in~\eqref{central MA}:
\begin{equation}\label{source MA}
 (\eta_j+\ddc v_{j,\delta})^n=f_j^*(G_{j,\delta}\mu_j^{\rm ref}),\qquad
 \sup_Y v_{j,\delta}=\sup_{\overline{\cC}}v_0,
\end{equation}
writing $v_{j,\delta}=v_{R_j,A_j,\delta}$. Dividing the right-hand side by $V_j$ gives $g_{j,\delta}\nu_j$, where
\begin{align*}
 g_{j,\delta}
 &=\frac d{V_j}\left(G_{j,\delta}\frac{d\mu_j^{\rm ref}}{d\omega_{\rm FS}^n}\right)\circ f_j
       \quad \nu_j\text{-almost everywhere},\\
 \int_Y g_{j,\delta}^p\,d\nu_j
 &=\frac{d^{p-1}}{V_j^p}\int_{\overline{Y_j}}
       G_{j,\delta}^p\left(\frac{d\mu_j^{\rm ref}}{d\omega_{\rm FS}^n}\right)^p\omega_{\rm FS}^n\le C
\end{align*}
uniformly for $j$ sufficiently large depending on $\delta$, since $V_j\to b_0^nd>0$. Hence~\eqref{source MA} admits a unique normalized solution, and by the uniform oscillation bound above we have
\[
 \sup_{\overline{\cC}}v_0-C\le v_{j,\delta}\le\sup_{\overline{\cC}}v_0.
\]
For fixed $j$ and $\delta$, take a resolution $\rho:\widetilde Y\to Y$ principalizing the ideal of coordinate volume minors. By~\eqref{canonical local density} and the squared Jacobian minors, on a finite chart cover we have
\[
 \rho^*f_j^*(G_{j,\delta}\mu_j^{\rm ref})\sim\prod_i|w_i|^{2a_i}\,d\lambda,\qquad
 \rho^*\eta_j^n\sim\prod_i|w_i|^{2b_i}\,d\lambda,\qquad
 a_i>-1,\quad b_i\ge0.
\]
Choosing $e>0$ small enough that $(1+e)a_i-eb_i>-1$ on this cover, and noting that $\sum_i(a_i-b_i)\log|w_i|^2+O(1)$ is integrable against $\rho^*\eta_j^n$, we obtain
\begin{equation}\label{source density bound}
 \frac{f_j^*(G_{j,\delta}\mu_j^{\rm ref})}{\eta_j^n}\in L^{1+e}(Y,\eta_j^n),
 \qquad
 \log\frac{f_j^*(G_{j,\delta}\mu_j^{\rm ref})}{\eta_j^n}\in L^1(Y,\eta_j^n),
\end{equation}
where $e$ and the norms may depend on $j,\delta$. Because $\eta_j$ is K\"ahler and its class is a real linear combination of first Chern classes, $v_{j,\delta}$ is continuous on $Y$ by~\cite[Theorem~3.9]{GGZ23}, and the solution metric is smooth and positive on $Y^{\rm reg}$ by Lemma~\ref{MA regularity}.

\begin{proposition}\label{compact potential convergence}
For fixed $\delta>0$ and any sequence $x_j\in Y$,
\[
      f_j(x_j)\longrightarrow z\in \overline{\cC}
      \quad\Longrightarrow\quad v_{j,\delta}(x_j)\longrightarrow
                                      v_{0,\delta}(z).
\]
\end{proposition}
\begin{proof}
Subtracting the common supremum from $v_{j,\delta}$ and $v_{0,\delta}$ (and writing $v_j=v_{j,\delta}$), we have $-C\le v_j\le0$ and $\sup v_j=\sup v_{0,\delta}=0$. Consider any initial subsequence.

We first extract an $L^1$ limit. By Lemma~\ref{source exponential integrability}\textup{(i)--(ii)}, there exist $w_j\in\PSH(\overline{Y_j},(b_0+K_0\epsilon_j)\omega_{\rm FS})$ with
\[
 w_j\circ f_j=v_j+\epsilon_j\psi_j,\qquad
 \|w_j\circ f_j-v_j\|_{L^1(\nu_j)}
 \le C\epsilon_j(1+\log R_j)\longrightarrow0.
\]
Take the graph charts $\Phi_j:U\to Y_j$ and $\Phi_0:U\to\cC^\circ$ from Proposition~\ref{affine density convergence}\textup{(iii)}, over which $f_j$ is an isomorphism. On smaller coordinate balls, $\Phi_j^*\omega_{\rm FS}^n$ is uniformly comparable to Lebesgue measure, so after adding local Fubini--Study potentials we can apply psh $L^1$ compactness. Passing to a diagonal subsequence, we get
\[
 w_j\circ\Phi_j\longrightarrow w\circ\Phi_0,\qquad
 v_j\circ f_j^{-1}\circ\Phi_j\longrightarrow w\circ\Phi_0
 \quad\text{in }L^1_{\rm loc}(U).
\]
Since $-C\le w\le0$ and $\overline{\cC}$ is normal, $w$ extends across $S:=\overline{\cC}\setminus\cC^\circ$ as a bounded $b_0\theta_0$-psh function. Put $N_s(S)=\{z:\dist_{\rm FS}(z,S)<s\}$ in $\PP^{N_\infty}$. By Lemma~\ref{projective convergence} and $(f_j)_*\nu_j=d^{-1}\omega_{\rm FS}^n|_{\overline{Y_j}}$, we have $(f_j)_*\nu_j\rightharpoonup d^{-1}\theta_0^n$. Since $\theta_0^n(S)=0$,
\[
 \lim_{s\downarrow0}\limsup_j\nu_j(f_j^{-1}N_s(S))
 \le d^{-1}\lim_{s\downarrow0}
       \int_{\overline{\cC}\cap\overline{N_s(S)}}\theta_0^n=0.
\]

Next, we identify the limiting equation. In a graph chart with coordinates $z=(z^1,\ldots,z^n)$, set
\[
 u_j=(w_j+(b_0+K_0\epsilon_j)P)\circ\Phi_j,\qquad
 u=(w+b_0P)\circ\Phi_0,\qquad
 dV=\left(i\sum_a dz^a\wedge d\bar z^a\right)^n.
\]
Then $u_j$ are psh and converge to $u$ in $L^1_{\rm loc}$. Since $K_0\chi_j+dd^c\psi_j\ge\bar\omega_*$ from Lemma~\ref{source exponential integrability}\textup{(i)}, we have $dd^cu_j\ge(f_j^{-1}\circ\Phi_j)^*(\eta_j+dd^cv_j)$. Convolving with a nonnegative radial mollifier $k_h$ of mass $1$ on smaller balls, the monotonicity and concavity of $L\mapsto(\det L)^{1/n}$ and~\eqref{source MA} give
\[
 \left(\frac{(dd^c(u_j*k_h))^n}{dV}\right)^{1/n}
 \ge\left(\frac{\Phi_j^*(G_{j,\delta}\mu_j^{\rm ref})}{dV}\right)^{1/n}*k_h.
\]
Letting $j\to\infty$ at fixed $h>0$, we have $u_j*k_h\to u*k_h$ in $C^\infty_{\rm loc}$ and the densities converge locally uniformly (as $c_{j,\delta}\to0$), so
\[
 (dd^c(u*k_h))^n
 \ge\left[\left(\frac{\Phi_0^*(G_\delta\mu_0^{\rm ref})}{dV}\right)^{1/n}*k_h\right]^n dV.
\]
Letting $h\downarrow0$, since $u$ is locally bounded and $u*k_h\downarrow u$, the Bedford--Taylor monotone convergence theorem~\cite{BT82} gives $(b_0\theta_0+dd^cw)^n\ge G_\delta\mu_0^{\rm ref}$ on $\cC^\circ$. Because both measures vanish on $S$ and have the same total mass $b_0^nd$, we have $(b_0\theta_0+dd^cw)^n=G_\delta\mu_0^{\rm ref}$, so $w=v_{0,\delta}+c$ for a constant $c$ by uniqueness.

We now prove the upper bound and show $c=0$. Suppose $z_j\in\overline{Y_j}$ tends to $z\in\overline{\cC}$, and choose a local potential $P_{\rm loc}$ with $dd^cP_{\rm loc}=\omega_{\rm FS}$ in an ambient projective chart (with Euclidean balls). Given $e>0$, upper semicontinuity gives $s>0$ such that
\[
 w+b_0P_{\rm loc}\le w(z)+b_0P_{\rm loc}(z)+e
 \quad\text{on }\overline{\cC}\cap B(z,3s).
\]
The nonnegative psh functions
\[
 t_j=\bigl(w_j+(b_0+K_0\epsilon_j)P_{\rm loc}
              -w(z)-b_0P_{\rm loc}(z)-e\bigr)_+
\]
are uniformly bounded (since $w_j\le0$) and tend to $0$ in $L^1$ on regular compact subsets. Splitting the integral over $N_a(S)$ and its complement gives
\[
 \limsup_j\int_{\overline{Y_j}\cap B(z,2s)}t_j\,\omega_{\rm FS}^n
 \le C\limsup_j\nu_j(f_j^{-1}N_a(S))
 \xrightarrow[a\downarrow0]{}0.
\]

To convert this $L^1$ decay into a pointwise upper bound, we derive a uniform submean value inequality following Demailly's proof of the Jensen--Lelong formula~\cite[Chapter~III, (6.5)]{Dem12}. First assume $t_j$ extends to a smooth nonnegative psh function on the ambient chart. For a fixed $j$, take a resolution $\rho_j:\widetilde{Y_j}\to\overline{Y_j}$ that is an isomorphism over the regular locus, fix a regular center $p$, and use ambient coordinates $x$. For $\varrho>0$, set $\omega_{\rm e}=dd^c|x-p|^2$ and $I(\varrho)=\int_{\rho_j^{-1}(B(p,\varrho))}(t_j\circ\rho_j)\,\rho_j^*\omega_{\rm e}^n$. For any regular level $\varrho^2$ of $|x-p|^2\circ\rho_j$ with $\overline{B(p,\varrho)}\subset B(z,3s)$, Stokes' theorem on $\rho_j^{-1}(B(p,\varrho))$ gives
\begin{align*}
 0&\le\int_{\rho_j^{-1}(B(p,\varrho))}
       \bigl((\varrho^2-|x-p|^2)\circ\rho_j\bigr)
       dd^c(t_j\circ\rho_j)\wedge\rho_j^*\omega_{\rm e}^{n-1}\\
  &=\int_{\rho_j^{-1}(\partial B(p,\varrho))}
       (t_j\circ\rho_j)\,\rho_j^*(d^c|x-p|^2\wedge\omega_{\rm e}^{n-1})-I(\varrho).
\end{align*}
Since the integrands are smooth on $\widetilde{Y_j}$, the exceptional locus has zero measure, so we can push back to $\overline{Y_j}^{\rm reg}$, where $n\,d|x-p|^2\wedge d^c|x-p|^2\wedge\omega_{\rm e}^{n-1}\le|x-p|^2\omega_{\rm e}^n$. By the coarea formula and $t_j\ge0$,
\[
 I(\varrho)=\int_{\overline{Y_j}^{\rm reg}\cap B(p,\varrho)}t_j\,\omega_{\rm e}^n
 \le\int_{\overline{Y_j}^{\rm reg}\cap\partial B(p,\varrho)}
       t_j\,d^c|x-p|^2\wedge\omega_{\rm e}^{n-1}
       \le\frac{\varrho}{2n}I'(\varrho).
\]
Thus $\varrho^{-2n}I(\varrho)$ is nondecreasing. Because its limit as $\varrho\downarrow0$ at a regular center is $(2\pi)^nt_j(p)$, we get $(2\pi)^nt_j(p)\le\varrho^{-2n}I(\varrho)$ independently of $j$. By continuity of $t_j$ in the ambient chart, letting regular centers approach any singular center (with radius $s/2$) and comparing $\omega_{\rm e}$ with $\omega_{\rm FS}$ gives, for every $p\in\overline{Y_j}\cap B(z,s)$,
\[
 t_j(p)\le Cs^{-2n}\int_{\overline{Y_j}\cap B(z,2s)}t_j\,\omega_{\rm FS}^n,
\]
with $C$ independent of $j$ and of the smooth nonnegative psh function.

Applying~\cite[Corollary~C]{CGZ13} to $w_j/(b_0+K_0\epsilon_j)$ and taking a decreasing smooth convex approximation of the positive part, we approximate $t_j$ from above by smooth nonnegative ambient psh functions and pass to the limit by bounded convergence:
\[
 0\le\sup_{\overline{Y_j}\cap B(z,s)}t_j
 \le Cs^{-2n}\int_{\overline{Y_j}\cap B(z,2s)}t_j\,\omega_{\rm FS}^n
 \longrightarrow0.
\]
In particular $t_j(z_j)\to0$, and letting $e\downarrow0$ yields $\limsup_j w_j(z_j)\le w(z)$.

We now pass this upper bound from $w_j$ to $v_j$. Suppose $f_j(x_j)\to z$, and take the polydisc $\DD_j$ from~\eqref{source polydiscs} centered at a lift of $x_j$ to $\widetilde Y$. Its image $(f_j\circ\rho)(\DD_j)$ has diameter tending to $0$, so~\eqref{source maximum} and the upper bound on $w_j$ give
\[
 \limsup_jv_j(x_j)
 \le\limsup_j\sup_{(f_j\circ\rho)(\DD_j)}w_j\le w(z).
\]
Picking maximizers $p_j$ of $v_j$ and passing to a subsequence with $f_j(p_j)\to z_*\in\overline{\cC}$, we obtain
\[
 0=\lim_jv_j(p_j)\le w(z_*)\le\sup_{\overline{\cC}}w\le0,
\]
which forces $c=0$ and hence $w=v_{0,\delta}$.

Finally, we prove the lower bound. By~\cite[Corollary~C]{CGZ13} applied to $w/b_0$, there exist smooth functions $w_k\in\PSH(\PP^{N_\infty},\omega_{\rm FS})$ such that $w_k/b_0|_{\overline{\cC}}\downarrow w/b_0$. Since $w=v_{0,\delta}$ is continuous, the convergence is uniform on $\overline{\cC}$ by Dini's theorem. For any $0<e<1$, pick $k$ so that $0\le w_k-w\le e$ on $\overline{\cC}$ and set $w_e=w_k-e$. Then $b_0\omega_{\rm FS}+dd^cw_e\ge0$ and $w-e\le w_e|_{\overline{\cC}}\le w$. Hence $w_e\circ f_j\in\PSH(Y,\eta_j)$, and by Hausdorff convergence $\|w_e\circ f_j\|_\infty\le C$ for all large $j$. Setting $h_j=(w_e\circ f_j-v_j)_+$, the local $L^1$ convergence and the bound near $S$ above give
\[
 0\le h_j\le C,\qquad
 \limsup_j\int_Yh_j\,d\nu_j
 \le C\limsup_j\nu_j(f_j^{-1}N_s(S))
 \xrightarrow[s\downarrow0]{}0.
\]
Set $q=p/(p-1)$, where $p>1$ is the uniform density exponent above. For every $\psi\in\PSH(Y,\eta_j)$ with $\sup_Y\psi=0$, H\"older's inequality and Lemma~\ref{source exponential integrability}\textup{(iii)} give
\begin{align*}
 \int_Y|\psi|^{n+1}g_{j,\delta}\,d\nu_j
 &\le \|g_{j,\delta}\|_{L^p(\nu_j)}
       \left(\int_Y|\psi|^{(n+1)q}\,d\nu_j\right)^{1/q}\le C,\\
 \int_Yh_jg_{j,\delta}\,d\nu_j
 &\le C\left(\int_Yh_j\,d\nu_j\right)^{1/q}\longrightarrow0.
\end{align*}
Since $Y$ is normal, pullback identifies psh functions on $Y$ with those on its fixed resolution, so we can apply~\cite[Theorem~2.6]{GL25Envelopes} there to $v_j$ and $w_e\circ f_j$: there are constants $C,\tau>0$ independent of $j$ such that
\[
 \sup_Yh_j\le C\left(\int_Yh_jg_{j,\delta}\,d\nu_j\right)^\tau
 \longrightarrow0.
\]
Therefore, whenever $f_j(x_j)\to z$, we have
\[
 \liminf_jv_j(x_j)\ge
 \liminf_j\bigl(w_e(f_j(x_j))-\sup_Yh_j\bigr)
 =w_e(z)\ge w(z)-e.
\]
Letting $e\downarrow0$ and combining with the upper bound shows that every subsequence has a further subsequence with limit $v_{0,\delta}(z)$, so the full sequence converges to $v_{0,\delta}(z)$.
\end{proof}

\subsection{Second order estimates}
In this subsection, we prove uniform second-order estimates. Recall that on $Y$, we set $\chi_j=f_j^*\omega_{\rm FS}$ and $\eta_j=b_0\chi_j+\epsilon_j\bar\omega_*$. For fixed $j$ and $\delta$, let $\omega_{j,\delta}=\eta_j+dd^cv_{j,\delta}$, and let $K\ge0$ be an upper bound for the holomorphic bisectional curvature of $\omega_{\rm FS}$. We first prove a Schwarz-type estimate.

\begin{lemma}\label{Schwarz estimate}
If $\Ric(\omega_{j,\delta})\ge-C\chi_j$ on $Y^{\rm reg}$ for some $C\ge0$, then with $\lambda=(C+K+1)/b_0$,
  \begin{equation}\label{Schwarz bound}
    \sup_{Y^{\rm reg}}\tr_{\omega_{j,\delta}}\chi_j\le n\lambda\exp(\lambda\osc_Y v_{j,\delta}).
  \end{equation}
\end{lemma}
\begin{proof}
We first obtain a qualitative trace bound for fixed $j$ and $\delta$, and then remove the dependence on this preliminary constant via the maximum principle. Since $v_{j,\delta}$ is continuous on $Y$ and smooth on $Y^{\rm reg}$, its density satisfies~\eqref{source density bound}, and $\Ric(\omega_{j,\delta})\ge-(C/b_0)\eta_j$, we may apply~\cite[Theorem~1.2]{CCHSTT25} (with empty divisor) to get $\omega_{j,\delta}\ge c_{j,\delta}\eta_j$ for some $c_{j,\delta}>0$. In particular,
  \[
    T:=\tr_{\omega_{j,\delta}}\chi_j\le n/(b_0c_{j,\delta})\quad\text{on }Y^{\rm reg}.
  \]

Next, applying~\cite[Lemma~2.1(i)]{DP04} to $Y^{\rm sing}$ inside a projective ambient space and restricting to $Y$ (and subtracting a constant), we obtain a quasi-plurisubharmonic function $\psi\le0$, smooth on $Y^{\rm reg}$, with $\psi\to-\infty$ along $Y^{\rm sing}$ and $dd^c\psi\ge-C_j\eta_j$ (if $Y$ is smooth, we simply take $\psi=0$).

Because $f_j$ is an isomorphism onto its image on a dense open subset of $Y^{\rm reg}$, we have $T>0$ there and $T\not\equiv0$. On $\{T>0\}$, we have $\chi_j\le T\omega_{j,\delta}$ and hence $\Ric(\omega_{j,\delta})\ge-CT\omega_{j,\delta}$. By the pointwise Chern--Lu inequality for $f_j$~\cite[Proposition~7.1, (7.5)]{Rub14}, $\Delta_{\omega_{j,\delta}}\log T\ge-(C+K)T$. Combining this with $\Delta_{\omega_{j,\delta}}v_{j,\delta}=n-\tr_{\omega_{j,\delta}}\eta_j$, for sufficiently small $\varepsilon>0$ we get
  \begin{align*}
    \Delta_{\omega_{j,\delta}}(\log T-\lambda v_{j,\delta}+\varepsilon\psi)
      &\ge(\lambda-\varepsilon C_j)\tr_{\omega_{j,\delta}}\eta_j-(C+K)T-n\lambda\\
      &\ge(1-\varepsilon b_0C_j)T-n\lambda.
  \end{align*}
By the qualitative bound above, $T$ stays bounded near $Y^{\rm sing}$, where $\varepsilon\psi\to-\infty$, while $\log T\to-\infty$ at any regular zero of $T$. Since $v_{j,\delta}$ is bounded, $\log T-\lambda v_{j,\delta}+\varepsilon\psi$ attains its maximum at a regular point $x_\varepsilon$ with $T(x_\varepsilon)>0$. At $x_\varepsilon$, the maximum principle gives $T(x_\varepsilon)\le n\lambda/(1-\varepsilon b_0C_j)$, so for every $x\in Y^{\rm reg}$ with $T(x)>0$,
  \[
    \log T(x)\le
     \log\frac{n\lambda}{1-\varepsilon b_0C_j}
     +\lambda\osc_Y v_{j,\delta}-\varepsilon\psi(x).
  \]
Letting $\varepsilon\downarrow0$ proves~\eqref{Schwarz bound}.
\end{proof}

We also need the following smooth approximation of the cone potential.

\begin{lemma}\label{smooth cone approximation}
There is $c_{L_0}>0$ such that for each $e>0$, there exist an open neighborhood $U$ of $\cC\cap\overline B_{2L_0}$ in $\CC^N$ and a smooth real function $u^{\rm sm}$ on $U$ satisfying
  \begin{equation}
    dd^cu^{\rm sm}\ge c_{L_0}\,dd^c|z|^2\ \text{on }U,\qquad
    \sup_{\cC\cap\overline B_{2L_0}}|u^{\rm sm}-r^2/2|\le e.
  \end{equation}
\end{lemma}
\begin{proof}
By~\eqref{Euclidean metric bound}, we can choose $c>0$ so that $r^2/2-2c|z|^2$ is continuous and strictly psh on $\cC\cap B_{3L_0}$. By Richberg's theorems~\cite[S\"atze~3.3 and~4.2]{Richberg68}, this function extends to a continuous strictly psh function $v$ near $\cC\cap\overline B_{2L_0}$ and admits a smooth psh approximation $v\le v_e\le v+e$ on a smaller neighborhood. Setting $u^{\rm sm}=v_e+2c|z|^2$ then gives the desired lower Hessian bound independent of $e$.
\end{proof}

Now fix an admissible pair $(R,A)$ and put $y=AF_R$. Since $y$ is proper and holomorphic, for $0\le b_-<b_+$ with $b_+$ a regular value of $|y|^2$, the domain
\[
  U_{b_+}=\{x\in X:|y(x)|^2<b_+\}\Subset X,\qquad
  \partial U_{b_+}=\{|y|^2=b_+\}
\]
has smooth boundary. On a neighborhood of $\overline{U_{b_+}}$, let $u$ be a smooth real solution of
\[
  \omega=R^{-2}\omega_*+dd^cu>0,\qquad \omega^n=R^{-2n}\mu_X,
\]
so that $\Ric(\omega)=0$. Suppose $u^{\rm sm}$ is a smooth real function on this neighborhood satisfying, for some $c>0$ and $0\le e\le1$,
\begin{equation}\label{potential closeness}
  dd^cu^{\rm sm}\ge c\,dd^c|y|^2,\qquad
  \|u-u^{\rm sm}\|_{L^\infty(U_{b_+})}\le e.
\end{equation}
The next lemma uses the $L^\infty$ closeness of $u$ and $u^{\rm sm}$ to improve the Schwarz bound on an inner domain, with the boundary contribution decaying exponentially as $e\downarrow0$.

\begin{lemma}\label{trace propagation}
There exist a sufficiently small constant $\kappa=\kappa(n,c,b_+)>0$ and a constant $C=C(n,c)>0$ such that, whenever $e>0$,
  \begin{align}
      &\sup_{\{|y|^2\le b_-\}}\log\bigl(1+\tr_\omega dd^c|y|^2\bigr)\notag\\
      &\qquad\le C+C\exp\!\left(-\frac{\kappa(b_+-b_-)}{\sqrt e}\right)
        \sup_{\partial U_{b_+}}\log\bigl(1+\tr_\omega dd^c|y|^2\bigr).\label{trace propagation bound}
  \end{align}
If $e=0$, then $\tr_\omega dd^c|y|^2\le n/c$ on $U_{b_+}$.
\end{lemma}
\begin{proof}
Because the components of $y$ are holomorphic, we have
  \[
    \tr_\omega dd^c|y|^2=\Delta_\omega |y|^2
      =\sum_{i=1}^N|\partial y_i|_\omega^2=|dy|_\omega^2,\qquad
    \bigl|\partial |y|^2\bigr|_\omega^2
      \le |y|^2 |dy|_\omega^2\le b_+|dy|_\omega^2.
  \]
Since $\Delta_\omega u=n-R^{-2}\tr_\omega\omega_*\le n$,~\eqref{potential closeness} implies
  \begin{equation}\label{potential Laplacian bound}
    -\Delta_\omega(u-u^{\rm sm})\ge c|dy|_\omega^2-n.
  \end{equation}
When $e=0$, we have $u=u^{\rm sm}$, so~\eqref{potential Laplacian bound} directly gives $|dy|_\omega^2\le n/c$.

Assume now that $e>0$, and let $\nabla^{1,0}$ be the $(1,0)$ covariant derivative. Since $\Ric(\omega)=0$ and $\CC^N$ is flat, Bochner's formula gives $\Delta_\omega|dy|_\omega^2=|\nabla^{1,0}dy|_\omega^2$, and Cauchy--Schwarz gives $|\partial|dy|_\omega^2|_\omega^2\le|dy|_\omega^2|\nabla^{1,0}dy|_\omega^2$. Hence
  \begin{align}
      \Delta_\omega\log(1+|dy|_\omega^2)
        &=\frac{\Delta_\omega|dy|_\omega^2}{1+|dy|_\omega^2}
          -\frac{\bigl|\partial |dy|_\omega^2\bigr|_\omega^2}
                 {(1+|dy|_\omega^2)^2}\notag\\
        &\ge\frac{|\nabla^{1,0}dy|_\omega^2}{1+|dy|_\omega^2}
          -\frac{|dy|_\omega^2|\nabla^{1,0}dy|_\omega^2}
                 {(1+|dy|_\omega^2)^2}
         =\frac{|\nabla^{1,0}dy|_\omega^2}{(1+|dy|_\omega^2)^2}\ge0.\label{logarithmic Bochner bound}
  \end{align}

Set $v:=\frac{u-u^{\rm sm}+(n+1)e}{ce}$. By~\eqref{potential closeness} and~\eqref{potential Laplacian bound}, we have
  \begin{equation}\label{trace barrier}
    \frac nc\le v\le\frac{n+2}{c},\qquad
    (1-e\Delta_\omega)v\ge |dy|_\omega^2.
  \end{equation}
Applying $\log a\le a-1$ with $a=(1+|dy|_\omega^2)/(1+v)$ and using~\eqref{trace barrier} yields
  \[
    \log(1+|dy|_\omega^2)
      \le\log(1+v)+\frac{|dy|_\omega^2-v}{1+v}
      \le(1-e\Delta_\omega)\log(1+v).
  \]
Choose $\kappa>0$ small enough that $\kappa+2b_+\kappa^2\le\frac{c}{2(n+2)}$, and define the barrier function
  \[
    \Phi=\sqrt{\frac{cv}{n}}\,
      \exp\!\left(\frac{\kappa(|y|^2-b_+)}{\sqrt e}\right).
  \]
On $\partial U_{b_+}$, we have $|y|^2=b_+$ and $cv\ge n$, so $\Phi\ge1$. In $U_{b_+}$, a direct calculation using $ce\Delta_\omega v\le n-c|dy|_\omega^2$ and $\kappa\sqrt e+2b_+\kappa^2\le c/[2(n+2)]\le1/(2v)$ gives
  \begin{align*}
    \frac{\Delta_\omega\Phi}{\Phi}
      &=\frac{\Delta_\omega v}{2v}
        +\frac{\kappa |dy|_\omega^2}{\sqrt e}
        +\frac{2\kappa^2}{e}\bigl|\partial |y|^2\bigr|_\omega^2
        -\left|\frac{\partial v}{2v}
           -\frac{\kappa\partial |y|^2}{\sqrt e}\right|_\omega^2\\
      &\le\frac{n}{2cev}
        +\frac{|dy|_\omega^2}{e}
         \left(\kappa\sqrt e+2b_+\kappa^2-\frac1{2v}\right)
        \le\frac1{2e},
  \end{align*}
so $(1-e\Delta_\omega)\Phi\ge0$. Together with~\eqref{logarithmic Bochner bound}, this gives
  \[
    (1-e\Delta_\omega)\left[
       \log(1+|dy|_\omega^2)-\log(1+v)
       -\Phi\sup_{\partial U_{b_+}}\log(1+|dy|_\omega^2)
    \right]\le0.
  \]
Since the expression in brackets is nonpositive on $\partial U_{b_+}$, the maximum principle implies that it is nonpositive on all of $U_{b_+}$. Using the upper bound on $v$ on $\{|y|^2\le b_-\}$, we conclude that
  \begin{equation}
    \log(1+|dy|_\omega^2)\le\log\!\left(1+\frac{n+2}{c}\right)
    +\sqrt{\frac{n+2}{n}}\,
      e^{-\kappa(b_+-b_-)/\sqrt e}
      \sup_{\partial U_{b_+}}\log(1+|dy|_\omega^2).
  \end{equation}
\end{proof}

\subsection{Convergence for the rescaled metrics}
We now combine the uniform $C^0$ estimate, stability estimate, and Schwarz estimate above to obtain a family of Ricci-flat metrics on expanding domains of $X$ whose rescalings converge to the cone potential and satisfy uniform Schwarz bounds.

\begin{proposition}\label{affine comparison metrics}
There exists a choice $\delta(R)\downarrow0$, independent of $A_R$, with the following properties. Writing $y=A_RF_R$ and setting
 \[
 u_{R,A_R}=b_0P(y)+v_{R,A_R,\delta(R)}|_X,\qquad
 \omega_{R,A_R}=R^{-2}\omega_*+\ddc u_{R,A_R},
 \]
on $\{x\in X:|y(x)|<2L_0\}$ we have $\omega_{R,A_R}>0$ and $\omega_{R,A_R}^n=R^{-2n}\mu_X$. As $R\to\infty$, uniformly over all $A_R$ satisfying~\eqref{admissible matrices},
 \begin{equation}\label{potential convergence}
  \sup_{\{|y|\le2L_0\}} |u_{R,A_R}-r(y)^2/2|
          \longrightarrow0.
 \end{equation}
Moreover, for every fixed $0<L<2L_0$, there is a constant $C_L$ independent of $R$ and $A_R$ such that
 \begin{equation}\label{affine trace bound}
  \sup_{\{|y|\le L\}} \tr_{\omega_{R,A_R}}\ddc|y|^2
          \le C_L,
 \end{equation}
where $r$ is the fixed continuous ambient extension of the cone radius.
\end{proposition}
\begin{proof}
We first bound the trace for a fixed $\delta>0$. By~\eqref{projective reference curvature} and~\eqref{source mass correction}, on $Y^{\rm reg}$ we have
\[
 \Ric(\omega_{j,\delta})
 =\Ric(f_j^*\mu_j^{\rm ref})-\ddc\log(G_{j,\delta}\circ f_j)
 \ge-C(1+\delta^{-k_*})\chi_j.
\]
On $\overline B_{2L_0}$, the fixed positive form $\theta=\ddc P$ satisfies $\theta\ge c_{2L_0}\ddc|z|^2$. Pulling back by $y_j$, on $\{|y_j|\le2L_0\}$ we get $\chi_j|_X=\ddc(P\circ y_j)$ and $\ddc|y_j|^2\le c_{2L_0}^{-1}\chi_j$. Since $\osc_Yv_{j,\delta}\le C$, Lemma~\ref{Schwarz estimate} with $\lambda\le C(1+\delta^{-k_*})$ gives
\[
 \sup_{\{|y_j|\le2L_0\}}\tr_{\omega_{j,\delta}}\ddc|y_j|^2
 \le C(1+\delta^{-k_*})\exp\!\bigl(C(1+\delta^{-k_*})\bigr).
\]

Next, we choose $\delta(R)$ uniformly in $A_R$. Take $C,\gamma$ from~\eqref{central stability bound}, choose $0<\delta_*<c_1/2$ small enough for Lemma~\ref{density approximation} and $(C+3)\delta_*^\gamma\le1$, and set $\delta_k=2^{-k}\delta_*$ for $k\ge1$. By Lemma~\ref{smooth cone approximation}, for each $k$ there is a smooth function $u_k^{\rm sm}$ on an ambient neighborhood of $\cC\cap\overline B_{2L_0}$ satisfying
\[
 \ddc u_k^{\rm sm}\ge c\,\ddc|z|^2,\qquad
 \sup_{\cC\cap\overline B_{2L_0}}|u_k^{\rm sm}-r^2/2|\le\delta_k^\gamma,
\]
with $c>0$ independent of $k$.

Fix $k$. For any admissible sequence with $R_j\to\infty$ and points $x_j$ satisfying $|y_j(x_j)|\le2L_0$, Proposition~\ref{affine density convergence}\textup{(ii)} gives a subsequence with $y_j(x_j)\to z\in\cC\cap\overline B_{2L_0}$. By Proposition~\ref{compact potential convergence},~\eqref{central stability bound}, and $b_0P+v_0=r^2/2$, we have
\begin{align*}
 b_0P(y_j(x_j))+v_{j,\delta_k}(x_j)
 &\longrightarrow b_0P(z)+v_{0,\delta_k}(z),\\
 |b_0P(z)+v_{0,\delta_k}(z)-u_k^{\rm sm}(z)|
 +|u_k^{\rm sm}(z)-r(z)^2/2|
 &\le(C+2)\delta_k^\gamma.
\end{align*}
Since this holds for every admissible sequence, we can find thresholds $R_k\to\infty$, independent of $A_R$, such that whenever $(R,A_R)$ is admissible with $R\ge R_k$, the set $y(X)\cap\overline B_{2L_0}$ lies in the domain of $u_k^{\rm sm}$ and
\[
 \sup_{\{|y|\le2L_0\}}
 \left(|b_0P(y)+v_{R,A_R,\delta_k}-u_k^{\rm sm}(y)|
       +|u_k^{\rm sm}(y)-r(y)^2/2|\right)
 \le(C+3)\delta_k^\gamma.
\]
Increasing the thresholds so that $R_{k+1}\ge R_k+1$ and all fixed-$\delta_k$ estimates above hold for $R\ge R_k$, we set
\[
 \delta(R)=\delta_k\qquad\text{for }R_k\le R<R_{k+1}.
\]
Then~\eqref{potential convergence} holds. Because $G_{j,\delta}=W=1$ on $B_{2L_0}$, equations~\eqref{source MA} and~\eqref{marked canonical measure} give $\omega_{R,A_R}^n=R^{-2n}\mu_X$ off the exceptional locus, and hence everywhere on $\{|y|<2L_0\}$ by smoothness.

Finally, we improve the trace bound on each inner ball $\{|y|\le L\}$ with $0<L<2L_0$. For $R_k\le R<R_{k+1}$, choose a regular value $b_+$ of $|y|^2$ with $\frac12(L^2+4L_0^2)<b_+<4L_0^2$, so that $U_{b_+}=\{|y|^2<b_+\}\Subset X$ has smooth boundary. From above, we have $\ddc(u_k^{\rm sm}\circ y)\ge c\,\ddc|y|^2$, $\|u_{R,A_R}-u_k^{\rm sm}\circ y\|_{L^\infty(U_{b_+})}\le(C+3)\delta_k^\gamma\le1$, and
\[
 \sup_{\partial U_{b_+}}\log\bigl(1+\tr_{\omega_{R,A_R}}\ddc|y|^2\bigr)
 \le C(1+\delta_k^{-k_*}).
\]
Applying Lemma~\ref{trace propagation} to $\omega_{R,A_R}$ with $u^{\rm sm}=u_k^{\rm sm}\circ y$, $b_-=L^2$, and $e=(C+3)\delta_k^\gamma$ (noting that $b_+\le4L_0^2$ and $b_+-L^2\ge(4L_0^2-L^2)/2$, so the constants are uniform in $R,A_R,k$), we obtain
\[
 \sup_{\{|y|\le L\}}\log\bigl(1+\tr_{\omega_{R,A_R}}\ddc|y|^2\bigr)
 \le C+C(1+\delta_k^{-k_*})e^{-c_L\delta_k^{-\gamma/2}}
 \le C_L.
\]
Exponentiating gives~\eqref{affine trace bound}.
\end{proof}

\section{Harmonic corrections and finite iteration}\label{harmonic iteration}
We now look for a sequence of admissible pairs $(R,A_R)$ with $R\to\infty$ such that the unrescaled metrics $R^2\omega_{R,A_R}$ have a smooth subsequential limit on $X$. While Proposition~\ref{affine comparison metrics} controls the rescaled potentials and affine traces, its $o(1)$ potential error becomes $R^2o(1)$ after undoing the rescaling, and any fixed compact set $E\Subset X$ satisfies $F_R(E)\to\{O\}$. Consequently, estimates on regular regions of $\cC$ do not directly give uniform bounds on $E$. The main task of this section is to establish, for each compact $E\Subset X$,
\[
 C_E^{-1}\omega_*\le R^2\omega_{R,A_R}\le C_E\omega_*
 \quad\text{on }E,
\]
with $C_E$ independent of $R$ along the chosen sequence. The harmonic correction method is motivated by Chiu--Sz\'ekelyhidi~\cite{CS23}.

\subsection{The finite iteration}\label{iteration procedure}
We first state the estimate for a single scale change and set up the finite iteration; the proof of the one-step-iteration estimate is given in Section~\ref{iteration estimate proof}.

Choose an admissible pair $(R_0,A_0)$ and use Proposition~\ref{affine comparison metrics} to set
\begin{gather*}
 \widehat u=R_0^2u_{R_0,A_0},\qquad
 \widehat\omega=\omega_*+\ddc\widehat u=R_0^2\omega_{R_0,A_0},\\
 \widehat\omega^n=\mu_X\quad\text{on }\{|A_0F_{R_0}|<2L_0\}.
\end{gather*}
We keep $\widehat\omega$ fixed. To compare $\widehat\omega$ at another admissible pair $(R,A)$, we put
\[
 y=AF_R,\qquad \mu_R=R^{-2n}\mu_X,\qquad
 B_b(R,A)=\{x\in X:r(AF_R(x))<b\},
\]
and assume that $B_3(R,A)$ lies in the domain of $\widehat\omega$. Given a real pluriharmonic function $H$ on $X$, we define
\[
 h=R^{-2}(\widehat u-H)-u_{R,A}.
\]
Because $\ddc H=0$ and $\omega_{R,A}=R^{-2}\omega_*+\ddc u_{R,A}$, we have
\[
 \ddc h=R^{-2}\widehat\omega-\omega_{R,A},\qquad
 (R^{-2}\widehat\omega)^n=\omega_{R,A}^n=\mu_R.
\]

For a homogeneous harmonic function $w$ of degree $\gamma$ on $\cC$ and $0<\theta<1$, we have $\theta^{-2}w\circ\Lambda_\theta=\theta^{\gamma-2}w$, so only terms of degree strictly greater than $2$ shrink under rescaling. We therefore subtract the harmonic modes of degree at most $2$ before replacing $R$ by $\theta R$.

Choose weighted homogeneous polynomials in $\CC[z_1,\ldots,z_N]$ whose restrictions to $\cC$ are the $q_\ell^{\rm hol}$ of Proposition~\ref{harmonic decomposition}, keeping the same notation. The harmonic functions of degree at most $2$ on $\cC$ have the form $\Re p+h_Z$, where
\[
 p=\sum_\ell c_\ell q_\ell^{\rm hol}\quad (c_\ell\in\RR),\qquad
 h_Z(z)=\left.\frac{d}{dt}\right|_{t=0}\frac{r(e^{tZ}z)^2}{2}\quad (Z\in\mathfrak p),
\]
and the $\Re q_\ell^{\rm hol}$ form a basis of the pluriharmonic summand. By Lemma~\ref{potential variation}, each $h_Z$ is continuous on $\cC$; we choose continuous ambient extensions for a real basis of $\mathfrak p$ and extend linearly in $Z$, denoting the result by $\widetilde h_Z$.

Fix a continuous nonnegative weight $\zeta(r^2/2)$ supported in $\{r<1\}$ and positive on an open annulus. We choose $(Z,p)$ to minimize
\[
 \int_{B_1(R,A)}\zeta(r(y)^2/2)
       \big|h-\widetilde h_Z(y)-\Re p(y)\big|^2\,d\mu_R.
\]
Differentiating at $t=0$ along $Z+tW$ ($W\in\mathfrak p$) and $p+tq_\ell^{\rm hol}$ ($t\in\RR$) gives the Euler--Lagrange equations
\begin{align}
 \int_{B_1(R,A)}\zeta(r(y)^2/2)
   \bigl(h-\widetilde h_Z(y)-\Re p(y)\bigr)
   \widetilde h_W(y)\,d\mu_R&=0,\notag\\
 \int_{B_1(R,A)}\zeta(r(y)^2/2)
   \bigl(h-\widetilde h_Z(y)-\Re p(y)\bigr)
   \Re q_\ell^{\rm hol}(y)\,d\mu_R&=0.\label{moment equations}
\end{align}
We then update the scale, automorphism, and pluriharmonic correction by setting
\begin{equation}\label{iteration update}
 R'=\theta R,\qquad A'=e^ZA,\qquad
 H'=H+R^2\Re p(y).
\end{equation}
Since $p\in\CC[z_1,\ldots,z_N]$, the composition $p(y)=p\circ A\circ F_R$ is holomorphic on $X$ even when $AF_R(X)\not\subset\cC$, so $\ddc H'=0$. The updated potential difference is
\[
 h'=R'^{-2}(\widehat u-H')-u_{R',A'},
\]
which compares the same fixed metric $\widehat\omega$ with the comparison metric at $(R',A')$.

Fix $0<a_0<a_1<a_2<2L_0$ with $\{r\le3\}\Subset B_{a_0}$. The next proposition applies to any $\widehat\omega=\omega_*+\ddc\widehat u>0$ with $\widehat\omega^n=\mu_X$ on $\{|y|<a_2\}$, with $H,h$ and the update defined above.

\begin{proposition}\label{one scale change}
There exist constants $C_{\mathrm{tr}},R_*>0$, $0<\theta,q<1$, $e_*>0$, and a nonincreasing function $\eta:[R_*,\infty)\to[0,\infty)$, all independent of the admissible pairs, such that $\eta(t)\to0$ as $t\to\infty$ and $\eta(R_*)/(1-q)<e_*$. Let $(R,A)$ be admissible with $R'=\theta R\ge R_*$, and assume
\[
 \|h\|_{L^2(B_2(R,A),\mu_R)}\le e_*,\qquad
 \sup_{|y|<a_0}\log(1+\tr_{R^{-2}\widehat\omega}\ddc|y|^2)\le C_{\mathrm{tr}}.
\]
Then:
\begin{enumerate}
 \item The minimizing pair $(Z,p)$ is unique, and
 \[
  \|Z\|+\sum_\ell|c_\ell|+\sup_{B_{3/2}(R,A)}|h|
  \le C(C_{\mathrm{tr}})\|h\|_{L^2(B_2(R,A),\mu_R)}.
 \]
 \item For a fixed $R$, the minimizers depend continuously on $(A,h)$: if $A_j\to A$ and $h_j\to h$ locally uniformly, then $(Z_j,p_j)\to(Z,p)$, where convergence of polynomials is coefficientwise.
 \item If the updated pair $(R',A')$ in~\eqref{iteration update} is admissible, then
 \begin{gather*}
  \{|A'F_{R'}|<a_2\}\subset B_1(R,A),\\
  \|h'\|_{L^2(B_2(R',A'),\mu_{R'})}
  \le q\|h\|_{L^2(B_2(R,A),\mu_R)}+\eta(R'),\\
  \sup_{|A'F_{R'}|<a_0}\log(1+\tr_{R'^{-2}\widehat\omega}\ddc|A'F_{R'}|^2)<C_{\mathrm{tr}}.
 \end{gather*}
\end{enumerate}
\end{proposition}

Here the contraction factor $q<1$ comes from the decay of harmonic modes of degree greater than $2$, while $\eta(R')$ bounds the discrepancy between the comparison potentials at the two scales uniformly over all admissible pairs.

Now fix an integer $k\ge1$ for the number of iteration steps, and start from
\[
 R_0=R_*\theta^{-k},\qquad A_0=e^a\quad (a\in\mathfrak p),
 \qquad H_0=0,
\]
with $(R_0,A_0)$ admissible. Given $(R_j,A_j,H_j)$, we write
\begin{gather*}
 y_j=A_jF_{R_j},\qquad
 h_j=R_j^{-2}(\widehat u-H_j)-u_{R_j,A_j},\\
 \|h_j\|_2^2=\int_{B_2(R_j,A_j)}|h_j|^2\,d\mu_{R_j},
\end{gather*}
choose $(Z_j,p_j)$ by the minimization above, and apply
\[
 R_{j+1}=\theta R_j,\qquad A_{j+1}=e^{Z_j}A_j,\qquad
 H_{j+1}=H_j+R_j^2\Re p_j(y_j)
\]
for $j=0,\ldots,k-1$, \textbf{provided the resulting pairs remain admissible}. Thus $R_j=R_*\theta^{j-k}$, and the iteration stops at $R_k=R_*$.

At $j=0$ we have $h_0=0$, so $Z_0=p_0=0$, $A_1=A_0$, $H_1=0$, and $h_1=\theta^{-2}u_{R_0,A_0}-u_{\theta R_0,A_0}$, which measures the difference between the comparison potentials at the first two scales. The initial trace bound is given by~\eqref{affine trace bound} for $R_0^{-2}\widehat\omega=\omega_{R_0,A_0}$. By Proposition~\ref{one scale change}, the logarithmic trace remains bounded by $C_{\mathrm{tr}}$, and for every $j=1,\ldots,k$,
\begin{equation}\label{iterated error bound}
 \|h_j\|_2\le\sum_{i=1}^j q^{j-i}\eta(R_i)
 \le\frac{\eta(R_j)}{1-q}\le\frac{\eta(R_*)}{1-q}<e_*,
\end{equation}
since $R_i\ge R_j\ge R_*$ for $i\le j$ and $\eta$ is nonincreasing. In particular, the bounds at the final scale $R_k=R_*$ are independent of $k$ and $A_0$.

\subsection{Initial coordinates and smooth compactness}
In this subsection, we choose the initial automorphism $A_0$ so that all pairs in the $k$-step iteration remain admissible and the final matrix $A_k$ is unitary, which gives uniform bounds on fixed compact subsets of $X$.

Let $d_{\min}=\min_i d_i$, and let $C$ be the constant in $\|Z\|\le C\|h\|_2$ from Proposition~\ref{one scale change}\textup{(i)}. We choose $\delta>0$ and $R_*\ge1$, independently of $k$, such that
\[
 0<\delta<\min(\sigma,d_{\min})\log(1/\theta),\qquad
 \frac{C\eta(R_*)}{1-q}\le\delta,\qquad
 1+2e^{1+2\delta}\le C_*R_*^\sigma.
\]
For $A\in\cG$, we write $x(A)=\frac12\log(A^*A)\in\mathfrak p$ as in Lemma~\ref{polar decomposition}, so that $\max\{\|A\|,\|A^{-1}\|\}=e^{\|x(A)\|}$. Throughout this subsection, $R_j=R_*\theta^{j-k}$.

The next lemma gives a sufficient condition for one further step to remain admissible.

\begin{lemma}\label{next admissible pair}
Let $k\ge1$ and $0\le j<k$ be integers. Suppose the iteration in Section~\ref{iteration procedure} has reached $(R_j,A_j,H_j,h_j)$, with $(R_i,A_i)$ admissible for every $0\le i\le j$. If
\[
 \|x(A_j)\|\le(k-j)\delta+1,
\]
then $(R_{j+1},A_{j+1})$ is admissible,
\[
 \|Z_j\|\le\delta,\qquad
 \|x(A_{j+1})-x(A_j)\|\le\delta,
\]
and $h_{j+1}$ satisfies the bounds in Proposition~\ref{one scale change}\textup{(iii)}.
\end{lemma}
\begin{proof}
By~\eqref{iterated error bound} and our choice of $R_*$, we have
\[
 \|Z_j\|\le C\|h_j\|_2\le\frac{C\eta(R_*)}{1-q}\le\delta.
\]
Since $Z_j$ is Hermitian,
\[
 e^{-2\|Z_j\|}A_j^*A_j
 \le A_j^*e^{2Z_j}A_j
 \le e^{2\|Z_j\|}A_j^*A_j,
\]
so by operator monotonicity of the logarithm, $\|x(A_{j+1})-x(A_j)\|\le\|Z_j\|\le\delta$. Therefore
\begin{align*}
 1+\|A_{j+1}\|+\|A_{j+1}^{-1}\|
 &\le1+2e^{(k-j+1)\delta+1}\\
 &\le(1+2e^{1+2\delta})e^{(k-j-1)\delta}\\
 &\le C_*R_*^\sigma\theta^{\sigma(j+1-k)}
 =C_*R_{j+1}^\sigma.
\end{align*}
Since $A_{j+1}=e^{Z_j}A_j\in\cG$ and $R_{j+1}\ge R_*$, Proposition~\ref{one scale change}\textup{(iii)} applies.
\end{proof}

To apply Lemma~\ref{next admissible pair} at every step $0\le j<k$, we choose the initial matrix $A_0$ via Brouwer's fixed-point theorem.

\begin{lemma}\label{initial matrix}
For every integer $k\ge1$, there exists $a\in\mathfrak p$ such that the iteration starting from
\[
 R_0=R_*\theta^{-k},\qquad A_0=e^a,\qquad H_0=0
\]
has admissible pairs $(R_j,A_j)$ for all $0\le j\le k$, with $A_k^*A_k=I$ and
\[
 \|x(A_j)\|\le(k-j)\delta,\qquad
 \max\{\|A_j\|,\|A_j^{-1}\|\}\le e^{(k-j)\delta}
\]
for every $0\le j\le k$.
\end{lemma}
\begin{proof}
Set $\cB=\{a\in\mathfrak p:\|a\|\le k\delta+1\}$. For every $a\in\cB$, the initial pair $(R_0,e^a)$ is admissible because
\[
 1+\|e^a\|+\|e^{-a}\|
 \le1+2e^{k\delta+1}
 \le C_*R_*^\sigma\theta^{-k\sigma}=C_*R_0^\sigma.
\]
We also have $h_0=0$, and the initial trace bound holds by~\eqref{affine trace bound}.

For a fixed $R$, the comparison equations lie in the same cohomology class, so applying~\cite[Theorem~C]{GZ12} on a fixed resolution of $Y$ gives
\begin{equation}
 A_i\to A\quad\Longrightarrow\quad
 \sup_X|u_{R,A_i}-u_{R,A}|\longrightarrow0.
\end{equation}
Hence $\widehat u=R_0^2u_{R_0,e^a}$ varies continuously with $a$ in the topology of locally uniform convergence on $X$. By induction, if $A_j$ and $H_j$ are continuous in $a$, then so is $h_j=R_j^{-2}(\widehat u-H_j)-u_{R_j,A_j}$, and by Proposition~\ref{one scale change}\textup{(ii)}, $Z_j$ and the coefficients of $p_j$ are continuous as well, which makes $A_{j+1}=e^{Z_j}A_j$ and $H_{j+1}=H_j+R_j^2\Re p_j(A_jF_{R_j})$ continuous.

We initialize $x_0(a):=x(A_0)=a$ and $\cE_0=\cB$. Suppose inductively that we have constructed $x_j\in C^0(\cB,\mathfrak p)$ and a closed set $\cE_j\subset\cB$ such that, for every $a\in\cE_j$, the objects $R_i,A_i,H_i,h_i$ are defined and admissible for $0\le i\le j$, with
\[
 x_j(a)=x(A_j(a)),\qquad \|x_j(a)\|\le(k-j)\delta+1.
\]
By Lemma~\ref{next admissible pair}, the next update is well-defined on $\cE_j$, and the continuous increment $a\mapsto x(A_{j+1}(a))-x(A_j(a))$ has norm at most $\delta$. Using the Tietze extension theorem on coordinates, projecting radially onto the closed $\delta$-ball in $\mathfrak p$, and adding the result to $x_j$, we obtain $x_{j+1}\in C^0(\cB,\mathfrak p)$ satisfying
\[
 \sup_{a\in\cB}\|x_{j+1}(a)-x_j(a)\|\le\delta,\qquad
 x_{j+1}(a)=x(A_{j+1}(a))\quad\text{for every }a\in\cE_j.
\]
Setting $\cE_{j+1}=\{a\in\cE_j:\|x_{j+1}(a)\|\le(k-j-1)\delta+1\}$ completes the induction step.

For every $a\in\cB$, we have
\[
 \|a-x_k(a)\|\le\sum_{j=0}^{k-1}\|x_{j+1}(a)-x_j(a)\|\le k\delta,
\]
so $a\mapsto a-x_k(a)$ maps $\cB$ continuously into itself. By Brouwer's fixed-point theorem, there is $a\in\cB$ with $x_k(a)=0$. For this $a$ and every $0\le j\le k$, we get
\[
 \|x_j(a)\|
 \le\sum_{i=j}^{k-1}\|x_{i+1}(a)-x_i(a)\|
 \le(k-j)\delta.
\]
By induction on $j$, we have $a\in\cE_j$ for all $j$, so all pairs $(R_j,A_j)$ are admissible, $x_j(a)=x(A_j(a))$, and $x(A_k)=0$ (meaning $A_k^*A_k=I$). The matrix bounds follow from the polar decomposition.
\end{proof}

For each $k\ge1$, we take the initial matrix from Lemma~\ref{initial matrix}, denote the resulting sequence by $A_j^{(k)},H_j^{(k)}$, and set
\begin{gather*}
 U_k=(A_0^{(k)}F_{R_0})^{-1}(B_{2L_0}),\qquad
 \widehat u_k=R_0^2u_{R_0,A_0^{(k)}},\\
 \widehat\omega_k=\omega_*+\ddc\widehat u_k
 =R_0^2\omega_{R_0,A_0^{(k)}}\quad\text{on }U_k.
\end{gather*}

\begin{lemma}\label{smooth compactness}
For every compact $E\Subset X$, there is $C_E>0$ such that for all sufficiently large $k$,
\[
 E\subset U_k,\qquad
 C_E^{-1}\omega_*\le\widehat\omega_k\le C_E\omega_*
 \quad\text{on }E.
\]
In particular, a subsequence of $\widehat\omega_k$ converges smoothly on compact subsets of $X$ to a K\"ahler form $\omega$ satisfying $\omega^n=\mu_X$.
\end{lemma}
\begin{proof}
Choose $b>0$ so that $F_1(E)\subset B_b$. For an integer $l\ge0$ and $k\ge l$, set $j=k-l$. By Lemma~\ref{initial matrix}, we have
\begin{gather*}
 R_j=R_*\theta^{-l},\qquad
 \|(A_j^{(k)})^{\pm1}\|\le e^{l\delta},\\
 \sup_{F_1^{-1}(\overline B_b)}|A_j^{(k)}F_{R_j}|
 \le bR_*^{-d_{\min}}(e^\delta\theta^{d_{\min}})^l.
\end{gather*}
Because $e^\delta\theta^{d_{\min}}<1$, we can fix $l=l(E)$ large enough that
\[
 F_1^{-1}(\overline B_b)
 \subset B_{3/2}(R_j,A_j^{(k)})
 \cap\{|A_j^{(k)}F_{R_j}|<a_0\}\subset U_k
\]
for all $k\ge l$, where the second inclusion follows from Proposition~\ref{one scale change}\textup{(iii)}. Now $R=R_j$ is fixed as $k\to\infty$. By~\eqref{potential convergence} and Proposition~\ref{one scale change}, the functions $\widehat u_k-H_j^{(k)}=R^2(u_{R,A_j^{(k)}}+h_j)$ have uniformly bounded oscillation on $F_1^{-1}(B_b)$. Putting $y=A_j^{(k)}F_R$, the relation $F_1=\Lambda_R(A_j^{(k)})^{-1}y$ and the uniform trace bound give
\[
 \sup_{F_1^{-1}(B_b)}
 \tr_{\widehat\omega_k}\ddc|F_1|^2\le C_E.
\]

Let $\zeta$ be the pullback by $F_1$ of a smooth ambient cutoff equal to $1$ near $F_1(E)$ and supported in $B_b$. Since $F_1$ is proper, $\supp\zeta\Subset U_k$. Set $t_k=\tr_{\widehat\omega_k}\omega_*$. On $F_1^{-1}(B_b)$, we have
\[
 \Delta_{\widehat\omega_k}\log t_k\ge-C_0t_k,\qquad
 \Delta_{\widehat\omega_k}(\widehat u_k-H_j^{(k)})=n-t_k,\qquad
 |\Delta_{\widehat\omega_k}\zeta|
   +|\partial\zeta|_{\widehat\omega_k}^2\le C_E.
\]
Fix $C_1>C_0+1$. At a positive maximum of $\zeta^2t_ke^{-C_1(\widehat u_k-H_j^{(k)})}$, the maximum principle gives
\[
 0\ge(C_1-C_0)t_k-C_1n-C_E(\zeta^{-1}+\zeta^{-2}).
\]
Multiplying by $\zeta^2$ and using the oscillation bound on $\widehat u_k-H_j^{(k)}$ gives $\sup_Et_k\le C_E$. Since $\widehat\omega_k^n=\mu_X$, the product of the eigenvalues of $\widehat\omega_k$ relative to $\omega_*$ is $\mu_X/\omega_*^n$, so the bound on $t_k$ controls both the eigenvalues and their inverses on $E$. Evans--Krylov theory and elliptic bootstrapping then give uniform bounds on all derivatives on compact sets, so a diagonal subsequence converges smoothly on compact subsets of $X$ to a K\"ahler form $\omega$ with $\omega^n=\mu_X$.
\end{proof}

\subsection{Proof of the iteration estimate}\label{iteration estimate proof}
We now prove Proposition~\ref{one scale change}. Let $(R_j,A_j)$ be an admissible sequence with $R_j\to\infty$, and put $y_j=A_jF_{R_j}$. The linear map $A_j\Lambda_{1/R_j}$ identifies $X'$ with $Y_j=y_j(X)$, and by Lemma~\ref{canonical descent},
\[
 y_j:y_j^{-1}(Y_j^{\rm reg})\xrightarrow{\simeq}Y_j^{\rm reg}.
\]
For a coordinate ball $U\subset\CC^n$, let $\Phi_j:U\to Y_j^{\rm reg}$ and $\Phi_0:U\to\cC^\circ\cap B_{2L_0}$ be the graph charts from Proposition~\ref{affine density convergence}\textup{(iii)}, with $\Phi_j\to\Phi_0$ in $C^\infty_{\rm loc}(U)$. We lift these charts to $X$ by setting
\[
 \widetilde\Phi_j:=\bigl(y_j|_{y_j^{-1}(Y_j^{\rm reg})}\bigr)^{-1}\circ\Phi_j:U\to X,
 \qquad y_j\circ\widetilde\Phi_j=\Phi_j.
\]

\begin{lemma}\label{comparison limits}
\leavevmode
\begin{enumerate}
 \item On every such coordinate ball $U$,
 \[
  \widetilde\Phi_j^*\omega_{R_j,A_j}\longrightarrow\Phi_0^*\omega_{\cC}
  \quad\text{in }C^\infty_{\rm loc}(U).
 \]
 \item Writing $\Sigma=\cC\setminus\cC^\circ$ and $N_\delta=\{z:\dist_{\rm Euc}(z,\Sigma)<\delta\}$, for every fixed $L>0$ we have
 \begin{equation}\label{singular tube mass}
  \lim_{\delta\downarrow0}\limsup_{j\to\infty}
  \mu_{R_j}\bigl(y_j^{-1}(N_\delta\cap B_L)\bigr)=0.
 \end{equation}
\end{enumerate}
\end{lemma}
\begin{proof}
\emph{(i)} On a smaller graph chart, let $\lambda_i$ be the eigenvalues of $\widetilde\Phi_j^*\omega_{R_j,A_j}$ relative to the Euclidean coordinate metric. Since $y_j\circ\widetilde\Phi_j=\Phi_j$, we have $\widetilde\Phi_j^*\mu_{R_j}=\Phi_j^*\mu_j^{\rm can}$. By~\eqref{affine trace bound} and Proposition~\ref{affine density convergence}\textup{(iii)}, we obtain
\[
 \sum_i\lambda_i^{-1}\le C,\qquad
 c\le\prod_i\lambda_i\le C,\qquad
 c'I\le\widetilde\Phi_j^*\omega_{R_j,A_j}\le C'I.
\]
Since these metrics are Ricci-flat, Evans--Krylov theory and elliptic bootstrapping yield uniform higher-order bounds. To identify any smooth subsequential limit, recall $\chi_j=f_j^*\omega_{\rm FS}$. Because $[\chi_j]$ is fixed and $\widetilde\Phi_j^*\chi_j=\Phi_j^*\omega_{\rm FS}$ uniformly dominates the coordinate metric on the chart, we have
\[
 R_j^{-2}\int_Y\bar\omega_*\wedge\chi_j^{n-1}=O(R_j^{-2}),\qquad
 R_j^{-2}\widetilde\Phi_j^*\omega_*\rightharpoonup0.
\]
Combined with~\eqref{potential convergence}, which gives $u_{R_j,A_j}\circ\widetilde\Phi_j\to(r^2/2)\circ\Phi_0$, we get
\[
 \widetilde\Phi_j^*\omega_{R_j,A_j}
 =R_j^{-2}\widetilde\Phi_j^*\omega_*+\ddc(u_{R_j,A_j}\circ\widetilde\Phi_j)
 \rightharpoonup\Phi_0^*\omega_{\cC}.
\]
Thus every smooth subsequential limit equals $\Phi_0^*\omega_{\cC}$, proving~(i).

\emph{(ii)} By H\"older's inequality and Proposition~\ref{affine density convergence}\textup{(i)},
\[
 \mu_{R_j}\bigl(y_j^{-1}(N_\delta\cap B_L)\bigr)
 \le C_L\left(\int_{y_j(X)\cap N_\delta\cap B_L}\omega_{\rm Euc}^n\right)^{1-1/p_0}.
\]
For fixed $\delta>0$, since $\overline{N_\delta}\cap\overline B_L$ is compact in $B_{L+1}$, current convergence from Proposition~\ref{affine density convergence}\textup{(ii)} gives
\[
 \limsup_{j\to\infty}\int_{Y_j\cap N_\delta\cap B_L}\omega_{\rm Euc}^n
 \le\int_{\cC\cap\overline{N_\delta}\cap\overline B_L}\omega_{\rm Euc}^n.
\]
As $\delta\downarrow0$, the sets $\overline{N_\delta}\cap\overline B_L$ shrink to $\Sigma\cap\overline B_L$, which has zero $\omega_{\rm Euc}^n$-measure on $\cC$. Thus the integral on the right tends to $0$, proving~\eqref{singular tube mass}.
\end{proof}

Recall the minimizing pair $(Z,p)$ from Section~\ref{iteration procedure}, with $p=\sum_\ell c_\ell q_\ell^{\rm hol}$ and $y=AF_R$, and write $\|h\|_2=\|h\|_{L^2(B_2(R,A),\mu_R)}$.

\begin{lemma}\label{correction bounds}
For all admissible pairs with $R$ sufficiently large:
\begin{enumerate}
 \item The minimizing pair is unique for every real $h\in L^2(B_2(R,A),\mu_R)$, and
 \begin{equation}\label{linear moments}
  \|Z\|+\sum_\ell|c_\ell|\le C\|h\|_2.
 \end{equation}
 For a fixed $R$, if $A_i\to A$ and $h_i\to h$ locally uniformly on $X$, then $(Z_i,p_i)\to(Z,p)$, with coefficientwise convergence for $p_i$.
 \item Suppose $h$ is smooth and $\widehat\omega$ is a K\"ahler form on $\{|y|<a_2\}$ satisfying $\ddc h=R^{-2}\widehat\omega-\omega_{R,A}$, $(R^{-2}\widehat\omega)^n=\omega_{R,A}^n=\mu_R$, and
 \[
  \sup_{|y|<a_0}\log(1+\tr_{R^{-2}\widehat\omega}\ddc|y|^2)\le C_{\mathrm{tr}}.
 \]
 Then
 \begin{equation}\label{potential sup bound}
  \sup_{B_{3/2}(R,A)}|h|\le C(C_{\mathrm{tr}})\|h\|_2.
 \end{equation}
\end{enumerate}
\end{lemma}
\begin{proof}
\emph{(i)} Fix a real basis $(Z_a)$ of $\mathfrak p$, and let $v,w$ range over $(\widetilde h_{Z_a})_a$ and $(\Re q_\ell^{\rm hol})_\ell$. The matrix entries of the linear system~\eqref{moment equations} are
\[
 \int_{B_1(R,A)}\zeta(r(y)^2/2)v(y)w(y)\,d\mu_R.
\]
Since $v$ and $w$ are bounded on $B_{a_0}$, the integral over $y^{-1}(N_\delta)$ is bounded by $C\mu_R(y^{-1}(N_\delta\cap B_{a_0}))$, which tends to $0$ as $R\to\infty$ and then $\delta\downarrow0$ by Lemma~\ref{comparison limits}\textup{(ii)}. Away from $N_\delta$, Proposition~\ref{affine density convergence}\textup{(iii)} gives smooth convergence of the charts and densities, so every matrix entry converges as $R\to\infty$ to
\[
 \int_{\cC\cap\{r<1\}}\zeta(r^2/2)vw\,\omega_{\cC}^n.
\]
By Proposition~\ref{harmonic decomposition}\textup{(i)}, $h_Z+\Re p$ vanishes on an annulus only when $Z=0$ and all $c_\ell=0$. Since $\zeta$ is positive on an annulus, the limiting matrix is positive definite. Hence, for all admissible pairs with $R$ sufficiently large,
\[
 c\left(\|Z\|^2+\sum_\ell c_\ell^2\right)
 \le\int_{B_1(R,A)}\zeta(r(y)^2/2)
       |\widetilde h_Z(y)+\Re p(y)|^2\,d\mu_R,
\]
so the coefficient matrix of~\eqref{moment equations} is positive definite and invertible, and the minimizer is unique. Testing~\eqref{moment equations} against $\widetilde h_Z(y)+\Re p(y)$ and applying Cauchy--Schwarz yields
\[
 \int_{B_1(R,A)}\zeta(r(y)^2/2)
       |\widetilde h_Z(y)+\Re p(y)|^2\,d\mu_R
 \le\int_{B_1(R,A)}\zeta(r(y)^2/2)|h|^2\,d\mu_R
 \le C\|h\|_2^2,
\]
which together with the lower bound proves~\eqref{linear moments}.

Now fix $R$ and put $y_i=A_iF_R$. Since $A_i\to A$ and $F_R$ is proper, there is a compact set $E\Subset B_2(R,A)$ containing the supports of $\zeta(r(y_i)^2/2)$ and $\zeta(r(y)^2/2)$ for all large $i$. On $E$, $y_i\to y$ and $h_i\to h$ uniformly, and
\[
 \zeta(r(y_i)^2/2)
 \bigl(|v(y_i)w(y_i)|+|h_i v(y_i)|\bigr)
 \le C(1+|h|)\mathbf1_E\in L^1(\mu_R).
\]
By dominated convergence, both the coefficient matrices and the right-hand sides of~\eqref{moment equations} converge to those for $(A,h)$. Since the limiting matrix is positive definite, the inverses converge as well, giving $(Z_i,p_i)\to(Z,p)$.

\emph{(ii)} Since $\omega_{R,A}+\ddc h=R^{-2}\widehat\omega>0$ and $(\omega_{R,A}+\ddc h)^n=\omega_{R,A}^n=\mu_R$, the arithmetic--geometric mean inequality gives
\[
 \Delta_{\omega_{R,A}}h=\tr_{\omega_{R,A}}(R^{-2}\widehat\omega)-n\ge0,
 \qquad
 \Delta_{R^{-2}\widehat\omega}(-h)=\tr_{R^{-2}\widehat\omega}\omega_{R,A}-n\ge0.
\]
Put $h_+=\max(h,0)$, with all integrals below over $B_2(R,A)$. For $p\ge2$ and nonnegative $\chi\in C_c^\infty(B_2(R,A))$, testing $\Delta_{\omega_{R,A}}h\ge0$ against $\chi^2h_+^{p-1}$ and applying integration by parts and Young's inequality gives
\begin{align*}
 (p-1)\int\chi^2h_+^{p-2}|\partial h_+|_{\omega_{R,A}}^2\,d\mu_R
 &\le2\int\chi h_+^{p-1}|\partial h_+|_{\omega_{R,A}}|\partial\chi|_{\omega_{R,A}}\,d\mu_R\\
 &\le\frac{p-1}{2}\int\chi^2h_+^{p-2}|\partial h_+|_{\omega_{R,A}}^2\,d\mu_R
   +\frac{2}{p-1}\int h_+^p|\partial\chi|_{\omega_{R,A}}^2\,d\mu_R.
\end{align*}
Absorbing the first term on the right into the left-hand side and expanding $\partial(\chi h_+^{p/2})$, we obtain
\[
 \int|\partial(\chi h_+^{p/2})|_{\omega_{R,A}}^2\,d\mu_R
 \le\left(2+\frac{2p^2}{(p-1)^2}\right)
       \int h_+^p|\partial\chi|_{\omega_{R,A}}^2\,d\mu_R
 \le10\int h_+^p|\partial\chi|_{\omega_{R,A}}^2\,d\mu_R.
\]

Choose cutoffs $0\le\chi_j\le1$ supported in $B_2(R,A)$, equal to $1$ on $B_{3/2}(R,A)\cup\supp\chi_{j+1}$, obtained by pulling back smooth ambient cutoffs with coordinate gradients at most $C2^j$. By~\eqref{affine trace bound} and the assumed trace bound, we have
\[
 |\partial\chi_j|_{\omega_{R,A}}^2
 +|\partial\chi_j|_{R^{-2}\widehat\omega}^2
 \le C(C_{\mathrm{tr}})4^j.
\]
Setting $p_j=2(2n/(2n-1))^j$ and applying Proposition~\ref{affine Sobolev} with $q=2n$ to $\chi_jh_+^{p_j/2}$, we get
\begin{align*}
 \|h_+\|_{L^{p_{j+1}}(\supp\chi_{j+1},\mu_R)}^{p_j}
 &\le\|\chi_jh_+^{p_j/2}\|_{L^{4n/(2n-1)}(B_2(R,A),\mu_R)}^2\\
 &\le C\int|\partial(\chi_jh_+^{p_j/2})|_{\omega_{R,A}}^2\,d\mu_R
  \le C(C_{\mathrm{tr}})4^j
       \|h_+\|_{L^{p_j}(\supp\chi_j,\mu_R)}^{p_j}.
\end{align*}
Taking $p_j$th roots, iterating from $L^2$, and letting $j\to\infty$ (using $\sum_{j=0}^\infty(j+1)/p_j<\infty$) gives
\[
 \sup_{B_{3/2}(R,A)}h_+
 \le\prod_{j=0}^\infty\bigl(C(C_{\mathrm{tr}})4^j\bigr)^{1/p_j}\|h\|_2
 \le C(C_{\mathrm{tr}})\|h\|_2.
\]
Repeating the same Moser iteration for $(-h)_+$ using $\Delta_{R^{-2}\widehat\omega}(-h)\ge0$ and the metric $R^{-2}\widehat\omega$ (for which Proposition~\ref{affine Sobolev} holds with the same constant since $(R^{-2}\widehat\omega)^n=\mu_R$) proves~\eqref{potential sup bound}.
\end{proof}

Let $C_0$ be the constant in~\eqref{trace propagation bound} associated with the lower Hessian bound of Lemma~\ref{smooth cone approximation}, and fix $C_{\mathrm{tr}}>C_0+2$ strictly above the logarithmic comparison trace bound from~\eqref{affine trace bound}. For the spectral gap $\gamma>0$ in~\eqref{high mode decay}, choose $\theta>0$ small enough that
\begin{gather*}
 3\theta<1,\qquad 3^{n+2+\gamma}\theta^\gamma<\tfrac14,\\
 e^{-Z}\Lambda_\theta\overline B_{a_2}\subset\{r<1\}
 \quad\text{for every }Z\in\mathfrak p\text{ with }\|Z\|\le\tfrac12,
\end{gather*}
which is possible because all weights $d_i$ are positive and $r$ is continuous at $0$.

\begin{lemma}\label{corrected decay}
There exist $e_*>0$ and $R_*>0$, independent of the admissible pair, such that under the hypotheses of Lemma~\ref{correction bounds}\textup{(ii)}, $R\ge R_*$ and $\|h\|_2\le e_*$ imply
\begin{equation}\label{harmonic decay bound}
 \theta^{-n-2}
 \|h-\widetilde h_Z(y)-\Re p(y)\|_{L^2(\{r(e^Zy)<2\theta\},\mu_R)}
 \le\tfrac12\|h\|_2.
\end{equation}
\end{lemma}
\begin{proof}
We adapt the harmonic approximation argument in~\cite[proof of Proposition~3.5]{CS23}, using Lemma~\ref{comparison limits} and the zero-capacity cutoffs to pass across $\Sigma$. Choose $e_*$ small enough that~\eqref{linear moments} gives $\|Z\|\le1/2$, so that $\{r(e^Zy)<2\theta\}\subset B_1(R,A)$. Suppose for contradiction that~\eqref{harmonic decay bound} fails; then there exist admissible pairs $(R_j,A_j)$ with $R_j\to\infty$ and counterexamples $h_j$ with $0<\|h_j\|_2\to0$. Let $(Z_j,p_j)$ be their minimizing pairs, and set $y_j=A_jF_{R_j}$ and $w_j=h_j/\|h_j\|_2$.

By~\eqref{potential sup bound}, we have $|w_j|\le C(C_{\mathrm{tr}})$ on $B_{3/2}(R_j,A_j)$. Lemma~\ref{comparison limits}\textup{(i)} controls $\omega_{R_j,A_j}$ on fixed regular charts, and repeating the eigenvalue and derivative bounds in its proof controls $R_j^{-2}\widehat\omega_j$ uniformly as well (using the assumed trace bound and volume identity). Since $h_j\circ\widetilde\Phi_j\to0$ uniformly by~\eqref{potential sup bound}, we have
\[
 \widetilde\Phi_j^*(R_j^{-2}\widehat\omega_j)
 -\widetilde\Phi_j^*\omega_{R_j,A_j}
 =\ddc(h_j\circ\widetilde\Phi_j)\rightharpoonup0,
\]
so both sequences of forms converge smoothly to $\Phi_0^*\omega_{\cC}$. For $0\le t\le1$, the convex combinations $\omega_{R_j,A_j}+t\ddc h_j=(1-t)\omega_{R_j,A_j}+tR_j^{-2}\widehat\omega_j$ are positive. Differentiating $\log[(\omega_{R_j,A_j}+t\ddc h_j)^n/\omega_{R_j,A_j}^n]$ in $t$, integrating from $0$ to $1$, and dividing by $\|h_j\|_2$ gives
\[
 \int_0^1\Delta_{(1-t)\omega_{R_j,A_j}+tR_j^{-2}\widehat\omega_j}w_j\,dt
 =\frac{1}{\|h_j\|_2}\log\frac{(R_j^{-2}\widehat\omega_j)^n}{\omega_{R_j,A_j}^n}=0.
\]
On each fixed regular chart $\Phi_0:U\to\cC^\circ\cap\{r<3/2\}$, this averaged operator is uniformly elliptic with uniformly bounded smooth coefficients. By interior Schauder estimates and~\eqref{potential sup bound}, for any $U'\Subset U$ we have
\[
 \|w_j\circ\widetilde\Phi_j\|_{C^k(U')}
 \le C_{k,U',U}\|w_j\circ\widetilde\Phi_j\|_{L^\infty(U)}
 \le C_{k,U',U}(C_{\mathrm{tr}}).
\]
Passing to a diagonal subsequence, $w_j\circ\widetilde\Phi_j\to w\circ\Phi_0$ smoothly on smaller charts. Because the averaged operators converge smoothly to $\Delta_{\Phi_0^*\omega_{\cC}}$, we obtain $\Delta_{\omega_{\cC}}w=0$ on $\cC^\circ\cap\{r<3/2\}$. Moreover, for each fixed $0<b<3/2$, the integral of $|w_j|^2$ over $B_b(R_j,A_j)\cap y_j^{-1}(N_\delta)$ is bounded by $C(C_{\mathrm{tr}})^2\mu_{R_j}(y_j^{-1}(N_\delta\cap B_{a_0}))$. Combining regular-chart convergence off $N_\delta$ with Lemma~\ref{comparison limits}\textup{(ii)} (and noting $\omega_{\cC}^n(\cC\cap\{r=b\})=0$), we obtain
\begin{gather*}
 \lim_{j\to\infty}\|w_j\|_{L^2(B_b(R_j,A_j),\mu_{R_j})}
 =\|w\|_{L^2(\cC\cap\{r<b\},\omega_{\cC}^n)},\\
 \|w\|_{L^\infty(\cC\cap\{r<3/2\})}\le C(C_{\mathrm{tr}}),\qquad
 \|w\|_{L^2(\cC\cap\{r<1\},\omega_{\cC}^n)}\le1.
\end{gather*}

We next verify that $w$ is weakly harmonic across $\Sigma$ and identify the limit of the corrections. Take the cutoffs $\eta_m$ from Lemma~\ref{singular cutoffs}\textup{(i)} on $B_{a_0}$ and a smooth radial cutoff $0\le\varphi\le1$ with $\supp_{\cC}\varphi\Subset\cC\cap\{r<3/2\}$, using $\omega_{\cC}$ and $\omega_{\cC}^n$ on $\cC^\circ\cap\{r<3/2\}$ for all norms below. Testing $\Delta_{\omega_{\cC}}w=0$ against $(\eta_m\varphi)^2w$, integrating by parts, and applying Cauchy--Schwarz gives
\[
 \|\eta_m\varphi\,\partial w\|_2^2
 \le2\|w\|_\infty\|\eta_m\varphi\,\partial w\|_2
       \|\partial(\eta_m\varphi)\|_2,
\]
so $\|\eta_m\varphi\,\partial w\|_2^2\le8\|w\|_\infty^2(\|\partial\eta_m\|_2^2+\|\partial\varphi\|_2^2)$. Letting $m\to\infty$ and applying Fatou's lemma shows $\|\varphi\,\partial w\|_2<\infty$, so $w$ has finite local energy. For any smooth real $v$ compactly supported in $\cC\cap\{r<3/2\}$, testing against $\eta_m v$ yields
\[
 \left|\int\eta_m\langle\partial w,\partial v\rangle_{\omega_{\cC}}\,\omega_{\cC}^n\right|
 =\left|\int v\langle\partial w,\partial\eta_m\rangle_{\omega_{\cC}}\,\omega_{\cC}^n\right|
 \le\|v\|_\infty\|\partial w\|_{L^2(\supp v)}\|\partial\eta_m\|_2\longrightarrow0
\]
as $m\to\infty$, so $\int\langle\partial w,\partial v\rangle_{\omega_{\cC}}\,\omega_{\cC}^n=0$. By Lemma~\ref{singular cutoffs}\textup{(ii)}, $w$ is weakly harmonic across $\Sigma$.

By~\eqref{linear moments}, after passing to a subsequence we have $Z_j/\|h_j\|_2\to Z_\infty$ and $p_j/\|h_j\|_2\to p_\infty$ (coefficientwise). Dividing~\eqref{moment equations} by $\|h_j\|_2$ and passing to the limit as above, Proposition~\ref{harmonic decomposition}\textup{(i)} gives, for every $v\in\cL_{\le2}$,
\[
 \int_{\cC\cap\{r<1\}}\zeta(r^2/2)(w-h_{Z_\infty}-\Re p_\infty)v\,\omega_{\cC}^n=0.
\]
Expanding $w-h_{Z_\infty}-\Re p_\infty=\sum_i c_i r^{\gamma_i}\varphi_i(y)$ in $L^2(\cC\cap\{r<1\},\omega_{\cC}^n)$ as in Proposition~\ref{harmonic decomposition}\textup{(ii)} and testing with $v=r^{\gamma_k}\varphi_k$ for each $\gamma_k\le2$, we obtain
\[
 0=n!c_k\int_0^1\zeta(r^2/2)r^{2\gamma_k+2n-1}\,dr.
\]
Because $\zeta$ is positive on an annulus, $c_k=0$ for all $\gamma_k\le2$. Thus $w-h_{Z_\infty}-\Re p_\infty$ is $L^2$-orthogonal to $\cL_{\le2}$, which implies $h_{Z_\infty}+\Re p_\infty=w_{\le2}$. On each regular chart, we have locally uniform convergence
\[
 \frac{h_j\circ\widetilde\Phi_j-\widetilde h_{Z_j}\circ\Phi_j
       -\Re(p_j\circ\Phi_j)}{\|h_j\|_2}
 \longrightarrow(w-w_{\le2})\circ\Phi_0,
\]
with a uniform $L^\infty$ bound on $B_{3/2}(R_j,A_j)$ by~\eqref{linear moments} and~\eqref{potential sup bound}. Splitting the integral over $N_\delta$ and its complement as before gives, for every $0<b<3/2$,
\[
 \lim_{j\to\infty}
 \left\|\frac{h_j-\widetilde h_{Z_j}(y_j)-\Re p_j(y_j)}{\|h_j\|_2}\right\|_{L^2(B_b(R_j,A_j),\mu_{R_j})}
 =\|w-w_{\le2}\|_{L^2(\cC\cap\{r<b\},\omega_{\cC}^n)}.
\]

Finally, since $Z_j\to0$, we have $\{r(e^{Z_j}y_j)<2\theta\}\subset\{r(y_j)<3\theta\}$ for all large $j$. Applying the $L^2$ convergence above with $b=3\theta$ together with~\eqref{high mode decay} (at $t=3\theta$) and $\|w\|_{L^2(\cC\cap\{r<1\},\omega_{\cC}^n)}\le1$, we obtain
\begin{align*}
 &\limsup_{j\to\infty}\theta^{-n-2}
 \left\|\frac{h_j-\widetilde h_{Z_j}(y_j)-\Re p_j(y_j)}{\|h_j\|_2}\right\|_{L^2(\{r(e^{Z_j}y_j)<2\theta\},\mu_{R_j})}\\
 &\qquad\le\theta^{-n-2}\|w-w_{\le2}\|_{L^2(\cC\cap\{r<3\theta\},\omega_{\cC}^n)}
 \le3^{n+2+\gamma}\theta^\gamma<\tfrac14.
\end{align*}
However, for the counterexamples every term inside the $\limsup$ exceeds $1/2$, a contradiction.
\end{proof}

We now prove Proposition~\ref{one scale change}.

\begin{proof}[Proof of Proposition~\ref{one scale change}]
Parts~\textup{(i)} and~\textup{(ii)} follow directly from Lemma~\ref{correction bounds}. For~\textup{(iii)}, assume $(R',A')=(\theta R,e^ZA)$ is admissible and write $y'=A'F_{R'}$. Since $\|Z\|\le1/2$, we have
\[
 y'=\Lambda_{\theta^{-1}}e^Zy,\qquad
 y=e^{-Z}\Lambda_\theta y',\qquad
 \{|y'|<a_2\}\subset B_1(R,A).
\]

We first estimate $\|h'\|_{L^2(B_2(R',A'),\mu_{R'})}$. Substituting $H'=H+R^2\Re p(y)$ yields
\begin{align}
 h'&=\theta^{-2}\bigl(h-\widetilde h_Z(y)-\Re p(y)\bigr)\notag\\
   &\quad+\theta^{-2}\bigl(u_{R,A}+\widetilde h_Z(y)\bigr)-u_{R',A'}.
\end{align}
Because $\mu_{R'}=\theta^{-2n}\mu_R$ and $B_2(R',A')=\{r(e^Zy)<2\theta\}$, the first term is bounded in $L^2$ by $\frac12\|h\|_2$ via Lemma~\ref{corrected decay}. For the second term, applying~\eqref{potential Taylor bound} at a nearest cone point to $y$ and using Hausdorff convergence and uniform continuity on bounded sets gives, uniformly for $\|Z\|\le1/2$,
\[
 \left|\widetilde h_Z(y)-\frac{r(e^Zy)^2-r(y)^2}{2}\right|
 \le C\|Z\|^{3/2}+o(1).
\]
Since $r(e^Zy)^2=\theta^2r(y')^2$, combining this with the potential convergence~\eqref{potential convergence} yields
\[
 \sup_{|y'|\le a_2}
 \left|\theta^{-2}\bigl(u_{R,A}+\widetilde h_Z(y)\bigr)-u_{R',A'}\right|
 \le C_\theta\|Z\|^{3/2}+o(1),
\]
where all $o(1)$ terms are uniform over admissible pairs as $R'\to\infty$. By Proposition~\ref{affine density convergence}\textup{(i)}, the $\mu_{R'}$-mass of $B_2(R',A')$ is uniformly bounded. Letting $\eta(R')\to0$ be a nonincreasing majorant of the resulting $L^2$ errors and applying~\eqref{linear moments}, we get
\[
 \|h'\|_{L^2(B_2(R',A'),\mu_{R'})}
 \le\tfrac12\|h\|_2+C_\theta\|h\|_2^{3/2}+\eta(R').
\]
Shrinking $e_*$ so that $C_\theta e_*^{1/2}\le1/4$ and setting $q=3/4$, we obtain
\begin{equation}
 \|h'\|_{L^2(B_2(R',A'),\mu_{R'})}\le q\|h\|_2+\eta(R').
\end{equation}

Next, we preserve the trace bound. From $y'=\Lambda_{\theta^{-1}}e^Zy$ and the assumed trace bound at scale $R$, we have
\[
 \tr_{R'^{-2}\widehat\omega}\ddc|y'|^2
 \le\theta^{2-2\max_i d_i}e^{2\|Z\|}
      \tr_{R^{-2}\widehat\omega}\ddc|y|^2,
\]
so $\log(1+\tr_{R'^{-2}\widehat\omega}\ddc|y'|^2)\le C_{\mathrm{tr}}+C_\theta$ on $\{|y'|\le a_2\}$. Moreover, by~\eqref{potential sup bound}, \eqref{linear moments}, and the potential comparison above,
\[
 \sup_{|y'|\le a_2}
 \left|R'^{-2}(\widehat u-H')-\frac{r(y')^2}{2}\right|
 \le C_\theta\|h\|_2+o(1).
\]
Choose a regular value $b_1\in(a_1^2,a_2^2)$ of $|y'|^2$. On $\{|y'|^2<b_1\}$, we have $R'^{-2}\widehat\omega=R'^{-2}\omega_*+\ddc[R'^{-2}(\widehat u-H')]$ and $(R'^{-2}\widehat\omega)^n=\mu_{R'}$, and the constants in~\eqref{trace propagation bound} are uniform for $b_1\in(a_1^2,a_2^2)$ and $b_-=a_0^2$. Pick $a>0$ small enough that $C_0+Ce^{-c/\sqrt a}(C_{\mathrm{tr}}+C_\theta)<C_{\mathrm{tr}}$, and take the smooth approximation from Lemma~\ref{smooth cone approximation} with error $a/3$ on the cone. After shrinking $e_*$ and increasing $R_*$, its pullback differs from $R'^{-2}(\widehat u-H')$ by at most $a$ on $\{|y'|^2<b_1\}$, so Lemma~\ref{trace propagation} gives
\[
 \sup_{|y'|\le a_0}\log\bigl(1+\tr_{R'^{-2}\widehat\omega}\ddc|y'|^2\bigr)
 \le C_0+C e^{-c/\sqrt a}(C_{\mathrm{tr}}+C_\theta)<C_{\mathrm{tr}}.
\]
Finally, increasing $R_*$ so that $\eta(R_*)/(1-q)<e_*$ completes the proof.
\end{proof}

\section{Completeness, volume growth and convergence of distances}\label{global geometry}
Fix a locally smooth subsequential limit $\widehat\omega_k\to\omega$ on $X$ given by Lemma~\ref{smooth compactness}. In this section, we prove that $\omega$ is complete, has Euclidean volume growth, and has $(\cC,d_{\cC},O)$ as its asymptotic cone.

\subsection{Completeness and volume growth}
Since $\omega^n=\mu_X$ and $\Omega_X$ is nowhere zero, we have $\Ric(\omega)=0$. By Lemma~\ref{initial matrix}, for each $l\ge0$ we have $\|A_{k-l}^{(k)}\|+\|(A_{k-l}^{(k)})^{-1}\|\le 2e^{l\delta}$. Setting $S_l=R_*\theta^{-l}$ and passing to a diagonal subsequence, we get $A_{k-l}^{(k)}\to\bar A_l\in\cG$ for every $l\ge0$. Put $y_l=\bar A_lF_{S_l}$, which is a proper holomorphic map from $X$ to $\CC^N$. The choice $\delta<\min(\sigma,d_{\min})\log(1/\theta)$ in Section~\ref{harmonic iteration} gives
\begin{gather}
  1+\|\bar A_l\|+\|\bar A_l^{-1}\|
  \le1+2e^{l\delta}\le C_*S_l^\sigma,\notag\\
  |y_l(x)|\le R_*^{-d_{\min}}(e^\delta\theta^{d_{\min}})^l|F_1(x)|
  \longrightarrow0\label{limit markings}
\end{gather}
locally uniformly on $X$. Hence every pair $(S_l,\bar A_l)$ is admissible. We write the rescaled distances and Riemannian volumes as
\begin{equation}\label{rescaled distance and volume}
 d_l=S_l^{-1}d_{g_\omega},\qquad
 \mu_l=\frac{(S_l^{-2}\omega)^n}{n!}
       =\frac{S_l^{-2n}\mu_X}{n!},\qquad
 \mu=\frac{\omega_{\cC}^n}{n!}.
\end{equation}

Choose $0<b<b_+<a_0$ with $\overline B_{b_+}\subset\{r<3/2\}$. For each fixed $l$, passing the trace bound of Proposition~\ref{one scale change}\textup{(iii)} at scale $R_{k-l}=S_l$ to the smooth limit $\widehat\omega_k\to\omega$ gives
\begin{equation}\label{limit inner trace}
 \sup_{|y_l|\le b_+}\tr_{S_l^{-2}\omega}\ddc|y_l|^2\le C,
\end{equation}
where $B_s\subset\CC^N$ denotes the ambient Euclidean ball of radius $s$. For the Euclidean metric $g_{\rm Euc}$, the eigenvalues of $y_l^*g_{\rm Euc}$ relative to $S_l^{-2}g_\omega$ are nonnegative and bounded by their sum, so on $y_l^{-1}(B_{b_+})$ we have
\begin{equation}\label{interior coordinate bound}
 y_l^*g_{\rm Euc}
 \le |dy_l|_{S_l^{-2}g_\omega}^2S_l^{-2}g_\omega
 \le C^2S_l^{-2}g_\omega.
\end{equation}

\begin{lemma}\label{completeness}
The metric $g_\omega$ is complete.
\end{lemma}
\begin{proof}
Let $\gamma$ be any piecewise $C^1$ path joining a point in $\{|y_l|\le b\}$ to a point on $\{|y_l|=b_+\}$. By~\eqref{interior coordinate bound},
\[
 b_+-b\le L_{g_{\rm Euc}}(y_l\circ\gamma)
 \le CS_l^{-1}L_{g_\omega}(\gamma).
\]
Given any $x\in X$ and $t>0$, by~\eqref{limit markings} we can pick $l$ large enough that $|y_l(x)|<b$ and $(b_+-b)S_l/C>t$. Then
\[
 \overline B_{g_\omega}(x,t)\subset y_l^{-1}(\overline B_{b_+})\Subset X.
\]
Thus every closed metric ball in $(X,g_\omega)$ is compact, so $g_\omega$ is complete by the Hopf--Rinow theorem.
\end{proof}

Next, we prove Euclidean volume growth, adapting the argument of Guo--Phong--Song--Sturm~\cite[Proposition~9.1]{GPSS23} via the eigenvalue bound of Proposition~\ref{affine Sobolev} and Bishop--Gromov volume comparison.

\begin{lemma}\label{volume growth}
There exists $v>0$ such that for every $x\in X$ and $t>0$,
\[
 \Vol_{g_\omega}B_{g_\omega}(x,t)\ge vt^{2n}.
\]
\end{lemma}
\begin{proof}
Fix $0<a<s<b_+$ (recalling $\overline B_{b_+}\subset\{r<3/2\}$). By~\eqref{interior coordinate bound}, there is $C_s\ge1$ independent of $l$ such that $|dy_l|_{S_l^{-2}g_\omega}\le C_s$ on $y_l^{-1}(B_s)$. Put $r_0=(s-a)/(8C_s)$. By the same length-comparison argument as in Lemma~\ref{completeness}, for every $x\in X$ with $|y_l(x)|\le a$, we have
\begin{equation}\label{interior ball containment}
 \overline B_{d_l}(x,4r_0)
 \subset y_l^{-1}(\overline B_{(a+s)/2})\Subset y_l^{-1}(B_s).
\end{equation}
Fix $q>n$ and apply Proposition~\ref{affine Sobolev} to $(R,A_R)=(S_l,\bar A_l)$ and the metric $S_l^{-2}\omega$. For all sufficiently large $l$ and every nonempty open $D\Subset y_l^{-1}(B_s)$, absorbing $n!$ into $c$, we have
\begin{equation}
 \lambda_1(-\Delta_{S_l^{-2}\omega},D)\ge c\,\mu_l(D)^{-1/q}.
\end{equation}

Fix such $l$ and $x$ with $|y_l(x)|\le a$, and set $V(h)=\mu_l(B_{d_l}(x,h))$. Because $S_l^{-2}g_\omega$ is complete and Ricci-flat, Bishop--Gromov comparison gives $V(h)/V(h/2)\le2^{2n}$. For $0<h\le r_0$, using $\psi=\min\{1,(2-2d_l(x,\cdot)/h)_+\}$ in the Rayleigh quotient (approximated by $(\psi-\varepsilon)_+$ compactly supported in $B_{d_l}(x,h)$) and noting $|\partial\psi|_{S_l^{-2}\omega}^2\le2/h^2$, we obtain
\[
 cV(h)^{-1/q}
 \le\lambda_1(-\Delta_{S_l^{-2}\omega},B_{d_l}(x,h))
 \le\frac{2V(h)}{h^2V(h/2)}
 \le\frac{2^{2n+1}}{h^2}.
\]
Evaluating at $h=r_0$ and using the monotonicity of $V(h)/h^{2n}$ gives
\[
 \frac{V(h)}{h^{2n}}\ge\frac{V(r_0)}{r_0^{2n}}
 \ge r_0^{-2n}\left(\frac{cr_0^2}{2^{2n+1}}\right)^q=:v>0.
\]
Finally, for any $x\in X$ and $t>0$, by~\eqref{limit markings} we can choose $l$ large enough that $|y_l(x)|\le a$ and $t/S_l\le r_0$. Rescaling the previous inequality gives
\[
 \Vol_{g_\omega}B_{g_\omega}(x,t)
 =S_l^{2n}\mu_l(B_{d_l}(x,t/S_l))\ge vt^{2n}.
\]
\end{proof}

Applying Lemma~\ref{volume growth} at radius $S_lh$, we have for all $l\ge0$, $x\in X$, and $h>0$,
\begin{equation}\label{ball volume bound}
 \mu_l(B_{d_l}(x,h))
 =S_l^{-2n}\Vol_{g_\omega}B_{g_\omega}(x,S_lh)
 \ge vh^{2n}.
\end{equation}

\subsection{Convergence of distances}
We first pass the estimates from the finite iteration to $S_l^{-2}\omega$ on arbitrary bounded affine regions. Recall $\Sigma=\cC\setminus\cC^\circ$. Proposition~\ref{affine density convergence}\textup{(iii)} gives regular cone charts $\Phi_0:U\to\cC^\circ$ and approximating charts $\Phi_l:U\to y_l(X)^{\rm reg}$ with $\Phi_l\to\Phi_0$ smoothly; as before Lemma~\ref{comparison limits}, we lift them to $X$ by $\widetilde\Phi_l=y_l^{-1}\circ\Phi_l$.

\begin{lemma}\label{affine limit convergence}
\leavevmode
\begin{enumerate}
 \item For every fixed $L>0$, there is $C_L>0$ such that
 \[
  \sup_{|y_l|\le L}\tr_{S_l^{-2}\omega}\ddc|y_l|^2\le C_L
 \]
 for all sufficiently large $l$.
 \item On every regular chart above,
 \begin{equation}\label{chart metric convergence}
  \widetilde\Phi_l^*(S_l^{-2}\omega)\longrightarrow\Phi_0^*\omega_{\cC}
  \quad\text{in }C^\infty_{\rm loc}(U).
 \end{equation}
 \item For every $\zeta\in C_c(\CC^N)$,
 \[
  \int_X\zeta(y_l)\,d\mu_l
  \longrightarrow\int_{\cC}\zeta\,d\mu.
 \]
\end{enumerate}
\end{lemma}
\begin{proof}
\emph{(i)} Fix an integer $m\ge1$. For $k\ge l+m$ and $k-l-m\le j<k-l$, Proposition~\ref{one scale change}\textup{(i)} and~\eqref{iterated error bound} give
\[
 A_{j+1}^{(k)}=e^{Z_j^{(k)}}A_j^{(k)},\qquad
 \|Z_j^{(k)}\|\le\frac{C\eta(R_j)}{1-q}
 \le\frac{C\eta(S_l)}{1-q}.
\]
Passing to the limit as $k\to\infty$, we obtain
\begin{equation}\label{adjacent coordinate changes}
 \|\bar A_{l+m}\bar A_l^{-1}-I\|
 \le\exp\!\left(\frac{mC\eta(S_l)}{1-q}\right)-1\longrightarrow0
 \quad\text{as }l\to\infty.
\end{equation}
Observe that $y_{l+m}=\Lambda_{\theta^m}\bar A_{l+m}\bar A_l^{-1}y_l$. For any fixed $L>0$, choose $m$ so that $\theta^{m d_{\min}}L<b/2$; then $\{|y_l|\le L\}\subset\{|y_{l+m}|\le b\}$ for all large $l$. By~\eqref{limit inner trace},
\[
 \tr_{S_l^{-2}\omega}\ddc|y_l|^2
 \le\theta^{2m}\|\bar A_l\bar A_{l+m}^{-1}\Lambda_{\theta^{-m}}\|^2
 \tr_{S_{l+m}^{-2}\omega}\ddc|y_{l+m}|^2
 \le C_L.
\]

\emph{(ii)} Fix $l$ sufficiently large and put $j=k-l$, so $R_j=S_l$. In the $k$-step iteration, we have
\[
 S_l^{-2}(\widehat u_k-H_j^{(k)})
 =u_{S_l,A_j^{(k)}}+h_j^{(k)}.
\]
Given any compact $E\Subset\{|y_l|<b_+\}$, we have $A_j^{(k)}F_{S_l}\to y_l$ uniformly on $E$. Since $\overline B_{b_+}\subset\{r<3/2\}$, for large $k$ we have $E\subset\{|A_j^{(k)}F_{S_l}|<b_+\}\subset B_{3/2}(S_l,A_j^{(k)})$. By~\eqref{potential convergence}, Proposition~\ref{one scale change}\textup{(i)}, and~\eqref{iterated error bound},
\[
 \sup_E|S_l^{-2}(\widehat u_k-H_j^{(k)})|
 \le\sup_E|u_{S_l,A_j^{(k)}}|+\sup_E|h_j^{(k)}|
 \le C+\frac{C\eta(S_l)}{1-q},
\]
independently of $k$. Moreover, $\Delta_{\omega_*}(S_l^{-2}(\widehat u_k-H_{k-l}^{(k)}))=S_l^{-2}\tr_{\omega_*}(\widehat\omega_k-\omega_*)$ converges smoothly as $k\to\infty$. By interior elliptic estimates and a diagonal subsequence, we obtain smooth functions $v_l$ on $\{|y_l|<b_+\}$ satisfying
\begin{gather*}
  S_l^{-2}\omega=S_l^{-2}\omega_*+\ddc v_l,\\
  \sup_{|y_l|\le b}|v_l-r(y_l)^2/2|
  \le\sup_{A\ \mathrm{admissible}}\sup_{|AF_{S_l}|\le b_+}
       |u_{S_l,A}-r(AF_{S_l})^2/2|
       +\frac{C\eta(S_l)}{1-q}\longrightarrow0.
\end{gather*}
Picking $m$ as in~(i), on $\{|y_l|\le L\}$ the function $\theta^{-2m}v_{l+m}$ is a potential for $S_l^{-2}(\omega-\omega_*)$. By~\eqref{adjacent coordinate changes} and uniform continuity of $r^2$ on compact sets,
\begin{align*}
 \sup_{|y_l|\le L}|\theta^{-2m}v_{l+m}-r(y_l)^2/2|
 &\le\theta^{-2m}\sup_{|y_{l+m}|\le b}|v_{l+m}-r(y_{l+m})^2/2|\\
 &\quad+\tfrac12\sup_{|z|\le L}|r(\bar A_{l+m}\bar A_l^{-1}z)^2-r(z)^2|
 \longrightarrow0.
\end{align*}

On a smaller regular chart, let $\lambda_i$ be the eigenvalues of $\widetilde\Phi_l^*(S_l^{-2}\omega)$ relative to the coordinate metric. By~(i), the volume identity, and Proposition~\ref{affine density convergence}\textup{(iii)}, we have $\sum_i\lambda_i^{-1}\le C$ and $c\le\prod_i\lambda_i\le C$, so $c'I\le\widetilde\Phi_l^*(S_l^{-2}\omega)\le C'I$. As in Lemma~\ref{comparison limits}\textup{(i)}, Ricci-flatness gives smooth subsequential convergence. Setting $\chi_l=f_{S_l,\bar A_l}^*\omega_{\rm FS}$, since $[\chi_l]$ is fixed and $\widetilde\Phi_l^*\chi_l$ uniformly dominates the coordinate metric, we have $S_l^{-2}\int_Y\bar\omega_*\wedge\chi_l^{n-1}=O(S_l^{-2})$ and $S_l^{-2}\widetilde\Phi_l^*\omega_*\rightharpoonup0$. Taking $\ddc$ of the convergent potentials identifies every smooth subsequential limit with $\Phi_0^*\ddc(r^2/2)=\Phi_0^*\omega_{\cC}$, proving~(ii).

\emph{(iii)} Pick $L>0$ with $\supp\zeta\subset B_L$. Off the $\varepsilon$-neighborhood $N_\varepsilon$ of $\Sigma$, the canonical measures converge smoothly in the charts of Proposition~\ref{affine density convergence}\textup{(iii)}, while the contribution over $N_\varepsilon$ is bounded by $\|\zeta\|_\infty\mu_l(y_l^{-1}(N_\varepsilon\cap B_L))$, whose $\limsup_{l\to\infty}$ tends to $0$ as $\varepsilon\downarrow0$ by Lemma~\ref{comparison limits}\textup{(ii)}. Since $\mu(\Sigma)=0$, inserting a smooth cutoff away from $N_\varepsilon$, letting $l\to\infty$, and then $\varepsilon\downarrow0$ proves~(iii).
\end{proof}

Fix $0<a<s$. By Lemma~\ref{affine limit convergence}\textup{(i)}, there is $C_s\ge1$ such that $|dy_l|_{S_l^{-2}g_\omega}\le C_s$ on $y_l^{-1}(B_s)$ for all large $l$. Setting $r_0=(s-a)/(8C_s)$, the same length-comparison argument gives~\eqref{interior ball containment} for these $a$ and $s$.

By Proposition~\ref{affine density convergence}\textup{(ii)}, $y_l(X)\to\cC$ locally in Hausdorff distance, and by Lemma~\ref{affine limit convergence}\textup{(iii)}, $(y_l)_*\mu_l\rightharpoonup\mu$. Writing $N_\varepsilon=\{z:\dist_{\rm Euc}(z,\Sigma)<\varepsilon\}$, for every $0<c<s$ we have
\begin{gather}
  \sup_l\mu_l(\{|y_l|\le c\})<\infty,\notag\\
  \limsup_l\mu_l(\{|y_l|\le c\}\cap y_l^{-1}(N_\varepsilon))
  \le\mu(\overline B_c\cap\overline{N_\varepsilon})
  \longrightarrow0\quad\text{as }\varepsilon\downarrow0.\label{limit singular tube mass}
\end{gather}

Recall that measured Gromov--Hausdorff convergence
\[
 (\{|y_l|\le c\},d_l,\mu_l)\xrightarrow{\mathrm{mGH}}(Z,d_Z,\nu)
\]
means that $(Z,d_Z)$ is a compact metric space with a finite Borel measure $\nu$, and after isometric embeddings into a common compact metric space $(\mathscr Z,d_{\mathscr Z})$, we have $d_H^{\mathscr Z}(\{|y_l|\le c\},Z)\to0$ and $\int_{\{|y_l|\le c\}}f\,d\mu_l\to\int_Z f\,d\nu$ for every $f\in C(\mathscr Z)$ (identifying each space with its embedded image and restricting $\mu_l$ to $\{|y_l|\le c\}$). Point convergence $x_l\to z$ means $d_{\mathscr Z}(x_l,z)\to0$, so $d_Z(z,z')=\lim_{l\to\infty}d_l(x_l,x_l')$ whenever $x_l\to z$ and $x_l'\to z'$.

\begin{lemma}\label{inner region compactness}
For the maps $y_l=\bar A_lF_{S_l}$ and distances $d_l$ in~\eqref{rescaled distance and volume}:
\begin{enumerate}
 \item For all large $l$, $(\{|y_l|\le a\},d_l)$ are compact metric spaces forming a Gromov--Hausdorff precompact sequence.
 \item For all sufficiently large $l$ and all $x,x'\in y_l^{-1}(\overline B_a)$,
 \[
  |y_l(x)-y_l(x')|_{\rm Euc}
  \le\max\{C_s,2a/r_0\}\,d_l(x,x').
 \]
 \item Let $a<c<s$, and suppose along a subsequence that
 \[
  (\{|y_l|\le c\},d_l,\mu_l)
  \xrightarrow{\mathrm{mGH}}(Z,d_Z,\nu),
 \]
 realized in a common compact metric space. Then for every sequence $x_l\in y_l^{-1}(\overline B_a)$,
 \[
  x_l\to z\in Z\quad\Longrightarrow\quad z\in\supp\nu.
 \]
\end{enumerate}
\end{lemma}
\begin{proof}
\emph{(i)} Given $0<\varepsilon\le r_0$ and an $\varepsilon$-separated subset of $(\{|y_l|\le a\},d_l)$, the geodesic balls $B_{d_l}(x,\varepsilon/2)$ in $(X,S_l^{-2}g_\omega)$ centered at these points are pairwise disjoint and lie inside $\{|y_l|\le(a+s)/2\}$ by~\eqref{interior ball containment}. Since each ball has $\mu_l$-volume at least $v(\varepsilon/2)^{2n}$ by~\eqref{ball volume bound}, the cardinality of the separated set is bounded uniformly by $\sup_l\mu_l(\{|y_l|\le(a+s)/2\})/[v(\varepsilon/2)^{2n}]$.

To bound the diameter, pick $\varepsilon>0$ small enough that the $\limsup$ in~\eqref{limit singular tube mass} with $c=(a+s)/2$ is strictly less than $vr_0^{2n}$. Then by~\eqref{interior ball containment} and~\eqref{ball volume bound}, every ball $B_{d_l}(x,r_0)$ with $|y_l(x)|\le a$ intersects $y_l^{-1}(\overline B_{(a+s)/2}\setminus N_\varepsilon)$ for all large $l$. Covering $\cC\cap\overline B_{(a+s)/2}\setminus N_{\varepsilon/2}$ by finitely many regular charts and joining their centers by fixed paths in $\cC^\circ$, Lemma~\ref{affine limit convergence}\textup{(ii)} bounds the diameters and lengths of the lifted charts and paths uniformly, giving
\[
 \diam_{d_l}\{|y_l|\le a\}
 \le2r_0+\diam_{d_l}y_l^{-1}(\overline B_{(a+s)/2}\setminus N_\varepsilon)
 \le2r_0+C.
\]
Together with the covering bound, this proves~(i).

\emph{(ii)} If $d_l(x,x')<r_0$, almost minimizing paths stay inside $y_l^{-1}(B_s)$, giving $|y_l(x)-y_l(x')|\le C_s\,d_l(x,x')$. Otherwise we use $|y_l(x)-y_l(x')|\le2a\le(2a/r_0)\,d_l(x,x')$. Thus $\max\{C_s,2a/r_0\}$ is a uniform Lipschitz constant.

\emph{(iii)} Suppose $x_l\to z$ with $|y_l(x_l)|\le a$. For any $0<h<\min\{r_0,(c-a)/C_s\}$, the balls $B_{d_l}(x_l,h/2)$ lie in $\{|y_l|\le c\}$ and eventually inside the ambient closed ball $\overline B(z,3h/4)$. Hence
\[
 \nu(B(z,h))\ge\nu(\overline B(z,3h/4))
 \ge\limsup_l\mu_l(B_{d_l}(x_l,h/2))
 \ge v(h/2)^{2n}>0,
\]
so $z\in\supp\nu$.
\end{proof}

Set $c=(a+s)/2$. By Lemma~\ref{inner region compactness}\textup{(i)--(ii)} (applied with $c$ in place of $a$) and the Arzel\`a--Ascoli theorem for varying metric spaces~\cite[\S11.1.3 and Lemma~11.1.9]{Pet16}, we can pass to a subsequence realized in a common compact metric space such that
\[
 (\{|y_l|\le c\},d_l,\mu_l)\xrightarrow{\mathrm{mGH}}(Z,d_Z,\nu),\qquad
 y_l\xrightarrow{\mathrm{uniform}} y_\infty:Z\longrightarrow\cC\cap\overline B_c.
\]
For any $\zeta\in C_c(B_c)$ (extended by zero outside $B_c$), uniform convergence of $y_l$ and weak convergence of the measures give
\begin{equation}\label{limit measure pushforward}
 \int_Z\zeta\circ y_\infty\,d\nu
 =\lim_{l\to\infty}\int_{\{|y_l|\le c\}}\zeta\circ y_l\,d\mu_l
 =\lim_{l\to\infty}\int_X\zeta\circ y_l\,d\mu_l
 =\int_{\cC}\zeta\,d\mu,
\end{equation}
where the last equality follows from Lemma~\ref{affine limit convergence}\textup{(iii)}.

\begin{lemma}\label{regular lifts}
\leavevmode
\begin{enumerate}
 \item For every $p\in\cC^\circ\cap B_c$, the fiber $y_\infty^{-1}(p)$ consists of a single point, which we denote by $\iota(p)$.
 \item For every piecewise $C^1$ path $\gamma:[0,1]\to\cC^\circ\cap B_c$ and all sufficiently large $l$, there exist piecewise $C^1$ paths $\gamma_l:[0,1]\to y_l^{-1}(B_c)$ such that
 \begin{gather}
   \gamma_l(0)\longrightarrow\iota(\gamma(0)),\qquad
   \gamma_l(1)\longrightarrow\iota(\gamma(1)),\notag\\
   L_{S_l^{-2}g_\omega}(\gamma_l)\longrightarrow L_{g_{\cC}}(\gamma).
\end{gather}
\end{enumerate}
\end{lemma}
\begin{proof}
\emph{(i)} Fix $p\in\cC^\circ\cap B_c$ and take the charts from Lemma~\ref{affine limit convergence}\textup{(ii)} with $\Phi_0(0)=p$. If $y_l(x_l)\to p$ and $y_l(x_l')\to p$, we can write $x_l=\widetilde\Phi_l(w_l)$ and $x_l'=\widetilde\Phi_l(w_l')$ with $w_l,w_l'\to0$. On a smaller coordinate ball,~\eqref{chart metric convergence} bounds the lifted straight segment by
\[
 d_l(x_l,x_l')
 \le\int_0^1\left|\frac{d}{dt}\widetilde\Phi_l\bigl((1-t)w_l+tw_l'\bigr)\right|_{S_l^{-2}g_\omega}dt
 \le C|w_l-w_l'|\longrightarrow0,
\]
with $C$ independent of $l$. By compactness, a subsequence of $\widetilde\Phi_l(0)$ converges to a point in $y_\infty^{-1}(p)$, and the distance estimate above implies that this fiber cannot contain two distinct points.

\emph{(ii)} Subdivide $0=t_0<\cdots<t_k=1$ so that each piece $\gamma_i:=\gamma|_{[t_{i-1},t_i]}$ lies in a regular chart $\Phi_{0,i}(U_i)\Subset B_c$, and lift each piece via $\gamma_{l,i}=\widetilde\Phi_{l,i}\circ\Phi_{0,i}^{-1}\circ\gamma_i$. At each join $t_i$, the endpoints of adjacent lifted pieces both map under $y_l$ to points converging to $\gamma(t_i)$, so we can connect them by lifted straight segments of total length $o(1)$ as in~(i). For the resulting concatenated path $\gamma_l$,~\eqref{chart metric convergence} gives
\[
 L_{S_l^{-2}g_\omega}(\gamma_l)
 =\sum_{i=1}^k L_{S_l^{-2}g_\omega}(\gamma_{l,i})+o(1)
 \longrightarrow\sum_{i=1}^k L_{g_{\cC}}(\gamma_i)
 =L_{g_{\cC}}(\gamma).
\]
For all large $l$, $\gamma_l$ stays in $y_l^{-1}(B_c)$, and endpoint convergence follows from compactness and~(i).
\end{proof}

\begin{lemma}\label{local distance comparison}
The maps $y_\infty:(y_\infty^{-1}(B_a),d_Z)\to(\cC,d_{\cC})$ and $r\circ y_\infty$ are locally $1$-Lipschitz.
\end{lemma}
\begin{proof}
We first construct minimizing segments avoiding the singular set. Fix $z\in y_\infty^{-1}(B_a)$ and a sequence $z_l\to z$ with $|y_l(z_l)|<a$, and pick $0<\rho<r_0$. By~\eqref{interior ball containment}, we have $B_{d_l}(z_l,3\rho)\subset\{|y_l|<c\}$. By Lemma~\ref{inner region compactness}\textup{(iii)}, $y_\infty^{-1}(B_c)\subset\supp\nu$, and by~\eqref{limit measure pushforward}, $\nu(y_\infty^{-1}(\Sigma\cap B_c))=\mu(\Sigma\cap B_c)=0$. Thus every nonempty open subset of $y_\infty^{-1}(B_c)$ meets $y_\infty^{-1}(\cC^\circ)$, so by Lemma~\ref{regular lifts}\textup{(i)} the regular lifts $\iota(p)$ are dense in $y_\infty^{-1}(B_c)$.

Fix $p,q\in\cC^\circ\cap B_c$ with $\iota(p),\iota(q)\in B_{d_Z}(z,\rho/2)$, and let $0<\varepsilon<\rho/4$. Choose regular coordinate balls $E\ni p$ and $H\ni q$, relatively compact in $\cC^\circ\cap B_c$, of $g_{\cC}$-diameter less than $\varepsilon/2$. Using the charts from Lemma~\ref{affine limit convergence}\textup{(ii)} on $E$ and $H$ respectively, we define
\begin{align*}
  E_l&:=\widetilde\Phi_l\bigl(\Phi_0^{-1}(E)\bigr),
  &p_l&:=\widetilde\Phi_l\bigl(\Phi_0^{-1}(p)\bigr)\in E_l,\\
  H_l&:=\widetilde\Phi_l\bigl(\Phi_0^{-1}(H)\bigr),
  &q_l&:=\widetilde\Phi_l\bigl(\Phi_0^{-1}(q)\bigr)\in H_l
\end{align*}
(see Figure~\ref{regular neighborhoods}). By~\eqref{chart metric convergence}, for all large $l$ we have $\max\{\diam_{d_l}E_l,\diam_{d_l}H_l\}<\varepsilon$, $\mu_l(E_l)\to\mu(E)>0$, and $\mu_l(H_l)\to\mu(H)>0$. By Lemma~\ref{regular lifts}\textup{(i)} and compactness, $p_l\to\iota(p)$ and $q_l\to\iota(q)$. Hence, for all large $l$, every point of $E_l\cup H_l$ has $d_l$-distance less than $\rho/2+\varepsilon<\rho$ from $z_l$, so minimizing geodesics between $E_l$ and $H_l$ have length at most $2\rho$ and lie in $B_{d_l}(z_l,3\rho)$. Denote the unique minimizing segment for almost every pair $(x,x')\in E_l\times H_l$ by $\gamma_{xx'}$.

Take the cutoffs $\eta_k$ from Lemma~\ref{singular cutoffs}\textup{(i)} on $\cC\cap B_s$; for large $k$, choose smooth ambient extensions vanishing near $\Sigma$ and equal to $1$ near $\overline E\cup\overline H$. Applying Cheeger--Colding's segment inequality~\cite[Theorem~2.11, (2.12)]{CC96} for the Ricci-flat metric $S_l^{-2}g_\omega$ to $|d(\eta_k\circ y_l)|_{S_l^{-2}g_\omega}$ on $B_{d_l}(z_l,3\rho)$ and dividing by $\mu_l(E_l)\mu_l(H_l)$, we obtain
\begin{align}
 &\fint_{E_l}\fint_{H_l}\int_{\gamma_{xx'}}
 |d(\eta_k\circ y_l)|_{S_l^{-2}g_\omega}\,d\ell\,d\mu_l(x')\,d\mu_l(x)\notag\\
 &\qquad\le C_n\rho\left(\frac1{\mu_l(E_l)}+\frac1{\mu_l(H_l)}\right)
 \int_{B_{d_l}(z_l,3\rho)}|d(\eta_k\circ y_l)|_{S_l^{-2}g_\omega}\,d\mu_l,\label{segment integral bound}
\end{align}
where $d\ell$ denotes $S_l^{-2}g_\omega$-arclength. Choose $0\le\zeta\le1$ in $C_c^\infty(B_s)$ equal to $1$ on $\overline B_c$. Since $d\eta_k$ is supported away from $\Sigma$ on $\supp\zeta$, regular-chart convergence and Cauchy--Schwarz give
\begin{align}
 \limsup_l\int_{|y_l|\le c}|d(\eta_k\circ y_l)|_{S_l^{-2}g_\omega}\,d\mu_l
 &\le\int_{\cC}\zeta|d\eta_k|_{g_{\cC}}\,d\mu\notag\\
 &\le\mu(\cC\cap B_s)^{1/2}\|d\eta_k\|_{L^2(\cC^\circ\cap B_s)}
\end{align}
which tends to $0$ as $k\to\infty$. By~\eqref{segment integral bound}, we can pick $k$ large enough that for all large $l$ the average is less than $1/2$, so some minimizing segment $\gamma_l$ between $E_l$ and $H_l$ satisfies $\int_{\gamma_l}|d(\eta_k\circ y_l)|_{S_l^{-2}g_\omega}\,d\ell<1/2$. Since $\eta_k\circ y_l=1$ on $E_l$ for large $l$, integrating from the starting point of $\gamma_l$ in $E_l$ shows that $\eta_k(y_l(x))>1/2$ for every $x\in\gamma_l$.

\begin{figure}[H]
\centering
\begin{tikzpicture}[x=1cm,y=1cm,font=\small,>=stealth,
  regular E/.style={draw=RoyalBlue,fill=RoyalBlue!10},
  regular H/.style={draw=BurntOrange,fill=BurntOrange!10},
  excluded/.style={draw=BrickRed!40,fill=BrickRed!12}]
 \node at (2.5,4.85) {$\cC\cap B_c$};
 \node at (11.25,4.85) {$(X,d_l)$};
 \draw[gray!60,fill=gray!4]
  (0.3,1.2) .. controls (0.5,3.8) and (2.9,4.35) .. (4.6,3.35)
  .. controls (5.0,1.8) and (3.6,0.65) .. (0.3,1.2);
 \draw[excluded]
  (2.45,1.3) .. controls (2.9,2.1) and (2.15,3.1) .. (2.55,3.8)
  .. controls (2.85,3.9) and (3.0,3.75) .. (2.92,3.55)
  .. controls (2.6,2.9) and (3.3,1.95) .. (2.8,1.2) -- cycle;
 \draw[BrickRed,thick,densely dotted]
  (2.63,1.3) .. controls (3.1,2.15) and (2.3,3.0) .. (2.73,3.72);
 \node[BrickRed,above] at (2.73,3.78) {$\Sigma$};
 \draw[regular E,rotate around={-15:(1.35,2.55)}]
  (1.35,2.55) ellipse [x radius=.5,y radius=.3];
 \fill[RoyalBlue] (1.35,2.55) circle (1.2pt);
 \node[RoyalBlue] at (.92,3.0) {$E$};
 \node[below right,inner sep=2pt] at (1.35,2.55) {$p$};
 \draw[regular H,rotate around={15:(3.8,2.9)}]
  (3.8,2.9) ellipse [x radius=.5,y radius=.3];
 \fill[BurntOrange] (3.8,2.9) circle (1.2pt);
 \node[BurntOrange] at (4.25,3.35) {$H$};
 \node[below right,inner sep=2pt] at (3.8,2.9) {$q$};
 \draw[->] (5.0,2.65) -- (9.1,2.65)
  node[midway,above=5pt] {$\widetilde\Phi_l\circ\Phi_0^{-1}$}
  node[midway,below=4pt] {on each chart};
 \draw[gray,fill=gray!3] (11.25,2.4) circle (1.85);
 \draw[gray,dashed] (11.25,2.4) circle (1.05);
 \node at (11.25,4.5) {$B_{d_l}(z_l,3\rho)$};
 \draw[gray] (10.55,1.62) -- (10.1,1.15);
 \node[below left,inner sep=1pt] at (10.1,1.15) {$B_{d_l}(z_l,\rho)$};
 \draw[excluded]
  (11.08,1.93) .. controls (10.98,2.6) and (11.2,3.1) .. (11.12,3.4)
  .. controls (11.1,3.65) and (11.55,3.65) .. (11.51,3.35)
  .. controls (11.42,2.9) and (11.5,2.45) .. (11.4,1.95) -- cycle;
 \fill (11.25,2.4) circle (1.2pt);
 \node[below=3pt] at (11.25,2.4) {$z_l$};
 \draw[regular E] (10.81,2.5) ellipse [x radius=.12,y radius=.1];
 \node[RoyalBlue,below left,inner sep=3pt] at (10.71,2.45) {$E_l$};
 \fill[RoyalBlue] (10.81,2.45) circle (1pt);
 \draw[RoyalBlue] (10.81,2.45) -- (10.79,2.12);
 \node[RoyalBlue,below,inner sep=2pt] at (10.79,2.12) {$p_l$};
 \draw[regular H] (11.71,2.6) ellipse [x radius=.12,y radius=.1];
 \node[BurntOrange,below right,inner sep=3pt] at (11.81,2.55) {$H_l$};
 \fill[BurntOrange] (11.71,2.55) circle (1pt);
 \draw[BurntOrange] (11.71,2.55) -- (11.75,2.18);
 \node[BurntOrange,below,inner sep=2pt] at (11.75,2.18) {$q_l$};
 \draw[thick]
  (10.80,2.57) .. controls (10.55,3.15) and (10.65,3.94) .. (11.32,3.94)
  .. controls (12.03,3.94) and (12.12,3.03) .. (11.73,2.67);
 \fill (10.80,2.57) circle (.8pt);
 \fill (11.73,2.67) circle (.8pt);
 \node[above left,inner sep=2pt] at (10.75,3.65) {$\gamma_l$};
 \draw[->] (11.25,.35) -- (11.25,-.38) node[midway,right] {$y_l$};
 \node at (11.25,-.7) {$y_l(E_l),\ y_l(H_l)\subset y_l(X)\subset\CC^N$};
\end{tikzpicture}
\caption{Regular neighborhoods, their lifts, and the selected minimizing segment. Shading denotes $\{\eta_k\le1/2\}$ on the cone and $\{\eta_k\circ y_l\le1/2\}$ on $X$. The segment $\gamma_l$ joins points of $E_l,H_l$ and avoids the shaded region.}
\label{regular neighborhoods}
\end{figure}
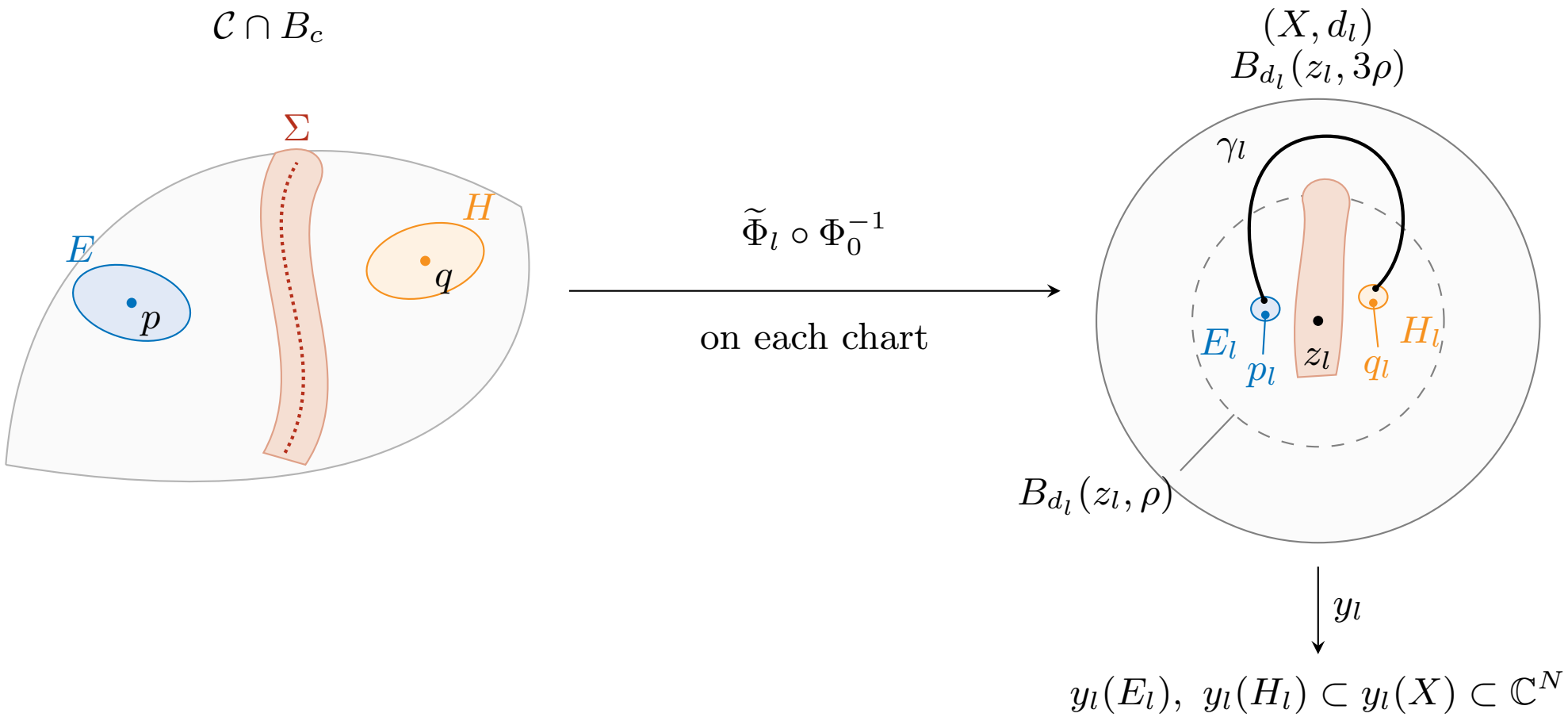

Now parametrize $\gamma_l$ at constant speed on $[0,1]$. By the uniform bound on $dy_l$, the curves $y_l\circ\gamma_l$ are uniformly Lipschitz and converge subsequentially to a curve in the compact regular set $\cC\cap\overline B_c\cap\{\eta_k\ge1/2\}$. By smooth metric convergence on this regular set and lower semicontinuity of length, we get
\[
 d_{\cC}(p,q)
 \le2\varepsilon+\liminf_l L_{S_l^{-2}g_\omega}(\gamma_l)
 \le4\varepsilon+\lim_l d_l(p_l,q_l)
 =4\varepsilon+d_Z(\iota(p),\iota(q)).
\]
Letting $\varepsilon\downarrow0$ and approximating arbitrary points in $B_{d_Z}(z,\rho/2)$ by regular lifts (using that the cone and affine topologies agree on $\cC$), we obtain on $B_{d_Z}(z,\rho/2)$
\begin{equation}
 |r(y_\infty(v))-r(y_\infty(w))|
 \le d_{\cC}(y_\infty(v),y_\infty(w))\le d_Z(v,w).
\end{equation}
\end{proof}

Next, we show that $\iota$ preserves distances between regular points in a sufficiently small cone ball.

\begin{lemma}\label{regular distances}
Fix radial levels $R,S>0$ with $3R<S$ and $\{z\in\CC^N:r(z)\le S\}\Subset B_a$.
\begin{enumerate}
 \item The two radial levels satisfy
 \begin{equation}
  \liminf_l\dist_{d_l}(\{r\circ y_l\le R\},\{r\circ y_l\ge S\})\ge S-R.
 \end{equation}
 \item If $p,q\in\cC^\circ$ and $r(p),r(q)\le R$, then
 \begin{equation}\label{regular distance equality}
  d_Z(\iota(p),\iota(q))=d_{\cC}(p,q).
 \end{equation}
\end{enumerate}
\end{lemma}
\begin{proof}
\emph{(i)} Let $\gamma_l:[0,1]\to X$ be piecewise $C^1$ paths with $r(y_l(\gamma_l(0)))\le R$ and $r(y_l(\gamma_l(1)))\ge S$. Truncating each path when $r\circ y_l$ first reaches $S$ and reparametrizing at constant speed on $[0,1]$ (keeping the notation $\gamma_l$), we have
\begin{equation}
 \gamma_l([0,1])\subset\{r\circ y_l\le S\}\subset y_l^{-1}(B_a).
\end{equation}
If $\liminf_l L_{S_l^{-2}g_\omega}(\gamma_l)=+\infty$, the claim is immediate. Otherwise, pass to a subsequence attaining this finite $\liminf$, so that $L_{S_l^{-2}g_\omega}(\gamma_l)\le C$ and hence $d_l(\gamma_l(t),\gamma_l(t'))\le C|t-t'|$ for all $t,t'\in[0,1]$. Since the curves lie in $\{|y_l|\le c\}$ and these spaces together with $(Z,d_Z)$ are embedded isometrically in a common compact metric space, the Arzel\`a--Ascoli theorem gives a subsequence converging uniformly to a path $\Gamma:[0,1]\to Z$. By uniform convergence of $y_l$ and continuity of $r$,
\begin{gather*}
 r(y_\infty(\Gamma(t)))=\lim_{l\to\infty}r(y_l(\gamma_l(t)))\le S,\\
 r(y_\infty(\Gamma(0)))\le R,\qquad r(y_\infty(\Gamma(1)))=S.
\end{gather*}
Because $\{z\in\CC^N:r(z)\le S\}\Subset B_a$, the path $\Gamma$ lies inside $y_\infty^{-1}(B_a)$. Applying the local $1$-Lipschitz property of $r\circ y_\infty$ from Lemma~\ref{local distance comparison} gives
\[
 S-R\le r(y_\infty(\Gamma(1)))-r(y_\infty(\Gamma(0)))
 \le L_{d_Z}(\Gamma)\le\liminf_l L_{S_l^{-2}g_\omega}(\gamma_l).
\]
Since the paths $\gamma_l$ were arbitrary, this proves~(i).

\emph{(ii)} First take $p,q\in\cC^\circ$ with $r(p),r(q)<S$. Choose piecewise $C^1$ paths contained in the regular loci from $p$ to $q$ with lengths tending to $d_{\cC}(p,q)$, and fix $\max\{r(p),r(q)\}<S'<S$. Replacing their radial coordinate $r$ by $\min\{r,S'\}$ does not increase their lengths and keeps their endpoints fixed. These paths lie in $\cC^\circ\cap\{r<S\}$, so we may lift them by Lemma~\ref{regular lifts}(ii). Letting their lengths tend to $d_{\cC}(p,q)$, we obtain
\begin{equation}\label{regular path distance bound}
 d_Z(\iota(p),\iota(q))\le d_{\cC}(p,q)\le r(p)+r(q).
\end{equation}
Now we assume $r(p),r(q)\le R$. By Lemma~\ref{affine limit convergence}(ii), we can choose $p_l,q_l\in X$ such that $y_l(p_l)\to p$ and $y_l(q_l)\to q$. By Lemma~\ref{regular lifts}(i), $p_l\to\iota(p)$ and $q_l\to\iota(q)$ in the common compact metric space. Then choose a minimizing geodesic $\gamma_l$ from $p_l$ to $q_l$, we have 
\[
 L_{S_l^{-2}g_\omega}(\gamma_l)=d_l(p_l,q_l)
 \longrightarrow d_Z(\iota(p),\iota(q))\le2R<S-R.
\]
Here $r(y_l(p_l))=r(p)+o(1)\le R+o(1)$. If any $\gamma_l$ reached the level $S$, apply the truncation argument of~(i). Since the initial radial values converge to $r(p)$, along a subsequence we have
\[
 \liminf_l L_{S_l^{-2}g_\omega}(\gamma_l)\ge S-r(p)\ge S-R,
\]
contrary to the preceding length bound. Thus these geodesics stay below level $S$ for all large $l$.

As in~(i), after constant-speed parametrization a subsequence converges uniformly to a path $\Gamma$ joining $\iota(p)$ to $\iota(q)$. Applying Lemma~\ref{local distance comparison} along $\Gamma$ and by the lower semicontinuity of length, we get 
\[
 d_{\cC}(p,q)
 \le L_{d_{\cC}}(y_\infty\circ\Gamma)
 \le L_{d_Z}(\Gamma)\le d_Z(\iota(p),\iota(q)).
\]
Together with~\eqref{regular path distance bound}, this proves~(ii).
\end{proof}

Now, we can identify the limit of balls. 
\begin{corollary}\label{cone ball limit}
The map $\iota$ extends to an isometry
\[
 \overline B_{\cC}(O,R)\xrightarrow{\simeq}
 \{z\in Z:r(y_\infty(z))\le R\} .
\]
Along the full sequence,
\[
 (\{r\circ y_l\le R\},d_l)\xrightarrow{\rm GH}
 (\overline B_{\cC}(O,R),d_{\cC}) ,
\]
and $y_l$ converges to the affine inclusion of this cone ball.
\end{corollary}
\begin{proof}
By~\eqref{regular distance equality}, we can extend $\iota$ isometrically from $\cC^\circ\cap\{r<R\}$ to $\overline B_{\cC}(O,R)$. Since $y_\infty(\iota(p))=p$ on the dense regular subset, the same identity holds on the closed ball by continuity. Thus the image of $\iota$ lies in $\{z\in Z:r(y_\infty(z))\le R\}$.

For the reverse inclusion, we fix $z\in Z$ with $r(y_\infty(z))\le R$. Similar to the discussion in the proof of Lemma~\ref{local distance comparison}, we can choose $p_m\in\cC^\circ\cap B_c$ with $\iota(p_m)\to z$. For $m>1/R$, we choose $p_m'$ on the ray $\{\Lambda_t(p_m):t>0\}$ generated by the cone dilations, so that
\[
 r(p_m')=\min\{r(p_m),R-1/m\}<R .
\]
Because $r(p_m)\to r(y_\infty(z))\le R$, we have, by~\eqref{regular path distance bound},
\[
 d_Z(\iota(p_m),\iota(p_m'))
 \le d_{\cC}(p_m,p_m')=r(p_m)-r(p_m')\longrightarrow0 .
\]
Therefore $\iota(p_m')\to z$. Since $r(p_m')<R$ and the image of the extended map is closed, we know that $z$ belongs to this image. So we proved the desired isometry. 

Next, we prove the Gromov--Hausdorff convergence in the common compact metric space $(\mathscr Z,d_{\mathscr Z})$. We first consider any sequence $x_l\in X$ with $r(y_l(x_l))\le R$ and $x_l\to z\in Z$ in this space. By uniform convergence of $y_l$ and continuity of $r$, we have
\[
 r(y_\infty(z))=\lim_{l\to\infty}r(y_l(x_l))\le R .
\]
Thus $z\in\iota(\overline B_{\cC}(O,R))$ by the preceding discussion. 

On the other hand, we show that points in $\iota(\overline B_{\cC}(O,R))$ can be approximated by points of $\{r\circ y_l\le R\}$. For $p\in\cC^\circ$ with $r(p)<R$, we choose $p_l\in X$ with $y_l(p_l)\to p$. By compactness and Lemma~\ref{regular lifts}(i), we have $p_l\to\iota(p)$. Since $r(y_l(p_l))\to r(p)<R$, these points belong to $\{r\circ y_l\le R\}$ for all large $l$.

For every $\varepsilon>0$, we apply the preceding approximation to a finite $\varepsilon$-net of $\iota(\overline B_{\cC}(O,R))$ chosen in its dense subset $\iota(\cC^\circ\cap\{r<R\})$, so every point of $\iota(\overline B_{\cC}(O,R))$ lies within $2\varepsilon$ of $\{r\circ y_l\le R\}$ in $d_{\mathscr Z}$ for all sufficiently large $l$.

Combining the two, we obtain Hausdorff convergence in $\mathscr Z$, and hence the claimed Gromov--Hausdorff convergence. Since the limit is unique, convergence holds along the full sequence. 
\end{proof}

Finally, we can prove the desired asymptotic cone of rescaled metrics. 
\begin{lemma}\label{pointed convergence}
For every $x\in X$,
\[
 (X,t^{-2}g_\omega,x)\xrightarrow[t\to\infty]{\rm pGH}(\cC,d_{\cC},O) .
\]
\end{lemma}
\begin{proof}
Fix $R>0$. By~\eqref{limit markings}, $y_l(x)\to O$. So $r(y_l(x))\le R/2$ for all large $l$. Applying Lemma~\ref{regular distances}(i) with radii $R/2,2R$, we have
\[
\dist_{d_l}(x,\{r\circ y_l\ge2R\})
 \ge\frac{3R}{2}
\] for large $l$. 
Thus $\overline B_{d_l}(x,R)\subset\{r\circ y_l\le2R\}$ for large $l$. By Corollary~\ref{cone ball limit}, these larger sublevel sets converge to $\overline B_{\cC}(O,2R)$, with $x$ tending to $O$. Realize this convergence in a common compact metric space. Whenever $p_l\to p$, we have $d_l(x,p_l)\to d_{\cC}(O,p)=r(p).$
So every limit of points of $\overline B_{d_l}(x,R)$ lies in $\overline{B}_{d_{\cC}}(O,R)$. Conversely, for each point $p\in \cC$ with $r(p)<R$, we choose approximating points $p_l\to p$. Since $d_l(x,p_l)\to r(p)<R$, these points belong to $\overline B_{d_l}(x,R)$ for all large $l$. If $r(p)=R$, we approximate $p$ by $\Lambda_{1-\varepsilon}p$, whose radius is $(1-\varepsilon)R<R$, and let $\varepsilon\downarrow0$. The finite $\varepsilon$-net argument in Corollary~\ref{cone ball limit} also works here and proves convergence of the closed $R$-balls $\overline B_{d_l}(x,R)$. Since $R$ is arbitrary, we obtain
\[
 (X,S_l^{-2}g_\omega,x)\xrightarrow{\rm pGH}(\cC,d_{\cC},O).
\]

For any sequence $t_i\to\infty$, we can choose $l_i$ with $S_{l_i}\le t_i<S_{l_i+1}$. Since $S_{l+1}=\theta^{-1}S_l$, after passing to a subsequence we have $t_i/S_{l_i}\to c\in[1,\theta^{-1}]$. Because $t_i^{-1}d_{g_\omega}=(S_{l_i}/t_i)d_{l_i}$, we obtain
\[
 (X,t_i^{-2}g_\omega,x)\xrightarrow{\rm pGH}(\cC,c^{-1}d_{\cC},O)
 \simeq(\cC,d_{\cC},O) .
\]
\end{proof}

Combining all together, we get the theorem. 

\begin{theorem}
The smooth subsequential limit $\omega$ above satisfies:
\begin{enumerate}
 \item $\omega^n=\mu_X$, $\Ric(\omega)=0$ and $[\omega]=\alpha$. For each smooth K\"ahler representative $\omega_\alpha\in\alpha$, there is $u\in C^\infty(X,\RR)$ with $\omega=\omega_\alpha+\ddc u$.
 \item The metric $g_\omega$ is complete.
 \item For some $v>0$ and every $x\in X$, $t>0$,
 \[
  \Vol_{g_\omega}B_{g_\omega}(x,t)\ge vt^{2n} .
 \]
 \item For every $x\in X$,
 \[
  (X,t^{-2}g_\omega,x)\xrightarrow[t\to\infty]{\rm pGH}(\cC,d_{\cC},O) .
 \]
\end{enumerate}
\end{theorem}
\begin{proof}
We are left only to prove the class condition. For every finite smooth singular $2$-cycle $C$, the support is compact. Therefore
\[
 \int_C\omega=\lim_k\int_C(\omega_*+\ddc\widehat u_k)=\int_C\omega_* .
\]
By de Rham's theorem, $[\omega]=\alpha$. Write $\omega-\omega_\alpha=d\gamma$ with $\gamma$ real. Since $\bar\partial\gamma^{0,1}=0$, Lemma~\ref{Dolbeault vanishing} gives $h\in C^\infty(X,\CC)$ with $\gamma^{0,1}=\bar\partial h$. Then $\omega-\omega_\alpha=\partial\bar\partial(h-\bar h)=\ddc(2\Im h)$.
Parts~(ii), (iii) and~(iv) are Lemmas~\ref{completeness}, \ref{volume growth} and~\ref{pointed convergence}, respectively.
\end{proof}

\appendix
\section{Compactification and reference measures}\label{appendix}
\subsection{Extending the model and the class over $\overline{X'}$}\label{compactification proofs}
The two compactifications $\overline{X'}=\overline{X'_1}$ and $\overline{\cC}$ share the boundary $D_\infty=\{[0:z]:T_{\nu,0}(z)=0\ \forall\nu\}$. For $t=0,1$, the monomial $z_0^\ell$ in~\eqref{projective monomials} gives
\[
 H_\infty=\ell D_\infty,\qquad
 \cO_{\overline{X'_t}}(H_\infty)=\cO(1)|_{\overline{X'_t}}
\]
in the projective embedding of Section~\ref{projective compactification}. 

\phantomsection
For a normal variety $Z$ and a boundary divisor $\Delta$ with $K_Z+\Delta$ $\QQ$-Cartier, the discrepancies $a_E(Z,\Delta)$ are defined on a log resolution $h:\widetilde Z\to Z$ by
\[
 K_{\widetilde Z}+\widetilde\Delta
    =h^*(K_Z+\Delta)+\sum_{E\ \mathrm{exceptional}}a_E(Z,\Delta)E,
\]
where $\widetilde\Delta$ is the strict transform of $\Delta$. Recall that $(Z,\Delta)$ is klt if the coefficients of $\Delta$ are less than $1$ and all exceptional discrepancies are greater than $-1$; for an irreducible reduced boundary, the latter condition defines the plt property. The same definitions apply to $\RR$-Cartier combinations.

For a prime divisor $B\subset D_\infty$, let $e_B$ be the order of the stabilizer of a general lift of $B$ under the action $z_i\mapsto\lambda^{p_i}z_i$; at a lift $z$, this order is $\gcd\{p_i:z_i\ne0\}$. We define the boundary divisor
\[
 \Delta_\infty=\sum_{B: e_B>1}(1-e_B^{-1})B.
\]

\begin{lemma}\label{boundary compactification}
For $t=0,1$, the pair $(\overline{X'_t},D_\infty)$ is plt, and both $\overline{X'_t}$ and $D_\infty$ are normal and irreducible. With $a=bn/g_q$ from~\eqref{primitive weights}, the canonical divisor and its restriction satisfy
  \begin{align*}
      K_{\overline{X'_t}}&\sim_{\QQ}-(a+1)D_\infty,\\
      K_{D_\infty}+\Delta_\infty
        &\sim_{\QQ}(K_{\overline{X'_t}}+D_\infty)|_{D_\infty}
        \sim_{\QQ}-aD_\infty|_{D_\infty}.
  \end{align*}
Thus $\overline{X'_t}$ is klt Fano and $(D_\infty,\Delta_\infty)$ is klt log Fano.
\end{lemma}
\begin{proof}
We follow the weighted compactification argument in~\cite[Lemma~3.3, Steps~1--2]{SZ26}. The weighted homogeneous coordinate ring of $\overline{X'}$ is $\CC[z_0,z_0^{p_1}f_1,\ldots,z_0^{p_N}f_N]\subset R(X')[z_0]$. Modulo $z_0$, this ring is $R(\cC)$ by the leading-term calculation in Section~\ref{affine convergence}. For $\overline{\cC}$, the ring is $R(\cC)[z_0]$ with the same grading. Because the open locus $z_0\ne0$ and the reduced Cartier divisor $z_0=0$ are normal in both affine cones, the total spaces are normal by the same argument as in Lemma~\ref{affine degeneration}. In the first ring, we obtain the relative canonical generator by removing the vanishing order along $z_0=0$ as in Lemma~\ref{relative canonical tensor}, while in the second ring it is simply the pullback of $\Omega_{\cC}$. Under the scaling $(z_0,z)\mapsto(\lambda z_0,(\lambda^{p_i}z_i)_i)$, the ratio of the pulled-back relative generator to itself is a unit in a positively graded ring, hence a constant. Restricting to $z_0=0$ and using~\eqref{compact weight choice}, we find that this ratio is $\lambda^{ma}$. Since $(dz_0)^{\otimes m}$ contributes $\lambda^m$, the absolute generator transforms by $\lambda^{m(a+1)}$.

By Lemma~\ref{canonical normalization}, the central divisor $\cC$ is klt, so by inversion of adjunction the affine cone pair is plt along that divisor. The grading action is free where $z_0\ne0$, and it is generically free on $z_0=0$ because $\gcd(p_i)=1$. Thus the finite slice quotients are unramified in codimension one, and the plt property descends~\cite[Proposition~5.20 and Theorem~5.50]{KM98}.

To compute the canonical divisor, let $\Xi$ be the absolute generator above and let $\cE$ be the Euler vector field generating the grading action. The horizontal tensor $z_0^{-m(a+1)}(\iota_{\cE})^{\otimes m}\Xi$ is invariant under the action, so it descends on the free locus to a rational $m$-canonical tensor on $\overline{X'_t}$ for $t=0,1$. Its only divisorial zero or pole is along $D_\infty$, of order $-m(a+1)$, because the action is generically free there and $z_0$ vanishes to order $1$ on the slice. By adjunction, we obtain the stated klt boundary pair, with coefficient $1-1/r$ in $\Delta_\infty$ at a codimension-one stabilizer of order $r$ on $D_\infty$. Since $a>0$ and $H_\infty=\ell D_\infty$ is ample, both varieties are Fano as claimed.
\end{proof}

To represent $\alpha$ by divisors on $X$, we use the localization argument in~\cite[Lemma~3.3, proof, Steps~3--4]{SZ26}. Write $H_*^{\rm BM}$ for Borel--Moore homology; on a complex manifold of dimension $n$, Poincar\'e duality identifies $H_{2n-2}^{\rm BM}$ with $H^2$.

\begin{lemma}\label{divisor classes}
Every class in $H^2(X,\RR)$ is a real linear combination of first Chern classes of algebraic line bundles on $X$.
\end{lemma}
\begin{proof}
We work with rational coefficients throughout the proof. First, since $(D_\infty,\Delta_\infty)$ is klt log Fano by Lemma~\ref{boundary compactification}, Braun's finiteness theorem~\cite[Theorem~2]{Bra21} gives $H^1(D_\infty^{\rm reg},\QQ)=0$. Because $D_\infty$ is normal, its singular locus has complex dimension at most $n-3$, so removing it does not change homology in degree $2n-3$. By localization and Poincar\'e duality, we get
  \[
    H_{2n-3}(D_\infty,\QQ)
    \simeq H_{2n-3}^{\rm BM}(D_\infty^{\rm reg},\QQ)
    \simeq H^1(D_\infty^{\rm reg},\QQ)=0.
  \]

Next, since $\overline{X'}$ is klt Fano, it has rational singularities and $H^1(\overline{X'},\cO)=H^2(\overline{X'},\cO)=0$. Writing $\Cl(\overline{X'})$ for the group of Weil divisors modulo principal divisors, Totaro's theorem~\cite[Theorem~3.1]{Tot12} gives
  \[
    \Cl(\overline{X'})\otimes\QQ
    \simeq H_{2n-2}(\overline{X'},\QQ).
  \]
From the localization sequence
  \[
    H_{2n-2}(\overline{X'},\QQ)
    \longrightarrow H_{2n-2}^{\rm BM}(X',\QQ)
    \longrightarrow H_{2n-3}(D_\infty,\QQ)=0,
  \]
restriction is surjective onto $H_{2n-2}^{\rm BM}(X',\QQ)$, so Weil divisor classes span this group. Since $X'$ is normal, we can again remove its singular locus and apply Poincar\'e duality on $X'^{\rm reg}$ to get
  \[
    H_{2n-2}^{\rm BM}(X'^{\rm reg},\QQ)
    \simeq H^2(X'^{\rm reg},\QQ).
  \]

Finally, let $U=\pi^{-1}(X'^{\rm reg})$. By Lemma~\ref{canonical descent}, $U\simeq X'^{\rm reg}$. Let $E_1,\ldots,E_s$ be the irreducible divisorial components of $X\setminus U$. Since the remaining components have complex dimension at most $n-2$, the localization sequence on the smooth manifold $X$ gives
  \[
    \bigoplus_{\nu=1}^{s}\QQ[E_\nu]
    \longrightarrow H^2(X,\QQ)
    \longrightarrow H^2(U,\QQ).
  \]
Given any $\gamma\in H^2(X,\QQ)$, we choose a rational Weil divisor on $X'$ whose class on $X'^{\rm reg}\simeq U$ equals $\gamma|_U$, and let $D$ be its strict transform on $X$. Pick a positive integer $r$ such that $rD$ is integral, and put $[D]=r^{-1}c_1(\cO_X(rD))$. By exactness,
  \[
    \gamma-[D]\in\ker\bigl(H^2(X,\QQ)\to H^2(U,\QQ)\bigr)
    =\Span_{\QQ}\{c_1(\cO_X(E_\nu))\}_{\nu=1}^s.
  \]
Extending scalars from $\QQ$ to $\RR$ proves the lemma.
\end{proof}

Recall that a line bundle $L$ on $X$ has the projective embedding property over $X'$ if it admits sections $s_0,\ldots,s_{N_L}$ with no common zero such that $(\pi,[s_0:\cdots:s_{N_L}]):X\hookrightarrow X'\times\PP^{N_L}$ is a closed embedding; $L$ is $\pi$-ample if some positive tensor power has this property. Numerical equivalence over $X'$, written $\equiv_\pi$, means equal intersection numbers with all compact curves contracted by $\pi$.

\begin{lemma}\label{algebraic class representatives}
For some $N_\alpha\ge1$, there exist algebraic line bundles $L_1,\ldots,L_{N_\alpha}$, each with the projective embedding property over $X'$, and constants $a_1,\ldots,a_{N_\alpha}>0$ such that
  \[
    \alpha=\sum_{j=1}^{N_\alpha}a_jc_1(L_j)\quad\text{in }H^2(X,\RR).
  \]
\end{lemma}
\begin{proof}
By Lemma~\ref{divisor classes}, we write $\alpha=\sum_i b_ic_1(M_i)$ for algebraic line bundles $M_i$ on $X$. For a $\pi$-ample divisor $H$, since $X'$ is affine we can pick a nonzero global section of $\pi_*\cO_X(-H)$, whose divisor $E$ satisfies $E\ge0$ and $E\sim-H$. For a small rational $\delta>0$, the pair $(X,\delta E)$ is klt and
  \[
    K_X+\delta E\equiv_\pi-\delta H.
  \]
Applying the relative cone theorem~\cite[Theorem~16.6]{Fuj11} with ample perturbation $\delta H/2$, relative positivity is determined by finitely many contracted curves $C_1,\ldots,C_{r_0}$ generating the closed cone modulo numerical equivalence. Since $\alpha$ is K\"ahler, for each $\ell=1,\ldots,r_0$ we have
  \[
    \sum_i b_i\deg(M_i|_{C_\ell})>0.
  \]
Taking a small rational box around $(b_i)$ inside this open cone, we can write $(b_i)$ as a convex combination of its rational vertices $(b_{ji})_i$ with weights $\tau_j>0$:
  \[
    b_i=\sum_j\tau_jb_{ji},\qquad \sum_j\tau_j=1,
    \qquad \sum_i b_{ji}\deg(M_i|_{C_\ell})>0
      \quad\text{for every }j,\ell.
  \]
By~\cite[Theorem~4.10]{Fuj11}, each vertex class is $\pi$-ample. Clearing denominators and taking sufficiently high powers, we choose integers $r_j>0$ with $r_jb_{ji}\in\ZZ$ so that the line bundles
  \[
    L_j=\bigotimes_i M_i^{\otimes r_jb_{ji}},\qquad
    a_j=\tau_j/r_j
  \]
define closed embeddings over $X'$ and satisfy $\sum_j a_jc_1(L_j)=\sum_i b_ic_1(M_i)=\alpha$.
\end{proof}

\phantomsection\label{fixed extension proof}
\begin{proof}[Proof of Lemma~\ref{fixed extension}]
We use the extraction and ample-model theorems of~\cite[Corollary~1.4.3 and Theorem~1.2]{BCHM10}, adapting~\cite[proof of Theorem~2.13]{SZ26}. By Lemma~\ref{algebraic class representatives}, we choose Cartier divisors $D_i$ on $X$ and constants $a_i>0$ such that
  \[
     D_X=\sum_i a_iD_i\ \text{is ample over }X',\qquad
     \sum_i a_i c_1(\cO_X(D_i))=\alpha\quad\text{in }H^2(X,\RR).
  \]

We first extend the divisors to a projective model over $\overline{X'}$. By Lemma~\ref{canonical descent}, each $\pi$-exceptional prime divisor defines a divisorial valuation over $\overline{X'}$ of discrepancy zero. On a log resolution of $\overline{X'}$ where these finitely many valuations appear as prime divisors, we apply~\cite[Corollary~1.4.3]{BCHM10} to them and the klt pair $(\overline{X'},0)$ (whose log discrepancies are $1$ and which has no non-klt centers). This gives a projective birational morphism $f:W\to\overline{X'}$ with $W$ $\QQ$-factorial whose exceptional prime divisors are precisely these valuations. In particular, $K_W=f^*K_{\overline{X'}}$ and $W$ is klt. Let $W'=f^{-1}(X')$. Because $W'$ and $X$ have the same prime divisors, the birational map $W'\dashrightarrow X$ is an isomorphism in codimension one. Let $D_{W,i}$ be the closure in $W$ of the strict transform of $D_i$, choose integers $r_i>0$ so that $r_iD_{W,i}$ is Cartier, and set $D_W=\sum_i a_iD_{W,i}$.

Next, we pass to a model where the extended divisor is relatively ample. Since $f_*\cO_W(r_iD_{W,i})$ has rank one, for $b_i\gg1$ we can choose a nonzero global section after twisting by $b_iH_\infty$, giving an effective divisor $G_i\ge0$ with $G_i\sim r_iD_{W,i}+b_i f^*H_\infty$. Set $G=\sum_i(a_i/r_i)G_i$ and $b=\sum_i a_ib_i/r_i$. For sufficiently small $\delta>0$, the pair $(W,\delta G)$ is klt and
  \[
    K_W+\delta G\sim_{\RR}\delta D_W+ f^*(K_{\overline{X'}}+\delta bH_\infty).
  \]
Since $f$ is birational, this divisor is big over $\overline{X'}$. By~\cite[Theorem~1.2(2)]{BCHM10}, it admits a relative log canonical model $g:W\dashrightarrow Y$, with $\bar\pi:Y\to\overline{X'}$ projective birational and $K_Y+\delta g_*G$ ample over $\overline{X'}$. Because $g$ is a birational contraction, every $\bar\pi$-exceptional prime is the transform of an $f$-exceptional prime and has discrepancy zero. Comparing coefficients of prime divisors gives
  \[
    K_Y=\bar\pi^*K_{\overline{X'}},\qquad
    K_Y+\delta g_*G\sim_{\RR}
     \delta g_*D_W+\bar\pi^*(K_{\overline{X'}}+\delta bH_\infty).
  \]
So $Y$ is klt, and $D_Y=g_*D_W$ is $\RR$-Cartier and ample over $\overline{X'}$.

We now identify $\bar\pi^{-1}(X')$ with $X$. On a common resolution $p:\widetilde W\to W'$ and $q:\widetilde W\to X$, set
  \[
    E=p^*(D_W|_{W'})-q^*D_X.
  \]
Since $W'\dashrightarrow X$ is an isomorphism in codimension one, we have $p_*E=q_*E=0$. For any $p$-contracted curve $C$, the image $q(C)$ is contracted over $X'$, so $(-E)\cdot C=q^*D_X\cdot C\ge0$. By the negativity lemma~\cite[Lemma~3.39]{KM98}, we have $E\ge0$. Thus $p^*(D_W|_{W'})-q^*D_X$ is effective and $q$-exceptional, meaning that $W'\dashrightarrow X$ is $D_W$-nonpositive over $X'$. Since $D_X$ is ample over $X'$, $X$ is the ample model of $D_W|_{W'}$ over $X'$~\cite[Definition~3.6.5 and Lemma~3.6.6(4)]{BCHM10}. Because $\bar\pi^{-1}(X')$ has the same property, uniqueness of the ample model~\cite[Lemma~3.6.6(1)]{BCHM10} identifies $\bar\pi^{-1}(X')\simeq X$ over $X'$, with $D_Y|_X=D_X$. Over $(\overline{X'})^{\rm reg}$, since $\bar\pi$ is crepant while every exceptional divisor over a smooth variety has positive discrepancy, there are no exceptional prime divisors. Therefore a relatively ample Cartier divisor agrees with the pullback of its pushforward in codimension one and hence everywhere, so it has degree zero on any contracted curve. Because $D_Y$ is relatively ample, no such curves can exist, and $\bar\pi$ is an isomorphism over $(\overline{X'})^{\rm reg}$.

Finally, we extend the absolute class to $Y$. For $c\gg1$, the divisor $\overline D=D_Y+c\bar\pi^*H_\infty$ is ample on $Y$, and its restriction to $X$ still represents $\alpha$ because $z_0^\ell$ trivializes $\cO_{\overline{X'}}(H_\infty)$ on $X'$. Writing $\overline D=\sum_j d_jT_j$ for Cartier divisors $T_j$ on $Y$, we take a rational box around $(d_j)$ inside the open ample cone and express $(d_j)=\sum_i\tau_i(d_{ij})$ as a convex combination of its vertices with $\tau_i>0$. Choosing integers $k_i>0$ so that each $L_i=\cO_Y(\sum_j k_id_{ij}T_j)$ is very ample, with projective embedding $\iota_i$ and $c_i=\tau_i/k_i$, we get
  \[
     \sum_i c_i[\iota_i^*\omega_{\rm FS}|_X]
       =\sum_i c_ic_1(L_i|_X)=[\overline D|_X]=\alpha.\qedhere
  \]
\end{proof}

\subsection{The affine disk estimate and fixed resolutions}\label{density proofs}
We return to the original affine canonical power $m$ from Section~\ref{canonical forms}. On each affine fiber $X'_t$, we use its canonical frame $\widehat\Omega_t$ and the measures
\[
 \mu_t^{\rm can}=|\widehat\Omega_t|^{2/m},\qquad
 \nu_t=(dd^c|z|^2)^n|_{(X'_t)^{\rm reg}}.
\]
\phantomsection
For every increasing $n$-tuple $I=(i_1,\ldots,i_n)$, write $dz_I=dz_{i_1}\wedge\cdots\wedge dz_{i_n}$, and define
\[
  dz_{I_1}\otimes\cdots\otimes dz_{I_m}=h_{t,\mathbf I}\widehat\Omega_t,
  \qquad \mathbf I=(I_1,\ldots,I_m),\qquad
  \mathfrak a_t=(h_{t,\mathbf I})_{\mathbf I}.
\]
Because $X'_t$ is normal, the coefficients $h_{t,\mathbf I}$ extend to regular functions on $X'_t$, and $\mathfrak a_t$ is the image of $(\bigwedge^n\Omega^1_{X'_t})^{\otimes m}\to K_{X'_t}^{[m]}$ in the frame $\widehat\Omega_t$. In local regular coordinates $w$, writing $dz_I=j_I\,dw^1\wedge\cdots\wedge dw^n$ and $\widehat\Omega_t=a(dw^1\wedge\cdots\wedge dw^n)^{\otimes m}$, we have
\[
  \nu_t=2^n n!\sum_I|j_I|^2\,d\lambda,\qquad
  \mu_t^{\rm can}=n!|a|^{2/m}\,d\lambda,\qquad
  \sum_{\mathbf I}|h_{t,\mathbf I}|^2
       =|a|^{-2}\Bigl(\sum_I|j_I|^2\Bigr)^m.
\]
Hence, for any $p>1$,
\begin{equation}\label{canonical density formula}
  \left(\frac{d\mu_t^{\rm can}}{d\nu_t}\right)^p d\nu_t
  =2^{-n(p-1)}
    \Bigl(\sum_{\mathbf I}|h_{t,\mathbf I}|^2\Bigr)^{-(p-1)/m}\,d\mu_t^{\rm can}.
\end{equation}

For $t=0,1$, we choose a log resolution of $\mathfrak a_t$ on $X'_t$. For each component $E$ of the exceptional divisor or of the resolved ideal divisor, write $a_E$ for its discrepancy and $e_E=\ord_E(\mathfrak a_t)$. By Lemmas~\ref{canonical descent} and~\ref{canonical normalization}, we have $a_E>-1$. Since there are only finitely many components, we can choose a rational number $p_+$ satisfying
\begin{equation}\label{density exponent}
  1<p_+<1+m,\qquad
  a_E+1>\frac{p_+-1}{m}\,e_E
  \quad\text{on both affine resolutions}.
\end{equation}
Because these ideals and discrepancies depend only on the embedded affine varieties $X',\cC$ (changing a canonical frame only multiplies the generators by a unit), the exponent $p_+$ can be fixed before choosing $q$ and $b$.

\begin{lemma}
For any fixed $q,b$ as in~\eqref{integral weight choice} and any $L<\infty$, there exist $t_L>0$ and $C_L<\infty$ (which may depend on $q,b$) such that
  \[
    \sup_{|t|<t_L}\int_{X'_t\cap B_L}
       \left(\frac{d\mu_t^{\rm can}}{d\nu_t}\right)^{p_+}d\nu_t
       \le C_L.
  \]
\end{lemma}
\begin{proof}
We adapt the residue calculation in~\cite[proof of Lemma~3.5]{GGZ24}, keeping the exponent $p_+$ from~\eqref{density exponent}. Set $c=(p_+-1)/m$, and let $W=\cX'$ over a disk with coordinate $t$. Using the relative frame $\widehat\Omega$ from Lemma~\ref{relative canonical tensor}, products of the relative coordinate differentials define coefficients $h_{\mathbf I}$ on $W$. They are regular on the smooth charts of the family and extend across the complement (which has codimension at least two) because $W$ is normal. By restriction, $h_{\mathbf I}|_{X'_t}=h_{t,\mathbf I}$, so the ideal $\mathfrak a=(h_{\mathbf I})_{\mathbf I}$ satisfies $\mathfrak a\cO_{X'_t}=\mathfrak a_t$.

We first compare vanishing orders on the total space $W$. On the chosen resolution of $X'_0$, the pullback of the right-hand side of~\eqref{canonical density formula} for $p=p_+$ is comparable on a relatively compact coordinate chart to $\prod_i|w_i|^{2(a_i-ce_i)}\,d\lambda(w)$, which is locally integrable by~\eqref{density exponent}. Choose a general linear combination $g$ of the $h_{\mathbf I}$. On the same resolution, by Bertini's theorem, the divisor of $g|_{X'_0}$ has fixed multiplicities $e_i$ together with a smooth moving part transverse to the exceptional divisor. Since $c<1$ and $a_i-ce_i>-1$, the pair $(X'_0,c\Div(g|_{X'_0}))$ is klt. Because the central fiber $X'_0$ is normal and Cartier and $W$ is smooth at every codimension-one point of $X'_0$, the adjunction boundary is precisely $c\Div(g|_{X'_0})$. By inversion of adjunction~\cite[Theorem~5.50]{KM98}, the pair $(W,X'_0+c\Div(g))$ is plt near $X'_0$. Therefore, for every divisor $E$ over $W$ near $X'_0$ other than the strict transform of $X'_0$, with discrepancy $k_E$ over $W$, we have
  \[
     k_E+1-\ord_E(t)-c\ord_E(\mathfrak a)
     \ge k_E+1-\ord_E(t)-c\ord_E(g)>0.
  \]

Next, we integrate on the fibers. Take a log resolution $\rho:\widetilde W\to W$ of $W$, $X'_0$, and $\mathfrak a$. Near $\rho^{-1}(X'_0)$, use a polydisk with coordinates $w_0,\ldots,w_n$, and let $k_i$ be the discrepancy of $w_i=0$ over $W$ (with $k_i=0$ for nonexceptional coordinate divisors). After absorbing a unit, we can write
  \[
     t=\prod_{i=0}^nw_i^{c_i},\qquad
     \mathfrak a\cO_{\widetilde W}=\Bigl(\prod_{i=0}^nw_i^{e_i}\Bigr),
     \qquad \delta_i=k_i+1-c_i-ce_i.
  \]
If the strict transform of $X'_0$ meets the chart, we take it to be $w_0=0$, so $c_0=1$, $k_0=e_0=0$, and $\delta_0=0$; otherwise we pick any $c_0>0$, giving $\delta_0>0$. In both cases, $\delta_i>0$ for all $1\le i\le n$. The pullback of $\widehat\Omega\otimes(dt)^{\otimes m}$ is a unit times $\prod_i w_i^{mk_i}\,(dw_0\wedge\cdots\wedge dw_n)^{\otimes m}$. For $t\ne0$, solving for $w_0$ brings in the residue factor $(\partial t/\partial w_0)^{-1}=w_0/(c_0t)$ for each top form. Hence on each branch, writing $w'=(w_1,\ldots,w_n)$, we have
  \begin{align*}
    \rho^*\mu_t^{\rm can}
     &\sim |w_0|^{2(k_0+1-c_0)}
             \prod_{i=1}^n|w_i|^{2(k_i-c_i)}\,d\lambda(w'),\\
    \rho^*\!\left[\left(\frac{d\mu_t^{\rm can}}{d\nu_t}\right)^{p_+}
                 d\nu_t\right]
     &\le C |w_0|^{2\delta_0}
             \prod_{i=1}^n|w_i|^{2(\delta_i-1)}\,d\lambda(w').
  \end{align*}
There are at most $c_0$ branches over $w'$. Since $\delta_0\ge0$ and $\delta_i>0$ for $i\ge1$, integrating over $|w_i|\le1$ bounds their total integral by $Cc_0\prod_{i=1}^n(\pi/\delta_i)$ independently of $t\ne0$. Because $\rho$ is proper, finitely many such charts cover $\rho^{-1}(X'_0\cap\overline B_L)$ and hence also cover $\rho^{-1}(X'_t\cap\overline B_L)$ for all small $|t|$, while the case $t=0$ is already covered by the local integrability above.
\end{proof}

\begingroup
  \setlength{\bibitemsep}{-.5pt}
  \printbibliography
\endgroup
\end{document}